\documentclass[11pt,a4paper]{article}
\usepackage[T1]{fontenc}
\usepackage[a4paper,textwidth=155mm,textheight=236mm,centering,headsep=15pt]{geometry}
\usepackage{amsmath,amssymb,amsthm,mathtools}
\usepackage{lmodern}
\usepackage{microtype,xcolor,mathrsfs}
\usepackage{booktabs,tabularx,enumitem}
\usepackage{tikz}
\usetikzlibrary{arrows.meta}
\usepackage[font=small,labelfont=bf,labelsep=period]{caption}
\usepackage{tocloft}
\setlist[enumerate]{leftmargin=*,topsep=4pt,itemsep=2pt,parsep=1pt}
\newcolumntype{Y}{>{\raggedright\arraybackslash}X}
\definecolor{navy}{RGB}{23,58,91}
\usepackage[colorlinks,linkcolor=navy,citecolor=navy,urlcolor=navy,bookmarksnumbered]{hyperref}
\hypersetup{pdftitle={The N-body problem with arbitrary masses: invariant tori via a nested critical point framework},pdfauthor={Yuxuan Qin and Yong Li}}
\usepackage{bookmark}
\newcommand{\resultmark}[2]{\bookmark[level=3,dest=\csname @currentHref\endcsname]{#1\space\thethm\space #2}}
\numberwithin{equation}{section}
\newtheorem{thm}{Theorem}[section]
\newtheorem{prop}[thm]{Proposition}
\newtheorem{lem}[thm]{Lemma}
\newtheorem{cor}[thm]{Corollary}
\theoremstyle{definition}

\theoremstyle{remark}

\newtheorem{rem}[thm]{Remark}
\newcommand{\step}[2]{\par\addvspace{.52\baselineskip}\noindent
  \textbf{Step #1.}\enspace\textit{#2.}\enspace\ignorespaces}
\newcommand{\R}{\mathbb R}
\newcommand{\T}{\mathbb T}
\newcommand{\Z}{\mathbb Z}
\newcommand{\C}{\mathbb C}
\newcommand{\ii}{\mathrm i}

\newcommand{\cH}{\mathcal H}

\newcommand{\av}[1]{\int_{\T^m} #1\,d\theta}
\newcommand{\dd}{\,\mathrm d}
\newcommand{\doi}[1]{\href{https://doi.org/#1}{doi:\nolinkurl{#1}}}
\newcommand{\arx}[1]{\href{https://arxiv.org/abs/#1}{arXiv:#1}}

\DeclareMathOperator{\Rea}{Re}
\allowdisplaybreaks[2]

\newcommand{\avg}[1]{\left\langle #1\right\rangle}
\newcommand{\norm}[1]{\left\|#1\right\|}
\newcommand{\GL}{\mathrm{GL}}\newcommand{\SL}{\mathrm{SL}}

\newcommand{\ddist}{\operatorname{dist}}
\newcommand{\diag}{\operatorname{diag}}
\newcommand{\Span}{\operatorname{span}}
\newcommand{\e}{\mathrm e}

\newcommand{\pr}{\operatorname{pr}}
\newcommand{\rank}{\operatorname{rank}}
\newcommand{\vol}{\operatorname{vol}}
\newcommand{\tr}{\operatorname{tr}}
\newcommand{\im}{\operatorname{im}}
\newcommand{\GF}{\mathcal G}

\newcommand{\Q}{\mathbb Q}

\newcommand{\authoraddress}[3]{%
  {\footnotesize\textsuperscript{#1}#2\par
   \href{mailto:#3}{\texttt{#3}}\par}%
}

\begin{document}
\pdfbookmark[1]{Abstract}{abs}
\begin{center}
{\Large\bfseries
The $N$-body problem with arbitrary masses:\\[2pt]
invariant tori via a nested critical point framework\par}
\medskip
{\large Yuxuan Qin\textsuperscript{1} and Yong Li\textsuperscript{2}\par}
\smallskip
\authoraddress{1}
  {School of Mathematics and Statistics, Northeast Normal University, Changchun, 130024, P.R. China}
  {yxqin888@nenu.edu.cn}
\smallskip
\authoraddress{2}
  {School of Mathematics, Jilin University, Changchun, 130012, P.R. China}
  {liyong@jlu.edu.cn}
\end{center}
\begin{abstract}
We prove the existence of infinitely many high-dimensional real-analytic
invariant tori in the $N$-body problem ($N\geqslant3$) for arbitrary
positive masses and every prescribed Diophantine frequency vector
of the corresponding torus dimension.
We treat the Newtonian potential $-r^{-1}$,
the homogeneous strong-force potential $-r^{-\alpha}$ ($\alpha>2$),
and the mixed potential $-r^{-1}-\varepsilon r^{-\alpha}$
(fixed $\varepsilon>0$). The tori carry global, collision-free
quasiperiodic motions and can be chosen pairwise disjoint and distinct
even up to orthogonal transformations.
In the Newtonian and mixed cases, these tori attain the maximal frequency
ranks of positions and mutual distances and, as the frequency varies,
occupy positive volume in phase space. In the Newtonian case, they also
occupy positive surface measure on every negative energy level.
To establish these results, we develop a nested critical point framework
on Fourier spaces that requires no infinite KAM iteration.
\end{abstract}
\begin{quote}\small

\end{quote}
\begingroup
\small
\setlength{\cftbeforesubsecskip}{0pt}
\setlength{\cftbeforesecskip}{2pt}
\setlength{\cftsubsecnumwidth}{2.8em}
\tableofcontents
\endgroup
\bookmarksetup{depth=3}
\clearpage
\section{Introduction}\label{sec:intro}
\begingroup
\linespread{0.85}\selectfont
\enlargethispage{0.6\baselineskip}

We prove that for arbitrary positive masses the spatial Newtonian
$N$-body problem ($N\geqslant3$) admits global, collision-free
quasiperiodic motions with $3N-4$ independent frequencies in the positions
and $3N-5$ in the mutual distances. Both ranks are simultaneously maximal
among real-analytic invariant tori with rationally independent frequencies.

For fixed masses, can every Diophantine vector $\omega\in\R^{3N-4}$ be realized as the
frequency vector of such a torus? For each prescribed $\omega$, are
there infinitely many geometrically distinct invariant tori with this
frequency? As $\omega$ varies, does the union of these tori have positive
volume in phase space and positive surface measure on every negative
energy level?

We answer all three questions affirmatively. To our knowledge,
Theorem~\ref{thm:newton} is the first result for the spatial Newtonian
$N$-body problem with arbitrary positive masses to combine infinite
multiplicity at every prescribed Diophantine frequency with maximal
frequency ranks of both positions and mutual distances. For Newtonian gravity in
dimensions $2\leqslant D\leqslant 2(N-1)$, the corresponding ranks are
$d_{\rm N}$ and $d_{\rm N}-r$, with the notation in \eqref{eq:dims-main}. For the mass ratios of the Sun
and the eight planetary systems in three dimensions, the two ranks are
$23$ and $22$. The multiplicity result extends to mixed potentials in the
same range of dimensions and to homogeneous strong forces for
$3\leqslant D\leqslant 2(N-1)$. In all three cases, finite-order normal
forms allow us to apply a nested critical point framework on Fourier
spaces without an infinite KAM iteration. For the general theory, see our companion paper~\cite{NCP}.

\subsection{Background and main difficulties}

In Newton's planetary regime~\cite[Book~I, Proposition~LXV]{Newton},
the planetary masses are small relative to the central mass.
For classical KAM results see~\cite{Kol,Mos}. Arnol'd~\cite{Arnold}
treated properly degenerate systems (see also~\cite{CPdeg}).
For sufficiently small planetary masses, F\'ejoz~\cite{FeH}, following Herman,
and Chierchia and Pinzari~\cite{CP} proved that spatial motions with
$3N-4$ independent frequencies occupy positive phase volume.
For well-spaced orbits in this regime, Pinzari~\cite{Pin} obtained motions with $3N-5$ frequencies.
Newton also used scale separation at fixed masses.
A distant body imparts nearly equal accelerations to the members of a close subsystem. In the planar three-body problem with
masses not all equal, Guardia, Mart\'in, Paradela and Seara~\cite{GMPS}
constructed oscillatory motions in which the third body makes arbitrarily
large excursions and returns. F\'ejoz studied the planar~\cite{FeP}
and spatial~\cite{FeK} lunar three-body problems. In the spatial case,
Zhao~\cite[Theorem~6.1 and the following sentence]{Zhao} obtained a
positive-measure family of five-dimensional tori. For general $N$ and arbitrary
positive masses, F\'ejoz announced a positive-measure result in $\R^3$~\cite{FeL}
and, as reported in~\cite[Remark~3.2]{BFM}, the existence of planar tori.

The abstract~\cite{FeL} does not state the prescribed-frequency, fixed-frequency
multiplicity, or frequency-rank conclusions proved here. Even a full-measure set of frequencies can miss the countable orbit
$\GL(d,\Z)\omega$ of a given $\omega\in\R^d$. For Diophantine $\omega$,
we choose the scales to place a point of this orbit in the frequency
range of the normal form while controlling the small divisors. An
integral change of angles recovers $\omega$ in physical time without
changing the torus itself.

To determine which frequencies persist after removing overall rotations,
we consider the mutual distances. Whenever a motion repeats up to a
rotation, all mutual distances have a common period. On our tori they
jointly carry at least two independent frequencies and retain their
full frequency module after normalization by the size of the configuration.

The passage from periodic to quasiperiodic motion changes the domain of
the action. Poincar\'e~\cite{Poincare1890,Poincare1892} studied periodic orbits,
which are critical points of the action on loops. Under Gordon's strong-force
condition~\cite{Gor}, Coti Zelati~\cite{cz} used symmetry to obtain periodic
orbits and Montgomery~\cite{Mont} obtained reduced periodic orbits in tied free
homotopy classes. For Newtonian gravity, Chen~\cite{Chen} constructed
quasiperiodic motions of four and six equal masses. Chen, Ouyang and
Xia~\cite{COX} obtained collision-free planar minimizers for arbitrary
positive masses under rotation and reflection symmetries. To prescribe several frequencies we pass
from loops to maps of a torus. The only differential operator entering
Percival's action~\cite{Per} is $D_\omega=\omega\cdot\partial_\theta$.
Since $k\cdot\omega$ can approach zero as $|k|\to\infty$, a bound on
$D_\omega u$ alone cannot control high Fourier modes. A uniform analytic
bound on the approximate critical points restores compactness.
\par\endgroup

\clearpage
\subsection{Main results}\label{sec:main}
\begingroup
\setlength{\abovedisplayskip}{4pt plus 1pt minus 1pt}
\setlength{\belowdisplayskip}{4pt plus 1pt minus 1pt}
\setlength{\belowdisplayshortskip}{4pt plus 1pt minus 1pt}
Let $N=n+1\geqslant3$ and $\alpha>2$. For $0\leqslant i\leqslant n$,
let $m_i>0$, $q_i\in\R^D$ and $p_i=m_i\dot q_i$ denote the mass,
position and momentum of the $i$th body, respectively. Set
\[
 r_{ij}=|q_i-q_j|,\qquad
 T=\sum_{i=0}^n\frac{|p_i|^2}{2m_i},\qquad
 U_\beta=\sum_{0\leqslant i<j\leqslant n}\frac{m_im_j}{r_{ij}^{\beta}},
 \quad\beta>0.
\]
On the collision-free barycentric phase space
\[
 \mathcal P_{N,D}=\left\{(q,p):\sum_i m_iq_i=\sum_i p_i=0,\
r_{ij}>0\ \text{for all }i<j\right\},
\]
we consider the Hamiltonians
\begin{equation}\label{eq:three}
 H_{\rm S}=T-U_\alpha,\quad H_{\rm N}=T-U_1,\quad
 H_\varepsilon=T-U_1-\varepsilon U_\alpha,\quad \varepsilon\geqslant0.
\end{equation}
Let $\Phi_H^t$ denote the Hamiltonian flow generated by $H$, with
$\iota_{X_H}\Omega=-\dd H$ and $\Omega=\sum_i\dd p_i\wedge\dd q_i$.
With the gravitational constant normalized to one, the equations of motion
for $H_{\rm N}$ read
\begin{equation}\label{eq:N}
 \ddot{q}_i=-\sum_{j\ne i}m_j\frac{q_i-q_j}{r_{ij}^{3}},
 \quad 0\leqslant i\leqslant n .
\end{equation}
On $\T^d=\R^d/(2\pi\Z)^d$ we use normalized Haar measure and write
$D_\omega=\omega\cdot\partial_\theta$. A torus of frequency $\omega\in\R^d$
is a real-analytic embedding $K:\T^d\to\mathcal P_{N,D}$ satisfying
\begin{equation}\label{eq:torus}
 D_\omega K=X_H(K),\quad
 \Phi_H^tK(\theta)=K(\theta+t\omega)\quad(t\in\R).
\end{equation}
We count tori by their images. If $K$ has frequency $\mathsf U\omega$
with $\mathsf U\in\GL(d,\Z)$, then $K\circ\mathsf U$ has frequency
$\omega$ and the same image.

A vector $\omega\in\R^d$ is \emph{Diophantine} if there exist
$\gamma>0$ and $\tau\geqslant1$ such that
\[
 |k\cdot\omega|\geqslant\frac{\gamma}{|k|_1^\tau}
 \quad\text{for all }0\ne k\in\Z^d,\qquad |k|_1=\textstyle\sum_{i=1}^d|k_i|.
\]

For an observable $F$ on $\T^d$, let $L(F)\subset\Z^d$ be the lattice
generated by the Fourier supports of its components. Its frequency
module is $\Gamma(F)=L(F)\cdot\omega$ and its frequency rank is
$\mathfrak r(F)=\rank_{\Z}\Gamma(F)$. We consider the positions
$Q=(q_i)_i$, the mutual distances $R=(r_{ij})_{i<j}$ and the normalized
distances $S=R/\sqrt{\mathcal I}$, where $\mathcal I=\sum_i m_i|q_i|^2$.
Set
\begin{equation}\label{eq:dims-main}
 r=\lfloor D/2\rfloor,\qquad
 d_{\rm N}=Dn-\lfloor (D-1)^2/4\rfloor,\qquad
 d_{\rm S}=d_{\rm N}-n.
\end{equation}

By compactness, \eqref{eq:torus} yields global, bounded, uniformly collision-free motions.

\begin{thm}[Newtonian and mixed potentials]\label{thm:newton}
\resultmark{Theorem}{Newtonian and mixed potentials}
Let $N=n+1\geqslant3$ and $2\leqslant D\leqslant2n$. Fix arbitrary
masses $m_0,\ldots,m_n>0$. Let $H=H_{\rm N}$ or $H=H_\varepsilon$
with fixed $\alpha>2$ and $\varepsilon>0$.
\begin{enumerate}[label=\textup{(\roman*)},ref=(\roman*),itemsep=3pt]
\item\label{it:exist}\textup{\textbf{Existence and multiplicity.}}
Every Diophantine vector $\omega\in\R^{d_{\rm N}}$ is realized as the
frequency vector of infinitely many pairwise disjoint real-analytic
invariant $d_{\rm N}$-tori of $H$, distinct modulo simultaneous
orthogonal transformations.
\item\label{it:ranks}\textup{\textbf{Maximal frequency ranks.}}
On each of these tori,
\begin{equation}\label{eq:N-claims}
 \begin{gathered}
 \min_{\theta,\,i<j}r_{ij}(\theta)>0,\qquad
 \Span\{q_i(t):0\leqslant i\leqslant n,\ t\in\R\}=\R^D,\\
 \Gamma(Q)=\Z^{d_{\rm N}}\cdot\omega,\quad
 \Gamma(R)=\Gamma(S),\quad
 \mathfrak r(R)=\mathfrak r(S)=d_{\rm N}-r .
 \end{gathered}
\end{equation}
The ranks $d_{\rm N}$ for positions and $d_{\rm N}-r$ for mutual
distances are simultaneously maximal among real-analytic invariant
tori with rationally independent frequencies.
\item\label{it:measure}\textup{\textbf{Positive measure.}}
As the frequency varies, the tori satisfying \eqref{eq:N-claims}
with Diophantine frequencies cover a compact set
$\mathcal K\subset\mathcal P_{N,D}$ of positive Lebesgue measure.
For $H=H_{\rm N}$ they also cover, for every $E<0$, a compact set
$\mathcal K_E\subset H_{\rm N}^{-1}(E)$ of positive induced surface measure.
\end{enumerate}
\end{thm}
\endgroup

Proposition~\ref{prop:rank-bounds} proves the rank bounds for arbitrary
angular momentum. At fixed frequency there are countably infinitely
many torus images in the nondegenerate class on a regular section
specified in Proposition~\ref{prop:exact}.

For the masses in Section~\ref{sec:solar}, label the Sun and the eight
planetary systems $0,\ldots,8$ in planetary order and set
$M_i=\sum_{j=0}^i m_j$. Let $\Pi$ be the orthogonal projection onto an
oriented plane. Along a trajectory on which $\Pi(q_i(t)-q_0(t))$ never
vanishes, let $\psi_i(t)$ be a continuous argument of this vector.

\begin{cor}[Nine-body model of the Solar System]\label{cor:solar}
\resultmark{Corollary}{Nine-body model of the Solar System}
For these masses in $\R^3$, every Diophantine vector $\omega\in\R^{23}$
is realized as the frequency vector of infinitely many pairwise disjoint
collision-free real-analytic Newtonian $23$-tori, distinct modulo rotations, with
\[
 \Gamma(Q)=\Z^{23}\cdot\omega,\quad \Gamma(R)=\Gamma(S),\quad
 \mathfrak r(R)=\mathfrak r(S)=22 .
\]
For every $0<\delta<1/3$, the tori can be chosen so that for each torus
there are an oriented plane and radii $A_1,\ldots,A_8>0$ such that
every trajectory on that torus satisfies
\begin{equation}\label{eq:solar-shells}
 \frac{A_i}{A_{i+1}}<\delta\quad(1\leqslant i<8),\quad
 \sup_{t\in\R}\left|\frac{|q_i(t)-q_0(t)|}{A_i}-1\right|<\delta
       \quad(1\leqslant i\leqslant8).
\end{equation}
The projected heliocentric vectors never vanish. Their mean angular
velocities are positive, rationally independent and satisfy
\begin{equation}\label{eq:solar-rates}
 \Omega_i=\lim_{t\to+\infty}\frac{\psi_i(t)-\psi_i(0)}{t},\quad
 \left|\frac{\Omega_i^2 A_i^3}{M_i}-1\right|<\delta,\quad
 1\leqslant i\leqslant8 .
\end{equation}
As the frequency varies, the noncollision and rank conclusions hold
on a compact subset of $\mathcal P_{9,3}$ of positive $48$-dimensional
volume and, for each $E<0$, on a compact subset of $H_{\rm N}^{-1}(E)$
of positive surface measure.
\end{cor}

In the natural angles of Section~\ref{sec:solar}, eight frequencies
describe orbital motion, eight apsidal precession and seven nodal
precession. The diagonal rotation about the angular momentum axis is the only independent
continuous phase shift preserving all $36$ mutual distances, so their joint frequency rank is $23-1=22$.
The masses are fixed, whereas the radii $A_i$ are chosen along with the
initial data and need not coincide with the observed semimajor axes.

For the homogeneous strong force the equations of motion are
\begin{equation}\label{orig:eq}
 \ddot{q}_i=-\alpha\sum_{a\ne i}m_a
        \frac{q_i-q_a}{|q_i-q_a|^{\alpha+2}},\quad
 V(q)=-\sum_{0\leqslant a<i\leqslant n}\frac{m_a m_i}{|q_i-q_a|^\alpha},
 \quad \alpha>2 .
\end{equation}

\begin{thm}[Homogeneous strong forces]\label{thm:strong-properties}
\resultmark{Theorem}{Homogeneous strong forces}
Let $N=n+1\geqslant3$, $3\leqslant D\leqslant2n$ and $\alpha>2$.
Fix arbitrary masses $m_0,\ldots,m_n>0$. Every Diophantine vector
$\omega\in\R^{d_{\rm S}}$ is realized as the frequency vector of infinitely
many pairwise disjoint real-analytic invariant $d_{\rm S}$-tori of $H_{\rm S}$,
distinct modulo simultaneous orthogonal transformations.
On each torus,
\[
 \Gamma(Q)=\Z^{d_{\rm S}}\cdot\omega,\qquad
 \Gamma(R)=\Gamma(S),\qquad
 \mathfrak r(R)=\mathfrak r(S)=d_{\rm S}-r .
\]
For every initial phase, the trajectory of each body has affine span
$\R^D$.
\end{thm}

Each Jacobi pair contributes a hyperbolic radial direction.
Corollary~\ref{cor:contract-bound} proves that $d_{\rm S}$ and
$d_{\rm S}-r$ are sharp for tori whose positions jointly span $\R^D$
and which have at least $n$ contracting directions at some point.
In dimension three the span assumption is unnecessary.

For each homogeneous potential, Corollary~\ref{cor:ray} also yields
infinitely many disjoint tori with frequencies $c_j\omega$, $c_j>0$,
on every energy surface of the appropriate sign, negative for $H_{\rm N}$
and positive for $H_{\rm S}$.

\subsection{Method and organization of the paper}

\par\smallskip\noindent\textbf{The nested critical point framework.}
We seek approximate critical points of the action in nested spaces
$V_m$ of trigonometric polynomials. To obtain bounds independent of $m$,
we group the Fourier modes by size. The cancellation established in
Lemma~\ref{lem:localshell} compensates for the loss of derivatives caused by the small divisors. The uniform analytic bound
\eqref{eq:localapriori} allows us to select these points in each $V_m$
and to verify the weighted nested Palais--Smale condition.

\begin{figure}[!ht]
\centering
\setlength{\abovecaptionskip}{6pt}
\begin{tikzpicture}[
  x=1mm,y=1mm,
  every node/.style={font=\small,inner sep=0pt,outer sep=0pt},
  line/.style={draw=navy!85!black,line width=.55pt},
  flow/.style={line,-{Stealth[length=1.6mm,width=1.4mm]}},
  tag/.style={text=navy,font=\small\bfseries,anchor=west},
  claim/.style={anchor=west},
  branch/.style={draw=navy!65,line width=.5pt,align=center,
    minimum width=71mm,minimum height=18mm},
  title/.style={font=\small\bfseries,text=navy}
]
  \node[tag] at (-66,0) {Lemma~\ref{lem:localinverse}};
  \node[claim] at (-31,0) {At fixed $v$, inverse bounds for the Hessian on each $V_l$, $l\leqslant m$};
  \draw[flow] (-50,-2.3) -- (-50,-6.8);
  \node[tag] at (-66,-9) {Lemma~\ref{lem:localshell}};
  \node[claim] at (-31,-9) {Cancellation for $J\leqslant |k|<2J$ offsets the loss of derivatives};
  \draw[flow] (-50,-11.3) -- (-50,-15.8);
  \fill[navy!6] (-74,-16) rectangle (74,-25);
  \draw[line] (-74,-16) -- (74,-16) (-74,-25) -- (74,-25);
  \node[tag] at (-66,-20.5) {Proposition~\ref{prop:localchoice}};
  \node[claim] at (-31,-20.5) {The a priori estimate \eqref{eq:localapriori} is uniform in the cutoff $m$};
  \foreach \x in {-38.5,38.5} {\draw[flow] (\x,-25) -- (\x,-30);}
  \node[branch] (pick) at (-38.5,-39) {
    \textbf{Selection on each finite section}\\[1.6pt]
    Residual minimization and continuation\\[1.6pt]
    $f_1(v_m)=g_m,\quad\Theta_m(v_m)\to0$};
  \node[branch] (bound) at (38.5,-39) {
    \textbf{Weighted nested PS condition}\\[1.6pt]
    $w_j\in\mathcal C_{m_j},\quad\Theta_{m_j}(w_j)\to0$\\[1.6pt]
    $\displaystyle\Longrightarrow\quad\sup_j |w_j|_{\widehat s,q}<\infty,\quad\widehat s>s$};
  \draw[line] (pick.south) -- (-38.5,-51) -- (38.5,-51) -- (bound.south);
  \draw[flow] (0,-51) -- (0,-55);
  \node[align=center] at (0,-58) {Extract a subsequence with $J_{m_j}(v_{m_j})\to c$ and check compatibility of first variations.};
  \draw[flow] (0,-61) -- (0,-65);
  \node[tag] at (-66,-68) {Theorem~\ref{o:6.12}};
  \node[claim] at (-31,-68) {A subsequence converges strongly in $H^q$ to a critical point};
  \draw[flow] (-50,-70.3) -- (-50,-74.8);
  \node[tag] at (-66,-77) {Theorem~\ref{thm:local}};
  \node[claim] at (-31,-77) {Translation invariance restores the mean angle equations};
  \draw[flow] (-50,-79.3) -- (-50,-83.8);
  \node[tag] at (-66,-86) {Corollary~\ref{cor:localwhole}};
  \node[claim] at (-31,-86) {Estimate~\eqref{eq:localrate} yields $v_m\to v$ in $H^q$ and $|\cdot|_{s,q}$};
\end{tikzpicture}
\caption{Theorem~\ref{thm:local} and Corollary~\ref{cor:localwhole}.
The left branch selects one sequence. The right branch controls every
sequence with $m_j\to\infty$ and vanishing weighted residual.}
\label{fig:passage}
\end{figure}
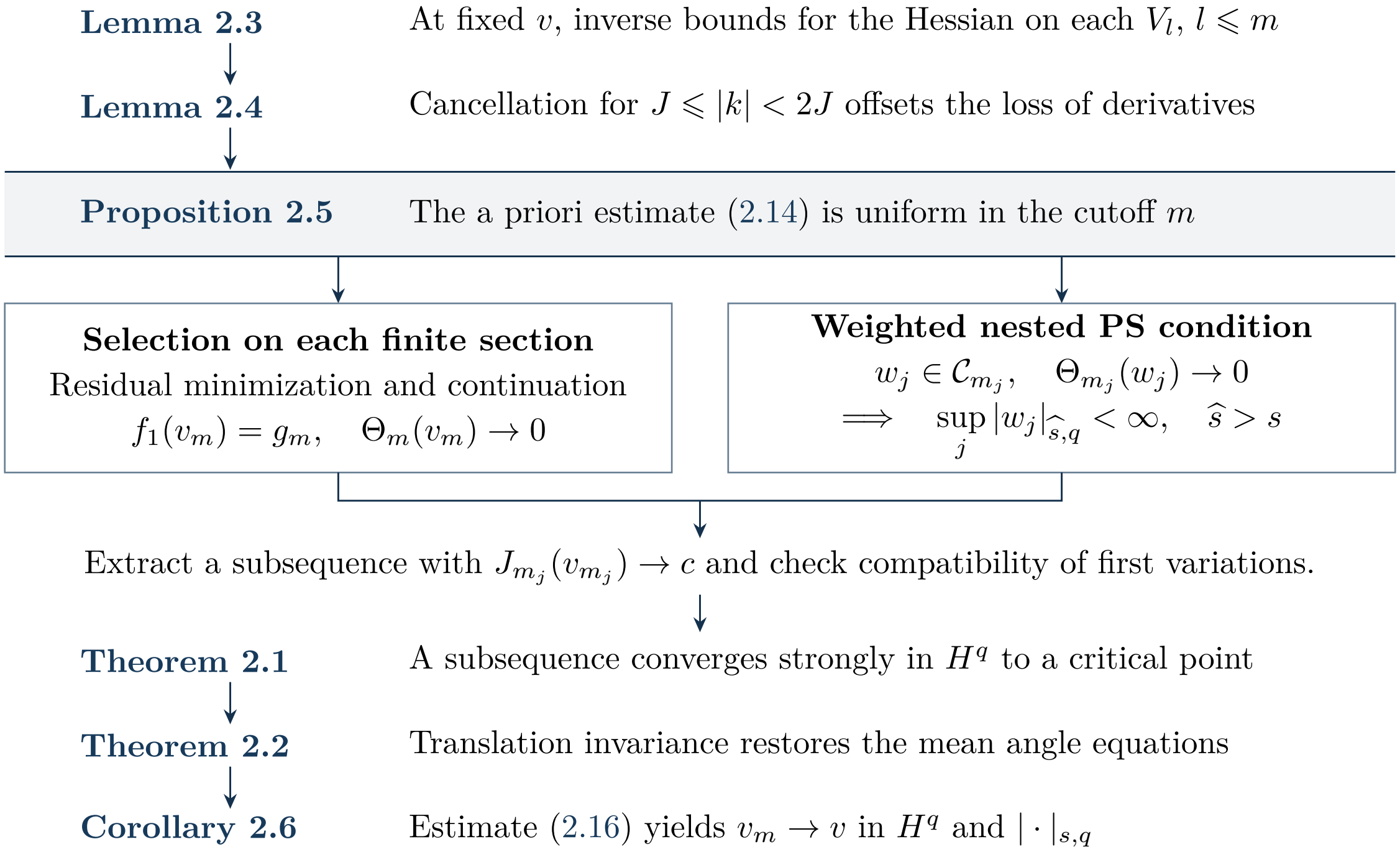

\noindent
Together with convergence in $H^q$, the uniform bound on the wider strip yields
convergence in the analytic norm on the strip of width $s$. In the Newtonian case the coefficient of the strong force
may tend to zero through positive values (Remark~\ref{rem:localmixed}).

\par\smallskip\noindent\textbf{Finite-order normal forms and frequency selection.}
For the strong force the slow twist comes from averaging the interaction
of the orbital planes. At each Newtonian splitting we average over the
fast angles and normalize the secular Hamiltonian through degree six.
The quartic terms determine the twist and the eighth-order remainder
permits further averaging to any finite order.
Lemma~\ref{app:GL} and Corollary~\ref{cor:arith-natural} place
$\mathsf U\omega$ in the frequency domain with polynomial bounds on
$\|\mathsf U\|$ of degree independent of that order. For fixed
$\varepsilon>0$, Proposition~\ref{prop:arith-dilate} controls the divisors
under the dilation that reduces the additional interaction.

\par\smallskip\noindent\textbf{Multiplicity and measure.}
At fixed $\omega$, varying the scales separates the ranges of one mutual
distance. For Newtonian and mixed potentials at fixed scales,
\eqref{eq:stability} makes the angles and frequencies bi-Lipschitz
coordinates on the union of the graphs (Lemma~\ref{lem:readfreq}).
This union has positive volume in the section. Rotations yield positive
phase volume. Newtonian scaling extends the surface measure conclusion
to every negative energy level.

\enlargethispage{\baselineskip}
\par\smallskip\noindent\textbf{Organization of the paper.}
Section~\ref{sec:framework} proves Theorem~\ref{thm:local}.
Section~\ref{part:nb} treats \hyperref[thm:strong-properties]{strong forces}
and develops arithmetic and geometric arguments used in
Section~\ref{part:newton} to prove the \hyperref[thm:newton]{main theorem}
and the \hyperref[cor:solar]{nine-body corollary}.
Appendix~\ref{sec:density} proves that the graphs cover a fraction
of at least $1-C\lambda^{B-20}$ of the last action domain at each angle.
Appendix~\ref{sec:locate} bounds the distance from a given state to a Newtonian torus.

\clearpage
\section{A nested critical point framework}\label{sec:framework}\label{sec:proofs}\label{part:local}

Theorem~\ref{o:6.12} is a compactness criterion for approximate
critical points chosen independently on nested spaces.
Theorem~\ref{thm:local} applies it to a Hamiltonian action at a fixed
frequency. Lemma~\ref{lem:passage} collects the conclusions needed
in Sections~\ref{part:nb} and~\ref{part:newton}. See~\cite{Mos,SZ,Zeh} for small divisors,
\cite{Bou} for Fourier truncations and~\cite{CW} for Newton iteration in wave equations.

The main issue is to bound the displacement in an analytic norm
uniformly in the cutoff. A bound on the directional derivative alone
leaves the transverse derivatives uncontrolled. Moreover, projecting a
critical point to a lower Fourier space need not preserve criticality.
For each trial map we estimate the compressed Hessians at all lower Fourier levels.

Taking $g=0$ in Proposition~\ref{prop:localchoice} suffices for
existence. We allow nonzero residuals at every level. The error
estimate of Corollary~\ref{cor:localwhole} yields local uniqueness
and continuity in the frequency in Section~\ref{sec:measure}.

\subsection{The weighted nested Palais--Smale condition}\label{sec:ps}
Mawhin and Willem~\cite[Sections~8--9]{MW} survey weighted
Palais--Smale conditions and the Galerkin $(\mathrm{PS})^*$ condition.
Here both the functional and the weight may vary with the level.

A small first variation need not control the high Fourier modes.
We weight its norm so that it bounds both the correction and the
defect. A separate functional $T_m$ controls compactness.
Let $(X_m,\|\cdot\|_m)$ be a nested sequence of real Banach spaces
in a common Banach space $Z$. Identify every element with its image
and assume
\[
 X_m\subset X_{m+1}\subset Z,\quad
 \|v\|_{m+1}\leqslant\|v\|_m,\quad v\in X_m,\quad
 \mathcal X=\bigcup_{m\geqslant1}X_m .
\]
The embeddings into $Z$ are continuous. Let $J_m\in C^1(U_m,\R)$
on an open set $U_m\subset X_m$. We test compactness on a set
$\mathcal C_m\subset U_m$ closed in $X_m$. In Section~\ref{sec:local}
this is a closed $H^q$ ball, and the correction operator is the
inverse Riesz map followed by inclusion into the next Fourier space.

For $u\in\mathcal C_m$ let $G_m(u):X_m^*\to X_{m+1}$ be a bounded linear
operator and put
\[
 \mu_m(u)=\|J_m'(u)\|_{X_m^*},\quad
 \chi_m(u)=\|G_m(u)J_m'(u)\|_{m+1}.
\]
Suppose a nonnegative defect $\sigma_m$ on $\mathcal C_m$, a
weight $Q_m:\mathcal C_m\to[1,\infty)$ and a constant $\kappa_m\geqslant1$
satisfy
\[
 \sigma_m(u)\leqslant\kappa_m\mu_m(u),\quad
 Q_m(u)\geqslant 1+\|G_m(u)\|+\kappa_m,\quad u\in\mathcal C_m .
\]
Since $\chi_m\leqslant\|G_m\|\mu_m$, the weighted quantity
$\Theta_m=Q_m\mu_m+\chi_m+\sigma_m$ satisfies
\[
 Q_m\mu_m\leqslant\Theta_m\leqslant (2Q_m-1)\mu_m\leqslant 2Q_m\mu_m.
\]
We call $(u_j)$ a weighted Palais--Smale sequence at $c\in\R$ if
\begin{equation}\label{eq:wseq}
 m_j\to\infty,\quad u_j\in\mathcal C_{m_j},\quad
 J_{m_j}(u_j)\to c,\quad \Theta_{m_j}(u_j)\to0 .
\end{equation}
A family of functions $T_m:U_m\to[0,+\infty]$ controls compactness if
\[
 \overline{\bigcup_{m\geqslant1}\{u\in\mathcal C_m:T_m(u)\leqslant A\}}^{\,Z}
 \quad\text{is compact for every finite } A>0.
\]
For this family we say that the weighted nested Palais--Smale
condition holds at $c$ if every sequence satisfying \eqref{eq:wseq}
has $\sup_j T_{m_j}(u_j)<+\infty$.

Let $J_\infty$ be a real functional on a subset of $Z$. For
$\varphi\in\mathcal X$ write $DJ_\infty(u)[\varphi]$ for its first
variation in the direction $\varphi$ whenever it exists.
Each such $\varphi$ belongs to $X_m$ for all sufficiently large $m$.

\begin{thm}\label{o:6.12}
\resultmark{Theorem}{Convergence to a critical point}
Fix $c\in\R$. Suppose $(T_m)$ controls compactness and the weighted
nested Palais--Smale condition holds at $c$. Assume that whenever
$m_j\to\infty$, $u_j\in\mathcal C_{m_j}$, $\sup_jT_{m_j}(u_j)<+\infty$
and $u_j\to u$ in $Z$, the limit lies in the domain of $J_\infty$ and
\[
 J_{m_j}(u_j)\to J_\infty(u),\quad
 J'_{m_j}(u_j)[\varphi]\to DJ_\infty(u)[\varphi],\quad \varphi\in \mathcal X.
\]
Then every weighted Palais--Smale sequence at $c$ has a subsequence
converging strongly in $Z$ to a point $u$ satisfying
\[
 J_\infty(u)=c,\quad DJ_\infty(u)[\varphi]=0,\quad \varphi\in \mathcal X.
\]
\end{thm}
\begin{proof}
By \eqref{eq:wseq} and the weighted condition, the values $T_{m_j}(u_j)$
are bounded. Since $(T_m)$ controls compactness, we may pass to a
subsequence with $u_j\to u$ in $Z$. Then $J_\infty(u)=c$ by hypothesis.
Fix $\varphi\in\mathcal X$ and choose $l$ with $\varphi\in X_l$.
For $m_j\geqslant l$, the norm inequalities for the inclusions imply
\[
 |J'_{m_j}(u_j)[\varphi]|
 \leqslant\mu_{m_j}(u_j)\|\varphi\|_{m_j}
 \leqslant\Theta_{m_j}(u_j)\|\varphi\|_l\to0.
\]
By the assumed convergence of the first variations,
$DJ_\infty(u)[\varphi]=0$.
\end{proof}
For the Hamiltonian action, $Z$ is a closed subspace of $H^q$.
We shall bound an analytic norm $T_m$ on a fixed strip in terms
of the projected first variation and the perturbation.

\subsection{A local nested critical point theorem}\label{sec:local}

We now consider the Hamiltonian action at a prescribed Diophantine
frequency. The number $n_\perp$ of hyperbolic normal pairs is $n$
in Theorem~\ref{thm:strong-properties} and zero in Theorem~\ref{thm:newton}.
Let $d\geqslant1$, $\nu\in\mathbb R^d$, $D_\nu=\nu\cdot\partial_\vartheta$, and let
$\langle\cdot\rangle$ denote integration with respect to normalized Haar
measure on $\mathbb T^d=\mathbb R^d/(2\pi\mathbb Z)^d$. Allow $n_\perp\geqslant0$
additional canonical pairs $z=(z_i^+,z_i^-)_{1\leqslant i\leqslant n_\perp}$ in
position--momentum order. Let $\mathbb J$ act by
$(x,y)\mapsto(-y,x)$ on each canonical pair, including $(\beta_j,P_j)$.
The common complex domain for all Fourier levels is
\[
 \mathcal D=\{(\beta,P,z):|\Im\beta|_\infty<s_*,\quad
  |(P,z)|_\infty<r_*\},\quad s_*,r_*>0,
\]
where $\beta$ is taken modulo $2\pi\mathbb Z^d$. Write $\|\cdot\|_{\mathcal D}$ for the supremum norm.
In this section we abbreviate $|k|_1$ to $|k|$ for Fourier indices $k\in\Z^d$. For a vector or matrix
function $w=\sum_{k\in\mathbb Z^d} w_k\exp(\mathrm i k\cdot\vartheta)$ put
\[
 |w|_{u,j}=\sum_{k\in\mathbb Z^d}\exp(u|k|)(1+|k|)^j|w_k|,
 \quad \|w\|_{H^j}^2=\sum_{k\in\mathbb Z^d}(1+|k|)^{2j}|w_k|^2 .
\]
The coefficient norms are Euclidean and induced operator norms.
In particular $|w|_{u,j}\leqslant |w|_{u',j}$ for $0\leqslant u\leqslant u'$.
Fix
$0<s<s_*/4$. In this section $m$ denotes a Fourier level.

A single bound $M$ measures the losses from the inverse twist, the
normal rates and the small divisors. We keep its dependence explicit in
the displacement estimate, since in both applications $M$ grows as the
orbital scales separate.

\begin{thm}\label{thm:local}
\resultmark{Theorem}{Existence of an invariant torus}
Let $\tau\geqslant 1$, $q\in\mathbb N$, $q>d+8\tau+12$, and
$a=10(q+\tau+d+1)$. Let $H_0(P,z)$ and $R_m(\beta,P,z)$, $m\geqslant 1$, be
bounded holomorphic functions on $\mathcal D$, real on the real domain.
Suppose $H_0$ depends on $z$ only through the products
$z_i^+z_i^-$. Assume $R_m\to R$ uniformly on $\mathcal D$. There is
$M_0=M_0(d,n_\perp,\tau,q,s,s_*,r_*)\geqslant1$ with the following property.
Suppose that the following conditions hold for a common $M\geqslant M_0$,
with the second line omitted when $n_\perp=0$.
\begin{equation}\label{eq:localhyp}
 \begin{split}
 H_{0,P}(0)&=\nu,\quad T_*=H_{0,PP}(0),\quad
 \max\{|\nu|,\|H_0\|_{\mathcal D},\|T_*^{-1}\|\}\leqslant M,\\
 \lambda_i&=H_{0,z_i^+z_i^-}(0),\quad |\lambda_i|\geqslant M^{-1},\quad 1\leqslant i\leqslant n_\perp,\\
 |k\cdot\nu|&\geqslant M^{-1}|k|^{-\tau},\quad 0\ne k\in\mathbb Z^d,
 \quad \delta:=\sup_m\|R_m\|_{\mathcal D}\leqslant M^{-100a}.
 \end{split}
\end{equation}
Then $H=H_0+R$ has a real-analytic invariant isotropic torus
parametrized by
\begin{equation}\label{eq:localgraph}
 \begin{gathered}
 Y(\vartheta)=(\vartheta,0,0)+v(\vartheta),\quad
 \langle v_\beta\rangle=0,\quad |v|_{s,q}\leqslant C M^3\delta,\\
 \mathbb J D_\nu Y=(\nabla H)\circ Y .
 \end{gathered}
\end{equation}
The torus is a graph over the angles, Lagrangian when $n_\perp=0$.
If each $R_m$ is invariant under translations of $\beta$ by a subgroup
$\mathcal S\subset\mathbb T^d$, one may choose $v$ so that
$v(\vartheta+\alpha)=v(\vartheta)$ for every $\alpha\in\mathcal S$.
The constant $C$ depends only on the data defining $M_0$.
\end{thm}

The proof of Theorem~\ref{thm:local} is completed in Section~\ref{sec:local-proof}.

\subsubsection{The action and its finite sections}
We truncate the first variation in the normal form coordinates.
A nonlinear change of coordinates need not preserve a Fourier space.
For $0\leqslant t\leqslant 1$ write $H_{m,t}=H_0+tR_m$ and $Y=(\beta,P,z)=(\vartheta+v_\beta,v_P,v_z)$.
Set $\lambda=P\cdot\mathrm d\beta+\sum_i z_i^-\dd z_i^+$ and $\Omega=\mathrm d\lambda$. Following Percival~\cite{Per}, we use the fixed-frequency action in phase space and the operators
\[
 \begin{gathered}
 \mathcal I_{m,t}(v)=\left\langle P\cdot D_\nu\beta+
  \sum_{i=1}^{n_\perp}z_i^-D_\nu z_i^+-H_{m,t}(Y)\right\rangle,\\
 F=\mathbb J D_\nu Y-\nabla H_{m,t}(Y),
 \quad L=\mathbb J D_\nu-H_{m,t}''(Y).
 \end{gathered}
\]
Integrating by parts on the real domain, we find
$\mathcal I'_{m,t}(v)[h]=\langle h^\top F\rangle$, $F'(v)=L$ and
$L^*=L$ formally for the $L^2$ pairing. We impose the gauge
$\langle v_\beta\rangle=0$ after taking the variation.

We enlarge the Fourier section around each mode $k$ with a small
divisor. For any mode $j$ outside the enlarged section,
\eqref{eq:localcross} then bounds $|k\cdot\nu|^{-1}$ in terms of $|j-k|$.
With $B_l=\{k\in\mathbb Z^d:|k|\leqslant l\}$, put
\[
 h(0)=0,\quad h(k)=\frac{1}{8}(M|k\cdot\nu|)^{-1/\tau},\quad k\ne0.
\]
For each integer $l\geqslant1$ start with $B_l$ and successively adjoin all
lattice points in the closed balls of radii $h(k)$ about the points $k$
already obtained. Denote the union by $\Lambda_l$. By \eqref{eq:localhyp},
$h(k)\leqslant |k|/8$, and for $k\ne0$,
\[
 0<|j-k|\leqslant h(k)
 \ \Rightarrow\
 |j\cdot\nu|\geqslant M^{-1}|j-k|^{-\tau}-|k\cdot\nu|
       \geqslant (8^\tau-1)|k\cdot\nu|
 \ \Rightarrow\ h(j)\leqslant \frac{h(k)}{7}.
\]
Indeed, $8^\tau-1\geqslant7^\tau$ for $\tau\geqslant1$.
Every such path starting in $B_l$ has length at most
$\frac{l}{8}\sum_{j\geqslant0}7^{-j}=\frac{7l}{48}$. The sets
$\Lambda_l$ are finite, symmetric and increasing, with
\begin{equation}\label{eq:localcross}
 B_l\subset\Lambda_l\subset B_{55l/48}\subset B_{5l/4},\quad
 |k\cdot\nu|^{-1}\leqslant 8^\tau M|j-k|^\tau,\quad
 0\ne k\in\Lambda_l,\ j\notin\Lambda_l.
\end{equation}
The last estimate follows from $|j-k|>h(k)$.

Let $\Pi_E$ denote Fourier projection on $E$,
$\Pi_l=\Pi_{\Lambda_l}$ and $P_l v=\Pi_l v-(\langle v_\beta\rangle,0,0)$.
The real spaces $V_l=\operatorname{ran}P_l$ are nested isometrically
in $Z=\{v\in H^q(\mathbb T^d,\mathbb R^{2d+2n_\perp}):\langle v_\beta\rangle=0\}$
and their union is dense in $Z$. At $v\in V_m$ define
\[
 f=f_t(v)=P_m F,\quad A_l=P_l L|_{V_l},\quad 1\leqslant l\leqslant m .
\]
Every $A_l$ is the compression to $V_l$ of the Hessian $A_m$
of $\mathcal I_{m,t}$ at $v$. The projected map $P_lv$ need not
be a critical point of the restricted action.

\subsubsection{Estimates for the full invariance equation}
The projection $P_m$ omits the mean angular equation and all modes
outside $\Lambda_m$. Translation invariance of the action controls
the mean. We estimate the omitted high modes in a weaker norm by
expanding the nonlinearity.
The loss of derivatives is determined by
$q'=q-\lceil d/2\rceil-1$ and $q''=q-q'+2\tau+2$. Since $q>d+8\tau+12$,
\[
 q-q'>\frac{d}{2},\quad q'-2\geqslant q''+\tau,\quad q'-q''-1>3\tau,\quad
 2q'>q+2\tau+2.
\]
For $0\leqslant u\leqslant s$ put
\[
 \rho_{m,u}(f)=|f|_{u,q+2\tau}+(1+m)^{3\tau}|f|_{u,q''+1},
 \quad X=|v|_{u,q'},\quad \eta=M^{-a/2}.
\]
For the estimates through Lemma~\ref{lem:localshell} assume
\begin{equation}\label{eq:localboot}
 \|v\|_{H^q}\leqslant M^{-a},\quad X\leqslant\eta,\quad
 \rho_{m,u}(f)\leqslant M^{-2a}.
\end{equation}
All constants in these estimates are independent of $M,m,l,t,u$.
In particular the condition $X\leqslant\eta$ ensures that $Y$ maps the strip
$|\Im\vartheta|_\infty\leqslant u$ into $\mathcal D$, once $M_0$ is large.
Extend $H_0$ to be independent of the angles and write
\[
 F=L_0v+\mathcal N(\vartheta,v),\quad
 L_0=\mathbb J D_\nu-H_0''(0),\quad B_*=\delta+MX^2 .
\]
In the expansion
$\mathcal N=\sum_{h,j}\exp(\mathrm i h\cdot\vartheta)
 \mathcal N_{hj}[v,\ldots,v]$
we may use $|\Im\vartheta|_\infty\leqslant 2s$ and a fixed complex ball
about $v=0$ since $4s<s_*$. Cauchy's estimates imply
\[
 |\mathcal N_{hj}|\leqslant C^{j+1}
  \big(\delta\exp(-2s|h|)+M\mathbf 1_{\{h=0,\ j\geqslant2\}}\big).
\]
Here $h\in\mathbb Z^d$, $j\geqslant0$, and the $j$-linear coefficients are
symmetric. The constant term $\nabla H_0(0)=(0,\nu,0)$ cancels
$\mathbb J D_\nu(\vartheta,0,0)$, and $L_0v$ already contains
$-H_0''(0)v$. Thus the contribution of $H_0$ to $\mathcal N$ starts
at order two. The weights in $|\cdot|_{u,q'}$ are submultiplicative,
so for $CX<1/2$ we can sum the series and its derivative to obtain
\begin{equation}\label{eq:localN}
 |\mathcal N|_{u,q'}\leqslant CB_*,\quad
 |\mathcal N_v|_{u,q'}\leqslant C(\delta+MX).
\end{equation}

Put $T=\partial_\vartheta Y$, $T_0=(I_d,0,0)^\top$ and
$W=T^\top\mathbb J T$. Differentiation of $F$ and symmetry of
$H_{m,t}''$ yield the first two identities below.
\begin{equation}\label{eq:localident}
 \begin{gathered}
 LT=\partial_\vartheta F,\quad
 D_\nu W=T^\top\partial_\vartheta F-(\partial_\vartheta F)^\top T,
 \\
 \langle W\rangle=0,\quad \langle T^\top F\rangle=0.
 \end{gathered}
\end{equation}
Indeed, $W$ represents the pullback of the exact form
$\mathrm d(P\cdot\mathrm d\beta+\sum_{i=1}^{n_\perp} z_i^-\mathrm d z_i^+)$.
Its coefficients are differences of derivatives of periodic functions.
For the last identity, differentiate the unrestricted action under
$Y(\vartheta)\mapsto Y(\vartheta+\alpha)$ at $\alpha=0$.
Since the Fourier support of $L_0v$ is contained in $\Lambda_m$,
the omitted modes of $F$ consist of the constant angle component
$T_0c$ and the tail of $\mathcal N$. As $T-T_0$ has zero mean and
support in $\Lambda_m$, \eqref{eq:localident} implies
\[
 F=f+T_0c+(1-\Pi_m)\mathcal N,\quad
 c=-\langle(T-T_0)^\top f\rangle.
\]
In particular $|c|\leqslant CX |f|_{u,0}$. For $k\notin\Lambda_m$ one has
$|k|>m$. Using \eqref{eq:localN} and $q'-q''-1>3\tau$, we obtain for
$E=|F|_{u,q''+1}$
\begin{equation}\label{eq:localE}
 \begin{split}
 E&\leqslant C|f|_{u,q''+1}+C(1+m)^{q''+1-q'}B_*,\\
 (1+l)^{3\tau}E&\leqslant C(M^{-2a}+\delta+M\eta^2),\quad 1\leqslant l\leqslant m.
 \end{split}
\end{equation}

\subsubsection{A simultaneous estimate of the compressed Hessians}
To localize the inverse to a frequency annulus we need decay between
separated sets of modes. For a matrix $A=(A_{kj})$ between Fourier
coefficient spaces put
\[
 a_{kj}=\exp(u|k-j|)(1+|k-j|)^{q''}\|A_{kj}\|,\quad
 \|A\|_\#=\max\Big\{\sup_k\sum_j a_{kj},\,\sup_j\sum_k a_{kj}\Big\}.
\]
By the triangle inequality, $\|AB\|_\#\leqslant\|A\|_\#\|B\|_\#$ and
$\|A^*\|_\#=\|A\|_\#$, where $A^*$ denotes the adjoint for the unweighted $L^2$ pairing
on the complexification. The projections $\Pi_l$ and $P_l$ have
norm at most one in this matrix norm. Multiplication by $S$ satisfies $\|M_S\|_\#\leqslant |S|_{u,q''}$.
If $\operatorname{dist}(E_1,E_2)\geqslant L_1$, we sum each column to obtain
\begin{equation}\label{eq:localoffdiag}
 |\Pi_{E_2} A\Pi_{E_1} z|_{u,0}\leqslant
 (1+L_1)^{-q''}\|A\|_\# |z|_{u,0}.
\end{equation}

We use the tangent frame $T$ of the same trial map for all $l\leqslant m$.
For a related construction on whiskered tori see
Fontich--de la Llave--Sire~\cite{FLS}. The estimate \eqref{eq:localcross}
controls the projection error at the boundary of $\Lambda_l$.

\begin{lem}\label{lem:localinverse}
Fix $m\geqslant1$, $t\in[0,1]$, $u\in[0,s]$ and $v\in V_m$ satisfying
\eqref{eq:localboot}. All the compressions $A_l=P_l L|_{V_l}$,
$1\leqslant l\leqslant m$, are invertible and satisfy
\begin{equation}\label{eq:localinverse}
 \|A_l^{-1}\|_\#\leqslant C M^3(1+l)^{2\tau}.
\end{equation}
\end{lem}

\begin{proof}
\step{1}{Change of variables in the quadratic form}
Write $(\xi,h)\in V_l$ with $\xi$ the angle component and $h$ the
remaining components. To compensate the tangential derivative in
$L$, set
\[
 R_\nu\xi=\sum_{k\ne0}\frac{\xi_k}{\mathrm i k\cdot\nu}
              \exp(\mathrm i k\cdot\vartheta),\quad
 \mathcal D_0 \xi=R_\nu\xi-\langle T_\beta R_\nu\xi\rangle,\quad
 \mathcal B(\xi,h)=T\mathcal D_0\xi+C_\perp h,
\]
where $T_\beta$ is the angle block of $T$ and $C_\perp h=(0,h)$ includes
all the nonangular variables. Thus $D_\nu\mathcal D_0\xi=\xi$ and
$\langle T_\beta\mathcal D_0\xi\rangle=0$ since
$\langle T_\beta\rangle=I_d$. In particular
\[
 B=P_l\mathcal B=\Pi_l\mathcal B
   =B_0\diag(R_\nu,I),\quad \|B_0-I\|_\#\leqslant CX .
\]
Indeed, on the mean-zero angle space we have
\[
 B_0(\xi,h)=P_l\{T(\xi-\langle(T_\beta-I_d)\xi\rangle)+C_\perp h\},
 \quad |T-T_0|_{u,q''}\leqslant CX .
\]
The mean projection has matrix norm one, so $\|B_0-I\|_\#\leqslant CX<1/2$.
Since $R_\nu$ is invertible on the mean-zero Fourier section, $B$ is
invertible on $V_l$. By \eqref{eq:localhyp} and $\Lambda_l\subset B_{5l/4}$,
\[
 \|\mathcal B\|_\#+\|\mathcal D_0\|_\#+\|B\|_\#
       \leqslant CM(1+l)^\tau .
\]

\step{2}{The unprojected quadratic form}
By \eqref{eq:localident},
\[
 L(T\mathcal D_0\xi)=(\partial_\vartheta F)\mathcal D_0\xi+\mathbb J T \xi .
\]
With the angle variables listed first, the two blocks in the first
column of $\mathcal B^*L\mathcal B$ on $V_l$ are
\[
 \mathcal D_0^* (T^\top\partial_\vartheta F)\mathcal D_0
               +\mathcal D_0^* W,\quad
 C_\perp^\top(\partial_\vartheta F)\mathcal D_0+C_\perp^\top\mathbb J T .
\]
The nonangular diagonal block is the compression of
$C_\perp^\top L C_\perp$. Its differential part is independent of $Y$.
Both $\xi$ and $\mathcal D_0\xi$ have Fourier support in $\Lambda_l$.
Thus the matrix of $\mathcal D_0^* W$ on the angle space involves
only coefficients of $W$ at differences $k-j$ with $k,j\in\Lambda_l$.
Since $|k-j|\leqslant 5l/2$, we may replace $W$ by $\Pi_{B_{4l}}W$.
Since $W$ has zero mean, it follows from \eqref{eq:localident} that
\[
 |\Pi_{B_{4l}}W|_{u,q''}
 \leqslant M(4l)^\tau |D_\nu W|_{u,q''}\leqslant CM(1+l)^\tau E.
\]
Let $\mathcal A_*$ denote $\mathcal B^*L\mathcal B$ at $v=0,t=0$.
It has the angle--action block
$\left(\begin{smallmatrix}0&I_d\\ I_d&-T_*\end{smallmatrix}\right)$
for $k\ne0$, the constant action block $-T_*$, and the normal blocks
\[
 \begin{pmatrix}
 0&-\mathrm i k\cdot\nu-\lambda_i\\
 \mathrm i k\cdot\nu-\lambda_i&0
 \end{pmatrix},\quad k\in\Lambda_l,\quad 1\leqslant i\leqslant n_\perp .
\]
To bound the error, denote the angular and nonangular components
by $1$ and $2$, respectively, and write
$\Delta=\mathcal B^* L\mathcal B-\mathcal A_*$. The block formulas
and \eqref{eq:localN} imply
\[
 \begin{aligned}
 \|\Delta_{11}\|_\#
 &\leqslant C\big(\|\mathcal D_0\|_\#^2 E
       +\|\mathcal D_0\|_\#|\Pi_{B_{4l}}W|_{u,q''}\big)
   \leqslant CM^2(1+l)^{2\tau}E,\\
 \|\Delta_{21}\|_\#=\|\Delta_{12}\|_\#
 &\leqslant C\big(M(1+l)^\tau E+X\big),\\
 \|\Delta_{22}\|_\#&\leqslant C(\delta+MX).
 \end{aligned}
\]
Since $M(1+l)^\tau\geqslant1$, these bounds imply
\begin{equation}\label{eq:localcongr}
 \|\mathcal B^* L\mathcal B-\mathcal A_*\|_\#
 \leqslant C\{ M^3(1+l)^{3\tau}E+MX+\delta\}.
\end{equation}

\step{3}{Projection error}
Put $Q=1-\Pi_l$ and $U=Q\mathcal B=\mathcal B-B$.
For $0\ne k\in\Lambda_l$, $j\notin\Lambda_l$, the $(j,k)$ coefficient
of $QM_S R_\nu$ is $S_{j-k}/(\mathrm i k\cdot\nu)$.
By \eqref{eq:localcross}, summing in each row and column yields
\[
 \|Q M_S R_\nu\|_\#\leqslant C M |S|_{u,q''+\tau}.
\]
Write $b\xi=\langle(T_\beta-I_d)R_\nu\xi\rangle$ for the constant
subtracted from $R_\nu\xi$ in $\mathcal D_0\xi$. Then
\[
 \begin{split}
 U(\xi,h)&=Q M_{T-T_0} R_\nu \xi-(QT)b\xi,\\
 D_\nu U(\xi,h)&=Q M_{D_\nu T}R_\nu\xi-(Q D_\nu T)b\xi
                  +Q M_{T-T_0}\xi .
 \end{split}
\]
By $|D_\nu T|_{u,q'-2}\leqslant CMX$ we have
\[
 \begin{gathered}
 |QT|_{u,q''}\leqslant C(1+l)^{q''+1-q'}X,\quad
 |Q D_\nu T|_{u,q''}\leqslant CM(1+l)^{q''+2-q'}X,\\
 \|b\|_\#\leqslant CM(1+l)^\tau X .
 \end{gathered}
\]
For the first terms in $U$ and $D_\nu U$ we use the bound for
$QM_SR_\nu$ with $S=T-T_0$ and $S=D_\nu T$, respectively.
In the terms containing $b$, the decay of $QT$ and $QD_\nu T$
absorbs $(1+l)^\tau$ since $q'-2\geqslant q''+\tau$.
Together with $\|H_{m,t}''(Y)\|_\#\leqslant CM$, this yields
\[
 \|U\|_\#\leqslant CMX,\quad \|D_\nu U\|_\#\leqslant CM^2X,\quad
 \|LU\|_\#\leqslant CM^2X.
\]
To estimate the terms linear in $U$, observe that
$Q\mathbb J C_\perp D_\nu h=0$. By Step 2,
\[
 QL\mathcal B(\xi,h)
 =Q\big((\partial_\vartheta F)\mathcal D_0\xi+\mathbb J T\xi
        -H_{m,t}''(Y)C_\perp h\big).
\]
Consequently \eqref{eq:localE} yields
\[
 \|QL\mathcal B\|_\#\leqslant CM(1+(1+l)^\tau E)\leqslant CM.
\]
Expanding $B=\mathcal B-U$ and using $QU=U$, we obtain
\[
 B^* A_l B-\mathcal B^* L\mathcal B
 =-U^* QL\mathcal B-(QL\mathcal B)^*U+U^*LU .
\]
The two linear terms have norm at most $CM^2X$ each and the last
has norm at most $CM^3X^2$. Thus the total error is at most $CM^3X$.

\step{4}{Inversion}
The inverse angle--action blocks of $\mathcal A_*$ are
$\left(\begin{smallmatrix}T_*&I_d\\ I_d&0\end{smallmatrix}\right)$
and $-T_*^{-1}$. Cauchy's estimate yields $\|T_*\|\leqslant CM$.
Since each $\lambda_i$ is real,
$|\mathrm i k\cdot\nu\pm\lambda_i|\geqslant|\lambda_i|\geqslant M^{-1}$.
Thus $\|\mathcal A_*^{-1}\|_\#\leqslant CM$.
By \eqref{eq:localE}, \eqref{eq:localcongr} and Step 3,
\[
 \|\mathcal A_*^{-1}(B^*A_lB-\mathcal A_*)\|_\#
 \leqslant C M^4(M^{-2a}+\delta+M\eta^2+\eta)<\frac{1}{2}.
\]
The Neumann series therefore yields $\|(B^* A_l B)^{-1}\|_\#\leqslant CM$.
Since $A_l^{-1}=B(B^* A_l B)^{-1}B^*$, Step 1 proves
\eqref{eq:localinverse}.
\end{proof}

\subsubsection{The estimate on frequency annuli}
On a dyadic annulus the terms with just one large input frequency
cancel against the linearization. The additional decay of the remaining
terms compensates for the factor $(1+l)^{2\tau}$ in
\eqref{eq:localinverse} when we sum over the annuli.

\begin{lem}\label{lem:localshell}
For $m,t,u,v$ as in Lemma~\ref{lem:localinverse} and $f=P_mF$,
\begin{equation}\label{eq:localshell}
 |v|_{u,q}\leqslant CM^3\big(\rho_{m,u}(f)+\delta+MX^2\big).
\end{equation}
\end{lem}

\begin{proof}
For $J=1,2,4,\ldots$ set
\[
 S_J=\{J\leqslant |k|<2J\},\quad I_J=\{J/2\leqslant |k|\leqslant 3J\},\quad
 l=\min(m,4J),\quad \phi(k)=\mathbf 1_{\{|k|\geqslant J/4\}} .
\]
Regard $\phi$ as a Fourier multiplier. Then $y=P_l\phi v$ agrees
with $v$ on $S_J$, since either $l=m$ or $S_J\subset B_l$.
As $\phi(0)=0$ and $L_0$ preserves Fourier support, we have
\[
 \begin{split}
 A_l y&=P_l\phi f+P_l(G_1+G_2),\\
 G_1&=\mathcal N_v\phi v-\phi\mathcal N,\quad
 G_2=-\mathcal N_v(1-P_l)\phi v.
 \end{split}
\]
Using \eqref{eq:localN} and the support of $\phi$, we have
\[
 |G_1|_{u,0}+|G_2|_{u,0}
 \leqslant CJ^{-q'}(|\mathcal N_v|_{u,q'} X+|\mathcal N|_{u,q'})
 \leqslant CB_*J^{-q'}.
\]
The additional decay needed near $S_J$ is
\begin{equation}\label{eq:localcancel}
 |\Pi_{I_J}G_1|_{u,0}+|\Pi_{I_J}G_2|_{u,0}\leqslant CB_* J^{-2q'}.
\end{equation}

Consider a term of $G_1$ with output $k=h+k_1+\cdots+k_j\in I_J$.
Differentiation in the direction $\phi v$ inserts $\phi(k_i)$ in
each input slot in turn. Since $\phi(k)=1$, the resulting multiplier
in $G_1$ is $\sum_{i=1}^j\phi(k_i)-1$. It vanishes if exactly one
input satisfies $|k_i|\geqslant J/4$. If at least two inputs satisfy
this inequality, their weights contribute $(1+J/4)^{-2q'}$.
If all inputs have length less than $J/4$ and $|h|<J/8$, then
\[
 \sum_{i=1}^j |k_i|\geqslant \frac{3J}{8},\quad
 \sum_{i=1}^j |k_i|-\max_{1\leqslant i\leqslant j}|k_i|\geqslant \frac{J}{8}.
\]
Hence $j\geqslant2$ and two input frequencies have length at least
$J/(8j)$. With at most $j^2$ choices of the pair and a multiplier
of modulus at most $j+1$, the two weights lead to a factor at most
$C(j+1)^{2q'+3}J^{-2q'}$. The sum over $j\geqslant2$ is bounded by
$C(\delta+M)X^2 J^{-2q'}$ since $CX<1/2$. The remaining case
$|h|\geqslant J/8$ contributes at most $C\delta J^{-2q'}$ by the exponential
decay of $\mathcal N_{hj}$. For $G_2$, if $l=m$ the term is zero.
Otherwise the input of $\mathcal N_v$ has length greater than $4J$,
so that its shift into $I_J$ has length greater than $J$. Hence
\[
 |\Pi_{I_J}G_2|_{u,0}\leqslant
 CJ^{-2q'}|\mathcal N_v|_{u,q'}X\leqslant CB_*J^{-2q'}.
\]
This proves \eqref{eq:localcancel}.

We apply $A_l^{-1}$ to the equation for $y$. On $I_J$ we use
\eqref{eq:localcancel}. For the contribution from $I_J^c$,
\eqref{eq:localoffdiag} supplies the additional factor $CJ^{-q''}$
since $\operatorname{dist}(S_J,I_J^c)\geqslant J/2$. As $l\leqslant4J$,
\eqref{eq:localinverse} now implies
\[
 |\Pi_{S_J}v|_{u,q}\leqslant CM^3 J^{q+2\tau}
   \left(|\phi f|_{u,0}+B_*(J^{-2q'}+J^{-q'-q''})\right).
\]
Here $q+2\tau-2q'<-2$ and $q+2\tau-q'-q''=-2$. For the term involving $f$, put $\mathscr D=\{2^i:i\geqslant0,\ i\in\Z\}$.
Interchanging the sums, we obtain
\[
 \sum_{J\in\mathscr D}J^{q+2\tau}|\phi f|_{u,0}
 =\sum_{k\ne0}\exp(u|k|)|f_k|
       \sum_{J\in\mathscr D,\ J\leqslant4|k|}J^{q+2\tau}
 \leqslant C|f|_{u,q+2\tau}.
\]
This bounds the sum over all nonzero modes. In the zero mode
the angle is fixed and the other blocks of $L_0$ have inverse bounded
by $CM$. Thus $|v_0|\leqslant CM(|f_0|+B_*)$ by \eqref{eq:localN}.
This proves \eqref{eq:localshell}.
\end{proof}

\subsubsection{Independent selection on the nested sections}
Continuity in the strip width $u$, starting at $u=0$, removes the
assumption $|v|_{u,q'}\leqslant\eta$ in \eqref{eq:localboot}.
In $V_m$ with the $H^q$ norm, let $\mathcal C_m$ and $U_m$ be the
closed ball of radius $M^{-a}$ and the open ball of radius $2M^{-a}$,
respectively, both centered at zero. Since $q>d/2+1$, the actions
$\mathcal I_{m,t}$ are well defined and smooth on $U_m$ for large $M$.

\begin{prop}\label{prop:localchoice}
For every $m\geqslant1$, $t\in[0,1]$ and $v\in\mathcal C_m$,
\begin{equation}\label{eq:localapriori}
 \rho:=\rho_{m,s}(f_t(v))\leqslant M^{-2a}
 \quad\Rightarrow\quad
 |v|_{s,q}\leqslant CM^3(\rho+\delta),\quad f_t'(v)\ \text{is invertible}.
\end{equation}
For each $g\in V_m$ with $\rho_{m,s}(g)\leqslant M^{-2a}/2$ the equation
$f_1(v)=g$ has a solution in $\mathcal C_m$. Under the symmetry
hypothesis of Theorem~\ref{thm:local}, if $g$ is $\mathcal S$-invariant
one can choose $v$ to be $\mathcal S$-invariant.
\end{prop}

\begin{proof}
By Cauchy--Schwarz and $q-q'>d/2$,
\[
 |v|_{0,q'}\leqslant
 \Big(\sum_{k\in\Z^d}(1+|k|)^{-2(q-q')}\Big)^{1/2}\|v\|_{H^q}
 \leqslant CM^{-a}<\frac{\eta}{2}.
\]
Suppose $\rho\leqslant M^{-2a}$. With $v$ fixed and $0\leqslant u\leqslant s$,
we have $\rho_{m,u}(f_t(v))\leqslant\rho$ and
$X=|v|_{u,q'}$ is continuous in $u$. As long as $X\leqslant\eta$,
Lemma~\ref{lem:localshell} implies
\[
 X\leqslant |v|_{u,q}\leqslant CM^3(\rho+\delta)+CM^4\eta X .
\]
For $M_0$ large enough, $CM^4\eta<1/2$, so
$|v|_{u,q}\leqslant2CM^3(\rho+\delta)<\eta/2$ whenever $X\leqslant\eta$.
By continuity $X$ cannot reach $\eta$. At $u=s$ this proves the
bound in \eqref{eq:localapriori}, and Lemma~\ref{lem:localinverse}
with $l=m$ proves invertibility of $f_t'(v)=A_m$.

Fix $m$ and let $W=V_m$ or, in the symmetric case, its
$\mathcal S$-fixed subspace. Then $g\in W$ and $f_t$ maps $W\cap U_m$
into $W$, since translating the displacement by $\alpha\in\mathcal S$
replaces $Y$ by $Y(\vartheta+\alpha)-(\alpha,0,0)$.
Let $I$ be the set of $t\in[0,1]$ for which $f_t(v)=tg$ has a
solution in $\mathcal C_m\cap W$. This set contains $0$ and is
closed by compactness. Fix $t_0\in I$ and a solution $v_0$ at $t_0$.
For $t$ near $t_0$ minimize
\[
 \tfrac12\|f_t(v)-tg\|_{H^q}^2\qquad(v\in\mathcal C_m\cap W).
\]
At any minimizer the residual norm is at most
$\|f_t(v_0)-tg\|_{H^q}$, which tends to zero as $t\to t_0$.
Since $m$ is fixed, equivalence of norms and the bound on $g$ imply
$\rho_{m,s}(f_t(v))\leqslant M^{-2a}$ for all such minimizers
when $t$ is close enough to $t_0$. By \eqref{eq:localapriori},
$\|v\|_{H^q}<M^{-a}$ and $A_m=f_t'(v)$ is invertible.
As $A_mW\subset W$, its restriction to $W$ is an isomorphism.
With $z=f_t(v)-tg$ take $h=(A_m|_W)^{-1}z$. Stationarity in this
direction yields
\[
 0=(z,A_mh)_{H^q}=\|z\|_{H^q}^2 .
\]
Thus $I$ is relatively open, so $I=[0,1]$.
\end{proof}

\subsubsection{Weighted nested Palais--Smale sequences and the limit}\label{sec:local-proof}

\begin{proof}[Proof of Theorem~\ref{thm:local}]
\step{1}{The weights and a sequence with nonzero residuals}
In the notation of Section~\ref{sec:ps}, take $X_m=V_m$ with the
$H^q$ norm and $J_m=\mathcal I_{m,1}$ on $U_m$. The inclusions
$X_m\to X_{m+1}\to Z$ are isometric. We take $G_m$ to be the
inverse Riesz map of $X_m$ followed by inclusion into $X_{m+1}$. The $H^q$ Riesz representative of the
functional $h\mapsto\langle h^\top f_1(v)\rangle$ has coefficients
$(1+|k|)^{-2q}(f_1(v))_k$. Hence $\|G_m\|=1$ and
\[
 \begin{gathered}
 \mu_m(v)=\|J_m'(v)\|_{X_m^*}=\|f_1(v)\|_{H^{-q}},\quad
 \sigma_m(v)=\rho_{m,s}(f_1(v)),\\
 \chi_m(v)=\|G_m J_m'(v)\|_{H^q}=\mu_m(v).
 \end{gathered}
\]
To obtain convergence at width $s$ we estimate the residual on
a wider strip. Put $\widehat s=(s+\min\{s_*/4,12s/11\})/2$, so
$s<\widehat s<s_*/4$ and $55\widehat s/48<5s/4$.
Since $\widehat s$ depends only on $s,s_*$, we choose $M_0$ large
enough for Proposition~\ref{prop:localchoice} at both $s$ and $\widehat s$.
By \eqref{eq:localcross}, $|k|\leqslant55m/48$ on $\Lambda_m$.
Since $\#\Lambda_m\leqslant C(1+m)^d$ and $q''+1+3\tau\leqslant q+2\tau$,
Cauchy--Schwarz yields, for $f\in V_m$,
\[
 \rho_{m,s}(f)\leqslant\rho_{m,\widehat s}(f)
 \leqslant\kappa_m\|f\|_{H^{-q}},\qquad
 \kappa_m=C_0\exp(5sm/4)(1+2m)^{2q+2\tau+d/2}\geqslant1
\]
for sufficiently large $C_0$. In particular $\sigma_m\leqslant\kappa_m\mu_m$. Consequently
\[
 Q_m=2+\kappa_m,\quad
 \Theta_m=Q_m\mu_m+\chi_m+\sigma_m\leqslant 2Q_m\mu_m .
\]
Fix a constant unit action vector $e_P$ and put
\[
 g_m=\frac{M^{-2a}}{Q_m(m+2)^2}\,e_P .
\]
Then $\rho_{m,\widehat s}(g_m)\leqslant M^{-2a}/(m+2)^2<M^{-2a}/2$.
Proposition~\ref{prop:localchoice} supplies independently selected
$v_m\in\mathcal C_m$ with $f_1(v_m)=g_m$. If the symmetry is present,
choose $v_m$ invariant. Thus
\[
 0<\Theta_m(v_m)\leqslant 2M^{-2a}(m+2)^{-2},\quad
 \sum_{m\geqslant1}\Theta_m(v_m)<+\infty .
\]
\step{2}{Compactness for every weighted sequence}
Take $T_m(v)=|v|_{s,q}$ on $\mathcal C_m$ and $T_m=+\infty$ on
$U_m\setminus\mathcal C_m$. For $L_1\geqslant1$,
\[
 \|\Pi_{\{|k|\geqslant L_1\}}v\|_{H^q}
 \leqslant \exp(-sL_1)T_m(v).
\]
For each finite $A$ the low-frequency projections of
$\bigcup_{m\geqslant1}\{T_m\leqslant A\}$ are bounded in finite-dimensional
spaces. Together with the uniform tail bound this proves
precompactness in $Z$.
Now let $m_j\to\infty$, $w_j\in\mathcal C_{m_j}$ and
$\Theta_{m_j}(w_j)\to0$. By Step~1,
$\rho_{m_j,\widehat s}(f_1(w_j))\leqslant Q_{m_j}\mu_{m_j}(w_j)
\leqslant\Theta_{m_j}(w_j)$, eventually at most $M^{-2a}$ for fixed $M$.
Applying \eqref{eq:localapriori} at the two widths, we obtain
\[
 \begin{aligned}
 T_{m_j}(w_j)&\leqslant CM^3(\delta+\sigma_{m_j}(w_j)),\\
 |w_j|_{\widehat s,q}&\leqslant CM^3(\delta+\Theta_{m_j}(w_j)).
 \end{aligned}
\]
The finitely many initial terms are trigonometric polynomials.
This verifies the weighted nested Palais--Smale condition at every level $c$.

\step{3}{Compatibility and strong convergence of a subsequence}
Every strong limit of points in the closed balls belongs to
$\{v\in Z:\|v\|_{H^q}\leqslant M^{-a}\}$. On a neighborhood of this ball
in $Z$, let $J_\infty$ denote the action for $H$ and $F_\infty$ the
residual in the invariance equation. If $w_j\to v$ in $Z$, then $w_j\to v$ in $C^1$.
By uniform convergence of $R_m$ to $R$, Cauchy's estimates on a
smaller tube imply uniform convergence of the first derivatives
there. Thus for every fixed $h\in\bigcup_l V_l$,
\[
 J_{m_j}(w_j)\to J_\infty(v),\quad
 J_{m_j}'(w_j)[h]\to\langle h^\top F_\infty(v)\rangle .
\]
For any sequence as in Step~2, the action values $J_{m_j}(w_j)$
are uniformly bounded by the $H^q$ estimate and \eqref{eq:localhyp}. From any subsequence
we can therefore extract one with action values converging to some
$c$. Theorem~\ref{o:6.12} now yields a further subsequence converging
strongly in $Z$ to $v$ with
\[
 J_\infty(v)=c,\quad
 \langle h^\top F_\infty(v)\rangle=0,\quad h\in\bigcup_{l\geqslant1} V_l.
\]

\step{4}{The full equation and the embedding}
The tests include every trigonometric polynomial whose angle
component has zero mean, even when the selected points are
$\mathcal S$-invariant. Thus $F_\infty(v)=T_0c_0$ for some constant
vector $c_0$. By the last identity in \eqref{eq:localident} for the
unrestricted limiting action and the periodicity of $v_\beta$,
\[
 0=\langle T^\top F_\infty(v)\rangle
 =\langle T_\beta^\top\rangle c_0=c_0 .
\]
Thus every subsequence in Step~2 has a further subsequence
converging in $H^q$ to a zero of $F_\infty$. Along this subsequence
Fatou's lemma and Step~2 yield
\[
 |v|_{s,q}\leqslant |v|_{\widehat s,q}
 \leqslant\liminf_{j\to\infty}|w_j|_{\widehat s,q}\leqslant CM^3\delta .
\]
Apply this conclusion to the points $v_m$ of Step~1. The resulting
map $Y$ is real analytic. Its angular part
$\vartheta\mapsto\vartheta+v_\beta(\vartheta)$ is a diffeomorphism
since $\|\partial_\vartheta v_\beta\|_\infty<1/2$ and its inverse
lift is obtained by contraction. The full equation implies invariance
and $D_\nu W=0$ by \eqref{eq:localident}. Nonresonance and
$\langle W\rangle=0$ imply $W=0$. The graph is isotropic and, for
$n_\perp=0$, has half the phase dimension. Invariance of the
displacement under $\mathcal S$ passes to the limit.
\end{proof}

\subsubsection{Uniqueness and strong convergence}
Fix the frequency and impose zero mean on the angular displacement.
The residual of the invariance equation then controls the distance to the solution. Write
\[
 Y(w)=(\vartheta,0,0)+w,\quad
 F_\infty(w)=\mathbb J D_\nu Y(w)-\nabla H(Y(w)),\quad H=H_0+R.
\]

\begin{cor}\label{cor:localwhole}
\resultmark{Corollary}{Uniqueness and convergence of the full sequence}
Under the assumptions of Theorem~\ref{thm:local}, let $v$ be the
displacement in \eqref{eq:localgraph}. Put
$\widehat s=(s+\min\{s_*/4,12s/11\})/2$ and $b=(s+\widehat s)/2$.
For $w\in Z$ with $\|w\|_{H^q}\leqslant M^{-a}$ and
$e=\|w-v\|_{L^2}$ we have
\begin{subequations}
\begin{equation}\label{eq:localerror}
 e\left(\frac{e}{2M^{-a}}\right)^{2\tau/q}
 \leqslant C M^3\|F_\infty(w)\|_{L^2}.
\end{equation}
In particular $v$ is the unique zero in this ball. At fixed $M$ the H\"older exponent
$q/(q+2\tau)$ is sharp in general, already for $d=2$.
The factor $M^3$ in \eqref{eq:localerror} is sharp uniformly in $M$,
already for $d=1$.
For $|w|_{t,q}\leqslant M^{-a}$ in the same gauge we also have
\begin{equation}\label{eq:stability}
 |w-v|_{u,q}\leqslant C M^3 |F_\infty(w)|_{u,q+2\tau}
 \qquad(0\leqslant u\leqslant t_0),
\end{equation}
where $(t,t_0)=(s,s/2)$ or $(\widehat s,s)$.
\end{subequations}
If $w\in\mathcal C_m$ and $\Theta_m(w)\leqslant M^{-2a}$, then
\begin{equation}\label{eq:localrate}
 |w-v|_{u,q}\leqslant CM^3
 \big(\exp(-(b-u)m)+\|R_m-R\|_{\mathcal D}\big),
 \qquad 0\leqslant u\leqslant s .
\end{equation}
The constants depend only on the data defining $M_0$.
Thus for $m_j\to\infty$, $w_j\in\mathcal C_{m_j}$ and
$\Theta_{m_j}(w_j)\to0$, the full sequence converges to $v$ in
$H^q$ and in $|\cdot|_{s,q}$.
\end{cor}

\begin{proof}
We first derive two linear estimates at the solution obtained
in Steps~3 and~4 of the proof of Theorem~\ref{thm:local}. Write
\[
 L_v=\mathbb J D_\nu-H''(Y(v)),\qquad
 D=H''(Y(v))-H_0''(0),\qquad N_k=1+|k|.
\]
Step~2 of the proof of Theorem~\ref{thm:local} and Fatou's lemma
imply $|v|_{t,q}\leqslant CM^3\delta\leqslant M^{-a}$ at both
widths $t$. Fix $0\leqslant u\leqslant t_0$ and set
$p=(t+u)/2$. For $A_l=P_lL_v|_{V_l}$ we claim
\[
 \|A_l^{-1}\|_{\#,p}\leqslant CM^3(1+l)^{2\tau},
 \qquad \|M_D\|_{\#,p}\leqslant C M^{-4},
\]
where the subscript $p$ indicates the width in the matrix norm.
Indeed, apply Lemma~\ref{lem:localinverse} to $\Pi_m v$ with
perturbation $R$ at every level. Since $F_\infty(v)=0$, the projected
residual is the projection of $F_\infty(\Pi_m v)-F_\infty(v)$.
The linear part vanishes after projection. By \eqref{eq:localN} and
$|(1-\Pi_m)v|_{p,q'}\leqslant\e^{-(t-p)m}|v|_{t,q}$, the nonlinear
part is $\mathcal O(\exp(-(t-p)m))$ in $|\cdot|_{p,q'}$.
On $\Lambda_m$ the additional powers in $\rho_{m,p}$ cost only a
polynomial in $m$, so \eqref{eq:localboot} holds for large $m$.
For fixed $l$, passage to the limit in the finite matrices proves
the first bound. The second follows from
$|D|_{p,q''}\leqslant C(\delta+M|v|_{t,q})$.

For each output mode $k$ choose $l=2|k|+1$. The $k$th rows of
$A_l^{-1}P_l$ and $A_l^{-1}P_l M_D(1-\Pi_l)$ define the $k$th
rows of two matrices $B$ and $E$, respectively. For $h\in Z$,
$P_lh=\Pi_lh$ and $L_0$ preserves modes. Consequently
$h=BL_vh+Eh$. The preceding bounds imply
\[
 \|B_{kj}\|\leqslant CM^3N_k^{2\tau}\e^{-p|k-j|},\qquad
 \|E_{kj}\|\leqslant CM^{-1}N_k^{2\tau}\e^{-p|k-j|}
                    \mathbf 1_{\{|k-j|\geqslant N_k\}} .
\]
Indeed, the second term uses only $j\notin\Lambda_l$, so
$|j-k|\geqslant N_k$. This separation absorbs the factor
$N_k^{2\tau}$ in $E$ even after inserting the weights at width $u$.
More precisely, both $N_k/N_j$ and $N_j/N_k$ are at most $N_{k-j}$.
For the analytic estimate the weighted entries of $B$ and $E$ are
therefore bounded by $CM^3$ and $CM^{-1}$, respectively, times
$N_{k-j}^{q+2\tau}\e^{-(p-u)|k-j|}$, a summable kernel.
The same bound with $u=0$ holds for the maps from $L^2$ and
$H^{-2\tau}$, respectively, into $H^{-2\tau}$. Young's inequality
and absorption of $Eh$ now yield
\[
 \|h\|_{H^{-2\tau}}\leqslant CM^3\|L_vh\|_{L^2},\qquad
 |h|_{u,q}\leqslant CM^3 |L_vh|_{u,q+2\tau},
\]
the latter when $|h|_{t,q}<\infty$.

Put $h=w-v$, $r=2M^{-a}$ and $\xi=e/r\leqslant1$.
Interpolation and Sobolev embedding yield
\[
 e\xi^{2\tau/q}\leqslant\|h\|_{H^{-2\tau}},\qquad
 \|h\|_\infty\leqslant C\|h\|_{H^{q/2}}\leqslant Cr\xi^{1/2}.
\]
Taylor's formula bounds $\|F_\infty(w)-L_vh\|_{L^2}$ by
$CM\|h\|_\infty e$. The first linear estimate thus implies
\[
 e\xi^{2\tau/q}\leqslant CM^3\|F_\infty(w)\|_{L^2}
                      +CM^4r\xi^{1/2}e .
\]
Since $2\tau/q<1/2$ and $CM^4r<1/2$ for large $M$, this proves
\eqref{eq:localerror}. If $|w|_{t,q}\leqslant M^{-a}$, Taylor's
formula and the algebra property give
\[
 |F_\infty(w)-L_vh|_{u,q+2\tau}
 \leqslant CM|h|_{u,q+2\tau}^2
 \leqslant CM|h|_{u,q}|h|_{t,q}.
\]
The last inequality follows by Cauchy--Schwarz and
$|h|_{u,q+4\tau}\leqslant C|h|_{t,q}$.
The second linear estimate and $|h|_{t,q}\leqslant r$ prove
\eqref{eq:stability}.

Now suppose $\Theta_m(w)\leqslant M^{-2a}$.
By Step~2 of the proof of Theorem~\ref{thm:local} we have
$|w|_{\widehat s,q}\leqslant M^{-a}$. Put $f=f_1(w)$ and let
$\mathcal N_m$ denote the nonlinear term for $H_0+R_m$. Then
\[
 F_\infty(w)=f+T_0c+(1-\Pi_m)\mathcal N_m
                      +\nabla(R_m-R)(Y(w)).
\]
By the definition of $\kappa_m$ and \eqref{eq:localcross},
\[
 |f|_{u,q+2\tau}\leqslant
 C\exp(-(5s/4-55u/48)m)\Theta_m(w)
 \leqslant C\exp(-(b-u)m).
\]
The identity $c=-\langle(T-T_0)^\top f\rangle$ gives the same
bound for $|c|$. By \eqref{eq:localN}, $|\mathcal N_m|_{\widehat s,q'}$
is bounded. Since $b<\widehat s$, the tail in $|\cdot|_{u,q+2\tau}$
is bounded by $C\exp(-(b-u)m)$. Cauchy's estimate on an interior
tube bounds the last term by $C\|R_m-R\|_{\mathcal D}$ in the same
norm. This proves \eqref{eq:localrate} by \eqref{eq:stability}.
For fixed $M$ every sequence in the statement eventually meets
the threshold. Taking $u=s$ proves both assertions of convergence.

\emph{Sharpness.}
Fix $\tau\geqslant1$. For $d=2$ we construct a frequency
$\nu=(1,\alpha)$ satisfying \eqref{eq:localhyp} with
$|k_j\cdot\nu|\asymp N_{k_j}^{-\tau}$ along an unbounded sequence.
Starting with $a_0=(0,1)$ and $a_1=(1,4)$, write $a_j=(p_j,q_j)$ and put
\[
 a_{j+2}=\lceil4q_{j+1}^{\tau-1}\rceil a_{j+1}+a_j .
\]
Then $|\det(a_j,a_{j+1})|=1$ and
$4q_j^\tau\leqslant q_{j+1}\leqslant6q_j^\tau$.
The closed intervals $|q_j\alpha-p_j|\leqslant2/q_{j+1}$
are nested, since consecutive centers differ by
$1/(q_jq_{j+1})$ and $q_{j+2}\geqslant4q_{j+1}$.
Choose $\alpha$ in their intersection. If $m,n$ are integers and
$q_j\leqslant|n|<q_{j+1}$, then $mq_{j+1}+np_{j+1}$ is a nonzero
integer and $|n(q_{j+1}\alpha-p_{j+1})|\leqslant1/2$. Hence
\[
 |m+n\alpha|\geqslant(2q_{j+1})^{-1}
 \geqslant(12|n|^\tau)^{-1}.
\]
This proves the divisor bound, the case $n=0$ being immediate.
Taking $k_j=(-p_j,q_j)$ proves the matching upper bound.

Take $n_\perp=0$, $R_m=0$ and
$H_0(P)=\nu\cdot P+|P|^2/2$ on the real domain. Then $v=0$.
For fixed large $M$ and sufficiently small $c>0$ the test functions
\[
 w_{\beta,j}=c M^{-a}N_{k_j}^{-q}\cos(k_j\cdot\vartheta)e_1,
 \qquad w_{P,j}=D_\nu w_{\beta,j}
\]
belong to the stated ball. Their residuals equal
$(-D_\nu^2 w_{\beta,j},0)$. Thus $\|w_j\|_{L^2}\asymp N_{k_j}^{-q}$
and $\|F_\infty(w_j)\|_{L^2}\asymp N_{k_j}^{-q-2\tau}$.
No larger H\"older exponent can hold on this ball.

Finally take $d=1$, $\nu=M^{-1}$, $H_0(P)=P/M+MP^2/4$ and
$s_*=r_*=1$, still with $n_\perp=0$ and $R_m=0$.
Fix $0<c\leqslant 2^{-q-1}$ and set $w_\beta=cM^{-a}\cos\vartheta$,
$w_P=2D_\nu w_\beta/M$. Then $\|w\|_{H^q}\leqslant M^{-a}$ for large $M$,
and $e/(2M^{-a})$ stays bounded away from zero while
$\|F_\infty(w)\|_{L^2}=\sqrt2\,cM^{-a-3}$. Thus no power below $3$
works uniformly in \eqref{eq:localerror}.
\end{proof}

\subsection{Passage from finite sections to the full equation}\label{sec:passage}

We prescribe the projected residual $g_m$ while keeping $H_0$, $\nu$ and $M$ fixed.

\begin{lem}\label{lem:passage}
\resultmark{Lemma}{From finite sections to the full equation}
Assume the hypotheses of Theorem~\ref{thm:local}. For each $m$ let
$g_m\in V_m$ satisfy
\[
 \xi_m=Q_m\|g_m\|_{H^{-q}}\leqslant M^{-2a}/2,\qquad \xi_m\to0,
\]
where $Q_m$ is the weight defined in Step~1 of the proof of
Theorem~\ref{thm:local}. Then one can solve
$f_1(v_m)=g_m$ in $\mathcal C_m$ independently for each $m$.
Every such choice satisfies
\[
 \Theta_m(v_m)\leqslant 2\xi_m,\qquad
 |v_m|_{s,q}\leqslant CM^3(\delta+\xi_m) .
\]
The full sequence converges in $H^q$ and in $|\cdot|_{s,q}$ to the
unique displacement $v\in Z$ with $\|v\|_{H^q}\leqslant M^{-a}$ solving
\[
 \mathbb J D_\nu Y=\nabla(H_0+R)(Y),\qquad
 Y=(\vartheta,0,0)+v,\qquad \langle v_\beta\rangle=0 .
\]
If $R_m$ and $g_m$ are invariant under the translations in
$\mathcal S$, the $v_m$ may be chosen invariant, and so is $v$.
\end{lem}

\begin{proof}
Since $\rho_{m,s}(g_m)\leqslant\kappa_m\|g_m\|_{H^{-q}}\leqslant \xi_m$,
Proposition~\ref{prop:localchoice} supplies the solutions, with the
stated symmetry when present. The two bounds follow from
$\Theta_m\leqslant2Q_m\mu_m$ and \eqref{eq:localapriori}.
As $\Theta_m(v_m)\to0$, Steps~2--4 of the proof of Theorem~\ref{thm:local}
apply. Theorem~\ref{o:6.12} supplies a strongly convergent subsequence
and translation invariance restores the mean angle equations.
Corollary~\ref{cor:localwhole} yields convergence of the full sequence
in both norms. The limit inherits the symmetry.
\end{proof}

\begin{rem}\label{rem:localmixed}
Let $R^{(0)},W_1$ be bounded and holomorphic on $\mathcal D$, real on
the real domain, with $\|R^{(0)}\|_{\mathcal D}+
\epsilon_*\|W_1\|_{\mathcal D}\leqslant M^{-100a}$ for some $\epsilon_*>0$.
For $R_m=R^{(0)}+\epsilon W_1$, $0\leqslant\epsilon\leqslant\epsilon_*$,
let $v^\epsilon$ be the displacement in \eqref{eq:localgraph}.
For the residual $F^0$ associated with $H_0+R^{(0)}$ we have
$F^0(v^\epsilon)=\epsilon\nabla W_1(Y(v^\epsilon))$. By Step~2 of the proof of
Theorem~\ref{thm:local}, $|v^\epsilon|_{\widehat s,q}\leqslant M^{-a}$
uniformly in $\epsilon$. Cauchy's estimate on a smaller tube and
\eqref{eq:stability} with $u=s$ yield
\[
 |v^\epsilon-v^0|_{s,q}\leqslant CM^3\epsilon\|W_1\|_{\mathcal D}.
\]
For $R_m=R^{(0)}+\epsilon_mW_1$ with $0\leqslant\epsilon_m\leqslant\epsilon_*$
and $\epsilon_m\to0$, Lemma~\ref{lem:passage} yields $v^0$ directly.
\end{rem}

\clearpage
\section{The homogeneous strong-force problem}\label{part:nb}
For $1\leqslant i\leqslant n$ put $s_i=\min(2i,D)$ and
$r_i=\lfloor s_i/2\rfloor$. In this section we write $d=d_{\rm S}$.
The dimension formula in \eqref{eq:dims-main} takes the form
\begin{equation}\label{dims}
 d=d_{\rm S}=\sum_{i=1}^n(s_i-1)
    =n(D-1)-\frac{D(D-1)-2r}{4}.
\end{equation}
For a Jacobi pair of total mass $M_{ab}$ and reduced mass $\mu$, the effective
potential is $W_\beta(s)=G^2/(2\mu s^2)-\mu M_{ab}s^{-\beta}$ at fixed angular
momentum $G$. At a circular orbit $W_\beta'(s_c)=0$, so
$G^2=\beta\mu^2M_{ab}s_c^{2-\beta}$ and
$W_\beta''(s_c)=\beta(2-\beta)\mu M_{ab}s_c^{-\beta-2}$.
For $\beta=\alpha>2$ the radial equilibrium is hyperbolic.
Averaging the interaction between the orbital planes supplies
the twist in the slow variables.

Section~\ref{nb:pre} builds a regular angular momentum section one
Jacobi pair at a time. Exact actions on the space of oriented planes
lead to a finite normal form with invertible twist and explicit bounds
on the hyperbolic rates. In Section~\ref{nb:sec} we choose an integral basis
for the prescribed Diophantine translation, verify \eqref{eq:localhyp}
and apply Lemma~\ref{lem:passage}. Section~\ref{sec:contract} bounds the
torus dimension in terms of the number of contracting directions.

\subsection{Finite-dimensional reduction of the strong-force problem}\label{nb:pre}
We work with the first $j$ Jacobi pairs in $\R^{s_j}$. The plane chart for the next pair depends on the
preceding actions and shifts their conjugate angles. We therefore
normalize each subsystem before adjoining the next pair, keeping the
axial angular momenta linear in the actions throughout.

\begingroup
\renewcommand{\av}[1]{\left\langle #1\right\rangle}
\def\tr{^{\mathsf T}}

\subsubsection{The role of the orbital planes}
The $i$th Jacobi pair contributes $s_i-1$ angles in \eqref{dims}.
One describes motion along a circle, the others the evolution of its
oriented plane. To distinguish the resulting motions from relative
periodic orbits, we count the frequencies of the mutual distances.

Coti Zelati~\cite{cz} studied solutions of prescribed period.
For planar strong forces, Montgomery~\cite{Mont} obtained reduced
periodic orbits, and Liang, Xia and Zhou~\cite[Theorem~3.2]{LXZ}
constructed orbits that close up to a prescribed nontrivial rotation.
In any dimension, if $q(t+T)=Aq(t)$ for some $T>0$ and $A\in\mathrm{O}(D)$,
then $S(t+T)=S(t)$ and $\mathfrak r(S)\leqslant1$.
In Theorem~\ref{thm:strong-properties},
\[
 d-r=\sum_{i=1}^n(s_i-1)-r\geqslant 2n-2\geqslant 2.
\]
For $D=3$ the first inequality is an equality. For $D\geqslant4$
it follows from $s_i\geqslant4$ for $i\geqslant2$ and $r\leqslant n$.

As in the planetary problem studied by Chierchia--Pinzari~\cite{CP},
the choice of actions is tied to rotational symmetry. Here each new
pair can add zero, one or two spatial directions. We construct the
angular momentum section and the actions successively, choosing the
scale ratios after the masses have been fixed.

\subsubsection{Jacobi coordinates and radial hyperbolicity}\label{nb:rad}
Jacobi coordinates diagonalize the kinetic energy and separate the
length scales $R_i=\rho^{n-i}$, $0<\rho<1$. Expansion about the inner
center of mass cancels the dipole term and isolates the quadrupole
interaction \eqref{quadr}. Near each radial saddle we choose analytic
canonical coordinates $(\xi_i,\eta_i)$ in which the central Hamiltonian
depends on the radial variables only through $w_i=\xi_i\eta_i$.

Let $M_j=\sum_{a=0}^j m_a$ and
$\bar q_j=M_j^{-1}\sum_{a=0}^j m_a q_a$ be the mass and center of mass
of bodies $0,\ldots,j$. For $1\leqslant j\leqslant n$ the Jacobi vector
$X_j$ and its conjugate momentum $\mathfrak{p}_j$ are defined by
\[
 X_j=q_j-\bar q_{j-1},\quad
 \mu_j=\frac{m_jM_{j-1}}{M_j},\quad
 \mathfrak{p}_j=\mu_j\dot X_j,\quad \varrho_j=|X_j|.
\]
Starting from $\bar q_n=0$, we recover the positions by backward
substitution in $\bar q_j=\bar q_{j-1}+m_j X_j/M_j$ and
$q_j=\bar q_{j-1}+X_j$. For $a<j$ put $Y_a=q_a-\bar q_{j-1}$.
Since $\sum_{a<j}m_aY_a=0$, the second moment satisfies
\[
 \sum_{a=0}^j m_a(q_a-\bar q_j)(q_a-\bar q_j)\tr
   =\sum_{a<j}m_aY_aY_a\tr+\mu_jX_jX_j\tr.
\]
Applying this identity successively to positions and velocities, we obtain
\begin{equation}\label{inertia}
 \sum_{a=0}^n m_a|\dot q_a|^2=\sum_{i=1}^n\frac{|\mathfrak{p}_i|^2}{\mu_i},\quad
 Q_{j-1}:=\sum_{a<j}m_aY_aY_a\tr=\sum_{i<j}\mu_i X_iX_i\tr .
\end{equation}
Polarization of the velocity identity yields
$\sum_{a=0}^n m_a\dot q_a\tr dq_a=\sum_{i=1}^n \mathfrak{p}_i\tr dX_i$.
In particular the Jacobi change is symplectic. The vectors $Y_a$ depend
only on the $X_i$ with $i<j$. Extending the scalar product bilinearly
and taking the branch of $f(X)=(X\cdot X)^{-\alpha/2}$ positive on the
real domain, we obtain the exact Hamiltonian
\begin{align}
 H&=\sum_{j=1}^n\left(\frac{|\mathfrak{p}_j|^2}{2\mu_j}-\mu_jM_j\varrho_j^{-\alpha}\right)
       +\sum_{j=2}^n U_j,\label{Hfull}\\
 U_j&=-m_j\sum_{a<j}m_a\big(f(X_j-Y_a)-f(X_j)\big).\notag
\end{align}
In \eqref{Hfull} the subscript on $U_j$ labels the $j$th Jacobi
interaction. The center-of-mass identity cancels its linear term in $Y_a$.
For $e_j=X_j/\varrho_j$ we have
\[
 D^2f(X_j)=\alpha\varrho_j^{-\alpha-2}
             \big((\alpha+2)e_je_j\tr-\mathrm{Id}\big).
\]
Thus for $\max_{a<j}|Y_a|\ll\varrho_j$, Taylor's formula yields
\begin{equation}\label{quadr}
 U_j=\frac{\alpha m_j}{2\varrho_j^{\alpha+2}}
 \left[\operatorname{tr}Q_{j-1}-(\alpha+2)e_j\tr Q_{j-1}e_j\right]
 +\mathcal{O}\left(\varrho_j^{-\alpha-3}\max_{a<j}|Y_a|^3\right).
\end{equation}
Only the leading term is used to compute the twist. We retain the
full $U_j$ in the construction.

Let $\rho$ be the common ratio of successive inner and outer radii.
For $0<\rho<1$ define the reference radii $R_i$, circular frequencies
$\Lambda_i$, angular momenta $L_i$ and energy scales $E_i,T_j$ by
\begin{align}
 b_\alpha&=\frac{\alpha-2}{2},\quad R_i=\rho^{n-i},\quad
 \Lambda_i=\sqrt{\alpha M_i}\,R_i^{-(b_\alpha+2)},\notag\\
 L_i&=\mu_i R_i^2\Lambda_i,\quad E_i=L_i\Lambda_i
      =\alpha m_i M_{i-1}R_i^{-\alpha},\quad T_j=\rho^2 E_j.\label{scales}
\end{align}
Write $X_i=\varrho_i x_i$ and
$\mathfrak{p}_i=p_{\varrho_i}x_i+(G_i/\varrho_i)y_i$ with $(x_i,y_i)$
orthonormal and $G_i>0$. Take $g_i=G_i/L_i$ close to one.
We scale the plane actions $J_i$ introduced below by setting
$a_i=g_iJ_i$ and write $u=(g,a)$.
Since $L_i=\mu_i\sqrt{\alpha M_i}\,R_i^{-b_\alpha}$ and $b_\alpha>0$,
\[
 \frac{L_{i+1}}{L_i}=\mathcal{O}(\rho^{b_\alpha}),\quad
 \frac{\Lambda_{i+1}}{\Lambda_i}=\mathcal{O}(\rho^{b_\alpha+2}),\quad 1\leqslant i<n.
\]

\smallskip\noindent\emph{The radial chart.}
With $\varrho_i=R_i u'_i$, $p_{\varrho_i}=(L_i/R_i)\pi_i$,
the radial form is $L_i\pi_i\,du'_i$. In units of $E_i$, the central
Hamiltonian is $\pi_i^2/2+V_0(u'_i,g_i)$, where
$V_0(s,g)=g^2/(2s^2)-s^{-\alpha}/\alpha$.
The equation $V_{0,s}(s_c,g)=0$ reads $g^2=s_c^{2-\alpha}$, whence
\[
 s_c=g^{-1/b_\alpha},\quad
 V_{0,ss}(s_c,g)=3g^2s_c^{-4}-(\alpha+1)s_c^{-\alpha-2}
               =-(\alpha-2)s_c^{-\alpha-2}<0.
\]
There are analytic canonical variables $(\xi_i,\eta_i)$ at this
saddle in which the central Hamiltonian is $E_i h_i(g_i,w_i)$,
$w_i=\xi_i\eta_i$, with
\begin{equation}\label{hrad}
\begin{aligned}
 h_i(g,0)&=\left(\frac12-\frac1\alpha\right)g^{\alpha/b_\alpha},\\
 h_{i,g}(g,0)&=g^{1+2/b_\alpha},\quad
 h_{i,w}(g,0)=\sqrt{\alpha-2}\,g^{1+2/b_\alpha}.
\end{aligned}
\end{equation}
We first construct the radial variables at fixed $g$. Suppressing the index, we set
\[
 \zeta=(s-s_c)\sqrt{\frac{2(V_0(s_c,g)-V_0(s,g))}{(s-s_c)^2}},
 \quad U=\frac{\pi+\zeta}{\sqrt2},\quad V=\frac{\pi-\zeta}{\sqrt2}.
\]
Then $\pi^2/2+V_0(s,g)-V_0(s_c,g)=UV$ and
\[
 dU\wedge dV=\zeta_s\,ds\wedge d\pi,\quad
 a(U,V)=\frac{1}{\zeta_s},\quad
 a(0,0)=\frac{1}{\sqrt{-V_{0,ss}(s_c,g)}}.
\]
To correct the area form without changing $UV$, set $z=UV$ and
$a_0(z)=\sum_{k\geqslant0}a_{kk}z^k$, where $a_{kl}$ are the Taylor
coefficients of $a$. Write $a/a_0-1=\sum_{k,l\geqslant0} b_{kl}U^kV^l$.
Multiplication by a series in $UV$ preserves the difference $k-l$,
so $b_{kk}=0$. The series
\[
 f=\sum_{k\ne l}\frac{b_{kl}}{k-l}U^kV^l,\quad
 (U\partial_U-V\partial_V)f=\frac{a}{a_0}-1
\]
converges on the same open polydisc, since $|k-l|\geqslant 1$.
With $(\widetilde U,\widetilde V)=(Ue^f,Ve^{-f})$ one has
$\widetilde U\widetilde V=z$ and
\[
 \frac{\partial(\widetilde U,\widetilde V)}{\partial(U,V)}
 =1+Uf_U-Vf_V=\frac{a}{a_0},
\]
where the left side denotes the Jacobian determinant. Set
$A(z)=\int_0^z a_0(t)\,dt$ and
$(\xi,\eta)=(\widetilde U,\widetilde V A(z)/z)$, using the removable
extension. The second Jacobian determinant is $A'(z)=a_0(z)$, so
\[
 d\xi\wedge d\eta=ds\wedge d\pi,\quad
 \xi\eta=A(z),\quad h_i(g,w)=V_0(s_c,g)+A^{-1}(w).
\]
This proves \eqref{hrad} since
$1/a_0(0)=\sqrt{\alpha-2}\,g^{1+2/b_\alpha}$. All these changes are analytic
on a fixed neighborhood for $g$ close to one.
To allow $g$ to vary, we integrate the closed radial part of
$\pi\,ds-\eta\,d\xi$ along segments from $(\xi,\eta)=(0,0)$.
The primitive $S$ is analytic in $g$ and vanishes at the center
for every $g$. Thus
\[
 \pi\,ds-\eta\,d\xi=dS+B\,dg,\quad
 B=\pi\,\partial_g s-\partial_g S,\quad B(g,0,0)=0 ,
\]
where $\partial_g$ holds $\xi,\eta$ fixed and $\pi=0$ at the center.
Let $\theta$ be the circular angle conjugate to $G_i$. For $i\geqslant2$
this is the angle $\Theta$ of Lemma~\ref{pl:lift}, with $G_iJ_i$ held fixed.
The identity $g\,d\theta+B\,dg=g\,d(\theta-B)+d(gB)$ shows that the
radial change of variables replaces $\theta$ by $\theta-B$.

\subsubsection{Actions on the space of orbital planes}\label{pl:section}

The leading contribution to $Q_{j-1}$ in \eqref{quadr} comes from the
$(j-1)$st orbit. On averaging over the fast circular phases and the
preceding plane angles, the dependence on the new plane reduces to
$h=\operatorname{tr}(\mathcal K P)$. Here $P$ projects orthogonally
onto that plane and the block values of $\mathcal K$ are separated by
the choice of the preceding actions.

Fix $j\geqslant 2$, put $s=s_j$ and $r=r_j=\lfloor s/2\rfloor$, and decompose
$\mathbb R^s$ into successive coordinate two-planes
$\mathsf E_0,\ldots,\mathsf E_{r-1}$, with one more line $\mathsf E_r$
when $s$ is odd. Write $d(a)=\dim\mathsf E_a$ and let $\Pi_a$ be the
corresponding orthogonal projections. We consider
\[
 \mathcal{K}=\mathcal{K}(u)=\sum_a\kappa_a(u)\Pi_a,\quad
 \Delta_a=\kappa_a-\kappa_0\quad(a\ne 0),
\]
where $u$ denotes the scaled actions of the preceding orbits.
On a compact real box the $\kappa_a$ are real analytic and pairwise
separated by a positive gap. They extend to a common complex neighborhood
on which, after shrinking, the gaps remain bounded away from zero.
For a positively oriented orthonormal frame $(x,y)$ of the variable plane,
put
\[
 \mathsf{M}=yx^{\mathsf T}-xy^{\mathsf T},\quad
 P=-\mathsf{M}^2=xx^{\mathsf T}+yy^{\mathsf T},\quad
 h=\operatorname{tr}(\mathcal{K}P).
\]
For unit angular momentum the canonical form on frames is $y^{\mathsf
T}dx$. Its differential descends under the circle action to the
symplectic form on oriented planes.

Near $\mathsf E_0$ we use $s-2$ commuting integrals to construct exact
action-angle coordinates depending analytically on $u$. The quartic
terms in the plane variables determine the quadratic part of
\eqref{pl:exp} in the actions $J$ and hence the leading slow twist.

\begin{lem}\label{pl:main}
There are $m=s-2$ actions near the oriented plane $\mathsf E_0$,
with a pair $J_{a,+},J_{a,-}$ for each transverse two-plane and one
$J_a$ for the remaining line, if present. Let $B$ be an open box
with compact closure in $(0,\infty)^m$. For all sufficiently small
$\varepsilon>0$ there is a real-analytic action-angle chart
$(J,\psi)\in\varepsilon B\times\mathbb T^m$, depending analytically
on $u$, in which $h$ depends only on $u,J$ and has the expansion
\begin{equation}\label{pl:exp}
\begin{aligned}
 h(u,J)={}&2\kappa_0+2\sum_{a\ne0}\Delta_a\sum_{\lambda\in a}J_\lambda\\
 &-4\sum_{a\ne0,\,d(a)=2}\Delta_a J_{a,+}J_{a,-}
 -\sum_{d(a)=1}\Delta_a J_a^2+\mathcal{O}(\varepsilon^3).
\end{aligned}
\end{equation}
Here $\lambda\in a$ indexes the actions in block $a$.
The chart extends holomorphically to a complex $c\varepsilon$-neighborhood
of the action box, a strip of fixed positive width in the angles
and a smaller fixed complex neighborhood of the parameters.
After differentiation of order $k\leqslant 2$ in $J$, the remainder is
$\mathcal{O}(\varepsilon^{3-k})$,
even after any fixed number of derivatives in $u$. In particular,
$\partial_J^2h$ has a uniformly bounded inverse.
\end{lem}

\begin{proof}
\emph{Commuting integrals.}
We construct a complete family of first integrals whose common
levels are graphs in polar coordinates near $\mathsf E_0$.
In each two-plane choose the standard oriented basis
$e_{a,1},e_{a,2}$ and put $\ell_a=e_{a,2}^{\mathsf T}\mathsf{M} e_{a,1}$.
On a line set $\ell_a=0$. Define
\begin{equation}\label{pl:integrals}
 Q_{ab}=\|\Pi_a \mathsf{M}\Pi_b\|_{\mathrm F}^2\quad(a\ne b),\quad
 F_a=\sum_{b\ne a}\frac{Q_{ab}}{\kappa_a-\kappa_b}.
\end{equation}
We extend the squared Frobenius norm holomorphically by summing
the squares of the entries.
The $F_a$ are of Gaudin type, with $Q_{ab}$ playing the role of the
generators $t_{ij}$ in Sch\"obel and Veselov~\cite[Section~3]{SV}.
Since $\mathsf{M}$ acts as a quarter turn on the plane and vanishes on its
orthogonal complement, $\|\mathsf{M}\|_{\mathrm F}^2=2$. Thus
\[
 \sum_{a<b}Q_{ab}+\sum_a\ell_a^2=1 .
\]
Taking block traces and combining the terms for $a,b$ and $b,a$, we get
\begin{align}
 \operatorname{tr}(\Pi_aP)&=\sum_{b\ne a}Q_{ab}+2\ell_a^2,\notag\\
 h&=\sum_a\kappa_a^2 F_a+2\sum_a\kappa_a\ell_a^2.\label{pl:hF}
\end{align}

For a real skew matrix $A$, the simultaneous rotation of $x,y$
preserves $y^{\mathsf T}dx$ and has momentum
$y^{\mathsf T}Ax=-\operatorname{tr}(\mathsf{M}A)/2$. Thus the matrix entries
of $\mathsf{M}$ generate coordinate rotations. The $\ell_a$ generate commuting
block rotations preserving every $Q_{bc}$. Two $Q$'s with disjoint
index pairs commute. For distinct $a,b,c$ the Hamiltonian vector field
of $Q_{ab}$ is a pointwise linear combination of infinitesimal rotations in
$\mathsf E_a\oplus\mathsf E_b$. These rotations preserve the squared
norm of the block mapping $\mathsf E_c$ into that direct sum. Hence
\[
 \{Q_{ab},Q_{ac}+Q_{bc}\}=0 .
\]
Interchanging the indices, we find
$\{Q_{ac},Q_{bc}\}=\{Q_{ab},Q_{ac}\}=-\{Q_{ab},Q_{bc}\}$.
Put $d_{ab}=\kappa_a-\kappa_b$. The contribution of the third index $c$
to $\{F_a,F_b\}$ is
\[
 \{Q_{ab},Q_{ac}\}
 \left(-\frac1{d_{ab}d_{bc}}+\frac1{d_{ac}d_{ab}}
                     +\frac1{d_{ac}d_{bc}}\right)=0 .
\]
Consequently all the $F_a,\ell_a$ commute, and by \eqref{pl:hF} they
commute with $h$. Here $u$ is held fixed.

\smallskip
\emph{The quartic term in symplectic coordinates.}
To identify the quartic part of $h$ we must first put the reduced
symplectic form on oriented planes in canonical coordinates.
For $w=(x-\mathrm i y)/\sqrt2$ we have
$w^{\mathsf T}w=0$, $w^*w=1$ and
$y^{\mathsf T}dx=\operatorname{Im}(w^*dw)$.
Put $e=(e_{0,1}-\mathrm i e_{0,2})/\sqrt2$.
Near $\mathsf E_0$ we can write uniquely
\[
 \begin{gathered}
 w=e^{\mathrm i\theta}(A e+B_0\overline e+z),\quad
 z\in\mathsf E_0^\perp\otimes\mathbb C,\\
 q=z^{\mathsf T}z,\quad B_0=-\frac{q}{2A},\quad
 A^2+|B_0|^2+|z|^2=1,\quad A>0 .
 \end{gathered}
\]
We use the analytic branch $A$ close to $1$, with
$\theta=\arg(e^*w)$ modulo $2\pi$. Formulas involving conjugation are
computed on the real phase space and then extended by complexifying
real and imaginary parts separately. Writing $z_a=\Pi_a z$, we obtain
\begin{align}
 y^{\mathsf T}dx&=d\theta+\beta,\quad
 \beta=\operatorname{Im}(z^*dz)+\frac{1}{4A^2}\operatorname{Im}(\overline q\,dq),
 \notag\\
 h&=2w^*\mathcal K w=2\kappa_0+2\sum_{a\ne0}\Delta_a|z_a|^2 .\label{pl:beta}
\end{align}
Since $d\beta$ is nondegenerate at the origin, it remains so
on a small ball. With $\widetilde Z=z+\overline z\,q/4$, we have
\[
 \widetilde Z^*d\widetilde Z
 =z^*dz+\frac14\left(\overline q\,z^{\mathsf T}dz+
 q\,\overline z^{\mathsf T}d\overline z+\overline q\,dq\right)
 +\mathcal{O}(|z|^5).
\]
The first two terms in parentheses are conjugate, and $A^{-2}=1+\mathcal{O}(|z|^2)$.
Thus the coefficients of $\operatorname{Im}(\widetilde Z^*d\widetilde Z)-\beta$
are $\mathcal{O}(|z|^5)$. Let $\beta_t$ interpolate linearly between
$\beta$ and $\operatorname{Im}(\widetilde Z^*d\widetilde Z)$. The equation
$\iota_{Y_t}d\beta_t=-\partial_t\beta_t$ defines a vector field of order
$\mathcal{O}(|z|^5)$ whose flow $\Phi_t$ satisfies
$\Phi_t^*d\beta_t=d\beta$. Thus
\[
 Z=\widetilde Z\circ\Phi_1=z+\frac14\overline z\,q+\mathcal{O}(|z|^5),\quad
 \beta=\operatorname{Im}(Z^*dZ)+dB_1 .
\]
Integrating the closed difference along radial segments determines
$B_1$ with $B_1(0)=0$. Both primitives in the interpolation are
invariant under each block rotation and the scalar phase action on
$z$. Hence $\Phi_1$ commutes with these actions, $Z$ is equivariant
and odd, and $B_1$ is invariant. Inverting, we obtain
\[
 |z_a|^2=|Z_a|^2-\frac12\operatorname{Re}
 \left(\overline{Z^{\mathsf T}Z}\,Z_a^{\mathsf T}Z_a\right)
 +\mathcal{O}(|Z|^6).
\]
Substituting this identity in \eqref{pl:beta} yields
\begin{equation}\label{pl:quartic}
\begin{aligned}
 h={}&2\kappa_0+2\sum_{a\ne0}\Delta_a|Z_a|^2\\
 &-\operatorname{Re}\left(
 \overline{Z^{\mathsf T}Z}\sum_{a\ne0}\Delta_a Z_a^{\mathsf T}Z_a
 \right)+\mathcal{O}(|Z|^6).
\end{aligned}
\end{equation}

\smallskip
\emph{The common levels.}
In every two-plane other than $\mathsf E_0$ use
$Z_{a,\pm}=(Z_{a,1}\pm\mathrm i Z_{a,2})/\sqrt2$.
On a line we retain the single coordinate. Writing
$Z_\lambda=\sqrt{I_\lambda}\,e^{\mathrm i\varphi_\lambda}$ for each component,
we have $\operatorname{Im}(Z^*dZ)=I\cdot d\varphi$.
The squared norm of the linear part of block $(a,0)$ of $\mathsf{M}$ is
$|\Pi_a x|^2+|\Pi_a y|^2$, which equals $2|z_a|^2$.
This block is odd in $z$, whereas the blocks between transverse spaces
start at degree two. Hence
\[
 Q_{a0}=2|Z_a|^2+\mathcal{O}(|Z|^4),\quad
 Q_{ab}=\mathcal{O}(|Z|^4),\quad a,b\ne0,\ a\ne b.
\]
It follows that $\widehat F_a=(\Delta_a/2)F_a=\sum_{\lambda\in a}I_\lambda+
\mathcal{O}(|I|^2)$ for $a\ne0$. If $a\ne0$ and $d(a)=2$, the sign of the
block momentum follows from
\[
 \ell_a=-2\operatorname{Im}(\overline z_{a,1}z_{a,2})
       =|Z_{a,+}|^2-|Z_{a,-}|^2+\mathcal{O}(|Z|^4)
       =I_{a,+}-I_{a,-}+\mathcal{O}(|I|^2).
\]
Consequently the functions $(\widehat F_a\pm\ell_a)/2$ for the transverse
two-planes and $\widehat F_a$ for a line form a family $\mathcal F$ of
$m$ commuting integrals satisfying
\[
 \mathcal F(I,\varphi,u)=I+\mathcal{O}(\varepsilon^2),\quad
 \partial_I\mathcal F=\mathrm{Id}+\mathcal{O}(\varepsilon),\quad I\in\varepsilon B.
\]
To solve for a common level $f$, write $\varepsilon=t^2$,
$I=t^2v$ and $f=t^2b$. On a fixed complex neighborhood of
$\overline B$ choose the square roots of $v_\lambda$ positive on the
real box. Substituting $Z_\lambda=t\sqrt{v_\lambda}\,\e^{\ii\varphi_\lambda}$
and $\bar Z_\lambda=t\sqrt{v_\lambda}\,\e^{-\ii\varphi_\lambda}$ yields
\[
 t^{-2}\mathcal F(t^2v,\varphi,u)=v+t^2R(t,v,\varphi,u).
\]
The terms beyond the quadratic part have degree at least four in
$Z,\bar Z$, so $R$ is analytic at $t=0$. Cauchy's estimate in $v$
also proves the bound on $\partial_I\mathcal F$.
At $t=0$ the equation $v+t^2R=b$ has solution $v=b$ and Jacobian
$\mathrm{Id}$ in $v$. By the analytic implicit function theorem and
compactness of the parameter box, $\overline B$ and $\T^m$, the
solution exists on fixed complex neighborhoods for small $t$.
Local uniqueness identifies the branches on overlaps and makes the
solution periodic in $\varphi$. Returning to $I$, we obtain
$I(\varphi,f,u)=f+\mathcal{O}(\varepsilon^2)$.
Since $\partial_I\mathcal F$ is invertible, the $m$ commuting Hamiltonian
fields of the integrals form a basis of the tangent space of this graph.
The graph is therefore Lagrangian, and $h$ is constant on it since
$h$ commutes with each integral.
Set $J=\langle I(\cdot,f,u)\rangle_\varphi$. In the scaled variables
$J/t^2=\langle v\rangle_\varphi=b+\mathcal O(t^2)$, with derivative
$\mathrm{Id}+\mathcal O(t^2)$ in $b$ by Cauchy's estimate. The same
argument yields $f=f(J,u)$ on a complex $c\varepsilon$-neighborhood
of $\varepsilon B$.
Each coordinate period of the closed form
$(I-J)\cdot d\varphi$ is independent of the other angles and has
mean zero, so all periods vanish. With $S$ its periodic primitive
of zero mean, set
\begin{equation}\label{pl:graph}
 I=J+\partial_\varphi S,\quad \psi=\varphi+\partial_JS .
\end{equation}
By integration along coordinate lines, $S=\mathcal{O}(\varepsilon^2)$. On a smaller
complex box and angle strip, Cauchy's estimates imply
$\|\partial_JS\|+\|\partial_\varphi\partial_JS\|=\mathcal{O}(\varepsilon)$.
Thus $\varphi\mapsto\psi$ is a torus diffeomorphism with analytic
inverse on a strip of fixed positive width. It induces the identity on
the period lattice. At fixed $u$,
\[
 I\cdot d\varphi-J\cdot d\psi=d(S-J\cdot\partial_JS),
\]
which proves the canonical property.

\smallskip
\emph{The twist.}
Since $h$ is constant on the graph we may compute it by averaging in
$\varphi$. The linear term in the actions in \eqref{pl:quartic} averages
exactly to $2\sum_{a\ne0}\Delta_a\sum_{\lambda\in a}J_\lambda$.
Since $I-J=\mathcal{O}(\varepsilon^2)$ and the derivative of the quartic
term in $I$ is $\mathcal{O}(\varepsilon)$ on the enlarged box, substituting $J$
for $I$ in this term introduces an error $\mathcal{O}(\varepsilon^3)$. At $I=J$ write
$\zeta_a=Z_a^{\mathsf T}Z_a$ for each transverse block.
As $\zeta_a$ has zero average in its own angles,
$\langle\overline{\zeta_a}\zeta_b\rangle_\varphi=0$ for
$a\ne b$. For a single block,
\[
 |\zeta_a|^2=
 \begin{cases}
  4|Z_{a,+}Z_{a,-}|^2=4J_{a,+}J_{a,-},&d(a)=2,\\
  |Z_a|^4=J_a^2,&d(a)=1.
 \end{cases}
\]
Averaging the quartic term now yields \eqref{pl:exp}. Cauchy's estimates
then imply the asserted derivative bounds. Up to $\mathcal{O}(\varepsilon)$
the Hessian is the direct sum of
\[
 \begin{pmatrix}0&-4\Delta_a\\-4\Delta_a&0\end{pmatrix}
 \quad(d(a)=2,\ a\ne0),\quad
 (-2\Delta_a)\quad(d(a)=1).
\]
The singular values of these blocks are bounded below by
$2\min_{a\ne0}|\Delta_a|$, which proves the uniform inverse bound.
\end{proof}

The dependence on $I_o$ in \eqref{pl:graph} requires a correction
to the preceding angles when we lift the plane chart.

\begin{lem}\label{pl:lift}
Let $I_o,\phi_o$ denote the preceding physical actions and angles.
Set $u=\mathsf L_o^{-1}I_o$, where $\mathsf L_o$ is diagonal with entry $L_i$
throughout each group $i<j$. For $G=G_j$, $J=J_j$, the chart of
Lemma~\ref{pl:main} lifts to a canonical chart leaving $I_o$ unchanged,
with new actions $G,GJ$ and standard $2\pi$ period lattice. The shift
of the preceding angles is $\mathcal{O}(L_j/L_{j-1})$ on the scaled complex
domain. All radial pairs are unchanged.
\end{lem}

\begin{proof}
Take $c=-\partial_u S$ at fixed $\varphi,J$ and express it in
$\psi,J,u$ by \eqref{pl:graph}. Set $\mathcal S=B_1+S-J\cdot\partial_JS$.
Since the reference blocks are fixed, the first Darboux correction
$B_1$ has no explicit dependence on $u$. Allowing $u$ to vary when
we differentiate $S$, we obtain
\[
 I\cdot d\varphi-J\cdot d\psi
 =d(S-J\cdot\partial_JS)-\partial_uS\cdot du,\quad
 y^{\mathsf T}dx=d\theta+J\cdot d\psi+d\mathcal S+c\cdot du .
\]
Set $\Theta=\theta+\mathcal S$ and
$\Phi_o=\phi_o-G\mathsf L_o^{-\mathsf T}c$. Since
$I_o\cdot d(\phi_o-\Phi_o)=u\cdot d(Gc)$, it follows that
\begin{equation}\label{pl:one}
 I_o\cdot d\phi_o+G y^{\mathsf T}dx
 =I_o\cdot d\Phi_o+G\,d\Theta+(GJ)\cdot d\psi+d(G c\cdot u).
\end{equation}
We recover $J$ as $(GJ)/G$. Both $\mathcal S$ and $c$ are single-valued
periodic functions. Since $\theta$ is determined by the argument of $e^*w$
and \eqref{pl:graph} recovers the original transverse angles from $\psi$,
the chart is one-to-one. On the fixed positive action boxes $\mathcal S,c$ and
their scaled derivatives of any fixed order are bounded. Since
$G\asymp L_j$ and $\min_{i<j}L_i\geqslant c_0L_{j-1}$, the preceding angles
satisfy the stated estimate. The correction to the new circular angle
is bounded and independent of that angle, although it need not tend
to zero with $\rho$. No radial variables enter.
\end{proof}

To adjoin the next pair we express the axial momenta and the mean
projection $\overline P$ in the new actions.

\begin{lem}\label{pl:moment}
For unit angular momentum the block momenta and the averaged projection
$\overline P=\langle P\rangle_\psi$ satisfy
\begin{align}
 \ell_0&=1-\sum_\lambda J_\lambda,\quad
 \ell_a=J_{a,+}-J_{a,-},\quad a\ne0,\ d(a)=2,\label{pl:ell}\\
 \overline P&=\sum_a\kappa'_a\Pi_a,\quad
 \kappa'_0=1-\sum_\lambda J_\lambda+\mathcal{O}(\varepsilon^2),\notag\\
 \kappa'_a&=\frac{2}{d(a)}\sum_{\lambda\in a}J_\lambda+
 \mathcal{O}(\varepsilon^2),\quad a\ne0.\label{pl:next}
\end{align}
The positive action boxes can be chosen successively so that
$\kappa'_a$, $|\kappa'_a-\kappa'_b|$ for $a\ne b$, and $\ell_a$ for
$d(a)=2$ have a common positive lower bound on the chosen boxes,
independent of $\rho$.
\end{lem}

\begin{proof}
Rotate the two-planes through angles $\gamma_a$. The rotation of
$\mathsf E_0$ increases $\theta$ by $\gamma_0$. Thus the transverse
angles change by $-\gamma_0\pm\gamma_a$ in a two-plane and by
$-\gamma_0$ on a line. The Darboux map constructed above commutes with
these rotations. All the integrals are invariant, so uniqueness of
the graph implies invariance of $I$ under the angle shifts. The
zero-mean normalization makes the primitive $S$ invariant, and hence
also $\partial_JS$ and $c$. Thus $\Theta,\psi$ undergo the same shifts
as the original angles, and the preceding angle corrections are invariant.
For the infinitesimal generator with angular velocities $\dot\gamma_a$,
the canonical one-form on unit frames evaluates to
\[
 \sum_{a=0}^{r-1}\ell_a\dot\gamma_a
 =\left(1-\sum_\lambda J_\lambda\right)\dot\gamma_0
   +\sum_{a=1}^{r-1}(J_{a,+}-J_{a,-})\dot\gamma_a,
\]
which proves \eqref{pl:ell}.

Since $P$ is independent of the circular phase and angular shifts
preserve Haar measure, $\overline P$ commutes with every block
rotation. By symmetry it is scalar on each block and has no
entries between distinct blocks.
For $a\ne0$,
\[
 \operatorname{tr}(\Pi_a P)=2|z_a|^2
       =2\sum_{\lambda\in a}J_\lambda+\mathcal{O}(\varepsilon^2).
\]
Averaging the block traces and using that their sum is two yields
\eqref{pl:next}. The estimates extend to the complex parameter
neighborhood. Choose
$J_{a,+}>J_{a,-}>0$ in every transverse two-plane and require the
numbers $(2/d(a))\sum_{\lambda\in a}J_\lambda$ for $a\ne0$ to be
distinct positive multiples of $\varepsilon$, separated by at least
$c\varepsilon$. We impose these conditions on a small closed box
in $\varepsilon^{-1}J$. For small $\varepsilon$ the quadratic errors
are less than half the leading values and half the gaps. The
eigenvalue on $\mathsf E_0$ stays close to one.

For $s_1=2$ the first circular projection is $\Pi_0$ and its unit
momentum is one. At step $j$ take $\mathcal{K}$ to be the preceding average
\eqref{pl:next}, extended by zero in the added directions. Whenever the
dimension increases, the preceding dimension is even and at most two
directions are added, so there is a single new zero block. The previous
gaps and positive lower bounds therefore suffice for
Lemma~\ref{pl:main}. Since the number of steps is finite, we may fix
the boxes and the numbers $\varepsilon_j$ successively, shrinking
earlier boxes if necessary, before choosing $\rho$.
\end{proof}

\subsubsection{Symplectic coordinates for partial angular momenta}\label{cg:section}

At stage $j$ the total angular momentum of the enlarged system in
$\mathbb R^{s_j}$ need no longer belong to the block diagonal
subalgebra $\mathfrak t$. We restore the regular angular momentum
section and correct the pulled-back symplectic form without altering
the preceding actions or radial pairs. As before, $s_j=\min(2j,D)$ and
$r_j=\lfloor s_j/2\rfloor$.

\paragraph{Rotations and the symplectic cross-section}

For the physical radius $\varrho_i$ write
\[
 X_i=\varrho_i x_i,\quad
 \mathfrak{p}_i=p_{\varrho_i}x_i+\frac{G_i}{\varrho_i}y_i,\quad
 x_i^{\mathsf T}x_i=y_i^{\mathsf T}y_i=1,\quad x_i^{\mathsf T}y_i=0,\quad G_i>0 .
\]
Then
\[
 \mathfrak{p}_i^{\mathsf T}dX_i=p_{\varrho_i}\,d\varrho_i+G_i y_i^{\mathsf T}dx_i,\quad
 \mathsf{M}_i=y_ix_i^{\mathsf T}-x_iy_i^{\mathsf T},\quad
 C_j=\sum_{i\leqslant j}G_i \mathsf{M}_i.
\]
For skew matrices use the pairing
$\langle U,V\rangle=\frac12\operatorname{tr}(U^{\mathsf T}V)$.
For the simultaneous rotation generated by $V$ one has
$\sum_{i\leqslant j}\mathfrak{p}_i^{\mathsf T}V X_i=\langle C_j,V\rangle$.
We use the convention $\iota_{X_H}d\lambda=-dH$ for the canonical
one-form $\lambda$.

Let $B_a$ act by $\left(\begin{smallmatrix}0&-1\\1&0\end{smallmatrix}\right)$
on $\mathsf E_a$, the plane of coordinates $2a+1,2a+2$, and vanish
on its orthogonal complement, $0\leqslant a<r_j$. The remaining line in
odd dimension carries no rotation. Denote by $\mathfrak t$ the span of
the $B_a$ and by $\mathfrak m$ the skew matrices with zero diagonal
blocks. We impose $C_j\in\mathfrak t$, retaining the block coefficients
and the corresponding rotations. For $C_j=\sum_a c_a B_a$ with
$|c_a|$ nonzero and pairwise distinct, the map $A\mapsto[A,C_j]$ is
invertible on $\mathfrak m$.
In complex coordinates the eigenvalues between two planes are
$\mathrm i(\pm c_a\pm c_b)$ and between a plane and a line they are
$\pm\mathrm i c_a$. If $V_A$ denotes the infinitesimal rotation
generated by $A\in\mathfrak m$, equivariance of $C_j$ yields
\[
 dC_j[V_A]=\left.\frac{d}{dt}\right|_{t=0}
    e^{tA}C_je^{-tA}=[A,C_j].
\]
Thus $d(\Pi_{\mathfrak m}C_j)$ is onto $\mathfrak m$, where
$\Pi_{\mathfrak m}$ projects onto the off-diagonal blocks.
The dimension of the cross-section is
\begin{equation}\label{cg:dimension}
 2js_j-\frac{s_j(s_j-1)}2+r_j=2\sum_{i\leqslant j}s_i ,
\end{equation}
as follows from $\sum_{i\leqslant j}s_i=r_j(r_j+1)+(j-r_j)s_j$.
For $A\in\mathfrak m$, the function $\langle C_j,A\rangle$ vanishes
on the cross-section. Thus $\iota_{V_A}d\lambda=-d\langle C_j,A\rangle$
annihilates every tangent vector to the cross-section. By the dimension
count the fields $V_A$ span the symplectic orthogonal of the tangent space. If $V_A$ is also tangent, then $[A,C_j]=0$, so
$A=0$. Thus the restricted symplectic form is nondegenerate.
A rotation-invariant Hamiltonian conserves $C_j$, so its full vector
field is tangent to the cross-section. The flow of its restriction
solves the original equations there.

\paragraph{Choosing the axes upon adjoining a pair}

Embed the preceding $j-1$ pairs into $\mathbb R^{s_j}$ by appending
zeros and write their angular momentum as $C=\sum_a c_aB_a$. We
assign coefficient zero to any new plane and take the last coordinate
axis for any new line. Once the dimension is odd it has reached $D$
and no further directions are added. Thus $\ker C$ has dimension at
most two and lies in a single block. The map $A\mapsto[A,C]$ is still
invertible on $\mathfrak m$ under the gap condition for the nonzero
coefficients.

Write $I_o,\beta_o$ for the preceding physical actions and angles,
and $u_o=\mathsf L_o^{-1}I_o$. We use $\|\cdot\|_\infty$ for
suprema of coefficients in the scaled action and radial variables,
the angles and fixed local coordinates on the new frame space.
We write $x^{\mathsf T}y$ for the complex bilinear extension of the
Euclidean inner product. Suppose that each preceding coefficient
$c_a$ is a fixed integer linear combination of the actions in
groups $a+1$ and later, and that on a small complex box
\begin{equation}\label{cg:sep}
 c_* L_{a+1}\leqslant |c_a|\leqslant C_* L_{a+1}
,\quad 0\leqslant a<r_{j-1},
\end{equation}
where $c_*,C_*>0$ are independent of $\rho$. Write
$G=G_j=L_jg_j$, $\mathsf{M}=yx^{\mathsf T}-xy^{\mathsf T}$ for the new pair and
$\delta_j=L_j/L_{j-1}=\mathcal{O}(\rho^{b_\alpha})$. We take $g_j$ close to one.
The following estimates hold on fixed bounded complex neighborhoods
and, after a fixed shrinking, for any prescribed finite number of
scaled derivatives. Constants $\mathfrak c_i$ are independent of
$\rho$.

An equivariant rotation of order $\delta_j$ removes the off-diagonal
blocks of $C+G\mathsf M$. The corresponding estimate for the one-form
$\zeta$ in \eqref{cg:connection} will control the symplectic
correction.

\begin{lem}\label{cg:rotate}
Under \eqref{cg:sep}, for all sufficiently small $\rho>0$ there
is a rotation $U=\exp A$, $A\in\mathfrak m$, unique within the
weighted ball specified in the proof, such that
\[
 U(C+G\mathsf{M})U^{\mathsf T}\in\mathfrak t,\quad
 \|A\|_\infty\leqslant\mathfrak c_1\delta_j .
\]
When this rotation is applied to all $j$ pairs, the additional term in
the pullback of the canonical one-form is
\begin{equation}\label{cg:connection}
 \zeta=\langle C+G\mathsf{M},U^{\mathsf T}dU\rangle,\quad
 \|\zeta\|_\infty\leqslant\mathfrak c_2 L_j\delta_j .
\end{equation}
The rotation depends analytically on $u_o,g_j,\mathsf{M}$ and transforms by
conjugation under block rotations.
\end{lem}

\begin{proof}
Set $\lambda_a=L_{a+1}$ on each preceding nonzero block and
$\lambda_a=0$ on any zero block, including a line. On $\mathfrak m$
use the weighted norm
\[
 |A|_*=\max_{a\ne b}\max(\lambda_a,\lambda_b)\|A_{ab}\|,\quad
 |A|\leqslant\mathfrak c_3\frac{|A|_*}{L_{j-1}}.
\]
The norm $|\cdot|$ is the operator norm, and on each block we
take a unitarily invariant norm. For $\lambda_a>\lambda_b$, the scale
ratios and \eqref{cg:sep} imply, for sufficiently small $\rho$,
\[
 |c_a\pm c_b|\geqslant |c_a|-|c_b|
       \geqslant c_*\lambda_a-C_*\lambda_b\geqslant\frac12 c_*\lambda_a,
\]
where $c_b=0$ on the zero block. Every off-diagonal block couples
two distinct scales. Diagonalizing the rotation blocks in fixed
bases, we obtain the following bounds for $\mathcal L_C A=[A,C]$.
\[
 |\mathcal L_C A|\leqslant\mathfrak c_4 |A|_*,
 \quad |\mathcal L_C^{-1}F|_*\leqslant\mathfrak c_4 |F|
,\quad F\in\mathfrak m.
\]
In particular these bounds are independent of the ratio of the largest
to the smallest preceding scale. Writing $\operatorname{ad}_A B=[A,B]$,
the equation for $A$ becomes
\[
 \begin{aligned}
  0&=\mathcal L_C A+\Pi_{\mathfrak m}(G\mathsf{M})+\mathcal N(A),\\
  \mathcal N(A)&=\Pi_{\mathfrak m}\left(
   \sum_{k\geqslant2}\frac{\operatorname{ad}_A^{k-1}[A,C]}{k!}
   +\sum_{k\geqslant1}\frac{\operatorname{ad}_A^k(G\mathsf{M})}{k!}\right).
 \end{aligned}
\]
On $|A|_*\leqslant\mathfrak c_5L_j$ the innermost commutator in the
first sum is bounded by $\mathfrak c_4|A|_*$. Each further commutator
costs at most $2|A|\leqslant 2\mathfrak c_3|A|_*/L_{j-1}$ in the operator
norm. For a difference of two such series we replace one factor $A$
at a time by $A-A'$. Summation yields
\begin{align*}
 |\mathcal N(A)|&\leqslant
  \mathfrak c_6\frac{|A|_*^2+L_j|A|_*}{L_{j-1}},\\
 |\mathcal N(A)-\mathcal N(A')|
 &\leqslant \mathfrak c_7\delta_j|A-A'|_* .
\end{align*}
Choosing $\mathfrak c_5$ sufficiently large and then $\rho$ sufficiently
small makes the map
$A\mapsto-\mathcal L_C^{-1}(\Pi_{\mathfrak m}(G\mathsf{M})+\mathcal N(A))$
a contraction of the ball into itself. The fixed point depends
analytically on the parameters. On a smaller fixed domain, Cauchy's
estimates imply $|dA|_*=\mathcal{O}(L_j)$ coefficientwise in the
scaled variables. Block rotations preserve the equation and the ball,
so uniqueness implies equivariance.

For each pair the rotated one-form is
\[
 (U\mathfrak{p}_i)^{\mathsf T}d(UX_i)=\mathfrak{p}_i^{\mathsf T}dX_i+
      \mathfrak{p}_i^{\mathsf T}(U^{\mathsf T}dU)X_i .
\]
Summing the last term over $i$ yields the one-form in \eqref{cg:connection}.
To estimate this form, we use
\[
 U^{\mathsf T}dU=\int_0^1 e^{-tA}dA\,e^{tA}\,dt,\quad
 \langle C,dA\rangle=0,
\]
so that the contribution of $C$ equals
$\int_0^1\langle e^{tA}Ce^{-tA}-C,dA\rangle\,dt$. Since
\[
 e^{tA}Ce^{-tA}-C=\int_0^t e^{vA}[A,C]e^{-vA}\,dv=\mathcal{O}(L_j),
 \quad dA=\mathcal{O}(\delta_j),
\]
this contribution is $\mathcal{O}(L_j\delta_j)$. The term involving $G\mathsf{M}$
satisfies the same estimate.
This proves \eqref{cg:connection}.
\end{proof}

The simultaneous rotation of the columns defines an injective map
on the chosen region. Indeed, the image determines the angular
momentum $UCU^{\mathsf T}$ of the first $j-1$ pairs. The spectral
projections of its negative square are $U\Pi_aU^{\mathsf T}$,
including the projection onto the zero block if present. The
separated scales determine their labels. The derivative
of $A\mapsto(e^A\Pi_a e^{-A})_a$ at the origin,
$\dot A\mapsto([\dot A,\Pi_a])_a$, is injective on $\mathfrak m$.
By taking independent components and using the inverse function theorem
we recover $A$ uniquely in a fixed neighborhood of zero. Applying
$U^{\mathsf T}$ to every column recovers the input. The separated
spectral projections also depend analytically on the image near each
point of the complex chart. Only the forward map requires uniform
bounds in the scaled domains.

\paragraph{A symplectic correction preserving the preceding actions}

We use the equivariance of the Moser flow to compute the momentum
increment in \eqref{cg:moment}.

\begin{lem}\label{cg:moser}
Let $\lambda_0$ be the sum of the physical Liouville forms
pulled back to the product of the preceding cross-section with
the added Jacobi pair. Its differential is the product symplectic
form in the chosen coordinates. We can precompose the simultaneous
rotation with an analytic diffeomorphism $\Psi$ onto its image such that
$\Psi^*d(\lambda_0+\zeta)=d\lambda_0$. This correction preserves
$I_o$, all preceding canonical radial pairs, the new $G$ and the
new physical radial pair. Its scaled displacement is
$\mathcal{O}(\delta_j)$, and the angles of each preceding group
$i$ shift by $\mathcal{O}(L_j\delta_j/L_i)$. After the correction
and the simultaneous rotation, the coefficient of the total angular
momentum on block $a$ equals
\begin{equation}\label{cg:moment}
 c_a+G\ell_a,\quad \ell_a=\langle \mathsf{M},B_a\rangle ,
\end{equation}
evaluated at the input before correction, with $c_a=0$ for a new plane.
\end{lem}

\begin{proof}
Set $\lambda_t=\lambda_0+t\zeta$ and solve
$\iota_{Y_t}d\lambda_t=-\zeta$. The preceding canonical one-form
enters this equation only through its differential.
On the new angular space the map
$(G,x,y)\mapsto(x,Gy)$ is an analytic diffeomorphism onto
$T^*S^{s_j-1}$ with its zero section removed. Thus for $G=L_jg_j$
the angular symplectic form is $L_j$ times a uniformly invertible
bounded form in local coordinates. The preceding groups have symplectic
weights $L_i$ in the scaled coordinates. Since $\min_{i\leqslant j}L_i=L_j$
for small $\rho$, Cauchy's estimates applied to \eqref{cg:connection}
on a slightly smaller domain imply
\[
 \|(d\lambda_0)^{-1}(t\,d\zeta)\|_\infty\leqslant\mathfrak c_8\delta_j,
 \quad \|Y_t\|_\infty\leqslant\mathfrak c_9\delta_j,\quad 0\leqslant t\leqslant1.
\]
We regard two-forms as maps from vectors to covectors. The first
estimate ensures invertibility by a Neumann series. By the second,
the flow $\Psi_t$ exists on a smaller domain for $0\leqslant t\leqslant1$,
with inverse given by the backward flow. The coefficients depend
on the preceding actions only through the $c_a$ and their differentials
and are analytic on the fixed scaled boxes. Differentiation yields
\[
 \frac{d}{dt}\Psi_t^*d\lambda_t
   =\Psi_t^*d(\zeta+\iota_{Y_t}d\lambda_t)=0 .
\]
Thus $\Psi=\Psi_1$ has the required pullback property.

We check which variables this correction preserves. The form $\zeta$
depends only on $c_a,G,\mathsf{M}$ and their differentials. It is invariant
along the preceding angular directions, the radial coordinate
directions and the new circular direction, and vanishes on each of
them. For any such generator $V$, Cartan's identity implies
\[
 \iota_V d\zeta=0,\quad
 d\lambda_0(V,Y_t)=d\lambda_t(V,Y_t)=\zeta(V)=0 .
\]
For the generator $V_\circ$ with $(\dot x,\dot y)=(y,-x)$
we have $\iota_{V_\circ}d\lambda_0=-dG$. Likewise, for any
preceding angle $\beta_{i,k}$,
$\iota_{\partial_{\beta_{i,k}}}d\lambda_0=-d\mathcal I_{i,k}$,
where $\mathcal I_{i,k}$ is the conjugate component of $I_o$.
Consequently $\dot G=0$, $\dot I_o=0$, and nondegeneracy on each
radial pair forces all radial velocities to vanish. Finally, testing
against the scaled action $u_{i,k}=\mathcal I_{i,k}/L_i$ yields
\[
 L_i|\dot\beta_{i,k}|
   =|(\zeta+t\,\iota_{Y_t}d\zeta)(\partial_{u_{i,k}})|
   \leqslant \mathfrak c_{10}L_j\delta_j .
\]
The velocity vector of the preceding angles is a linear combination
of the $\partial_{I_o}c_a$, since $\zeta$ depends on $I_o$ only
through the $c_a$ and their differentials. Thus the correction acts
on the preceding subsystem by block rotations.

Let $V_a$ generate the simultaneous rotation in block $a$.
The pulled-back physical one-form $\lambda_0$ and $\zeta$ are
invariant, so $\Psi_t$ commutes with the rotation and
$d(\lambda_t(V_a))=-\iota_{V_a}d\lambda_t$. Hence
\[
 \frac{d}{dt}\big(\lambda_t(V_a)\circ\Psi_t\big)
 =\big(\zeta(V_a)+d\lambda_t(Y_t,V_a)\big)\circ\Psi_t=0 .
\]
By equivariance, the momentum coefficient after correction and
rotation is therefore $\lambda_1(V_a)\circ\Psi_1=\lambda_0(V_a)
=c_a+G\ell_a$.
\end{proof}

\paragraph{Composition with the preceding normal form}

Write $\mathcal I_i=(G_i,G_iJ_i)$ for the canonical angular actions,
$u_i=(g_i,a_i)=\mathcal I_i/L_i$ with $a_i=g_iJ_i$.
The first pair has no slow actions $J_1$. After normalization
$\mathcal I_i$ denotes the transformed actions. Its first component
may then differ slightly from the magnitude of the pair's physical
angular momentum.
Denote the fast and slow angles of group $j$ by $\theta_j,\varphi_j$,
corresponding to $\Theta,\psi$ in Lemma~\ref{pl:lift}.
Define the linear functions
\[
 m_{i0}=G_i-\sum_\lambda (G_iJ_i)_\lambda,\quad
 m_{ia}=(G_iJ_i)_{a,+}-(G_iJ_i)_{a,-}\quad(1\leqslant a<r_i),
\]
where $\lambda$ runs over all slow actions in group $i$.
Take $m_{10}=G_1$ and put $m_{ia}=0$ for $a\geqslant r_i$.

We compose the lift of Lemma~\ref{pl:lift}, the correction of
Lemma~\ref{cg:moser} and the rotation of Lemma~\ref{cg:rotate}.
The linearity in \eqref{cg:total} and the angle bounds allow us
to repeat this construction on shrinking complex domains.

\begin{prop}\label{cg:step}
Choose the scaled action boxes as in Lemma~\ref{pl:moment} and use
polar coordinates for the first orbit. Before adjoining the $j$th
pair, assume that the preceding normalization is an injective
real-analytic canonical change preserving the block momenta and
extending holomorphically to the indicated domain. Assume also that
the angle coordinates have the standard period lattice. The finite
compositions of flows generated by periodic Hamiltonians below
satisfy these hypotheses.
Then the enlarged chart is injective, analytic and symplectic, with
\begin{equation}\label{cg:total}
 \langle C_j,B_a\rangle=\sum_{i\leqslant j}m_{ia}(\mathcal I_i),
 \quad 0\leqslant a<r_j .
\end{equation}
The $r_j$ translation directions in the angles are independent and
generate the block rotations with standard periods. The input to the
preceding chart changes only by an angle shift of size $\mathcal{O}(L_j/L_i)$
in group $i<j$. The preceding actions and canonical radial pairs are
unchanged, as are the new physical radial pair and $G_j$ before the new
radial normalization. The added coordinate maps in scaled variables
admit uniform bounds on fixed complex neighborhoods independent of
$\rho$. For a preceding chart given on a shrinking domain we need
only an angular margin greater than $CL_j/L_{j-1}$ for the composition.
\end{prop}

\begin{proof}
For the positively oriented first circle, \eqref{cg:total} holds
directly. Assume the identity for the preceding subsystem. We recover
the product variables by Lemma~\ref{pl:lift}, apply $\Psi$ from
Lemma~\ref{cg:moser} and then rotate all pairs as in
Lemma~\ref{cg:rotate}. The only parameters in Lemma~\ref{pl:lift} are
the preceding scaled actions. The matrix $\mathcal{K}$ is the
averaged projection in Lemma~\ref{pl:moment}, analytic on a fixed box
and independent of $\rho$ and of all preceding angles. The lift
shifts the angles of
group $i<j$ by $\mathcal{O}(G_j/L_i)$ and the shift from $\Psi$ has the extra
factor $\delta_j$. By \eqref{cg:moment} and \eqref{pl:ell} the increment
of momentum is exactly $m_{ja}$. This proves \eqref{cg:total}.
For each plane the first contribution, from group $a+1$, is positive
on the real box and comparable to $L_{a+1}$. If $a+1<j$, the later contributions
sum to $\mathcal{O}(L_{a+2})$. Hence \eqref{cg:sep} persists on
sufficiently small fixed complex boxes throughout the induction,
without any smallness assumption on the given positive mass ratios.

The coefficients of $m_{ia}$ are integers. The first fast angle changes
by $\gamma_0$ alone, and for $a>0$ the slow angle $(a,+)$ of group
$a+1$ changes by $-\gamma_0+\gamma_a$. These components form a minor
of order $r_j$ with determinant one. Thus the action is faithful
and has the claimed periods. The three maps in the composition are
injective by Lemma~\ref{pl:lift}, uniqueness of the backward flow and
the reconstruction after Lemma~\ref{cg:rotate}, respectively. The
nondegeneracy of the pullback implies injectivity of the differential. By
\eqref{cg:dimension} the image is open in the cross-section.

On the preceding cross-section the block rotation has Hamiltonian
$\langle C_{j-1},B_a\rangle$. In the symplectic chart this is linear
in the actions, so the rotation acts by a constant angle shift.
A new plane rotation fixes the preceding columns. The invariant
generating Hamiltonians of the finite normalization Poisson commute
with the momenta in \eqref{cg:total}, and the radial chart changes
only the new circular phase among the angles. Thus both changes
preserve the momentum formula for the next stage. The uniform complex
bounds follow from the fixed gaps, \eqref{cg:connection} and
Lemma~\ref{pl:lift}. Only the preceding angles move, so no additional
margin is needed in the preceding actions or radial variables.
\end{proof}

\smallskip
\emph{The preceding energy.}
Suppose the Hamiltonian of the preceding subsystem in its canonical
coordinates is $\mathcal H_o(I_o,w_o)+\mathcal E_o$, with
$w_i=\xi_i\eta_i$. A common rotation preserves the preceding
distances and kinetic energy, so the preceding Hamiltonian upon
adjoining the new pair is exactly
\begin{equation}\label{cg:noLoss}
 \mathcal H_o(I_o,w_o)
 +\mathcal E_o(\beta_o+\Delta\beta_o,I_o,\xi_o,\eta_o),
 \quad |\Delta\beta_i|\leqslant C\frac{L_j}{L_i},\quad i<j.
\end{equation}
The shift may involve several angles, but $\mathcal H_o$ is unchanged
and the supremum norm of $\mathcal E_o$ cannot increase on the smaller domain.

\smallskip
\emph{The leading circular motion.}
Let $(x_i^0,y_i^0)$ be the frame from the plane chart at
$u_{\leqslant i}$, including the radial correction to the circular phase.
It depends only on the angles of group $i$ at fixed actions and radial
variables. With this frame and the radius and radial momentum of the
$i$th chart, the leading expressions for $X_i/R_i$ and
$R_i\mathfrak p_i/L_i$ have bounded derivatives on fixed inner domains.
Each subsequent rotation, symplectic correction and shift of the preceding
angles is $\mathcal O(\rho^{b_\alpha})$. If the intervening
normalizations have total scaled displacement $\sigma$, summing over
the finitely many stages bounds both errors by
$\mathcal O(\rho^{b_\alpha}+\sigma)$. We estimate each earlier error
by its supremum on the image, without differentiating the earlier Hamiltonian.

\subsubsection{The quadrupole average off the circular locus}\label{av:section}

The homological equation for the hyperbolic pairs requires control of
the average on a full radial polydisc. We therefore retain all powers
of the products $w_i=\xi_i\eta_i$ in the radial projection. The
preceding normalizations enter through their displacement bounds and
the conservation of axial momenta. For $j=2$ the inner system consists
of a single central pair.

\paragraph{The leading positions and the radial projection}

Write $\beta_i=(\theta_i,\varphi_i)$ with $s_i-2$ slow angles
$\varphi_i$. Denote by $P_i^0=P_i^0(\varphi_i,u_{\leqslant i})$ the
plane projection in Lemmas~\ref{pl:main} and~\ref{pl:lift},
where $J_i=a_i/g_i$. For $i=1$ this is the projection onto the
first coordinate two-plane. Extend matrices by zero on any new
coordinates. With normalized angular averages, put
\[
 \mathcal K_{j-1}=\langle P_{j-1}^0\rangle_{\varphi_{j-1}},\quad
 \widehat h_j(u_{\leqslant j})
   =\operatorname{tr}(\mathcal K_{j-1}P_j^0).
\]
We use $\mathcal K_{j-1}$ as the parameter matrix for the $j$th
plane chart. By Lemma~\ref{pl:main}, the trace defining
$\widehat h_j$ is independent of $\varphi_j$. These functions are
analytic on fixed complex neighborhoods chosen before the torus
frequency.

The frame of the $i$th pair incorporates the phase changes from
the radial chart in \eqref{hrad} and from Lemma~\ref{pl:lift}.
Write $x_i^0$ for its first unit vector and
$u'_i=u'_i(g_i,\xi_i,\eta_i)$ for the dimensionless radius, so
$u'_i(g_i,0,0)=g_i^{-1/b_\alpha}$. The leading normalized position is
\[
 Y_i^0(\beta_i,u_{\leqslant i},\xi_i,\eta_i)=u'_i x_i^0 .
\]
At fixed actions and radial coordinates it depends only on $\beta_i$.
Both phase changes are independent of $\theta_i$ and preserve the
plane. It follows that
\begin{equation}\label{av:circle}
 \left\langle x_i^0(x_i^0)^{\mathsf T}\right\rangle_{\theta_i}
      =\frac12P_i^0,\quad
 \left\langle ((x_{j-1}^0)^{\mathsf T}x_j^0)^2
   \right\rangle_{\theta_{j-1},\theta_j,\varphi_{j-1}}
      =\frac14 \widehat h_j .
\end{equation}
Indeed, the first average follows from the circular means of
$\cos^2\theta_i$, $\sin^2\theta_i$ and $\sin\theta_i\cos\theta_i$.
Averaging the squared inner product over the two fast angles thus
yields $\operatorname{tr}(P_{j-1}^0P_j^0)/4$. The remaining average
replaces $P_{j-1}^0$ by $\mathcal K_{j-1}$ and is trivial for $j=2$.
Both identities extend holomorphically.

Let $\Pi_i^{\rm r}$ retain the terms of equal degree in
$\xi_i$ and $\eta_i$. For $\sigma\in\{2,-\alpha-2\}$ put
\[
 B_i^{(\sigma)}(g_i,w_i)
   =\Pi_i^{\rm r}\big[(u'_i)^\sigma\big]
   =\frac1{2\pi}\int_0^{2\pi}
      u'_i(g_i,e^{\mathrm it}\xi_i,e^{-\mathrm it}\eta_i)^\sigma\,dt,
 \quad w_i=\xi_i\eta_i.
\]
On a fixed small polydisc the radial chart is bounded and $u'_i$
stays near the positive real axis. We use the logarithm of $(u'_i)^2$
in the right half-plane to define $(u'_i)^\sigma$. For each pair of
nonnegative integers $k,l$ the projection of $\xi_i^k\eta_i^l$ is
zero if $k\ne l$ and equals $w_i^k$ otherwise. Let $r_0$ be the common
radius in $\xi_i$ and $\eta_i$. Termwise integration therefore defines
a holomorphic function of $w_i$ for $|w_i|<r_0^2$. In particular,
$B_i^{(\sigma)}(g_i,0)=g_i^{-\sigma/b_\alpha}$.

\paragraph{The new interaction}

Let $\Pi_j^{\rm f}$ average over all fast angles through stage $j$
and all slow angles through stage $j-1$, and apply $\Pi_i^{\rm r}$
to every radial pair through stage $j$. Set
$\delta=\min(1,b_\alpha)$ and $K_\rho=\lceil|\log\rho|^2\rceil$.
We use supremum norms on complex domains with angular widths bounded
below independently of $\rho$. The radii in the scaled actions and
radial variables may be fixed multiples of $K_\rho^{-B}$ for fixed
$B>0$. When passing
to an inner domain we leave a fixed positive margin in the angle
strips and a fixed positive multiple of $K_\rho^{-B}$ in the other
coordinates. Write $\epsilon_\rho=CK_\rho^C\rho^\delta$, allowing
constants and exponents to increase a fixed finite number of times.

Although $\Pi_j^{\rm f}$ retains the new slow angles, the principal
term $V_j$ in \eqref{av:principal} is independent of them.

\begin{prop}\label{av:input}
Assume that the canonical normalizations at stages $2\leqslant i<j$
preserve the axial momenta in \eqref{cg:total} and that each has
scaled displacement at most $\epsilon_\rho$. After adjoining pair $j$
as in Proposition~\ref{cg:step} and applying the radial chart, write
the exact interaction as $U_j=T_j\mathcal P_j$. Then
\begin{equation}\label{av:estimate}
 \|\mathcal P_j\|\leqslant C,\quad
 \|\Pi_j^{\rm f}\mathcal P_j-V_j\|\leqslant C K_\rho^C\rho^\delta ,
\end{equation}
where
\begin{equation}\label{av:principal}
 V_j=\frac{\mu_{j-1}}{2M_{j-1}}\,
 B_{j-1}^{(2)}(g_{j-1},w_{j-1}) B_j^{(-\alpha-2)}(g_j,w_j)
 \left(1-\frac{\alpha+2}{4}\widehat h_j(u_{\leqslant j})\right).
\end{equation}
The function $V_j$ is analytic in a fixed complex neighborhood, and
$\partial^2_{a_j a_j}V_j(u_{\leqslant j},0)$ has a uniformly bounded inverse
on the chosen real action box. The new interaction is invariant
under all axial rotations at stage $j$.
\end{prop}

\begin{proof}
In this proof $e_{j-1}$ denotes the largest of the errors
$\|X_i/R_i-Y_i^0\|$ for $i<j$ just before pair $j$ is added.
For the first pair $X_1/R_1=Y_1^0$, so $e_1=0$.
By Proposition~\ref{cg:step} the actions and radial pairs of the first
$j-1$ pairs are unchanged. Their angles shift by $\mathcal O(\rho^{b_\alpha})$,
and the common rotation and symplectic correction differ from the
identity by the same order. Since the scaled columns are uniformly
bounded, the rotation $U$ changes each of them by at most
$C\|U-\mathrm{Id}\|\leqslant C\rho^{b_\alpha}$. Both new phase shifts
are included in $Y_j^0$. Using the bounded derivatives of $Y_i^0$ on a smaller fixed
domain and the supremum of each preceding error on the image, we obtain
\begin{equation}\label{av:pos}
 \max_{i\leqslant j}\left\|\frac{X_i}{R_i}-Y_i^0\right\|\leqslant e_{j-1}+C\rho^{b_\alpha} .
\end{equation}
If $\Psi_j$ is the normalization at stage $j$, the same comparison
in scaled variables yields
$e_j\leqslant e_{j-1}+C(\rho^{b_\alpha}+\|\Psi_j-\mathrm{id}\|)$.
To bound $e_{j-1}$ we iterate this inequality only over the completed
stages $i<j$. Since $n$ is fixed and $\epsilon_\rho=o(K_\rho^{-B})$,
the compositions are defined on successive inner domains. The
right-hand side of \eqref{av:pos} is therefore
$\mathcal{O}(K_\rho^C\rho^\delta)$.

On a fixed small complex domain the bilinear square
$(Y_i^0)^{\mathsf T}Y_i^0=(u'_i)^2$ is near the positive real axis
and bounded away from zero. By \eqref{av:pos}, on the current
inner domain the same holds for
$X_i^{\mathsf T}X_i/R_i^2$, whence
$\varrho_i/R_i=u'_i+\mathcal{O}(\epsilon_\rho)$ and
$X_i/\varrho_i=x_i^0+\mathcal{O}(\epsilon_\rho)$. For $a<j$ the barycentric
identities imply $|Y_a|\leqslant CR_{j-1}$. Since $R_{j-1}=\rho R_j$,
\[
 \frac{(X_j-tY_a)^{\mathsf T}(X_j-tY_a)}{R_j^2}
 = (u'_j)^2+\mathcal{O}(\epsilon_\rho+\rho),\quad 0\leqslant t\leqslant1.
\]
The entire segment lies in the chosen branch domain. Taylor's formula
\eqref{quadr} is thus uniform on the complex box, and after division
by $T_j=\alpha m_j M_{j-1}R_j^{-\alpha}\rho^2$ its error is bounded by
\[
 C\frac{R_j^{-\alpha-3}R_{j-1}^3}{R_j^{-\alpha}\rho^2}=C\rho.
\]
By the second moment identity \eqref{inertia} and $R_{j-1}=\rho R_j$,
\[
 \frac{Q_{j-1}}{R_{j-1}^2}
 =\mu_{j-1}Y_{j-1}^0(Y_{j-1}^0)^{\mathsf T}
       +\mathcal{O}(\rho^2+\epsilon_\rho).
\]
Indeed, for $\rho$ sufficiently small,
$\sum_{i=1}^{j-2}(R_i/R_{j-1})^2\leqslant \rho^2/(1-\rho^2)\leqslant 2\rho^2$.
Substitution in \eqref{quadr} yields
\begin{equation}\label{av:raw}
 \mathcal P_j=
 \frac{\mu_{j-1}(u'_{j-1})^2}{2M_{j-1}(u'_j)^{\alpha+2}}
 \left[1-(\alpha+2)\big((x_{j-1}^0)^{\mathsf T}x_j^0\big)^2\right]
 +\mathcal{O}(K_\rho^C\rho^\delta).
\end{equation}
This proves the uniform bound on $\mathcal P_j$. The exact
interaction depends on physical distances and is invariant under
the common block rotations generated by \eqref{cg:total}.

By \eqref{av:circle}, the angular average of the bracket in
\eqref{av:raw} is independent of the radial variables. The two radial factors
involve different pairs, so their joint diagonal projection is the
product of their projections. All these projections are compact
group averages preserving the current domain and are contractions
in the supremum norm. This proves \eqref{av:estimate} and
\eqref{av:principal} for the full range of $w$ in the domain.
At $w=0$, keeping $g_j$ and the preceding actions fixed, we obtain
\[
 \partial^2_{a_j a_j} V_j
 =-\frac{(\alpha+2)\mu_{j-1}}{8M_{j-1}}\,
   g_{j-1}^{-2/b_\alpha}g_j^{(\alpha+2)/b_\alpha-2}
            \partial_{J_j}^2 \widehat h_j.
\]
The last matrix has a uniformly bounded inverse by Lemma~\ref{pl:main},
and all scalar factors are bounded away from zero.
\end{proof}

\smallskip
\noindent\textit{Order of the construction.}
Formula \eqref{av:principal} fixes all $V_j$ before normalization,
so we can choose $u^0$ and the inner domains in advance. At $j=2$
Proposition~\ref{av:input} requires no preceding displacement bound.
At every stage \eqref{cg:noLoss} and \eqref{hrad} supply the terms from the preceding stage
and the central term of \eqref{nf:input}, and Proposition~\ref{av:input}
yields \eqref{nf:inputavg}. Proposition~\ref{nf:finite} below proves
the bound $\|\Psi_j-\mathrm{id}\|\leqslant CK_\rho^C\rho^\delta$
needed at stage $j+1$.

For later use, suppose that after the last normalization the scaled
actions tend to $u^0$, the radial variables to zero, and each group
of angles to the corresponding parameter $\vartheta_i$ as $\rho\to0^+$,
all uniformly on a common complex angle strip of positive width.
By \eqref{av:pos} and the derivative bounds for the leading positions,
we obtain, uniformly on any fixed inner strip,
\begin{equation}\label{av:columns}
 \frac{X_i(\vartheta)}{R_i}=f_i(\vartheta_i)+o(1),\quad
 f_i(\vartheta_i)=Y_i^0(\vartheta_i,u^0_{\leqslant i},0,0).
\end{equation}
Each $f_i$ depends only on the $i$th group of angles.
On the first $s_i$ coordinate directions
its second moment
\[
 \langle f_i f_i^{\mathsf T}\rangle=
 \frac12(g_i^0)^{-2/b_\alpha}\langle P_i^0\rangle_{\varphi_i}
\]
is positive definite by Lemma~\ref{pl:moment}. Here $g_i^0$ denotes
the corresponding component of $u^0$.

\subsubsection{Two successive averages and the slow frequencies}\label{nf:section}

The central Hamiltonian has zero frequency in every new plane angle. We
first average at the energy scale $E_j$ over the fast angles and the
preceding slow angles, taking the diagonal part in each radial pair.
The term $T_jV_j$ can then be included in the integrable Hamiltonian.
By \eqref{nf:gain} the remaining error is small compared with $T_j$, so
we can divide by the slow frequencies in the subsequent homological
equations.

\paragraph{The normal form and its domain}

Let $d_i=s_i-2$, so $d_1=0$. Write $\beta$ for the collection of
fast angles $\theta_i$ and slow vectors $\varphi_i\in\mathbb T^{d_i}$.
Their physical actions are $L_i g_i$ and $L_i a_i$, with $a_i=g_i J_i$.
We set $u=(g,a)$, $w_i=\xi_i\eta_i$ and use the convention
$\{\xi_i,\eta_i\}=L_i^{-1}$. Subscripts $\leqslant j$ and $<j$ on $u,w$
indicate the variables through stages $j$ and $j-1$, respectively.

Suppose that the first $j-1$ pairs have been normalized. The
change of variables adjoining pair $j$ preserves the preceding
actions and radial products. By \eqref{cg:noLoss}, the restricted
Hamiltonian in the enlarged chart is
\begin{equation}\label{nf:input}
 H_j^{(0)}=\sum_{i=1}^j E_i h_i(g_i,w_i)
       +\sum_{2\leqslant i<j} Z_i(u_{\leqslant i},w_{\leqslant i})
       +T_j\mathcal P_j+\mathcal E_{<j}.
\end{equation}
Here $E_i=L_i\Lambda_i$, $T_i=\rho^2 E_i$, and
$\mathcal E_{<j}$ is the composition of the preceding
absolute remainder with the map adjoining pair $j$. All preceding
coordinate changes are included in $\mathcal P_j$. The central
functions $h_i$ are analytic on a fixed complex neighborhood of
the real action box at $w=0$, with
\[
 (h_{i,g},h_{i,w})(g_i,0)=g_i^{1+2/b_\alpha}(1,\sqrt{\alpha-2}).
\]
The projection $\Pi^{\rm f}_j$ integrates out every angle except
$\varphi_j$ and retains only equal powers of $\xi_i$ and $\eta_i$
for each $1\leqslant i\leqslant j$. With $\delta=\min\{1,b_\alpha\}$ as above,
Proposition~\ref{av:input} implies
\begin{equation}\label{nf:inputavg}
 \big\|\Pi^{\rm f}_j\mathcal P_j-V_j(u_{\leqslant j},w_{\leqslant j})\big\|
      \leqslant C\rho^\delta K_\rho^C,\quad
 \det \partial^2_{a_ja_j}V_j(u_{\leqslant j},0)\ne0 .
\end{equation}
The $V_j$ are independent of $\rho$ and analytic on a fixed complex
neighborhood of the real box at $w=0$. Both the norm estimate and
$\|\mathcal P_j\|\leqslant C$ hold on the full current domain, including
nonzero $w$. The determinant is nonzero on the real box. We
differentiate with respect to the $w_i$ as independent variables.

Let $I=\mathsf L u$ be the physical action vector and $\mathsf F$
the diagonal matrix of frequency scales. On $(g_i,a_i)$ the entries
of $\mathsf L$ are $(L_i,L_i)$ and those of $\mathsf F$ are
$(\Lambda_i,\rho^2\Lambda_i)$, with the second entry repeated $d_i$
times in each case. Define
\begin{equation}\label{nf:map}
 \Omega_i(u)=\partial_{a_i}V_i(u_{\leqslant i},0)\quad(i\geqslant 2),
 \quad
 \mathcal F_0(u)=\big((g_i^{1+2/b_\alpha})_{i=1}^n,(\Omega_i(u))_{i=2}^n\big).
\end{equation}
For $\tau_0>\max_{i\geqslant 2}(d_i-1)$ and $B>\tau_0+2$ take
\[
 K_\rho=\left\lceil|\log\rho|^2\right\rceil,\quad
 \mathcal D_r=\left\{(\beta,u,\xi,\eta)\,\middle|\,
 \begin{array}{l}
 |\operatorname{Im}\beta|_\infty<r,\quad |u-u^0|_\infty<rK_\rho^{-B},\\
 |\xi|_\infty,\ |\eta|_\infty<rK_\rho^{-B}
 \end{array}\right\}.
\]
We shall choose $u^0$ in the proof. For a subsystem we use the
projection of $\mathcal D_r$ to the corresponding variables.

Besides the finite normal form we need the size of its frequency
image and the inverse twist estimate \eqref{nf:inverse} in physical actions.

\begin{prop}\label{nf:finite}
There exist a point $u^0$ in the interior of the real action box
and a number $r_*>0$ such that for each $A>0$ and all sufficiently
small $\rho$, the successive charts adjoining the pairs and the canonical
normalizations $\Psi_j$ define a real-analytic symplectic chart
$\Phi$ on $\mathcal D_{r_*}$ satisfying
\begin{equation}\label{nf:result}
 \begin{aligned}
 H\circ\Phi&=\mathcal H(I,w)+\mathcal E,\quad
 \|\mathcal E\|\leqslant C_A\rho^A,\\
 \mathcal H(\mathsf L u,w)
   &=\sum_{i=1}^n E_i h_i(g_i,w_i)
      +\sum_{j=2}^n Z_j(u_{\leqslant j},w_{\leqslant j}),\\
 \max_{2\leqslant j\leqslant n}\|\Psi_j-\mathrm{id}\|_{C^2}
   +\sum_{j=2}^n\|Z_j/T_j-V_j\|_{C^2}
   &\leqslant C_A \rho^\delta K_\rho^{C_A}.
 \end{aligned}
\end{equation}
We measure displacements in scaled variables, using the periodic
parts of the angular lifts. We estimate each $\Psi_j$ on the
corresponding projection of $\mathcal D_{r_*}$. For functions of
$w$ the radial domain is $|w|_\infty<r_*^2K_\rho^{-2B}$. Estimates
of the same form hold for any fixed number of derivatives, with
adjusted constants. Each $\Psi_j$ commutes with the constant angle translations
preserving $\mathcal P_j$, in particular with those generated by
the axial momenta. The scaled frequency map
\[
 \mathcal F_\rho(u)=\mathsf F^{-1}
       \partial_I\mathcal H(\mathsf L u,0)
\]
satisfies $\|\mathcal F_\rho-\mathcal F_0\|_{C^1}
\leqslant C_A\rho^\delta K_\rho^{C_A}$. Its real image contains the open box
centered at $\mathcal F_\rho(u^0)$ with half-width $cK_\rho^{-B}$ in
every direction.
\end{prop}

\begin{proof}
\step{1}{Choice of the center and the complex domains}
Since $\Omega_i$ depends only on $u_{\leqslant i}$, the matrix
$D\mathcal F_0$ in the order $g,a_2,\ldots,a_n$ is block lower
triangular. By \eqref{nf:map} and \eqref{nf:inputavg},
\[
 \det D\mathcal F_0(u)
 =\left(1+\frac{2}{b_\alpha}\right)^n\prod_{i=1}^n g_i^{2/b_\alpha}
   \prod_{j=2}^n\det \partial^2_{a_j a_j}V_j(u_{\leqslant j},0)
 \ne 0 .
\]
The inverse function theorem yields an interior neighborhood $U$
on which $\mathcal F_0$ is one-to-one. Fix an open box compactly
contained in $\mathcal F_0(U)$.
For $0\ne k\in\mathbb Z^{d_i}$ the subset of this box where
$|k\cdot\Omega_i|<\gamma_0|k|_1^{-\tau_0}$ has volume at most
$C\gamma_0 |k|_1^{-\tau_0-1}$, by integration in a direction
$\ell$ maximizing $|k_\ell|$. There are at most $C m^{d_i-1}$
integer vectors of length $|k|_1=m$. Thus the total excluded volume
does not exceed
\[
 C\gamma_0\sum_{i=2}^n\sum_{m=1}^{\infty}m^{d_i-2-\tau_0}.
\]
Since $\tau_0>d_i-1$ for every $i\geqslant 2$, this is smaller than the
volume of the box for sufficiently small $\gamma_0>0$. Taking the
inverse image of a remaining point, we find $u^0$ such that
\begin{equation}\label{nf:slowdc}
 |k\cdot\Omega_i(u^0)|\geqslant \gamma_0 |k|_1^{-\tau_0}
 ,\quad 2\leqslant i\leqslant n,\quad 0\ne k\in\mathbb Z^{d_i}.
\end{equation}
The point $u^0$ fixes the center of the normal form. We shall
choose the physical frequency in a neighborhood of its image.

We choose $r_*>0$ so that all fixed charts and central functions
are analytic on $\mathcal D_{2r_*}$. For a prescribed $A$ choose an
integer $h_*$ such that $\delta 2^{h_*}>A+\alpha(n-1)$. For each new
pair we perform one initial average and $h_*$ further steps. We
subdivide $[r_*,2r_*]$ so that $r$ decreases strictly at each Cauchy
estimate, composition, flow and final differentiation. These gaps
are independent of $\rho$.
The bound $CK_\rho^C$ below allows both constants to depend on $A$,
the gaps and the fixed system. A derivative in a scaled action
or a radial variable costs at most $CK_\rho^B$ and an angle derivative
costs at most $C$. A function whose radial dependence is through
$w$ inherits the same supremum bound for $|w_i|<r^2K_\rho^{-2B}$,
since we can choose $|\xi_i|=|\eta_i|=|w_i|^{1/2}$ with
$\xi_i\eta_i=w_i$. A $w$ derivative thus costs at most $CK_\rho^{2B}$.

\step{2}{The divisors at stage $j$}
We proceed by induction on $j=2,\ldots,n$. Assume the bounds
in \eqref{nf:result} for the terms $Z_i$, $2\leqslant i<j$, on
the current domain. This assumption is vacuous for $j=2$. For the
first average put
\[
 \mathcal B=\sum_{i=1}^j E_i h_i+\sum_{2\leqslant i<j}Z_i .
\]
At iteration $h\geqslant0$ after the first average, $\mathcal B$
also includes the current term $Z_j^{(h)}$, with
\begin{equation}\label{nf:cur}
 \|Z_j^{(h)}/T_j-V_j\|\leqslant CK_\rho^C\rho^\delta .
\end{equation}
We verify \eqref{nf:cur} inductively in Step 4. Since
$\mathcal B$ depends only on $u,w$, its derivatives
\[
 \begin{aligned}
 (\nu_i,\lambda_i)&=L_i^{-1}(\partial_{g_i},\partial_{w_i})\mathcal B,
   &1\leqslant i\leqslant j,\\
 \sigma_i&=L_i^{-1}\partial_{a_i}\mathcal B,&2\leqslant i\leqslant j,
 \end{aligned}
\]
are constant along its flow. In the first average $\sigma_j=0$,
so the slow frequency estimates below apply only to the preceding
blocks in $\mathcal B$. Thereafter they include the new block. We have
\begin{align}
 \frac{(\nu_i,\lambda_i)}{\Lambda_i}
 &= (h_{i,g},h_{i,w})(g_i,w_i)+\mathcal{O}(\rho^2 K_\rho^C),\notag\\
 \frac{\sigma_i}{\rho^2\Lambda_i}
 &=\partial_{a_i}V_i(u_{\leqslant i},w_{\leqslant i})+\mathcal{O}(\rho^\delta K_\rho^C)\notag\\
 &=\Omega_i(u^0)+\mathcal{O}(K_\rho^{-B}+\rho^\delta K_\rho^C).
 \label{nf:freq}
\end{align}
Indeed $Z_h$ is independent of $(g_i,a_i,w_i)$ if $h<i$. For $h\geqslant i$
the two ratios controlling its derivatives on an inner domain are
\[
  \frac{T_h}{E_i}\leqslant C\rho^{2+\alpha(h-i)},\quad
  \frac{T_h}{T_i}\leqslant C\rho^{\alpha(h-i)}.
\]
By Cauchy's inequalities the errors in the first two lines of
\eqref{nf:freq} are bounded, respectively, by
\[
 CK_\rho^C\sum_{h=i}^j\frac{T_h}{E_i},\quad
 CK_\rho^C\left(\rho^\delta+\sum_{h=i+1}^j\frac{T_h}{T_i}\right).
\]
For $h=i$ in the second estimate we used \eqref{nf:cur} or the
induction hypothesis. The last line of \eqref{nf:freq} follows by
analyticity of $V_i$ on a fixed domain.

Let $W$ be holomorphic in the variables of the first $j$ pairs
and real on the real domain. Write $W_{k,\ell}$ for its component of angular index $k=(k^\theta,k^\varphi)$
and radial exponent difference $\ell$. This is the Fourier
coefficient of index $(k,\ell)$ in $(s,t)$ of
\[
 W\big(\beta+s,u,(e^{\mathrm i t_i}\xi_i)_i,
                       (e^{-\mathrm i t_i}\eta_i)_i\big).
\]
On passing from $\mathcal D_r$ to $\mathcal D_{r'}$ with $0<r'<r$,
we may take $|\operatorname{Im}s|_\infty<r-r'$ and
$|\operatorname{Im}t|_\infty<\log(r/r')$. Both widths are
independent of $\rho$. Write $|k,\ell|=|k|_1+|\ell|_1$ and denote the
supremum norm on a smaller domain $\mathcal D_{r'}$ by $\|\cdot\|_{r'}$. Shifting the
contours in each variable and summing the resulting bounds, we obtain
\[
 \|W_{k,\ell}\|_{r'}\leqslant C e^{-c|k,\ell|}\|W\|,
 \quad
 \sum_{|k,\ell|>K_\rho}\|W_{k,\ell}\|_{r'}\leqslant C e^{-c'K_\rho}\|W\|.
\]
In the first average the projection $\Pi=\Pi_j^{\rm f}$ retains
precisely the modes with $k^\theta=\ell=0$ and $k^\varphi_{<j}=0$.
In subsequent steps $\Pi W=W_{0,0}$. Both projections are contractions
on the same domain. Write $W_<$ for the sum of the modes omitted by
$\Pi$ with $|k,\ell|\leqslant K_\rho$, and $W_>=W-\Pi W-W_<$.

A monomial $e^{\mathrm i k\cdot\beta}\xi^{a'}\eta^{b'}$ in
$W_{k,\ell}$ has $a'-b'=\ell$. Since
$\{\xi_i,\eta_i\}=L_i^{-1}$, its radial contribution to the
bracket with $\mathcal B$ is multiplication by
$\sum_{i=1}^j(a'_i-b'_i)\lambda_i$. Thus
$\{W_{k,\ell},\mathcal B\}=\Delta_{k,\ell}W_{k,\ell}$, where
\begin{equation}\label{nf:mult}
 \Delta_{k,\ell}=\sum_{i=1}^j(\mathrm i k_i^\theta\nu_i+\ell_i\lambda_i)
       +\mathrm i\sum_{2\leqslant i\leqslant j} k_i^\varphi\cdot\sigma_i .
\end{equation}
To estimate this multiplier on the complex domain, put
$c_i^{\rm f}=(g_i^0)^{1+2/b_\alpha}>0$. By \eqref{nf:freq}, uniformly there as
$\rho\to0^+$,
\[
 \begin{aligned}
 \frac{|\mathrm i k_i^\theta\nu_i+\ell_i\lambda_i|}{\Lambda_i}
 &\geqslant c_i^{\rm f}\sqrt{(k_i^\theta)^2+(\alpha-2)\ell_i^2}
       -o(1)(|k_i^\theta|+|\ell_i|)\\
 &\geqslant c(|k_i^\theta|+|\ell_i|).
 \end{aligned}
\]
For each slow block present in $\mathcal B$ with
$0<|k_i^\varphi|_1\leqslant K_\rho$, \eqref{nf:slowdc} implies
\[
 \frac{|k_i^\varphi\cdot\sigma_i|}{\rho^2\Lambda_i}
 \geqslant\gamma_0K_\rho^{-\tau_0}-CK_\rho(K_\rho^{-B}+\rho^\delta K_\rho^C)
 \geqslant\frac{\gamma_0}{2}K_\rho^{-\tau_0}.
\]
Here $B>\tau_0+2$ and every fixed power of $K_\rho$ grows more slowly
than $\rho^{-\delta}$.
We order the groups by decreasing scale, starting with $\Lambda_1$
and taking, for each $2\leqslant i\leqslant j$, first $\Lambda_i$ and
then $\rho^2\Lambda_i$. We omit $\rho^2\Lambda_j$ in the first
average. The ratio of each scale to its predecessor is at most
$C\rho^{\min\{b_\alpha,2\}}$, since
$\Lambda_{i+1}/(\rho^2\Lambda_i)=\mathcal{O}(\rho^{b_\alpha})$.
Every mode in $W_<$ has a first nonzero block in this order,
since the modes with no such block belong to $\Pi W$. Denote its
scale by $S$. All later terms together have modulus at most
$CK_\rho\rho^{\min\{b_\alpha,2\}}S=o(SK_\rho^{-\tau_0})$. The first
nonzero block therefore dominates, and using the smallest scale yields
\begin{equation}\label{nf:denom}
 |\Delta_{k,\ell}|\geqslant c K_\rho^{-\tau_0}\Gamma,\quad
 \Gamma=
 \begin{cases}
 \Lambda_j & \text{first average},\\
 \rho^2\Lambda_j & \text{all subsequent averages}.
 \end{cases}
\end{equation}

\step{3}{A bound independent of the preceding energies}
Let $\mathcal S_<$ be the index set of $W_<$ and put
\[
 F=\sum_{(k,\ell)\in\mathcal S_<}
        \frac{W_{k,\ell}}{\Delta_{k,\ell}}.
\]
Each divisor depends only on $u,w$, so division preserves the
component and $\{F,\mathcal B\}=W_<$. The function $F$ is real
analytic. Indeed, on real variables conjugation acts on both
the divisors and the Fourier components by $(k,\ell)\mapsto(-k,\ell)$,
since the radial coordinates are independent and real.
By \eqref{nf:denom} and the exponential decay of the components,
\[
 \|F\|_{r'}
 \leqslant\frac{CK_\rho^{\tau_0}}{\Gamma}
       \sum_{(k,\ell)\in\mathcal S_<}\|W_{k,\ell}\|_{r'}
 \leqslant\frac{CK_\rho^{\tau_0}}{\Gamma}\|W\|.
\]
For $1\leqslant i\leqslant j$ the Poisson bracket in the scaled variables
carries the factor $L_i^{-1}\leqslant C/L_j$. Hence on smaller domains
Cauchy's inequalities imply, for every analytic $Q$,
\begin{equation}\label{nf:field}
 \|X_F\|_{r'}\leqslant CK_\rho^C\frac{\|W\|}{L_j\Gamma},\quad
 \|\{Q,F\}\|_{r'}\leqslant CK_\rho^C\|Q\|\frac{\|W\|}{L_j\Gamma}.
\end{equation}
When the first bound is less than half the available margin, the
flow $\Phi_F^t$ exists up to $t=1$ on a further inner domain with
the same bound on its displacement. In every application below
this bound is a positive power of $\rho$ times at most $CK_\rho^C$,
hence is $o(K_\rho^{-B})$.

Since $\{\mathcal B,F\}=-W_<$, we have along the flow
\[
 \frac{d}{dt}\mathcal B\circ\Phi_F^t=-W_<\circ\Phi_F^t,\quad
 \frac{d}{dt}W\circ\Phi_F^t=\{W,F\}\circ\Phi_F^t.
\]
Taylor's formula with integral remainder for the first composition
and integration of the second identity yield
\begin{align}
 (\mathcal B+W)\circ\Phi_F^1&=\mathcal B+\Pi W+\mathcal U,\notag\\
 \mathcal U&=W_>+\int_0^1
     \big(\{W,F\}-(1-t)\{W_<,F\}\big)\circ\Phi_F^t\,dt.
 \label{nf:integral}
\end{align}
The integral thus involves no derivatives of the full sum of the
preceding energies. Using \eqref{nf:field} with $Q=W,W_<$ and
$\|W_<\|_{r'}\leqslant C\|W\|$, we obtain
\begin{equation}\label{nf:step}
 \|\mathcal U\|_{r'}\leqslant CK_\rho^C
       \left(e^{-cK_\rho}+\frac{\|W\|}{L_j\Gamma}\right)\|W\|.
\end{equation}

\step{4}{The gain before division by the slow frequencies}
We first apply \eqref{nf:integral} with $W=T_j\mathcal P_j$.
Here $L_j\Gamma=E_j$, so the displacement is $\mathcal{O}(K_\rho^C\rho^2)$.
We add only $T_jV_j$ to the integrable part and set
\[
 W_0=T_j(\Pi_j^{\rm f}\mathcal P_j-V_j)+\mathcal U .
\]
By \eqref{nf:inputavg} and \eqref{nf:step},
\begin{equation}\label{nf:gain}
 \|W_0\|_{r'}/T_j
       \leqslant CK_\rho^C(\rho^\delta+\rho^2+e^{-cK_\rho})
       \leqslant CK_\rho^C\rho^\delta.
\end{equation}
In the second homological equation $L_j\Gamma=T_j$. Thus
\eqref{nf:gain} makes the displacement small also at this scale.
It is essential here that \eqref{nf:inputavg} controls the average
on the whole radial polydisc, including the terms of positive degree
in $w$.

For the remaining steps put $\Pi W=W_{0,0}$ and $Z_j^{(0)}=T_jV_j$.
In $\Pi W$ the two radial exponents coincide in each pair, so its
convergent series depends only on $u$ and $w_i=\xi_i\eta_i$.
At step $h$ we include $Z_j^{(h)}$ in $\mathcal B$ and compare
the divisors in \eqref{nf:mult} with those at $h=0$.
By \eqref{nf:cur}, Cauchy's estimates and $L_i^{-1}\leqslant C/L_j$
for $i\leqslant j$, on the next smaller domain and for $|k,\ell|\leqslant K_\rho$,
\[
 |\Delta_{k,\ell}^{(h)}-\Delta_{k,\ell}^{(0)}|
 \leqslant CK_\rho^C\rho^\delta T_j/L_j
 =o(K_\rho^{-\tau_0}\rho^2\Lambda_j).
\]
Thus half the lower bound in \eqref{nf:denom} at $h=0$ suffices
throughout. Applying \eqref{nf:integral} with this updated
$\mathcal B$ and $W=W_h$, we set
\[
 Z_j^{(h+1)}=Z_j^{(h)}+\Pi W_h,\quad
 W_{h+1}=\mathcal U,\quad e_h=\|W_h\|/T_j .
\]
Each norm is on the domain of the corresponding step. Since
$L_j\Gamma=T_j$,
\[
 e_{h+1}\leqslant CK_\rho^C\big(e^{-cK_\rho}+e_h\big)e_h,\quad
 \|Z_j^{(h+1)}-Z_j^{(h)}\|/T_j\leqslant e_h.
\]
Since $h_*$ is fixed, $e^{-cK_\rho}\leqslant\rho^{\delta 2^{h_*}}$
for small $\rho$. Starting from \eqref{nf:gain}, the first inequality
doubles the exponent of $\rho$ at each step. Summing the second
verifies \eqref{nf:cur} for the next step. Thus for $0\leqslant h\leqslant h_*$,
\begin{equation}\label{nf:induction}
 e_h\leqslant C_{h_*} K_\rho^{C_{h_*}}\rho^{\delta 2^h},\quad
 \|Z_j^{(h)}/T_j-V_j\|\leqslant C_{h_*} K_\rho^{C_{h_*}}\rho^\delta .
\end{equation}
By \eqref{nf:field} each of these flows moves the scaled coordinates
by at most $CK_\rho^C e_h$.
The displacement of the full composition consequently satisfies
\[
 \|\Psi_j-\mathrm{id}\|\leqslant CK_\rho^C
       \left(\rho^2+\sum_{h=0}^{h_*-1}e_h\right)
 \leqslant C_{h_*}K_\rho^{C_{h_*}}\rho^\delta=o(K_\rho^{-B}).
\]
These bounds use only the margins fixed in Step 1.

\step{5}{Passage to the next pair}
With $Z_j=Z_j^{(h_*)}$, \eqref{nf:induction} implies
\[
  \|W_{h_*}\|=T_j e_{h_*}
  \leqslant C_{h_*} K_\rho^{C_{h_*}}\rho^{\delta 2^{h_*}-\alpha(n-1)}
  \leqslant C_A\rho^A
\]
by the strict inequality in the choice of $h_*$.
Let $\mathcal E_{j-1}$ denote the absolute
remainder at the preceding stage and let $\mathcal C_j$ be the
component of the adjoining chart in the coordinates of the preceding stage. Then
\[
 \mathcal E_j=W_{h_*}+
          \mathcal E_{j-1}\circ\mathcal C_j\circ\Psi_j,\quad
 \|\mathcal E_j\|\leqslant C_A\rho^A+\|\mathcal E_{j-1}\|.
\]
Since $\mathcal E_1=0$, iteration bounds $\|\mathcal E_n\|$
by $(n-1)C_A\rho^A$. In particular the preceding remainder enters
only by composition, without division by the new frequency scale.

If translation by $h$ preserves $\mathcal P_j$, its angular Fourier
indices satisfy $e^{\mathrm i k\cdot h}=1$. Projection, truncation and
division in \eqref{nf:mult} preserve this condition, so each $F$ is
invariant. Its flow commutes with the translation and the remainder
in \eqref{nf:integral} stays invariant. Differentiating along the
groups in \eqref{cg:total} shows that $F$ Poisson commutes with the
axial momenta, preserving their linear expressions.

At the next stage the chart in Proposition~\ref{cg:step} takes
the normalized system for the first $j$ pairs as its input.
It preserves all their actions and radial products, and with
them the entire integrable part pointwise. The angles of these pairs and
the spectral frame change by $\mathcal{O}(\rho^{b_\alpha})$, while $\Psi_j$ has
displacement $\mathcal{O}(\rho^\delta K_\rho^C)$. The bounded phase shift of
the new circle is already included in \eqref{av:circle}. The
fixed charts for the new variables need only a common sufficiently
small angle width, which exists since there are finitely many of
them. In the preceding variables the displacements are $o(K_\rho^{-B})$,
so the allotted margins suffice. Thus \eqref{av:pos} and
Proposition~\ref{av:input} apply at stage $j+1$ with the same
power of $\rho$. The induction starts at $j=2$. For the derivative
bounds in \eqref{nf:result}, we retain the exponent
$\delta 2^{h_*}-\alpha(n-1)>A$ in each absolute remainder until
the final application of Cauchy's estimates. The strict inequality
absorbs any fixed power of $K_\rho$ lost in differentiation.

\step{6}{The frequency image}
For the completed system we use \eqref{nf:freq} at $w=0$, keeping
the term $\partial_{a_i}V_i(u_{\leqslant i},0)$ as a function of $u$.
Differentiating once more in $u$ on an inner domain, we obtain
$\|\mathcal F_\rho-\mathcal F_0\|_{C^1}\leqslant C_A\rho^\delta K_\rho^{C_A}$.
Let $Q=D\mathcal F_0(u^0)$. On the closed real box centered at
$u^0$ with half-width $r_*K_\rho^{-B}/2$ we have
$\|\mathrm{Id}-Q^{-1}D\mathcal F_\rho\|_\infty<1/2$ for small
$\rho$. Fix $c>0$ with $c\|Q^{-1}\|_\infty<r_*/4$. For each
$|v-\mathcal F_\rho(u^0)|_\infty<cK_\rho^{-B}$ the mapping
$T_v(u)=u-Q^{-1}(\mathcal F_\rho(u)-v)$ satisfies
\[
 |T_v(u)-u^0|_\infty\leqslant \frac{1}{2} |u-u^0|_\infty
                         +cK_\rho^{-B}\|Q^{-1}\|_\infty
 < \frac{r_*}{2} K_\rho^{-B}.
\]
This contraction of the box into itself has a fixed point mapping
to $v$. The derivative bound implies
$\|(D\mathcal F_\rho)^{-1}\|_\infty\leqslant 2\|Q^{-1}\|_\infty$
throughout the box. Since
\[
 D\mathcal F_\rho=\mathsf F^{-1}\mathcal H_{II}\mathsf L,\quad
 (\mathcal H_{II})^{-1}
 =\mathsf L(D\mathcal F_\rho)^{-1}\mathsf F^{-1},
\]
we conclude that
\begin{equation}\label{nf:inverse}
 \|(\mathcal H_{II})^{-1}\|
 \leqslant C\|\mathsf L\|\,\|\mathsf F^{-1}\|
 \leqslant C\max_i L_i\,\rho^{-2},\quad
 L_i^{-1}\partial_{w_i}\mathcal H\geqslant c\Lambda_i\quad(w=0).
\end{equation}
The last inequality follows from the estimate for the radial
frequencies in \eqref{nf:freq}.
\end{proof}

\subsection{Selection and recovery of the invariant tori}\label{nb:sec}
To prove Theorem~\ref{thm:strong-properties}, we
first place the prescribed frequency in the image of the map in
Proposition~\ref{nf:finite} by an integral change of angles. We then
apply Theorem~\ref{thm:local} and return to physical coordinates to
separate the tori, compute their frequency modules and determine
the affine span of each trajectory.

\subsubsection{Prescribing the frequency vector}
\label{app:section}

Fix a Diophantine frequency vector $\omega\in\R^d$ and constants
$\gamma>0$, $\tau\geqslant1$ such that $|k\cdot\omega|\geqslant
\gamma |k|_1^{-\tau}$ for all $0\ne k\in\Z^d$. With the action boxes,
the $\varepsilon_j$ and the center $u^0$ of \eqref{nf:slowdc} fixed,
we choose $P_0,q,a,p_*$ independently of the order $A$. We then
choose $A>100ap_*+3$ and $h_*$ with $\delta 2^{h_*}>A+\alpha(n-1)$.
Finally we take $\rho$ small and set $M=\rho^{-p_*}$.

As $\rho\to0$ the norm of the center of the frequency box tends to infinity
and the smallest half-width tends to zero. We must place $\mathsf
U_\rho\omega$ in this box with a unimodular matrix $\mathsf U_\rho$
whose norm grows at most polynomially in $\rho^{-1}$.

\paragraph{A change of integral basis}
We retain $b_\alpha$ from \eqref{scales} and the cutoff
$K_\rho=\lceil|\log\rho|^2\rceil$ from Proposition~\ref{nf:finite}.
As in \eqref{scales}, $L_i,\Lambda_i$ are the mechanical scales.
The Fourier level $m$ in Section~\ref{sec:local} is independent of $K_\rho$.
Let $a_0=(n-1)(b_\alpha+2)$ and
$\nu^0=\mathsf F\mathcal F_\rho(u^0)$. In physical units the frequency
image contains the open box
\[
 \mathcal B_\rho=\{\nu\in\R^d:
       |\nu_\ell-\nu_\ell^0|<cK_\rho^{-B}\mathsf F_{\ell\ell}
       \text{ for }1\leqslant\ell\leqslant d\}.
\]
We decrease $c$ so that the preimages in the local inverse chart lie
in the concentric action box of half the original radius.
By \eqref{nf:map}, \eqref{nf:slowdc} and Proposition~\ref{nf:finite},
the absolute values of the fast and slow components in group $i$
are comparable to $\Lambda_i$ and $\rho^2\Lambda_i$, respectively.
In particular $|\nu^0|\leqslant C\rho^{-a_0}$. The smallest half-width
is comparable to $\rho^2 K_\rho^{-B}$.

An approximation by fractional parts supplies a primitive row.
Unimodular row operations then place $\nu=\mathsf U_\rho\omega$ in
$\mathcal B_\rho$ with a loss in the divisor bound independent of the
normalization order $A$.

\begin{lem}\label{app:GL}
For all sufficiently small $\rho$ there is a matrix $\mathsf{U}_\rho\in
\mathrm{GL}(d,\Z)$ such that $\nu=\mathsf{U}_\rho\omega\in\mathcal B_\rho$ and
\[
 \|\mathsf{U}_\rho\|\leqslant C\rho^{-P_0},\quad
 |k\cdot\nu|\geqslant c_\omega\rho^{P_0\tau}|k|_1^{-\tau}
 ,\quad 0\ne k\in\Z^d.
\]
One may take $P_0=15+6\tau+2a_0$.
\end{lem}
\begin{proof}
We first construct two rows that will also be used in
Lemma~\ref{lem:arith-basis}. For any integer $Q\geqslant2$, two of the
$Q+1$ fractional parts of $j\omega_1/\omega_2$, $0\leqslant j\leqslant Q$,
lie in the same one of $Q$ equal subintervals of $[0,1)$. Subtracting,
dividing by the greatest common divisor and choosing the sign, we
obtain a primitive row $v=(v_1,v_2,0,\ldots,0)$ with $v_1\ne0$ and
\[
 |v|_1\leqslant C_\omega Q,\qquad
 c_\omega Q^{-\tau}\leqslant v\omega\leqslant |\omega_2|/Q .
\]
The lower bound follows from the Diophantine condition.
B\'ezout's identity supplies a second row $w=(w_1,w_2,0,\ldots,0)$
with $v_1w_2-v_2w_1=1$. Adding an integer multiple of $v$ makes
$|w_1|\leqslant |v_1|/2$, hence $|w_2|\leqslant1+|v_2|/2$.
Appending the remaining coordinate rows completes a matrix in
$\mathrm{SL}(d,\Z)$.

Take $Q=\lceil\rho^{-3}\rceil$. Decreasing $c_\omega$ if necessary,
we obtain
\[
 c_\omega\rho^{3\tau}\leqslant v\omega\leqslant |\omega_2|\rho^3
 =o(\rho^2K_\rho^{-B}).
\]
Thus $v\omega$ is smaller than every half-width of $\mathcal B_\rho$.
We use this row to adjust all the others before adjusting $v$ itself.
Place $v$ in the position $i_0$ of the first fast frequency.

For each remaining row $u$ in position $\ell$ take the nearest
integer $l_\ell$ to $(\nu_\ell^0-u\omega)/(v\omega)$. Then
\[
 \begin{aligned}
 |(u+l_\ell v)\omega-\nu_\ell^0|&\leqslant\frac{v\omega}{2},\\
 |l_\ell|&\leqslant\frac{1}{2}+C(\rho^{-a_0}+\rho^{-3})\rho^{-3\tau},\\
 |u+l_\ell v|_1&\leqslant C\rho^{-(a_0+6+3\tau)}.
 \end{aligned}
\]
Since $s_n=D\geqslant 3$, one adjusted row $w_*$ corresponds
to a slow frequency in the last group. By $\Lambda_n=\sqrt{\alpha M_n}$
and \eqref{nf:slowdc} applied to a coordinate vector, the target
component has magnitude comparable to $\rho^2$. The error is
$\mathcal O(\rho^3)$, so
$c_2\rho^2\leqslant |w_*\omega|\leqslant C_2\rho^2$.
We replace $v$ by $v+lw_*$ with $l$ the nearest integer to
$(\nu^0_{i_0}-v\omega)/(w_*\omega)$. This operation leaves all
previously adjusted rows fixed. Then
$|l|\leqslant C\rho^{-a_0-2}$ and the first fast component has error
at most $C_2\rho^2/2$, smaller than its half-width
$cK_\rho^{-B}\Lambda_1$. All row operations are unimodular.
For the first fast row we obtain
\[
 |v+lw_*|_1\leqslant C\big(\rho^{-3}+\rho^{-(2a_0+8+3\tau)}\big)
 \leqslant C\rho^{-P_0}.
\]
Writing $\mathsf{U}_\rho$ for the resulting matrix, we have
$0<|\mathsf{U}_\rho^{\mathsf T}k|_1\leqslant C\rho^{-P_0}|k|_1$ for $k\ne0$.
It follows that
\[
 |k\cdot\nu|=|(\mathsf{U}_\rho^{\mathsf T}k)\cdot\omega|
 \geqslant\gamma |\mathsf{U}_\rho^{\mathsf T}k|_1^{-\tau}
 \geqslant c_\omega\rho^{P_0\tau}|k|_1^{-\tau}.
\]
\end{proof}

\paragraph{The full action on a fixed complex domain}

By construction there is a point $u_\rho$ in the inner action
box with $\partial_I\mathcal H(\mathsf L u_\rho,0)=\nu$. Thus
$|u_\rho-u^0|\leqslant CK_\rho^{-B}$. Write $I_\rho=\mathsf L u_\rho$ and
$\chi=K_\rho^{-2B-2}$. Denote by $\mathcal S_\rho$ the substitution
\[
 I=I_\rho+\chi P,\quad
 (\xi_i,\eta_i)=\sqrt{\frac{\chi}{L_i}}\,(z_i^+,z_i^-),\quad
 \beta\ \text{unchanged}.
\]
In fact, with the differentials of the angle and action vectors
paired componentwise,
\[
 \mathcal S_\rho^*\left(dI\wedge d\beta+
       \sum_{i=1}^n L_i\,d\eta_i\wedge d\xi_i\right)
 =\chi\left(dP\wedge d\beta+\sum_{i=1}^n dz_i^-\wedge dz_i^+\right).
\]
To preserve the time variable we therefore take
\begin{equation}\label{app:scale}
 \begin{aligned}
 \widehat H&=\chi^{-1}H\circ\Phi\circ\mathcal S_\rho
              =H_0+\mathcal R,\\
 H_0(P,z)&=\chi^{-1}\mathcal H
       \left(I_\rho+\chi P,(\chi z_i^+z_i^-/L_i)_i\right).
 \end{aligned}
\end{equation}
Since $\min_i L_i\geqslant c>0$, on a fixed bounded complex
neighborhood of the zero section
\[
 |u-u_\rho|_\infty\leqslant C\chi,\quad
 |(\xi,\eta)|_\infty\leqslant C\sqrt\chi=CK_\rho^{-B-1}.
\]
The preimage $u_\rho$ lies in the inner half of the action box.
Thus $\mathcal S_\rho$ maps this neighborhood with a fixed
angular strip into $\mathcal D_{r_*}$ for small $\rho$. Since
$H_{0,P}(0)=\nu$ and $\mathcal R=\chi^{-1}\mathcal E\circ\mathcal S_\rho$,
we may apply \eqref{nf:result} and \eqref{nf:inverse} to
\eqref{app:scale} to obtain
\[
 \begin{aligned}
 \|H_0\|&\leqslant C\chi^{-1}\rho^{-\alpha(n-1)},&
 \|\mathcal R\|&\leqslant C_A\chi^{-1}\rho^A,\\
 \|H_{0,PP}(0)^{-1}\|&\leqslant C\chi^{-1}\rho^{-2-b_\alpha(n-1)},&
 H_{0,z_i^+z_i^-}(0)&=L_i^{-1}\partial_{w_i}\mathcal H(I_\rho,0)
                   \geqslant c\Lambda_i .
 \end{aligned}
\]
Here $H_{0,PP}(0)=\chi\mathcal H_{II}(I_\rho,0)$ and
$\max_i L_i\leqslant C\rho^{-b_\alpha(n-1)}$. Choose the Sobolev index $q$
and the exponent $a$ as in Theorem~\ref{thm:local}, with
$n_\perp=n$. Fix
\[
 p_*>5+\max\{\alpha(n-1),a_0,2+b_\alpha(n-1),P_0\tau\},\quad
 A>100ap_*+3,
\]
and put $M=\rho^{-p_*}$. With $T_*$ and $\lambda_i$ as in
\eqref{eq:localhyp}, the preceding estimates and Lemma~\ref{app:GL} yield
\[
\begin{aligned}
 M^{-1}|\nu| &\leqslant C\rho^{p_*-a_0},&
 \sup_{k\ne0}\frac{M^{-1}|k|_1^{-\tau}}{|k\cdot\nu|}
   &\leqslant C_\omega\rho^{p_*-P_0\tau},\\
 M^{-1}\|H_0\| &\leqslant C\chi^{-1}\rho^{p_*-\alpha(n-1)},&
 M^{100a}\|\mathcal R\| &\leqslant C_A\chi^{-1}\rho^{A-100ap_*},\\
 M^{-1}\|T_*^{-1}\|
     &\leqslant C\chi^{-1}\rho^{p_*-2-b_\alpha(n-1)},&
 M^{-1}\max_i |\lambda_i|^{-1}&\leqslant C\rho^{p_*}.
\end{aligned}
\]
All six upper bounds tend to zero, since $\chi^{-1}=K_\rho^{2B+2}$
grows more slowly than every negative power of $\rho$ and
$\min_i\Lambda_i$ has a fixed positive lower bound. The tube
may depend on $A$, but its width is independent of $\rho$.

\subsubsection{Strong convergence, equivariance and separation}
Choose the widths $s_*,r_*$ of Theorem~\ref{thm:local} inside the
fixed tube and take $0<s<s_*/4$. For sufficiently small $\rho$,
$M=\rho^{-p_*}\geqslant M_0$ and the estimates above verify
\eqref{eq:localhyp} with $n_\perp=n$. We fix $\rho$ and $\nu$
while passing to the limit in the Fourier sections.

For $\gamma\in\T^r$ let $\mathfrak b(\gamma)$ be the angle shift
generated by the axial momenta in \eqref{cg:total}. These momenta
are linear in the actions, so the shift fixes all actions and
radial variables. The original Hamiltonian is invariant under simultaneous
rotations, and each normalization preserves the axial momenta.
Thus $\widehat H$ is invariant under $\mathfrak b(\gamma)$, as is its remainder
$\mathcal R$ since $H_0$ is independent of $\beta$.

Set $R_m=\mathcal R$ at every level and $K_*=(\vartheta,0,0)$.
Take the nonzero constant action residual $g_m$ of Step~1 in the
proof of Theorem~\ref{thm:local}. Both $\mathcal R$ and $g_m$ are
invariant under the axial translations.
Lemma~\ref{lem:passage} therefore provides invariant displacements
$v_m$ with $f_1(v_m)=g_m$ such that
\[
 v_m\to v\quad\text{in }H^q\text{ and }|\cdot|_{s,q},\qquad
 \mathbb J D_\nu(K_*+v)=\nabla\widehat H(K_*+v).
\]
By translation invariance and the limiting estimate, the embedding
$\mathcal K_\nu=K_*+v$ satisfies
\[
 \mathcal K_\nu(\vartheta+\mathfrak b(\gamma))
 =\mathcal K_\nu(\vartheta)+(\mathfrak b(\gamma),0,0),\quad
 |\mathcal K_\nu-K_*|_{s,q}\leqslant C M^3\|\mathcal R\|.
\]

For $\mathscr P_\rho=\Phi\circ\mathcal S_\rho$ the symplectic form
$\Omega$ on the cross-section and the canonical form $\Omega_0$
in scaled variables satisfy $\mathscr P_\rho^*\Omega=\chi\Omega_0$,
while $H\circ\mathscr P_\rho=\chi\widehat H$. Hence for any vector $h$,
\[
 \Omega(D\mathscr P_\rho X_{\widehat H},D\mathscr P_\rho h)
 =-\chi\,d\widehat H[h]
 =\Omega(X_H\circ\mathscr P_\rho,D\mathscr P_\rho h).
\]
Both fields are tangent to the cross-section, and $D\mathscr P_\rho$
maps onto its tangent space. Nondegeneracy of $\Omega$ implies
$D\mathscr P_\rho X_{\widehat H}=X_H\circ\mathscr P_\rho$. Thus
$D_\nu(\mathscr P_\rho\circ\mathcal K_\nu)
=X_H\circ\mathscr P_\rho\circ\mathcal K_\nu$ in physical time.
Inverting the Jacobi transformation with zero center of mass, we
obtain a phase space embedding $\mathcal X_\nu$ solving \eqref{orig:eq}.
The $r$ independent translations by $\mathfrak b(\gamma)$ now act by the
corresponding simultaneous rotations of the positions and momenta.

The estimate $M^3\|\mathcal R\|\leqslant M^{3-100a}$ implies
$\mathcal K_\nu-K_*=\mathcal{O}(M^{-2a})$ on the common strip in the natural
angles. Since $u_\rho\to u^0$, applying $\mathcal S_\rho$
to this embedding puts us in the setting of \eqref{av:columns}.
In particular
$|X_i|\asymp R_i$ uniformly at real phases. For $a<j$ the Jacobi
relations imply $|q_a-\bar q_{j-1}|\leqslant C\sum_{i=1}^{j-1}R_i\leqslant C\rho R_j$.
As $q_j-\bar q_{j-1}=X_j$, it follows that
\begin{equation}\label{app:separate}
 cR_j\leqslant |q_j-q_a|\leqslant CR_j,\quad 0\leqslant a<j\leqslant n,
\end{equation}
on the entire torus. Choose a decreasing sequence $\rho_\ell\to0^+$
with $C\rho_{\ell+1}^{n-1}<c\rho_\ell^{n-1}$. The intervals in
\eqref{app:separate} for $(a,j)=(0,1)$ are pairwise disjoint.
Thus no simultaneous orthogonal transformation can identify two of
these tori.

Finally, $\vartheta\mapsto\mathcal X_\nu(\mathsf{U}_\rho\vartheta)$
is an analytic embedding with frequency $\omega$, since
$\mathsf{U}_\rho\in\mathrm{GL}(d,\Z)$ and $\mathsf{U}_\rho\omega=\nu$. Indeed,
\[
 D_\omega(\mathcal X_\nu\circ \mathsf{U}_\rho)
 =(D_\nu\mathcal X_\nu)\circ \mathsf{U}_\rho.
\]
If the embedding in the natural angles has width $s$, the
composition is analytic for $|\operatorname{Im}\vartheta|_\infty
<s/\|\mathsf{U}_\rho\|_\infty$, where the matrix norm is the maximum
absolute row sum. This width may depend on $\rho$.
Together with \eqref{app:separate} this proves existence and
multiplicity in Theorem~\ref{thm:strong-properties}.

\subsubsection{Shape frequencies and spatial dimension}\label{sh:section}

It remains to determine the position and distance modules and the
affine span of each trajectory. We use the natural angles
$\vartheta\in\T^d$ and write $\dot F=D_\nu F$. Let $X=(X_1,\ldots,X_n)$
be the matrix of Jacobi positions. The integral change of angles
preserves all time frequency modules.

\paragraph{Translations preserving the mutual distances}
Injectivity of the phase space embedding determines the full position
lattice. For the distance rank we show that any translation preserving
the labeled distances also preserves the Gram matrix of $(X,\dot X)$
and hence acts by an orthogonal transformation.

\begin{prop}\label{sh:gram}
Let an analytic collision-free phase space embedding of \eqref{orig:eq}
at zero center of mass carry a linear flow with rationally independent
frequencies $\nu\in\R^d$. Suppose that the positions on the torus
jointly span $\R^D$. Then the joint position frequency module is
$\Z^d\cdot\nu$, and the joint frequency rank of the labeled distances satisfies
\[
 \mathfrak r(R)\geqslant d-r,
 \quad r=\lfloor D/2\rfloor.
\]
Equality holds if $r$ independent one-parameter groups of angular
translations act by simultaneous spatial rotations.
\end{prop}

\begin{proof}
For a family of observables $f$ with Fourier lattice $L(f)$,
let $H\subset\T^d$ be the group of translations preserving $f$.
Fourier uniqueness and Smith normal form yield
\[
 H=\{h\in\T^d:k\cdot h\in2\pi\Z\ \text{for all }k\in L(f)\},
 \quad \operatorname{rank} L(f)=d-\dim H^\circ ,
\]
where $H^\circ$ is the identity component. In particular $H$ is
trivial precisely when $L(f)=\Z^d$. Restriction to an orbit
multiplies each coefficient by a phase and $k\mapsto k\cdot\nu$
is injective, so $\Gamma(f)=L(f)\cdot\nu$.
A translation preserving all positions preserves their derivatives
along the flow as well. Injectivity of the phase space embedding
forces this translation to be trivial, proving the first claim.

Now let $H$ be the stabilizer of all labeled distances. Write
$X_i=\sum_{a=0}^n c_{ia}q_a$ with $\sum_{a=0}^n c_{ia}=0$.
By polarization,
\[
 G=X^{\mathsf T}X,\quad
 G_{ij}=-\frac{1}{2}\sum_{a,b=0}^n c_{ia}c_{jb}|q_a-q_b|^2 .
\]
Every difference $q_a-q_b$ is a fixed linear combination of the
$X_i$. Thus \eqref{orig:eq} takes the form $\ddot X=XB(R)$, since its
scalar coefficients depend only on the distances. Set $F=X^{\mathsf T}\dot X$.
Differentiating $G$ twice and $F$ once yields
\begin{equation}\label{sh:identities}
 2\dot F=\ddot G+GB-B^{\mathsf T}G,\qquad
 \dot X^{\mathsf T}\dot X=\dot F-GB .
\end{equation}
For $h\in H$ the first identity implies that
$F(\vartheta+h)-F(\vartheta)$ is constant along the dense flow.
Its mean is zero, so it vanishes. The second identity then shows
that $h$ preserves the full Gram matrix of $Y=(X,\dot X)$.

At each phase $Y$ has full row rank. Otherwise uniqueness would
confine the orbit to the proper span of its columns, contradicting
the joint spanning hypothesis by density. At a fixed $\vartheta_*$,
equality of the Gram matrices preserves all linear relations and
inner products among columns. Thus a unique $U_h\in\mathrm O(D)$
maps $Y(\vartheta_*)$ to $Y(\vartheta_*+h)$. By orthogonal
equivariance, uniqueness and density, $Y(\vartheta+h)=U_hY(\vartheta)$
at every phase. Uniqueness implies $U_{h+h'}=U_hU_{h'}$, and a fixed
right inverse of $Y(\vartheta_*)$ expresses $U_h$ continuously in $h$.
The embedding is injective, so the kernel is trivial.

The torus $H^\circ$ thus embeds into $\mathrm{O}(D)$. Under simultaneous
unitary diagonalization of its commuting matrices, the nontrivial
characters occur in conjugate pairs, each pair using two real
dimensions. Faithfulness implies that the characters generate a
lattice of rank $\dim H^\circ$, so $2\dim H^\circ\leqslant D$.
If $r$ independent rotational translations are present, they lie
in $H^\circ$, whence $\dim H^\circ=r$.
\end{proof}

\paragraph{Removing the scale}
For $\alpha>2$ the sign in the virial identity forces every translation
preserving the normalized distances to preserve the moment of inertia
$\mathcal{I}$ as well. We therefore recover the entire distance module
after normalization.

\begin{prop}\label{sh:normalized}
Let $\alpha>2$ and let $K:\T^d\to\mathcal P_{N,D}$ be an analytic
invariant torus of \eqref{orig:eq} with rationally independent
frequencies $\nu\in\R^d$. Set
\[
 \mathcal{I}=\sum_{a=0}^n m_a |q_a|^2
   =M_n^{-1}\sum_{0\leqslant a<j\leqslant n}m_am_j|q_j-q_a|^2,\quad
 S_{aj}=|q_j-q_a|/\sqrt{\mathcal{I}}.
\]
Then the normalized and unscaled distance lists have the same
frequency module, $\Gamma(S)=\Gamma(R)$.
\end{prop}
\begin{proof}
Every translation preserving the distances preserves the $S_{aj}$.
Conversely, suppose that $h$ preserves all $S_{aj}$. Put
$\mathcal{I}_h(\vartheta)=\mathcal{I}(\vartheta+h)$ and
$U(S)=\sum_{0\leqslant a<j\leqslant n}m_am_j S_{aj}^{-\alpha}$.
Then $V=-U(S)\mathcal{I}^{-\alpha/2}$. The total energy $\mathscr E$
is constant on the torus by density. Since $V$ is homogeneous of
degree $-\alpha$, Euler's identity yields
\[
 \begin{aligned}
 D_\nu^2\mathcal{I}
 &=2\sum_{a=0}^n m_a|\dot q_a|^2-2\sum_{a=0}^n q_a\cdot\nabla_{q_a} V\\
 &=4(\mathscr E-V)+2\alpha V
 =4\mathscr E-(2\alpha-4)U(S)\mathcal{I}^{-\alpha/2}.
 \end{aligned}
\]
For fixed $S$ the right-hand side is strictly increasing in
$\mathcal I>0$ since $\alpha>2$. If $w=\mathcal I_h-\mathcal I$
were nonzero, its zero mean would force a positive maximum, where
the identity implies $D_\nu^2w>0$ despite $D_\nu^2w\leqslant0$. Thus $h$
preserves every distance. The two translation groups coincide, so
their annihilators $L(S)$ and $L(R)$ coincide by Smith normal form.
Hence $\Gamma(S)=\Gamma(R)$.
\end{proof}

\paragraph{Affine span of each body's trajectory}
Since $R_n=1$ and $\bar q_n=0$, \eqref{av:columns} and the last
Jacobi pair yield, uniformly in phase,
\[
 q_a=b_a f_n(\vartheta_n)+o(1),\quad
 b_a=
 \begin{cases}
  -m_n/M_n,&a<n,\\
  M_{n-1}/M_n,&a=n .
 \end{cases}
\]
Indeed $q_a-\bar q_{n-1}=\mathcal{O}(\rho)$ for $a<n$.
The circular average of $f_n$ vanishes. Consequently
\begin{equation}\label{sh:columns}
 \av{q_a q_a^{\mathsf T}}-\av{q_a}\av{q_a}^{\mathsf T}
 \longrightarrow b_a^2\av{f_n f_n^{\mathsf T}}
 \quad(\rho\to0^+).
\end{equation}
The limit is positive definite by the second moment calculation
following \eqref{av:columns}, since $s_n=D$ and $b_a\ne0$.
So is the covariance for all sufficiently small scales. By density,
an affine hyperplane containing a body's trajectory would contain
its entire torus image, forcing zero variance in the normal direction.
This proves the assertion for every initial phase.

\begin{proof}[Conclusion of the proof of Theorem~\ref{thm:strong-properties}]
By \eqref{sh:columns} the spanning hypothesis of
Proposition~\ref{sh:gram} holds on each torus selected in
\eqref{app:separate}. The $r$ independent axial rotations therefore imply $\Gamma(Q)=\Z^d\cdot\nu=\Z^d\cdot\omega$ and
$\mathfrak r(R)=d-r$. Proposition~\ref{sh:normalized} proves
$\Gamma(R)=\Gamma(S)$.
\end{proof}

\endgroup

\subsection{Dimension in the presence of contracting directions}\label{sec:contract}

At a point $x$ of an invariant torus define the subspace of
contracting directions by
\[
 E^s(x)=\{v\in T_x\mathcal P_{N,D}:D\Phi_H^t(x)v\to0\text{ as }t\to+\infty\}.
\]
Each contracting direction reduces by one the dimension available to
the torus in the symplectic quotient by rotations. We first prove this
estimate for all three Hamiltonians in \eqref{eq:three}.

\begin{lem}\label{lem:contract-rank}
Let $2\leqslant D\leqslant 2n$ and let
$K:\T^k\to\mathcal P_{N,D}$ be an analytic invariant torus
carrying a dense linear flow for one of the Hamiltonians in
\eqref{eq:three}. Suppose that the positions on the torus jointly
span a space of dimension at least $D-1$. If $m=\dim E^s(x)$ at
some point $x$ of the torus, then
\begin{equation}\label{eq:contract-bound}
 k+m\leqslant d_{\rm N},\qquad
 \max\{\mathfrak r(R),\mathfrak r(S)\}+m\leqslant d_{\rm N}-r .
\end{equation}
\end{lem}
\begin{proof}
We use the angular momentum calculation in the proof of
Proposition~\ref{prop:rank-bounds}, with rotations acting in the
ambient space $\R^D$. The equations of motion keep all positions along
the orbit of $x$ in the span of the positions and momenta at $x$.
By density this span contains all positions on the torus. Conversely,
the momenta at $x$ belong to the span of those positions by
differentiation along the flow. A skew matrix vanishing on this space has rank at most
one and hence vanishes identically. Thus the infinitesimal action
is injective even in codimension one.

Write $W=T_xK(\T^k)$ and let $\mathcal O$ be the tangent space
at $x$ to the rotation orbit. For the angular momentum $C$ in
\eqref{eq:mom} put
\[
 L=\ker\dd C(x)=\mathcal O^\Omega,\quad Z_0=L\cap\mathcal O,\quad
 h=\dim Z_0,\quad b=\dim(W\cap Z_0),\quad g=D(D-1)/2.
\]
As in that calculation, $W\subset L$ is isotropic, $\dim L=2Dn-g$
and $b\leqslant r\leqslant h$. The $b$ independent rotations tangent
to the torus act by translations preserving $R$ and $S$, so both
distance ranks are at most $k-b$.

Write $x=K(\theta)$ and $V_t=D\Phi_H^t(x)$. For $u\in\R^k$ and
$A\in\mathfrak{so}(D)$, let $\widehat A$ be the infinitesimal
rotation generated by $A$. By equivariance and \eqref{eq:torus},
\[
 V_t\bigl(DK(\theta)u+\widehat A(x)\bigr)
 =DK(\theta+t\omega)u+\widehat A(K(\theta+t\omega)).
\]
The right-hand side is bounded and converges to its initial value
along a sequence $t_j\to+\infty$ with $t_j\omega\to0$ in $\T^k$.
Hence $E^s(x)\cap(W+\mathcal O)=\{0\}$. For $v\in E^s(x)$ and
$w\in E^s(x)+W+\mathcal O$, the vector $V_tw$ stays bounded in
forward time. Since $V_t$ is symplectic,
\[
 \Omega(v,w)=\Omega(V_tv,V_tw)\longrightarrow0 .
\]
In particular $E^s(x)\subset L$, and $E^s(x)\oplus W$ is isotropic.
Its intersection with the radical $Z_0$ is exactly $W\cap Z_0$,
since $v+w\in Z_0$ with $v\in E^s(x)$ and $w\in W$ implies
$v\in E^s(x)\cap(W+\mathcal O)$. Passing to $L/Z_0$ now yields
\[
 m+k-b\leqslant Dn-\frac{g+h}{2}
 \leqslant Dn-\frac{g+r}{2}=d_{\rm N}-r .
\]
Together with $b\leqslant r$ and the distance rank estimates, this
proves \eqref{eq:contract-bound} even at singular angular momentum.
\end{proof}

\begin{lem}\label{lem:contract-ode}
Under the hypotheses of Theorem~\ref{thm:local}, let $M$ be
sufficiently large. Along every real orbit of $H_0+R$ satisfying
$|(P,z)|_\infty\leqslant M^{-6}$ for all $t\geqslant0$, the
variational equation has at least $n_\perp$ linearly independent
solutions decaying as $O(\exp(-t/(2M)))$.
\end{lem}
\begin{proof}
We may assume $n_\perp>0$. We order the coordinates in each normal
pair by the signs of the linear exponents. In angle, action,
contracting and expanding coordinates the variational equation is
\[
 \dot u=(A+B(t))u,\qquad
 A=\diag\left(\begin{pmatrix}0&T_*\\0&0\end{pmatrix},
              -\Lambda,\Lambda\right),\qquad
 \Lambda=\diag(|\lambda_i|)_i .
\]
Indeed, $H_0$ depends on the normal variables only through their
products, which determines the normal blocks at the zero section.
On a smaller fixed domain Cauchy's estimates bound the third
derivatives of $H_0$ by $CM$ and the second derivatives of
$R$ by $C\delta$. By \eqref{eq:localhyp},
\[
 \|T_*\|\leqslant CM,\qquad \Lambda\geqslant M^{-1}\mathrm{Id},\qquad
 \sup_{t\geqslant0}\|B(t)\|\leqslant C(MM^{-6}+\delta)
 \leqslant C'M^{-5}.
\]
Let $\Pi_s$ project onto the $-\Lambda$ block. For each
$\xi\in\im\Pi_s$ consider the equation
\[
 \begin{aligned}
 u(t)={}&e^{tA}\xi+\int_0^t e^{(t-v)A}\Pi_s B(v)u(v)\,\dd v\\
 &-\int_t^\infty e^{(t-v)A}(\mathrm{Id}-\Pi_s)B(v)u(v)\,\dd v .
 \end{aligned}
\]
Use the norm $\sup_{t\geqslant0} e^{t/(2M)}|u(t)|$ and put
$w=|t-v|$. On the contracting block the weight changes the forward
bound $e^{-w/M}$ to $e^{-w/(2M)}$. In backward time the expanding
block contracts and the center block has norm at most $1+CMw$,
since its generator has square zero. The weight contributes
$e^{-w/(2M)}$ on both backward blocks. Thus the sum of the two
integral operators has norm at most
\[
 CM^{-5}\int_0^\infty(1+Mw)e^{-w/(2M)}\,\dd w
 =CM^{-5}(2M+4M^3)=\mathcal O(M^{-2}).
\]
For large $M$ the bound is less than one,
so the contraction mapping theorem yields a unique solution for
each $\xi$. Differentiation shows that it satisfies the variational
equation. Since $\Pi_su(0)=\xi$, the solutions corresponding to a
basis of $\im\Pi_s$ are linearly independent.
\end{proof}

\begin{cor}[Sharp bounds with contracting directions]\label{cor:contract-bound}
\resultmark{Corollary}{Sharp bounds with contracting directions}
Under the hypotheses of Theorem~\ref{thm:strong-properties}, let
$K:\T^k\to\mathcal P_{N,D}$ be a real-analytic invariant torus of
$H_{\rm S}$ with rationally independent frequencies. If its positions
jointly span $\R^D$ and $\dim E^s(x)\geqslant n$ at some point, then
\[
 k\leqslant d_{\rm S},\qquad
 \max\{\mathfrak r(R),\mathfrak r(S)\}\leqslant d_{\rm S}-r .
\]
In dimension three the span assumption is unnecessary. The tori
constructed in Theorem~\ref{thm:strong-properties} attain all three
bounds and satisfy $\dim E^s(x)=n$ at every point.
\end{cor}
\begin{proof}
The upper bounds follow from \eqref{eq:contract-bound} with
$m\geqslant n$ and $d_{\rm N}-n=d_{\rm S}$. In dimension three the
joint span always has dimension at least two. Otherwise the bodies
would move on a line, and the absence of collisions would keep the
same body rightmost. By \eqref{orig:eq} and compactness of the torus,
its acceleration along the line would be negative and bounded away
from zero, contradicting boundedness of its velocity.

For the tori obtained from \eqref{app:scale}, $n_\perp=n$ and
the displacement in \eqref{eq:localgraph} is bounded by
$CM^3\|\mathcal R\|_{\mathcal D}\leqslant CM^{3-100a}<M^{-6}$.
Lemma~\ref{lem:contract-ode} therefore supplies
$n$ independent decaying solutions of the variational equation at
every phase. The map from the scaled section to physical phase space
intertwines the flows in physical time. At each fixed scale its
differential is injective and bounded on the torus. Differentiating
the flow identity thus transports these solutions to independent
decaying solutions in physical coordinates. The full span and both
distance ranks follow from Theorem~\ref{thm:strong-properties}. Since
$d_{\rm S}+n=d_{\rm N}$, the first bound in \eqref{eq:contract-bound}
forces $\dim E^s(x)=n$ at every point.
\end{proof}

\clearpage
\section{The Newtonian and mixed problems}\label{part:newton}
For the inverse-square law the radial equilibrium is elliptic, but the
Kepler energy depends on a single action. A close pair therefore
contributes just one fast frequency. The dimension count in
Section~\ref{sec:split} calls for $D$ new actions, so we must recover
$D-1$ slow frequencies from the interaction with the exterior bodies.

We use coordinates regular at a circular orbit (Section~\ref{sec:chart})
to compute the secular Hessian by double averaging (Section~\ref{sec:avg}).
Starting from the finite normal form of Section~\ref{sec:nf}, we
choose an integral basis of angles and apply Theorem~\ref{thm:local}
in Section~\ref{sec:select}.
Section~\ref{sec:shape} determines which angle translations preserve the
mutual distances and verifies the hypotheses for the next splitting.
We complete the proof of Theorem~\ref{thm:newton}
in Section~\ref{sec:measure} and apply it to nine bodies in
Section~\ref{sec:solar}.

\subsection{Frequency rank bounds and the inductive construction}\label{sec:split}

For positions and momenta in an $s$-dimensional Euclidean space,
write the angular momentum and its pairing with infinitesimal
rotations as
\begin{equation}\label{eq:mom}
 C=\sum_i(p_iq_i^\top-q_ip_i^\top),\quad
 \langle C,A\rangle=-\frac{1}{2}\tr(CA)=\sum_i p_i^\top A q_i,\quad A\in\mathfrak{so}(s).
\end{equation}

\begin{prop}[Frequency ranks at arbitrary angular momentum]\label{prop:rank-bounds}
\resultmark{Proposition}{Upper bounds for the frequency ranks}
Let $N=n+1\geqslant3$. Suppose that a real-analytic embedding
$K:\T^k\to\mathcal P_{N,D}$ satisfies \eqref{eq:torus} for one of
the Hamiltonians in \eqref{eq:three} and a rationally independent
frequency vector $\omega$. Let $s$ be the dimension of the linear
span of all positions as the phase varies over $\T^k$.
Then $L(Q)=\Z^k$, so $\Gamma(Q)=\Z^k\cdot\omega$ and
$\mathfrak r(Q)=k$. Moreover $s\leqslant\min\{D,2n\}$ and
\begin{equation}\label{eq:bound}
 \begin{aligned}
 k&\leqslant sn-\left\lfloor\frac{(s-1)^2}{4}\right\rfloor,\\
 \max\{\mathfrak r(R),\mathfrak r(S)\}&\leqslant sn-\left\lfloor\frac{s^2}{4}\right\rfloor .
 \end{aligned}
\end{equation}
Both bounds hold with $s$ replaced by $\min\{D,2n\}$, without any
regularity assumption on the angular momentum.
\end{prop}
\begin{proof}
The argument for the position lattice in Proposition~\ref{sh:gram} uses only
$p_i=m_iD_\omega q_i$ and the injectivity of $K$. Hence $L(Q)=\Z^k$, and rational independence implies $\mathfrak r(Q)=k$.

At a fixed phase let $E$ be the span of the positions and momenta.
Each acceleration is a linear combination of relative positions,
so uniqueness keeps all positions in $E$ along the orbit. By density
they lie in $E$ on the entire torus. Conversely, the span of all
positions on the torus contains their time derivatives and hence
all momenta. Thus $E$ is independent of the phase, and the two
barycentric constraints imply $s\leqslant\min\{D,2n\}$.
We identify $E$ with $\R^s$ and put $g=s(s-1)/2$, $r_s=\lfloor s/2\rfloor$.

Since the flow is symplectic, $K^*\Omega$ is invariant under translation
by $t\omega$, hence under all translations by density. This constant
two-form is exact. Its integral over each coordinate two-torus
vanishes, so $K^*\Omega=0$. Conservation of angular momentum and
density likewise imply that $C$ is constant on the torus.
At $K(\theta)$ let $W$ and $\mathcal O$ be the tangent spaces to
the torus and to the rotation orbit, respectively. For
$A\in\mathfrak{so}(s)$ denote the infinitesimal rotation by
$\widehat A=((Aq_i,Ap_i))_i$. Differentiating \eqref{eq:mom} yields
\[
 \iota_{\widehat A}\Omega=-\dd\langle C,A\rangle,\quad
 \dd C(\widehat A)=[A,C].
\]
The infinitesimal action is injective because the positions and
momenta span $E$. Therefore $\dim\mathcal O=g$ and
\[
 \begin{aligned}
 W&\subset L=\ker\dd C=\mathcal O^\Omega, &\dim L&=2sn-g,\\
 Z_0&=L\cap L^\Omega, &h&=\dim Z_0=\dim\{A:[A,C]=0\}\geqslant r_s.
 \end{aligned}
\]
Indeed $L^\Omega=\mathcal O$, and $\widehat A\in L$ precisely when
$[A,C]=0$. Each of the $r_s$ coordinate plane rotations in the
orthogonal block decomposition of $C$ commutes with $C$, even when
some of the blocks coincide or vanish.

Let $r_W=\dim(W\cap Z_0)$. For each $\widehat A(K(\theta))\in W\cap Z_0$
there is a unique $v\in\R^k$ with $\widehat A(K(\theta))=DK(\theta)v$.
Equivariance of the flow and \eqref{eq:torus} imply
\[
 \widehat A(K(\theta+t\omega))
 =D\Phi_H^t(K(\theta))DK(\theta)v=DK(\theta+t\omega)v .
\]
By density this holds at every phase with the same $v$.
The restricted fields commute because they are constant in the angles.
Injectivity of the infinitesimal action then forces their matrices to
commute. Simultaneous unitary diagonalization pairs the nonzero
joint eigenvalues by conjugation. At most $r_s$ real parameters
therefore determine the matrices, so $r_W\leqslant r_s$. The image of the isotropic space $W$ in the
symplectic quotient $L/Z_0$ is isotropic, so
\[
 k-r_W=\dim((W+Z_0)/Z_0)
 \leqslant\frac{\dim L-\dim Z_0}{2}
 =sn-\frac{g+h}{2}
 \leqslant sn-\frac{g+r_s}{2}.
\]
Integrating the identity for $\widehat A$ yields
$K(\theta+uv)=\exp(uA)K(\theta)$ for all $u\in\R$.
Both distance lists are invariant under these $r_W$ independent
translations. Their Fourier indices are orthogonal to all $r_W$
directions. Since integer matrices have the same rank over $\Q$
and $\R$, both frequency ranks are at most $k-r_W$.
Using $r_W\leqslant r_s$ and $(g-r_s)/2=\lfloor(s-1)^2/4\rfloor$,
$(g+r_s)/2=\lfloor s^2/4\rfloor$, we obtain \eqref{eq:bound}.
As $s$ increases by one for $s<2n$, the two bounds increase by
$n-\lfloor s/2\rfloor$ and $n-\lfloor(s+1)/2\rfloor$, respectively.
Both increments are nonnegative, so we may replace $s$ by $\min\{D,2n\}$.
\end{proof}

To attain the bounds in Proposition~\ref{prop:rank-bounds}, we fix the
rotation planes and let the angular momentum in each plane vary.
This retains the actions conjugate to the axial rotations.

In $\R^D$ put $g=D(D-1)/2$, $r=\lfloor D/2\rfloor$. Let
$\mathfrak t\subset\mathfrak{so}(D)$ consist of the independent
infinitesimal rotations of the coordinate two-planes. Orthogonal
complements are taken with respect to the pairing in \eqref{eq:mom}.
Let $c_a$ denote the coefficient of the positive rotation in the $a$th
block of $C\in\mathfrak t$. We work locally with a fixed ordering of
the blocks on the section
\[
 \Sigma=\big\{(q,p)\in\mathcal P_{N,D}: C(q,p)\in\mathfrak t,\
 c_a\ne0\ \forall a,\ |c_a|\ne|c_b|\ \text{for }a\ne b\big\}.
\]
The argument at \eqref{cg:dimension} applies here. The map
$A\mapsto[A,C]$ is invertible on $\mathfrak t^\perp$, so the
$g-r$ infinitesimal rotations in these directions span the symplectic
orthogonal of $T\Sigma$ and meet $T\Sigma$ trivially. Conservation of
$C$ makes $\Sigma$ invariant. Its dimension is $2d(N,D)$, where
\[
 d(N,D)=D(N-1)-\frac{g-r}{2}
       =D(N-1)-\left\lfloor\frac{(D-1)^2}{4}\right\rfloor .
\]
Fix the final dimension $D_f$. We use the subscripts $o$ and $i$ for the
outer system and the inner pair, respectively. Thus $N_o$ is the number
of bodies before the splitting. At each step take
\[
 s=\min\{D_f,2(N_o-1)\},\quad D=\min\{D_f,2N_o\},\quad
 d(N_o+1,D)-d(N_o,s)=D .
\]
If $D=s$ the last identity is immediate. Otherwise $s=2(N_o-1)$
and $d(N_o,s)=N_o(N_o-1)$. For $D=2N_o-1$ and $D=2N_o$ the corresponding
values of $d(N_o+1,D)$ are $N_o(N_o+1)-1$ and $N_o(N_o+1)$, respectively.
Thus each splitting requires exactly $D$ new actions, even when the
dimension increases.

We start with masses $m_0$ and $\sum_{j=1}^{N-1}m_j$. At each
splitting we separate the next mass from the remaining cluster
until all prescribed masses have been separated. If the dimension
increases, $s=2(N_o-1)$ is even and we embed $\R^s$ in $\R^D$
by adjoining zeros.

For $N_o=2$ we start from the family of noncircular Kepler ellipses
described below. The argument of periapsis is then constant along
each orbit. We do not require a two-frequency motion at this step.
For $N_o\geqslant3$ we assume that the angular momentum section of the outer system contains a
collision-free Lagrangian torus with Diophantine frequency $\Omega$.
For the induction we require a real-analytic symplectic chart
with this torus as the zero section in which
\begin{equation}\label{eq:old-chart}
 H_o=c+\Omega\cdot P+
       \frac{1}{2} P^\top A_o(\theta)P+\mathcal{O}(|P|^3),\quad
 \det\avg{A_o}\ne0 .
\end{equation}
Axial rotations act by translations on $\theta$ and leave $P$ fixed.
As the outer angles vary, the positions span $\R^s$. We keep the reflection
of the remaining coordinate line in odd dimension as a symmetry
throughout the construction, as detailed in
Section~\ref{sec:shape}. The stabilizer of the mutual distances is
the group $\mathcal H_s$ of Proposition~\ref{prop:finite-shape}, so their
rank is $d(N_o,s)-\lfloor s/2\rfloor$. The tidal coefficients satisfy the
finite inequalities specified in Section~\ref{sec:avg} for the next
step, together with the strict inequalities imposed there on the principal
block when it lies in $\R^s$. Section~\ref{sec:shape} shows how to ensure
these properties at the preceding step. We then hold the outer scales
fixed throughout the construction of the next torus.

\subsection{Symplectic coordinates for splitting a mass}\label{sec:chart}

The relative motion of the new pair contributes one Kepler action and
$D-1$ slow actions. We separate these variables from the exterior
motion by restoring the angular momentum section, then introduce
canonical coordinates that remain regular at a circular inner orbit. We
use the conventions
\[
 \iota_{X_H}\Bigl(\sum_j \dd p_j\wedge\dd q_j\Bigr)=-\dd H,\quad
 \{f,H\}=X_H f.
\]
All estimates for analytic mappings in this construction hold on
smaller complex neighborhoods of the indicated real compact sets.
With the outer scale fixed, the neighborhoods in the scaled variables
can be chosen independently of $\lambda$.

\subsubsection{The exterior motion and the angular momentum section}
At the first splitting the two outer bodies follow a noncircular
Kepler ellipse in relative coordinates. The mean anomaly is the fast
Delaunay angle. The argument of periapsis is conjugate to the angular
momentum that generates rotations in the orbital plane.

Let $M_o$ and $\mu_o$ be the total and reduced masses of the two outer bodies. Denote their eccentricity, eccentric anomaly and true anomaly by $e_o$, $E_o$ and $f_o$. The coordinates
$(\ell_o,g_o,L_o,G_o)$ are determined by
\begin{equation}\label{eq:outerdel}
\begin{aligned}
 a_o&=\frac{L_o^2}{\mu_o^2 M_o},\quad
 G_o=L_o\sqrt{1-e_o^2},\quad \ell_o=E_o-e_o\sin E_o,\\
 r_o&=a_o(1-e_o\cos E_o),\quad \varphi_o=g_o+f_o,\quad
 p_{r_o}=\frac{\mu_o^2 M_o e_o\sin E_o}{L_o(1-e_o\cos E_o)},\\
 \e^{\ii f_o}&=\frac{\cos E_o-e_o+\ii\sqrt{1-e_o^2}\sin E_o}
 {1-e_o\cos E_o}.
\end{aligned}
\end{equation}
Here $a_o$ denotes the semimajor axis, $r_o,\varphi_o$ the polar
coordinates of the relative position, $p_{r_o}$ the radial momentum
and $g_o$ the argument of periapsis. The map is analytic since
$\partial_{E_o}\ell_o=1-e_o\cos E_o>0$. On $0<G_o<L_o$ the energy
and the oriented angular momentum determine $L_o,G_o$, while
$r_o,p_{r_o}$ determine $\cos E_o,\sin E_o$ analytically.
Differentiating the last identity in \eqref{eq:outerdel} yields
\[
 \dd f_o=\frac{\sqrt{1-e_o^2}}{1-e_o\cos E_o}\,\dd E_o
    +\frac{\sin E_o}{\sqrt{1-e_o^2}(1-e_o\cos E_o)}\,\dd e_o .
\]
Substitution and the identity $\dd a_o=2a_o\dd L_o/L_o$ yield
\begin{align*}
 p_{r_o}\dd r_o+G_o\dd\varphi_o
 &=L_o\dd\ell_o+G_o\dd g_o+\dd(2L_o e_o\sin E_o),\\
 K_o(L_o)&=\frac{p_{r_o}^2+G_o^2/r_o^2}{2\mu_o}
           -\frac{\mu_o M_o}{r_o}=-\frac{\mu_o^3 M_o^2}{2L_o^2}.
\end{align*}
We use a neighborhood of $L_o=L_o^*>1$, $G_o=1$. A rotation in the orbital plane translates $g_o$.

The inner pair contributes an angular momentum of order $\lambda$. We
compensate for its off-diagonal blocks by rotating the outer system,
leaving the relative coordinates of the pair in the final frame.

Let $s$ and $D$ be the dimensions before and after the splitting
of Section~\ref{sec:split}. We replace the body $c$ of mass
$M_{ab}=m_a+m_b$ by two bodies of masses $m_a,m_b$ and put
$\mu=m_am_b/M_{ab}$. In the common frame the change of variables is
\begin{equation}\label{eq:ch-jac}
 \begin{aligned}
 q_a&=q_c+\frac{m_b}{M_{ab}}x,& q_b&=q_c-\frac{m_a}{M_{ab}}x,\\
 p_a&=\frac{m_a}{M_{ab}}p_c+y,& p_b&=\frac{m_b}{M_{ab}}p_c-y .
 \end{aligned}
\end{equation}
The center of mass and the total momentum are unchanged. In particular,
\begin{align*}
 p_a\cdot\dd q_a+p_b\cdot\dd q_b&=p_c\cdot\dd q_c+y\cdot\dd x,\\
 \frac{|p_a|^2}{2m_a}+\frac{|p_b|^2}{2m_b}
 &=\frac{|p_c|^2}{2M_{ab}}+\frac{|y|^2}{2\mu}.
\end{align*}
Set $x=\lambda^2X$, $y=\lambda^{-1}Y$, $0<\lambda\ll1$. Since
$y\cdot\dd x=\lambda Y\cdot\dd X$ at fixed $\lambda$, we divide both
the Hamiltonian and the symplectic form by $\lambda$. This preserves
physical time and puts the inner part of the Hamiltonian in the form
\begin{equation}\label{eq:ch-en}
 \lambda^{-3}K_i(L),\quad
 K_i(L)=\frac{|Y|^2}{2\mu}-\frac{\mu M_{ab}}{|X|}
       =-\frac{\mu^3M_{ab}^2}{2L^2},\quad a_L=\frac{L^2}{\mu^2 M_{ab}}.
\end{equation}
Here $L>0$ is the Kepler action on the negative energy region and $a_L$ is the semimajor axis in $X$-coordinates.

Write $(\theta,P)$ for the outer coordinates, with symplectic form
$\Omega_o=\sum_j\dd P_j\wedge\dd\theta_j$. At the first step these are
$(\ell_o,g_o,L_o,G_o)$. Extend the angular momentum $C_o$ of the
outer system by zero in the additional directions. We have $C_o=C_o(P)$,
since a rotation generated by $U$ in a coordinate plane of $\R^s$
translates $\theta$ by $\rho_U$. Indeed,
\[
 \dd\langle C_o,U\rangle=-\iota_{(\rho_U,0)}\Omega_o
 =\rho_U\cdot\dd P .
\]
For the inner pair put $\Omega_i=\sum_j\dd Y_j\wedge\dd X_j$ and $C_{ab}=YX^\top-XY^\top$.

\begin{lem}\label{lem:frame}
Consider the exterior torus and an inner circular orbit with $L=1$ in a
coordinate plane, taken to be the new plane if $D=s+2$. For all
sufficiently small $\lambda>0$, a fixed neighborhood of their product
admits a real-analytic embedding into the new angular momentum section
under which the scaled symplectic form pulls back to
\[
 \lambda^{-1}\Omega_o+\Omega_i.
\]
The embedding intertwines the coordinate plane rotations. It consists
of a change of variables preserving $P,L$, followed by a common
rotation of the outer positions and momenta and the splitting
\eqref{eq:ch-jac}. The first change displaces $\theta$ by
$\mathcal{O}(\lambda^2)$ and $X,Y$ by $\mathcal{O}(\lambda)$.
The rotation differs from the identity by $\mathcal{O}(\lambda)$.
\end{lem}

\begin{proof}
With $\mathfrak t$ as in Section~\ref{sec:split}, we seek $A\in\mathfrak t^\perp$ satisfying
\begin{equation}\label{eq:ch-align}
 \pr_{\mathfrak t^\perp}(RC_oR^\top+\lambda C_{ab})=0,\quad R=\exp A.
\end{equation}
At $\lambda=0$, $A=0$ the derivative with respect to $A$ is
$A\mapsto[A,C_o]$. The nonzero block coefficients of $C_o$ have
distinct absolute values. If $s<D$, $s$ is even and
$\dim\ker C_o=D-s\leqslant2$ after extension. Any matrix commuting with
$C_o$ preserves each eigenspace of $C_o^2$. Thus the centralizer
of $C_o$ in $\mathfrak{so}(D)$ is precisely $\mathfrak t$, including the rotation of the
kernel plane when $D=s+2$. The derivative is therefore invertible on
$\mathfrak t^\perp$. By the analytic implicit function theorem,
\[
 A=A(C_o,C_{ab},\lambda)=\mathcal{O}(\lambda),\quad
 A(C_o,UC_{ab}U^\top,\lambda)=UA(C_o,C_{ab},\lambda)U^\top,\quad U\in\exp\mathfrak t.
\]
The second equality follows from uniqueness. Since $[A,C_o]\in\mathfrak t^\perp$,
\[
 \pr_{\mathfrak t}(RC_oR^\top+\lambda C_{ab})
 =C_o+\lambda\pr_{\mathfrak t}C_{ab}+\mathcal{O}(\lambda^2).
\]
If a new plane is present, the absolute value of its coefficient
in $C_{ab}$ is close to $1$. Its coefficient in the total
angular momentum consequently has size comparable to $\lambda$, while all
other coefficients retain their separation from zero and from one
another in absolute value.

We apply $R$ to the outer positions and momenta, leave $(X,Y)$ unchanged
and perform \eqref{eq:ch-jac}. The inverse Jacobi transformation
recovers $(X,Y)$ and the merged state, whose angular momentum is
$RC_oR^\top$. The differential of
\[
 (H,A)\mapsto \e^AH\e^{-A},\quad (H,A)\in\mathfrak t\times\mathfrak t^\perp,
\]
at $(C_o,0)$ is $(\delta H,\delta A)\mapsto\delta H+[\delta A,C_o]$,
an isomorphism. Since $C_o$ is constant on the reference torus,
one inverse neighborhood suffices for all phases. Thus the merged
angular momentum determines $C_o$ and $R$, and applying $R^{-1}$
recovers the state of the outer system. The dimensions agree by
$d(N_o+1,D)-d(N_o,s)=D$.

To compute the change in the symplectic form, observe that for
each rotated pair $(Rq,Rp)$,
\[
 (Rp)\cdot\dd(Rq)=p\cdot\dd q+p^\top R^{-1}(\dd R)q.
\]
The pullback of the scaled symplectic form is therefore $\Omega_1$, where
\[
 \Omega_t=\lambda^{-1}\Omega_o+\Omega_i+t\dd\alpha_\lambda,\quad
 \alpha_\lambda=\lambda^{-1}\langle C_o,R^{-1}\dd R\rangle,\quad 0\leqslant t\leqslant1.
\]
The differential here is taken at fixed $\lambda$. As $\dd A\in\mathfrak t^\perp$ and
$\dd A=\mathcal{O}(\lambda)$, we obtain
\[
 R^{-1}\dd R=\int_0^1\e^{-uA}(\dd A)\e^{uA}\,\dd u
            =\dd A+\mathcal{O}(\lambda^2),\quad
 \alpha_\lambda=\mathcal{O}(\lambda),\quad\dd\alpha_\lambda=\mathcal{O}(\lambda).
\]
Cauchy's inequality on a smaller complex domain yields the bound on
$\dd\alpha_\lambda$. The inverse of $\Omega_0$ has diagonal blocks
$\lambda\Omega_o^{-1},\Omega_i^{-1}$. In the Neumann series for
$\Omega_t^{-1}$ the leftmost factor $\Omega_0^{-1}$ therefore
contributes a factor $\lambda$ to the rows corresponding to $(\theta,P)$.
Thus $\Omega_t^{-1}$ is uniformly bounded and these rows are
$\mathcal{O}(\lambda)$ for $0\leqslant t\leqslant1$. We define
\[
 \iota_{Z_t}\Omega_t=-\alpha_\lambda,\quad
 \partial_t\chi_t=Z_t\circ\chi_t,\quad \chi_0=\mathrm{id}.
\]
The two components of $Z_t$ are $\mathcal{O}(\lambda^2)$ and $\mathcal{O}(\lambda)$, so $\chi_t$ exists for $0\leqslant t\leqslant1$ on a smaller fixed domain. Moreover
\[
 \partial_t(\chi_t^*\Omega_t)
 =\chi_t^*(\dd\alpha_\lambda+\dd\iota_{Z_t}\Omega_t)=0.
\]
Since $R$ depends only on $C_o,C_{ab}$ at fixed $\lambda$,
both $\alpha_\lambda$ and $\dd\alpha_\lambda$ are pullbacks
under $(C_o,C_{ab})$. Both $C_o$ and
$C_{ab}$ are constant along $\partial_{\theta_j}$ and the inner
Hamiltonian vector field $X_L$, since $\{L,(C_{ab})_{ij}\}=0$.
For either field $V$ we therefore have
\[
 \alpha_\lambda(V)=0,\quad \iota_V\dd\alpha_\lambda=0,\quad
 \Omega_0(Z_t,V)=0.
\]
Taking $V=\partial_{\theta_j}$ and $V=X_L$ in turn yields
$\dd P_j(Z_t)=\dd L(Z_t)=0$. Invariance of the forms under simultaneous
coordinate plane rotations makes the flow equivariant. Precomposing
the map defined by \eqref{eq:ch-align} with $\chi_1$ yields the
required symplectic chart.

Let $\Lambda_o$ denote the pullback of the physical Liouville form of the outer system.
For $U\in\mathfrak t$ the generator $\widehat U$ preserves
$\Lambda_t=\lambda^{-1}\Lambda_o+Y\cdot\dd X+t\alpha_\lambda$.
Thus $\dd(\Lambda_t(\widehat U))=-\iota_{\widehat U}\Omega_t$.
As in Lemma~\ref{cg:moser},
\[
 \frac{\dd}{\dd t}\big(\Lambda_t(\widehat U)\circ\chi_t\big)
 =\big(\alpha_\lambda(\widehat U)+\Omega_t(Z_t,\widehat U)\big)\circ\chi_t=0 .
\]
By equivariance and \eqref{eq:ch-jac}, the quantity in parentheses
on the left equals $\lambda^{-1}\langle C_+,U\rangle$ at $t=1$
and $\lambda^{-1}\langle C_o,U\rangle+\langle C_{ab},U\rangle$
at $t=0$. Since $C_+\in\mathfrak t$, we obtain
\begin{equation}\label{eq:ch-moment}
 C_+=C_o(P)+\lambda\pr_{\mathfrak t} C_{ab}(X,Y),
\end{equation}
where $C_+$ is the physical angular momentum after the embedding
and $C_o(P),C_{ab}(X,Y)$ are evaluated before $\chi_1$.
\end{proof}

\subsubsection{Canonical coordinates near a circular Kepler orbit}
The angle of periapsis used in \eqref{eq:outerdel} ceases to be
defined at a circle. To treat the inner orbit we use its angular
momentum and eccentricity vector. Order the axes so that the principal
circle is positively oriented in the $(1,2)$-plane. Put $X=L^2X_0$,
$Y=L^{-1}Y_0$. The pair $(X_0,Y_0)$ has unit Kepler action by
\eqref{eq:ch-en}. With an auxiliary index $\star$ following $D$,
define the skew array $B$ by
\begin{equation}\label{eq:ch-orbit}
 \begin{aligned}
 B_{ij}&=X_{0i}Y_{0j}-X_{0j}Y_{0i},\quad 1\leqslant i,j\leqslant D,\\
 B_{i\star}&=e_i=\frac{|Y_0|^2X_{0i}-(X_0\cdot Y_0)Y_{0i}}{\mu^2M_{ab}}
                  -\frac{X_{0i}}{|X_0|},\quad 1\leqslant i\leqslant D.
 \end{aligned}
\end{equation}
Thus $e$ is the eccentricity vector and $B_{ij}=(C_{ab})_{ji}$ at $L=1$ for $i,j\leqslant D$.

The bivector $B$ describes the oriented orbit even at zero
eccentricity. Separating the periodic phase from the Liouville form
identifies the reduced bracket needed for the secular calculation.

\begin{lem}\label{lem:ch-orbit}
At $L=1$ the simple unit bivectors $B$ near $B_{12}=1$ parametrize
the oriented inner Kepler orbits near the positively oriented circle.
There is a phase $\ell_0$ of period $2\pi$ and a one-form $\beta$
on this space of orbits such that
\begin{equation}\label{eq:ch-alpha}
 \alpha=Y_0\cdot\dd X_0-2\dd(X_0\cdot Y_0)=\dd\ell_0+\beta(B).
\end{equation}
The Poisson bracket of the symplectic form $\dd\beta$ is given by
\begin{equation}\label{eq:ch-br}
 \{B_{ij},B_{kl}\}
 =\delta_{ik}B_{jl}-\delta_{il}B_{jk}
 -\delta_{jk}B_{il}+\delta_{jl}B_{ik}
\end{equation}
for all indices in $\{1,\ldots,D,\star\}$.
\end{lem}
\begin{proof}
Write $\kappa=\mu^2M_{ab}$ and let $\pr$ denote projection onto the
physical coordinates of $\R^{D+1}$. We identify the energy surface
$L=1$ near the reference circle with the orthonormal frames $(u,v)$
for which $u\wedge v$ is near the reference bivector. Put
$h=u_\star$ and $\sigma=1-v_\star>0$, and set
\[
 \kappa X_0=\pr(\sigma u+h v),\qquad Y_0=\frac{\kappa}{\sigma}\pr v .
\]
Since $(\sigma u+h v)_\star=h$, orthonormality yields
\[
 \kappa|X_0|=\sigma,\qquad X_0\cdot Y_0=h,\qquad
 |Y_0|^2/\kappa^2=2/\sigma-1 .
\]
The last identity is precisely the energy equation at $L=1$.
Conversely, with $\sigma=\kappa|X_0|$ and $h=X_0\cdot Y_0$,
\[
 v=(\sigma Y_0/\kappa,1-\sigma),\qquad
 u=\sigma^{-1}\big((\kappa X_0,h)-h v\big).
\]
Indeed $|v|=1$ by the energy equation, while $(\kappa X_0,h)$ has
component $h$ along $v$ and squared length $\sigma^2+h^2$.
Substitution in \eqref{eq:ch-orbit} yields $B=u\wedge v$, including
$e=v_\star\pr u-u_\star\pr v$. Both maps are analytic at $e=0$.

Choose an analytic orthonormal frame $(\xi,\eta)$ for each nearby $B$,
for instance by orthonormalizing the projections of the first two
coordinate vectors onto its plane. Every frame over $B$ has the form
\[
 u=\xi\cos E+\eta\sin E,\qquad v=-\xi\sin E+\eta\cos E .
\]
Taking the scalar product of $\dd(\sigma u+h v)$ with $v$ yields
$\sigma v\cdot\dd u+\dd h$ and, by the reconstruction formula,
$\sigma Y_0\cdot\dd X_0+v_\star\dd h$. Hence
\[
 \alpha=v\cdot\dd u-\dd h=\dd(E-h)+\eta\cdot\dd \xi .
\]
Since $\partial_E(E-h)=1-v_\star=\sigma>0$, the angle
$\ell_0=E-h$ has period $2\pi$ and \eqref{eq:ch-alpha} holds
with $\beta=\eta\cdot\dd \xi$. The kernel of $\dd\alpha$ on this
regular energy surface is the Kepler line. It contains
$\partial_{\ell_0}$, so $\dd\beta$ is nondegenerate. Moreover
\[
 \alpha(X_{K_i})=\frac{|Y_0|^2}{\mu}
 -2\left(\frac{|Y_0|^2}{\mu}-\frac{\mu M_{ab}}{|X_0|}\right)
 =-2K_i(1)=K_i'(1).
\]
Hence $X_{K_i}=K_i'(1)\partial_{\ell_0}$ and each $B$ labels
exactly one oriented Kepler orbit.

To recover the radial coordinates, write $W=(B_{ij})_{i,j\leqslant D}$ and
$g^2=\sum_{i<j\leqslant D}B_{ij}^2=1-|e|^2$, with $g>0$.
The radial direction turns at the positive rate $g/(\mu|X_0|^2)$.
The unique crossing of $X_{0,2}=0$ with $X_{0,1}>0$ is
\begin{equation}\label{eq:ch-cross}
 \begin{aligned}
 \mathbf{n}&=\frac{W\mathbf e_2}{|W\mathbf e_2|},\quad
 \mathbf{n}^\perp=-\frac{W\mathbf{n}}{g},\quad
 r=\frac{a_1g^2}{1+e\cdot \mathbf{n}},\\
 X_0&=r\mathbf{n},\quad
 Y_0=-\frac{\mu^2M_{ab}}{g}(e\cdot \mathbf{n}^\perp)\mathbf{n}+\frac{g}{r}\mathbf{n}^\perp .
 \end{aligned}
\end{equation}
Indeed $W\mathbf e_2$ spans the intersection of the physical orbit
plane with $X_{0,2}=0$ and has positive first component.
For any unit radial direction $\mathbf n$ in that plane,
\eqref{eq:ch-orbit} yields $1+e\cdot\mathbf n=g^2/(\kappa r)$
and $e\cdot\mathbf n^\perp=-g(Y_0\cdot\mathbf n)/\kappa$.

Finally, the simultaneous rotation of $u,v$ generated by
$A_{kl}\mathbf e_j=\delta_{kj}\mathbf e_l-\delta_{lj}\mathbf e_k$
preserves $v\cdot\dd u$ and has momentum $v\cdot A_{kl}u=B_{kl}$.
Since $\dd(v\cdot\dd u)$ is the pullback of $\dd\beta$, this rotation
induces the Hamiltonian field of $B_{kl}$ on the orbit space.
Differentiating $u_i v_j-u_j v_i$ along it proves \eqref{eq:ch-br},
including the brackets with $B_{i\star}$. At the reference circle
$\{B_{1a},B_{2b}\}=\delta_{ab}$ for $a,b\in\{3,\ldots,D,\star\}$.
\end{proof}

We need Darboux coordinates in which the axial rotations act linearly.
The following parametrization also separates the eccentricity variable
from the transverse variables.

Set $\mathcal J=\{3,\ldots,D,\star\}$, omitting the physical indices if $D=2$. Write $z_a=(x_a+\ii y_a)/\sqrt2$ for $a\in\mathcal J$ and put
\[
 P_z=\sum_{a\in\mathcal J}|z_a|^2,\quad w=\sum_{a\in\mathcal J}z_a^2,\quad
 \beta_0=\frac{1}{2}\sum_{a\in\mathcal J}(y_a\dd x_a-x_a\dd y_a).
\]
In the next formula $P_z$ is a scalar and the bars denote complex conjugation on the real phase space. For analytic continuation the variables $z,\bar z$ are independent. Put
\[
 c_0^2=\frac{1}{2}\left(1-\frac{P_z}{2}+\sqrt{1-P_z+\frac{|w|^2}{4}}\right),\quad
 b_0=\frac{1}{4c_0},\quad a_0=c_0-P_z b_0,\quad c_0(0)=1.
\]
Define $\mathcal B_{\rm K}:z\mapsto B$ by
\begin{equation}\label{eq:ch-biv}
 B_{12}=1-P_z,\quad B_{ab}=2\Im(\bar z_a z_b),\quad
 U_a=B_{1a}+\ii B_{2a}=\sqrt{2}\,(a_0z_a+b_0w\bar z_a).
\end{equation}

We choose the frame in Lemma~\ref{lem:ch-orbit} so that
$\eta\cdot\dd \xi$ pulls back to $\beta_0$. The same choice fixes the
fast phase when we restore the Kepler action.

\begin{lem}\label{lem:kepler}
Formula \eqref{eq:ch-biv} defines a real-analytic chart near the
reference orbit with $\mathcal B_{\rm K}^*\dd\beta=\dd\beta_0$.
The fast phase $\ell$ can be chosen analytically so that
\begin{equation}\label{eq:ch-lio}
 Y\cdot\dd X=L\dd\ell+\beta_0(\sqrt L z)+\dd(2L X_0\cdot Y_0).
\end{equation}
A rotation through $t$ in the principal plane and an orthogonal
transformation $O$ of the transverse physical space act by
\[
 (\ell,L,z)\mapsto
 (\ell+t,L,\e^{\ii t}\widetilde O z),\quad
 \widetilde O=O\oplus 1
\]
with the last component corresponding to $\star$.
\end{lem}

\begin{proof}
Let $Z=(x\ \ y)$ have columns $x,y\in\R^{D-1}$ and put
\[
 J=\begin{pmatrix}0&1\\-1&0\end{pmatrix},\qquad
 T=Z^\top Z-P_z I=\begin{pmatrix}\Re w&\Im w\\ \Im w&-\Re w\end{pmatrix}.
\]
Here $I$ denotes the two-dimensional identity. Define
\[
 A=\sqrt{1-P_z+|w|^2/4}\,I+\tfrac12 T,\qquad
 R=\frac{I+A}{2c_0},\qquad
 F=(\xi\ \ \eta)=\begin{pmatrix}A\\ ZJR\end{pmatrix}.
\]
Since $T^2=|w|^2 I$, we have $\det A=1-P_z$ and
$\det(I+A)=4c_0^2$, so $\det R=1$. Moreover
\[
 J^\top Z^\top ZJ=P_zI-T=(I-A)(I+\operatorname{adj}A),
 \qquad (P_zI-T)R=2c_0(I-A).
\]
Consequently $F^\top F=A^2+R(P_zI-T)R=I$.
The top and bottom diagonal blocks of $FJF^\top$ are
$(1-P_z)J$ and $ZJZ^\top$, respectively. Its upper right block is
\[
 A\,\operatorname{adj}(R) Z^\top
 =\frac{A+(1-P_z)I}{2c_0}Z^\top
 =(a_0 I+b_0 T)Z^\top .
\]
These are exactly the components in \eqref{eq:ch-biv}.
Since $U_a=B_{1a}+\ii B_{2a}=\sqrt2z_a+\mathcal O(|z|^3)$
in that formula, the map to the $2(D-1)$-dimensional space of
oriented planes is locally invertible.

Write $[A,\dd A]=A\dd A-(\dd A)A$. Taking the skew part of
$F^\top\dd F$ and using $\det(JR)=1$, we obtain
\[
 2 F^\top\dd F
 =[A,\dd A]+Z^\top\dd Z-(\dd Z)^\top Z+2c_0[I-A,\dd R].
\]
Indeed, congruence by $JR$ fixes every skew two-by-two matrix,
and $R(P_zI-T)=2c_0(I-A)$. Since $R=(I+A)/(2c_0)$, the two
commutators cancel. The $(2,1)$ entry now reads
$\eta\cdot\dd \xi=(y\cdot\dd x-x\cdot\dd y)/2=\beta_0$.
This proves the assertion about $\dd\beta$.

Use this frame to define $\ell=\ell_0$ in \eqref{eq:ch-alpha}.
Restoring $L$ yields
\begin{align*}
 Y\cdot\dd X
 &= L Y_0\cdot\dd X_0+2(X_0\cdot Y_0)\dd L\\
 &= L(\dd\ell+\beta_0(z))+\dd(2L X_0\cdot Y_0).
\end{align*}
The terms containing $\dd L$ cancel in $\beta_0(\sqrt L z)$, proving
\eqref{eq:ch-lio}. By \eqref{eq:ch-biv} the stated physical
transformations send $z$ to $\e^{\ii t}\widetilde O z$.
They preserve $\alpha$ and $\beta_0$, hence also $\dd\ell$.
The resulting translation of $\ell$ is $t$, as one sees on
the circle $z=0$.
\end{proof}

We now absorb the factor $\sqrt L$ in \eqref{eq:ch-lio} into $z$.
In these canonical coordinates $B=\mathcal B_{\rm K}(z/\sqrt L)$,
so \eqref{eq:ch-biv} applies directly when $L=1$. In \eqref{eq:ch-orbit},
$e$ is the eccentricity vector of the scaled orbit. For physical indices
$B_{ij}=(C_{ab})_{ji}/L$, so \eqref{eq:ch-moment} determines the
angular momentum components in these coordinates.

\subsection{The double average and the secular Hessian}\label{sec:avg}

The inner Kepler energy \eqref{eq:ch-en} depends only on $L$. We
recover the twist in the other $D-1$ actions by averaging the
quadrupole interaction over the inner and outer fast angles. At the
first splitting the only fast exterior angle is the mean anomaly, so we
retain the action $G_o$ conjugate to the argument of periapsis.

\subsubsection{The quadrupole term}
Subtracting the potential of the merged mass removes the monopole, and
the choice of center of mass cancels the dipole. In the scaled
Hamiltonian the first surviving term has order $\lambda^3$.

For each companion $j$ of the merged body write
\[
 s_j=q_j-q_c,\quad r_j=|s_j|,\quad \mathbf{n}_j=\frac{s_j}{r_j},\quad
 \rho_a=\frac{m_b}{M_{ab}},\quad \rho_b=\frac{m_a}{M_{ab}} .
\]
Thus $q_a=q_c+\rho_a x$, $q_b=q_c-\rho_b x$,
$m_a\rho_a-m_b\rho_b=0$ and $m_a\rho_a^2+m_b\rho_b^2=\mu$.
Before the change of frame the difference of the external potentials,
divided by $\lambda$, is
\[
 -\lambda^{-1}\sum_jm_j
 \left(\frac{m_a}{|s_j-\rho_a\lambda^2 X|}
             +\frac{m_b}{|s_j+\rho_b\lambda^2 X|}-\frac{M_{ab}}{r_j}\right).
\]
Since $\partial_s^2|s|^{-1}=|s|^{-3}(3\mathbf{n}\mathbf{n}^\top-\mathrm{Id})$,
$\mathbf{n}=s/|s|$, this difference is $\lambda^3 V+\mathcal{O}(\lambda^5)$, where
\begin{equation}\label{eq:secular-V}
 V=-\frac{\mu}{2}\sum_j\frac{m_j}{r_j^3}
       \big(3(\mathbf{n}_j\cdot X)^2-|X|^2\big).
\end{equation}
The estimate is uniform on a smaller complex neighborhood of the
product of the exterior torus and the inner circle. Indeed, $r_j$
has a positive minimum on the real torus and $X$ is bounded. In the chart of
Section~\ref{sec:chart}, the change of frame and the correction of the
symplectic form change $V$ by $\mathcal{O}(\lambda)$. At the inductive steps
the outer actions also vary by $\mathcal{O}(\lambda)$. Thus the coefficient of
$\lambda^3$ is evaluated on the exterior torus and the unperturbed inner
Kepler orbit. At the first step we retain both outer actions.

Let $\avg{\cdot}_o$ denote normalized Haar average over the outer angles
at the inductive steps and average over the outer mean anomaly $\ell_o$
alone at the first step. Put
\[
 C_*=\avg{\sum_jm_jr_j^{-3}}_o,\quad
 T_o=\avg{\sum_jm_jr_j^{-3}
                   (3\mathbf{n}_j\mathbf{n}_j^\top-\mathrm{Id})}_o .
\]
Let $\mathscr B$ consist of the coordinate two-planes and, in odd
dimension, the remaining line. For $A\in\mathscr B$, write
$m_A=\dim A$ and let $\pr_A$ denote orthogonal projection onto $A$.
At each subsequent step, rotations in the coordinate planes of $\R^s$
act by translations of the outer angles and preserve Haar measure.
The symmetric matrix $T_o$ commutes with these rotations. It is therefore
scalar on each block of $\R^s$, with no mixed terms between blocks.
All $\mathbf n_j$ have zero projection onto any added directions. Thus
\begin{equation}\label{eq:tidal-u}
 \begin{aligned}
 T_o|_A&=t_A\,\mathrm{Id}_A,\quad t_A=-C_*+u_A,\\
 u_A&=\frac{3}{m_A}\avg{\sum_jm_j r_j^{-3}
                       |\pr_A \mathbf{n}_j|^2}_o,\quad
 \sum_{A\in\mathscr B}m_Au_A=3C_* .
 \end{aligned}
\end{equation}
For every block $A$ in $\R^s$, $u_A>0$. Indeed, $u_A=0$ would force
all outer positions to have the same projection onto $A$, hence zero projection
by the center of mass condition, contrary to the span hypothesis.

At the first step let $m_j$ be the mass of the sole outer companion,
$\mu_o=M_{ab}m_j/(M_{ab}+m_j)$, and let $a_o,e_o,f_o$ be the outer semimajor axis,
eccentricity and true anomaly, respectively. Then
\[
 a_o=\frac{L_o^2}{\mu_o^2(M_{ab}+m_j)},\quad
 1-e_o^2=\frac{G_o^2}{L_o^2},\quad
 r_j^{-3}\dd\ell_o
  =\frac{1+e_o\cos f_o}{a_o^3(1-e_o^2)^{3/2}}\dd f_o .
\]
In orthonormal axes of the outer ellipse,
$\mathbf{n}_j=(\cos f_o,\sin f_o)$ up to sign.
The mean of $(1+e_o\cos f_o)\mathbf{n}_j\mathbf{n}_j^\top$ in $f_o$ is
$\frac{1}{2}\mathrm{Id}$ on its plane. Thus \eqref{eq:tidal-u} still holds
at each fixed outer argument of periapsis $g_o$, and
\begin{equation}\label{eq:secular-co}
 C_*=\frac{m_j\mu_o^6(M_{ab}+m_j)^3}{L_o^3G_o^3},\quad
 u_A=\frac32 C_*,\quad u_{A'}=0 .
\end{equation}
Here $A$ is the outer orbital plane and $A'$ is any added block.

For the inner ellipse put $\epsilon=|e|$ and use orthonormal axes
$v_1,v_2$ with $e=\epsilon v_1$. In terms of eccentric anomaly $E'$,
\[
 X=a_L\big((\cos E'-\epsilon)v_1+
          \sqrt{1-\epsilon^2}\sin E'\,v_2\big),\quad
 \dd\ell=(1-\epsilon\cos E')\dd E' .
\]
Here $\ell$ and the mean anomaly differ by a constant along a fixed
ellipse since both increase at the rate $K_i'(L)$ for the
unscaled Kepler flow. Writing
$\avg{\cdot}_{E'}$ for the uniform average in $E'$, we find
\begin{align*}
 \avg{(\cos E'-\epsilon)^2(1-\epsilon\cos E')}_{E'}
 &=\frac{1}{2}+2\epsilon^2,\\
 (1-\epsilon^2)\avg{\sin^2 E'(1-\epsilon\cos E')}_{E'}
 &=\frac{1-\epsilon^2}{2}.
\end{align*}
The mixed term has zero average because it is odd in $E'$. With $\Pi$ the orthogonal projection onto the ellipse
plane and $W=(B_{ij})_{1\leqslant i,j\leqslant D}$, we obtain
\[
 \avg{XX^\top}_\ell
 =\frac{a_L^2}{2}\big((1-\epsilon^2)\Pi+5ee^\top\big),
 \quad WW^{\top}=(1-\epsilon^2)\Pi .
\]
Both identities extend through $\epsilon=0$. Denote by $t_i$ the
eigenvalue of $T_o$ on the block containing coordinate $i$. For the
canonical complex variable $z$, the bivector in the next formula is
$B=\mathcal B_{\rm K}(z/\sqrt L)$. We have obtained
\begin{equation}\label{eq:secular-Q}
 \begin{aligned}
 \overline V&=\avg{\avg{V}_o}_\ell
      =-\frac{\mu}{2}\tr(T_o\avg{XX^\top}_\ell)
      =-\frac{\mu a_L^2}{4} Q\left(\frac{z}{\sqrt L}\right),\\
 Q&=\sum_{i=1}^D t_i
       \left(\sum_{j=1}^D B_{ij}^2+5B_{i\star}^2\right).
 \end{aligned}
\end{equation}

\subsubsection{Axial symmetries and finite resonances}
The two circular modes of a transverse plane have the same quadratic
frequency. Their opposite rotation weights restrict the resonant
monomials that can occur in the average.

When the dimension increases by two, the new plane is the principal
plane $A_0$. Otherwise we take the plane in $\R^s$ for which $t_{A_0}$
is positive and strictly larger than every other block value.
This condition follows from \eqref{eq:secular-co} at the first
splitting and is imposed inductively thereafter. We label the
principal axes $1,2$ and write $c=t_{A_0}$ throughout this section. Set
\[
 \mathscr B'=\mathscr B\setminus\{A_0\},\quad
 s_\star=3c,\quad s_A=t_A-c,\quad A\in\mathscr B'.
\]
For a plane $A$ with ordered axes $a,b$ introduce the circular variables
\begin{equation}\label{eq:secular-circular}
 z_{A\pm}=\frac{z_a\pm\ii z_b}{\sqrt2},\quad
 I_A=|z_{A+}|^2+|z_{A-}|^2,\quad
 J_A=|z_{A+}|^2-|z_{A-}|^2 .
\end{equation}
For a line $A=\R e_a$ put $I_A=|z_a|^2$, $J_A=0$.
Write $E=|z_\star|^2$ for the eccentricity action. The change
\eqref{eq:secular-circular} of complex coordinates is unitary. In these
coordinates $I$ denotes the vector of the $D-1$ individual actions
$I_j=|z_j|^2$, including $E$. Thus $z_j=\sqrt{I_j}\,\e^{-\ii\phi_j}$
on $I_j>0$ and the slow Liouville form is $\sum_j I_j\dd\phi_j$.
For this sign convention the contribution of a transverse plane
with axes $a,b$ to the inner momentum is
\[
 LB_{ab}=2\Im(\bar z_a z_b)=-J_A,\quad
 LB_{12}=L-\sum_j I_j .
\]
The second formula is the principal component. These identities
determine the rotation weights of the individual angles.

At $L=1$ put $S_a=\sum_{j=1,\ldots,D,\star}B_{aj}^2$.
Each squared component of $B$ occurs twice in $\sum_a S_a=2$.
Thus $\sum_{a=1}^D(S_a+4B_{a\star}^2)=2+3S_\star$, and
\eqref{eq:secular-Q} becomes
\begin{equation}\label{eq:secular-exact}
 Q=2c+3cS_\star+
        \sum_{A\in\mathscr B'} s_A\sum_{a\in A}
                         (S_a+4B_{a\star}^2).
\end{equation}
Here $a\in A$ ranges over the coordinate axes of $A$. The quadratic
part of $Q$ is
\[
 Q_2=6c E+2\sum_{A\in\mathscr B'}s_A I_A .
\]
For the normalization through degree six we require only
\begin{equation}\label{eq:secular-NR}
 t_A\ne t_B\qquad(A,B\in\mathscr B',\ A\ne B).
\end{equation}
Indeed, if the principal plane lies in $\R^s$, then $c>0$ is the unique
maximum of the $t_A$. If the plane is new, all transverse blocks lie
in $\R^s$ and $c=-C_*<0$ is a strict minimum. Thus
\begin{equation}\label{eq:secular-planes}
 s_\star s_A<0,\qquad s_A-s_B=u_A-u_B
 \qquad(A,B\in\mathscr B').
\end{equation}
At the first splitting there is at most one transverse block.
We show that the symmetries of the average reduce every nonzero
divisor through degree six to $4\ii$ times a difference of two frequencies.
\begin{lem}\label{lem:secular-NF}
Suppose \eqref{eq:secular-NR} holds. In a
neighborhood of $z=0$ there is a real-analytic canonical transformation
that commutes with the axial rotations and preserves the fast actions.
The transformed $\overline V$ equals $A+\mathcal{O}(|z|^8)$, where
\begin{equation}\label{eq:secular-A}
 A(I,L;L_o,G_o)=-\frac{\mu a_L^2}{4}\,\widehat Q\left(\frac{I}{L}\right).
\end{equation}
The last two arguments occur only at the first step. The polynomial
$\widehat Q$ has degree at most three in the actions.
At $L=1$ its expansion at $I=0$ is
\begin{equation}\label{eq:secular-four}
 \begin{aligned}
 \widehat Q(I)={}&2c+3c(2E-E^2)\\
 &+\sum_{A\in\mathscr B'}s_A
       (2I_A-I_A^2+J_A^2+8I_AE)+\mathcal{O}(|I|^3).
 \end{aligned}
\end{equation}
The change in $z$ is $\mathcal{O}(|z|^3)$ and the change in $\ell$ is
$\mathcal{O}(|z|^4)$. The transformation leaves the outer variables fixed.
\end{lem}

\begin{proof}
A principal rotation by $t$ acts by $z\mapsto\e^{\ii t}z$. A transverse
rotation by $t$ on the plane $A$ acts by
$z_{A\pm}\mapsto\e^{\pm\ii t}z_{A\pm}$. Formula \eqref{eq:secular-Q}
is invariant under these rotations, including at the first step by
\eqref{eq:secular-co}. Every monomial $z^\alpha\bar z^\beta$ occurring
in $Q$ therefore has $m=\alpha-\beta$ satisfying
\[
 \sum_jm_j=0,\quad m_{A+}=m_{A-},\quad\dim A=2.
\]
In particular all degrees are even. On a transverse line $A=\R e_a$,
reflection sends $z_a$ to $-z_a$ and fixes the other variables.
Indeed, the expressions in \eqref{eq:ch-biv} transform by the
corresponding reflection of the axes, and every entry in
\eqref{eq:secular-exact} is a sum of squares. Thus $m_a$ is even.

Put $k_A=\sum_{j\in A}m_j$ for the circular modes in each
transverse block and $k_\star=m_\star$. The $k_A$ are even, and
so is $k_\star$ since their total sum is zero. Through degree seven,
$\sum_A |k_A|\leqslant 7$, with $\star$ included in the sum.
The positive and negative parts of $k/2$ therefore have the same
integer mass, at most one. If $k\ne0$, then $k=2(e_A-e_B)$ for
distinct indices $A,B$, and $\{z_j,\bar z_l\}=-\ii\delta_{jl}$ yields
\[
 \{Q_2,z^\alpha\bar z^\beta\}
 =2\ii\Big(\sum_C k_Cs_C\Big)z^\alpha\bar z^\beta
 =4\ii(s_A-s_B)z^\alpha\bar z^\beta .
\]
This divisor is nonzero by \eqref{eq:secular-NR} and
\eqref{eq:secular-planes}. If $k=0$, equality of the two weights on
each plane implies $m=0$. Hence the kernel on invariant polynomials
through degree seven consists precisely of polynomials in the actions.

At $L=1$, let $F_j$ be the degree-$j$ term of $Q$ after the
preceding changes, and let $\mathcal P F_j$ be its average over
the independent phases of $z$. For $j=4$ and then $j=6$, we solve
$\{Q_2,\chi_j\}=\mathcal P F_j-F_j$ by dividing the nonresonant
coefficients by the displayed divisors and setting $\mathcal P\chi_j=0$.
The divisors for conjugate monomials are opposite, purely imaginary
numbers. Hence $\chi_j$ is real on the real domain and has the same
rotation and reflection symmetries. For a homogeneous term $F_i$,
$\{F_i,\chi_j\}$ has degree $i+j-2$ whenever nonzero. In particular
\[
 (Q_2+F_j)\circ\Phi_{\chi_j}^1
 =Q_2+F_j+\{Q_2,\chi_j\}+\mathcal{O}(|z|^{2j-2})
 =Q_2+\mathcal P F_j+\mathcal{O}(|z|^{2j-2}).
\]
Indeed, both $\{F_j,\chi_j\}$ and $\{\{Q_2,\chi_j\},\chi_j\}$
have degree $2j-2$ when nonzero. The integral remainder in
\eqref{eq:nf-lie} has the same bound since the flow fixes the origin.
Brackets with terms of degrees $i>2$ contribute only above degree $j$.
Both time-one maps are defined on a smaller neighborhood and
preserve the symmetries. Odd degrees are absent throughout, so the
remainder after the second map is of order eight.

For general $L$ we lift the generator to $L\chi_j(z/\sqrt L)$,
with conjugate arguments understood. The two factors $L^{-1/2}$
in its slow bracket with a function of $z/\sqrt L$ cancel the factor
$L$. By homogeneity, the generator has the form
$L^{1-j/2}\chi_j(z)$. Independence of $\ell$ preserves $L$, while
its $L$-derivative is $\mathcal{O}(|z|^j)$ and the displacement of $z$ is
$\mathcal{O}(|z|^{j-1})$. At the first splitting all the coefficients
$t_A$ are constant multiples of $C_*$ by \eqref{eq:secular-co}.
If the preceding generators are independent of $L_o,G_o$, this
common factor persists in $F_j$ and cancels against the same factor
in the divisors. Induction shows that all generators are independent
of the outer actions and angles. The remainder is uniform on a
smaller fixed neighborhood of the reference actions.

For the quartic calculation we set $L=1$ and return to the original
transverse coordinates. Both $P_z=\sum_{a\in\mathcal J}|z_a|^2$ and
$w=\sum_{a\in\mathcal J}z_a^2$ include $\star$.
For $a\in\mathcal J$ put $D_a=\Rea(w\bar z_a^2)$.
By \eqref{eq:ch-biv},
\[
 S_a=|U_a|^2+\sum_{b\in\mathcal J}B_{ab}^2
    =2|a_0z_a+b_0w\bar z_a|^2+2P_z|z_a|^2-2D_a .
\]
Using $a_0^2-b_0^2|w|^2=1-P_z$ and $4b_0(a_0+P_z b_0)=1$, we obtain
\[
 S_a=2|z_a|^2-D_a+4b_0^2\bigl(|w|^2|z_a|^2-P_zD_a\bigr).
\]
Since $|w|\leqslant P_z$ and $b_0$ is bounded near zero, the last term
is $\mathcal O(P_z^2|z_a|^2)=\mathcal O(|z|^6)$.
On a plane $w_A=\sum_{a\in A}z_a^2=2z_{A+}z_{A-}$, whereas on a line
$w_A=z_a^2$. In either case $|w_A|^2=I_A^2-J_A^2$. Independence
of the circular phases implies
\[
 \mathcal P\Rea(w\bar w_A)=I_A^2-J_A^2,\quad
 \mathcal P\Rea(w\bar z_\star^2)=E^2,\quad
 \mathcal P\sum_{a\in A}B_{a\star}^2=2I_A E .
\]
The last identity follows by averaging
$\sum_{a\in A}B_{a\star}^2=2I_AE-2\Rea(\bar w_A z_\star^2)$.
Since the cubic term is zero, the quartic normal form is the phase
average of the quartic term itself. Substitution into
\eqref{eq:secular-exact} yields \eqref{eq:secular-four}.
\end{proof}

More generally, for an integer $P\geqslant4$, suppose
$\sum_{A\in\mathscr B'}k_A(s_A-3c)\ne0$ whenever
$k\in\Z^{\mathscr B'}$ and $0<|k|_1\leqslant P$.
Eliminating $k_\star$ by the zero sum of the weights shows that
every resonant monomial through degree $P$ is a monomial in the
actions. Repeating the same homological equation at each even degree
through $P$ yields a polynomial of degree at most $\lfloor P/2\rfloor$
in the actions and a remainder $\mathcal O(|z|^{P+1})$.

\subsubsection{The two twist conditions}

We need the inner Hessian to select the slow frequencies. At the first
splitting $K_o(L_o)$ is independent of $G_o$, so we must also
check the augmented Hessian in $(I,G_o)$. Both tests involve only the
expansion \eqref{eq:secular-four} at the circular orbit.

\begin{lem}\label{lem:secular-twist}
For the principal plane chosen above, $A_{II}$ is invertible at
$I=0$, $L=1$. At the first splitting, with $G_o=1$ and $L_o=L_o^*>1$,
the Hessian of $A$ in $(I,G_o)$ is also invertible at this point.
Both conclusions persist for $I$ small and positive and $L$ near $1$,
allowing the outer actions to vary near $(L_o^*,1)$ at the first splitting.
\end{lem}

\begin{proof}
On each transverse plane the change from individual circular actions
to $(I_A,J_A)$ has determinant $-2$. A transverse line contributes
only $I_A$. In the order $((I_A)_A,E,(J_A)_{\dim A=2})$, the Hessian
of $\widehat Q$ at $I=0$ is, by \eqref{eq:secular-four},
\[
 \begin{pmatrix}
 -2\diag(s_A)&8s&0\\
 8s^\top&-6c&0\\
 0&0&2\diag_{\dim A=2}(s_A)
 \end{pmatrix},\quad s=(s_A)_{A\in\mathscr B'} .
\]
For a new principal plane, $c=-C_*<0$ and $s_A=u_A>0$ on every
transverse block. Otherwise $c>0$ and each $s_A<0$. Thus the
diagonal blocks in $I_A$ and $J_A$ are invertible whenever present.
Eliminating the $I_A$ variables leaves the Schur complement
\[
 S=-6c-(8s)^\top(-2\diag(s_A))^{-1}(8s)
   =-6c+32\sum_{A\in\mathscr B'}s_A.
\]
The two terms on the right have the same sign when the sum is
nonempty. For an empty sum we have $S=-6c\ne0$. Since the prefactor
in \eqref{eq:secular-A} is $-\mu a_1^2/4\ne0$ at $L=1$, it follows
that $A_{II}$ is invertible at the stated center.

At the first splitting we factor out
\[
 \kappa=-\frac{\mu a_1^2}{4}\,
             \frac{m_j\mu_o^6(M_{ab}+m_j)^3}{(L_o^*)^3}.
\]
By \eqref{eq:secular-co} the remaining Hessian is that of
$G_o^{-3}\widehat Q(I)|_{C_*=1}$ at $(0,1)$.
The mixed column is $-3$ times the linear coefficient in $I$
and the $G_o,G_o$ entry is $24c$ with $C_*=1$. For $D=2,3$ one has
$c=1/2$ and, in dimension three, $s_A=-3/2$. The respective orders
are $(E,G_o)$ and $(I_A,E,G_o)$. Hence
\[
 H_2=\begin{pmatrix}-3&-9\\-9&12\end{pmatrix},\quad
 H_3=\begin{pmatrix}3&-12&9\\-12&-3&-9\\9&-9&12\end{pmatrix},
\]
\[
 \det H_2=-117,\quad \det H_3=108,\quad
 \det\begin{pmatrix}3&-12\\-12&-3\end{pmatrix}=-153 .
\]
For $D=4$ one has $c=-1$, $s_A=3/2$. In the order $(I_A,E,G_o,J_A)$
and in the order $(I_{A+},I_{A-},E,G_o)$ one obtains, respectively,
\[
 H_4=\begin{pmatrix}-3&12&-9\\12&6&18\\-9&18&-24\end{pmatrix}
          \oplus(3),\quad
 \widetilde H_4=
 \begin{pmatrix}
  0&-6&12&-9\\
  -6&0&12&-9\\
  12&12&6&18\\
  -9&-9&18&-24
 \end{pmatrix}.
\]
The two matrices are related by
\[
 \widetilde H_4=B^\top H_4B,\quad
 B=\begin{pmatrix}1&1&0&0\\0&0&1&0\\0&0&0&1\\1&-1&0&0\end{pmatrix},
 \quad|\det B|=2 .
\]
Thus $\det H_4=1458$ and $\det \widetilde H_4=4\det H_4=5832$.
Restoring $\kappa$ multiplies the determinant in dimension $D$ by
$\kappa^D$. Since $\kappa\ne0$, all three augmented Hessians are
invertible. Continuity preserves invertibility near the reference actions.
\end{proof}

\subsection{A finite normal form on the angular momentum section}\label{sec:nf}

Lemma~\ref{lem:secular-twist} controls the slow block at the circular
orbit. To apply Theorem~\ref{thm:local} we need an estimate for the
inverse of the full Hessian and a remainder small in comparison with
the losses in that estimate. We keep the outer system of $N_o$
bodies fixed throughout the normalization.

Let $D$ be the spatial dimension after the splitting, $d=d(N_o+1,D)$
the number of actions on the new section and $l=D-1$. The $l$ slow
actions $I=(I_1,\ldots,I_l)$ correspond to the individual circular
components, the transverse line when present, and the eccentricity
variable. We denote their conjugate angles by $\phi$.
To use polar coordinates while retaining the twist at the origin,
we take
\begin{equation}\label{eq:nf-scales}
 \lambda=\eta^8,\quad h=\eta^2,\quad \rho=\eta^3,\quad
 I_*=hb,\quad b\in\mathcal B\Subset(0,\infty)^l ,
\end{equation}
where $\mathcal B$ is a fixed closed box with nonempty interior.
For $N_o=2$ start at a noncircular exterior ellipse with $L_o=L_o^*>1$,
$G_o=1$. The order of the conjugate variables in the final chart is
\begin{equation}\label{eq:nf-chart}
\begin{aligned}
 N_o=2:\quad
 &x=(\ell,\ell_o,\phi,g_o),\quad \mathsf{p}=(L,Y_1,I,Y_2),\\
 &Y_1=(L_o-L_o^*)/\lambda,\quad Y_2=(G_o-1)/\lambda,\\
 &\mathsf{p}_*=(1,0,I_*,0),\\[2pt]
 N_o\geqslant 3:\quad
 &x=(\ell,\theta,\phi),\quad \mathsf{p}=(L,Y_o,I),\\
 &Y_o=P/\lambda,\quad \mathsf{p}_*=(1,0,I_*).
\end{aligned}
\end{equation}
Here $\ell$ is the inner Kepler angle and $(\theta,P)$ are the
exterior coordinates at the previously constructed torus. The
Hamiltonian and symplectic form are both divided by $\lambda$.
In \eqref{eq:nf-scales}, $h$ sets the size of the slow actions
and $\rho$ the radius of their complex neighborhood. The constants
$C_{\mathsf K}$ may depend on the fixed outer system, the masses,
the analytic domains, the admissible set of centers and the normalization
orders. The center is chosen in the interior of any prescribed subbox
with nonempty interior and is then fixed as $\lambda$ tends to zero.

Successive averaging over the inner and outer fast angles avoids
divisors involving both sets of frequencies. For the slow angles we
separate the resonant modes of $A_I(0)$ and use the twist to remove
them at the next order in $h$.

\begin{prop}\label{prop:nf}
Fix an integer $\mathsf{K}\geqslant 5$. With the principal
plane chosen as in Section~\ref{sec:avg}, suppose that
\eqref{eq:secular-NR} holds.
For $N_o\geqslant3$ assume that the exterior torus has Diophantine
frequency $\Omega$, an equivariant real-analytic symplectic chart and an invertible
averaged twist matrix $\overline A_o$ as in Section~\ref{sec:split}.
There exists a center $b\in\operatorname{int}\mathcal B$ such that
for every sufficiently small $\lambda>0$ there are real-analytic canonical coordinates
\eqref{eq:nf-chart} in which, up to an additive constant,
\[
 \mathcal H_\lambda(x,\mathsf{p})=F_\lambda(\mathsf{p})+R_\lambda(x,\mathsf{p}).
\]
The chart is equivariant under the independent plane rotations.
There exists $s_0>0$ independent of $\lambda$ such that on
$|\Im x|_\infty<s_0$, $|\mathsf{p}-\mathsf{p}_*|_\infty<4\lambda^{12}$ we have
\begin{equation}\label{eq:nf-bounds}
\begin{aligned}
 \norm{\nabla F_\lambda}+\norm{F_\lambda''}+\norm{F_\lambda'''}
 &\leqslant C_{\mathsf{K}}\lambda^{-3},\\
 \norm{(F_\lambda'')^{-1}}&\leqslant C_{\mathsf{K}}\lambda^{-5},\quad
 \norm{R_\lambda}\leqslant C_{\mathsf{K}}\lambda^{\mathsf{K}} .
\end{aligned}
\end{equation}
The norms in \eqref{eq:nf-bounds} are supremum norms with operator
norms on the derivatives.
\end{prop}

\begin{proof}
In canonical coordinates we use
$\{f,g\}=\partial_x f\cdot\partial_{\mathsf{p}} g-\partial_{\mathsf{p}} f\cdot\partial_x g$.
For the Hamiltonian flow $\Phi_\chi^t$ we have
$\partial_t(f\circ\Phi_\chi^t)=\{f,\chi\}\circ\Phi_\chi^t$. Integrating twice,
we obtain
\begin{equation}\label{eq:nf-lie}
 f\circ\Phi_\chi^1=f+\{f,\chi\}
 +\int_0^1(1-t)\{\{f,\chi\},\chi\}\circ\Phi_\chi^t\,dt .
\end{equation}

\step{1}{Normalization on the exterior torus}
For $N_o\geqslant3$, the quadratic part of \eqref{eq:old-chart} may
depend on the exterior angles. We normalize the exterior Hamiltonian
before rescaling. At degree $j\geqslant2$ in $P$, let
$B_j(\theta,P)$ be the current homogeneous term and define
\[
 S_j(\theta,P)=
 \sum_{k\ne0}\frac{(B_j)_k(P)}{\ii k\cdot\Omega}
                       \e^{\ii k\cdot\theta},
 \quad
 \Omega\cdot\partial_\theta S_j=B_j-\avg{B_j}_\theta .
\]
All angle averages use normalized Haar measure. For $0<\sigma<s$,
the Diophantine bound $|k\cdot\Omega|\geqslant\gamma_o |k|_1^{-\tau_o}$
bounds the norm of the zero-mean inverse of
$\Omega\cdot\partial_\theta$ from width $s$ to $s-\sigma$ by
$\gamma_o^{-1}\sum_{k\ne0}|k|_1^{\tau_o}\e^{-\sigma|k|_1}$.
The cancellation at degree $j$ follows from
\[
 B_j+\{\Omega\cdot P,S_j\}=
 B_j-\Omega\cdot\partial_\theta S_j=\avg{B_j}_\theta .
\]
The time-one map of $S_j$ changes $\theta$ by $\mathcal{O}(|P|^{j-1})$ and $P$ by
$\mathcal{O}(|P|^j)$. Since a bracket of two terms of degrees $i,j$ has degree at
least $i+j-1$, the transformation replaces $B_j$ by its average and
preserves all preceding degrees. Repeating this for $j=2,\ldots,\mathsf{K}$,
we arrive at
\[
 H_o=c+\Omega\cdot P+\sum_{j=2}^{\mathsf{K}} P_j(P)+\mathcal{O}(|P|^{\mathsf{K}+1}),\quad
 P_2(P)=\frac{1}{2} P^\top\overline A_o P .
\]
Here $P_j$ is a homogeneous polynomial of degree $j$.
Each generator is invariant under the exterior angular translations
by uniqueness of the zero-mean solution. Its flow therefore preserves
the angular momentum components. The displacement estimates show
that it also fixes $P=0$ pointwise.

We now apply Lemmas~\ref{lem:frame} and~\ref{lem:kepler}. Since the
frame correction preserves $P$ and $L$, all dependence of the
exterior Hamiltonian on the angles is confined to its remainder.
After division by $\lambda$ this remainder is bounded by
\[
 \lambda^{-1}C_{\mathsf{K}}|P|^{\mathsf{K}+1}
 \leqslant C_{\mathsf{K}}\lambda^{\mathsf{K}},\quad P=\lambda Y_o,\quad |Y_o|\leqslant 1.
\]

At the first splitting, $N_o=2$, the exterior Hamiltonian is already
integrable, and the frame correction preserves $L_o,G_o,L$.
We leave $L_o,G_o$ unscaled until the slow averaging is complete.
The Poisson bracket for the scaled symplectic form is then
\[
 \{f,g\}=\{f,g\}_{(X,Y)}+
 \lambda\{f,g\}_{(\ell_o,g_o,L_o,G_o)},
\]
where both brackets on the right are canonical.

\step{2}{The two sets of fast angles}
Before introducing polar coordinates for the slow variables, put
\begin{equation}\label{eq:nf-integrable}
 F_{\rm f}=\lambda^{-3}K_i(L)+
 \begin{cases}
   \lambda^{-1}K_o(L_o),& N_o=2,\\
   \displaystyle\Omega\cdot Y_o+
          \sum_{j=1}^{\mathsf{K}-1}\lambda^jP_{j+1}(Y_o),& N_o\geqslant 3 .
 \end{cases}
\end{equation}
Denote the exterior fast angles by $\vartheta_o=\ell_o$ if $N_o=2$
and $\vartheta_o=\theta$ otherwise. The leading exterior frequency is
$\omega_o=K_o'(L_o)$ in the first case and $\omega_o=\Omega$ in the
second. After subtraction of \eqref{eq:nf-integrable} and an additive
constant, the Hamiltonian is analytic in $\lambda$ at zero. Indeed,
the implicit rotation in \eqref{eq:ch-align} depends analytically on
$\lambda$. In Lemma~\ref{lem:frame} the numerator of $\alpha_\lambda$
vanishes to second order, and the inverse of $\Omega_t$ has a
convergent expansion at $\lambda=0$ uniform for $0\leqslant t\leqslant1$.
The correcting flow is therefore analytic in $\lambda$.
Before division by $\lambda$ the exterior remainder is
$\mathcal O(\lambda^{\mathsf K+1})$ by Step~1. The expansion
\eqref{eq:secular-V} is analytic on a fixed complex neighborhood
of the exterior torus and inner circle, with the constant and
dipole terms canceled. It follows
that, on a smaller fixed neighborhood,
\[
 \mathcal H_\lambda
 =F_{\rm f}+\sum_{j=3}^{\mathsf{K}-1}\lambda^j B_j^*+\mathcal{O}(\lambda^{\mathsf{K}}),
 \quad B_3^*=V ,
\]
where $V$ is the quadrupole term. For $N_o\geqslant 3$ the coefficient $V$ is
evaluated on the exterior torus, which the transformation of Step~1
fixes pointwise.

For $3\leqslant j\leqslant\mathsf{K}-1$, let $B$ be the current
coefficient of $\lambda^j$ outside $F_{\rm f}$. We apply successively
the time-one flows generated by $\lambda^{j+3}S$ and $\lambda^j T$, where
\begin{equation}\label{eq:nf-fast}
\begin{aligned}
 K_i'(L)\partial_\ell S&=B-\avg{B}_\ell,
 &\avg{S}_\ell&=0,\\
 \omega_o\cdot\partial_{\vartheta_o}T
 &=\avg{B}_\ell-\avg{B}_{\ell,\vartheta_o},
 &\avg{T}_{\vartheta_o}&=0,\quad \partial_\ell T=0.
\end{aligned}
\end{equation}
On smaller fixed domains $K_i'$ and, at the first splitting, $K_o'$
are bounded away from zero. For $\omega_o=\Omega$ we use the
Fourier estimate of Step~1. Writing
$F_{\rm o}=F_{\rm f}-\lambda^{-3}K_i(L)$, we have
\begin{align*}
 \{\lambda^{-3}K_i,\lambda^{j+3}S\}
   &=-\lambda^j(B-\avg B_\ell),\\
 \{\lambda^{-3}K_i,\lambda^jT\}&=0,\\
 \{F_{\rm o},\lambda^jT\}
   &=-\lambda^j(\avg B_\ell-\avg B_{\ell,\vartheta_o})
        +\mathcal{O}(\lambda^{j+1}).
\end{align*}
At the first splitting the last error vanishes since
$\lambda\partial_{L_o}(\lambda^{-1}K_o)=K_o'$.
For the first flow, the bracket with $F_{\rm o}$ is
$\mathcal{O}(\lambda^{j+3})$ even for $N_o=2$, since the exterior
bracket contributes a factor $\lambda$. The iterated bracket with
the inner term is $\mathcal{O}(\lambda^{2j+3})$. The second flow
preserves the inner term exactly. Its second bracket with the leading
exterior term is $\mathcal{O}(\lambda^{2j})$. For both flows the
brackets with the perturbation, which starts at order three, are
$\mathcal{O}(\lambda^{j+3})$. Thus \eqref{eq:nf-lie} replaces $B$
by $\avg{B}_{\ell,\vartheta_o}$ without changing the lower orders.
No divisor combines inner and outer fast frequencies.

We repeat \eqref{eq:nf-fast} up to $j=\mathsf{K}-1$. At each step
\eqref{eq:nf-lie} removes the apparent poles from the difference of
the transformed Hamiltonian and $F_{\rm f}$. This difference stays
holomorphic in $\lambda$, so the terms of order at least $\mathsf{K}$ are
bounded by $C_{\mathsf{K}}\lambda^{\mathsf{K}}$ on a smaller fixed domain. Since there are
only finitely many flows, the strip losses can be chosen with sum
less than half the initial width. Cauchy's estimates then bound the
total displacement in the present coordinates by
$C_{\mathsf{K}}\sum_{j=3}^{\mathsf{K}-1}(\lambda^{j+3}+\lambda^j)=\mathcal{O}(\lambda^3)$.
Each generator is invariant under the simultaneous rotations since
the averages and zero-mean inverses in \eqref{eq:nf-fast} commute
with these rotations.

\step{3}{Choice of a slow frequency}
The coefficient of $\lambda^3$ is now
$\avg{V}_{\ell,\vartheta_o}=\overline V$. The canonical transformation
of Lemma~\ref{lem:secular-NF} normalizes this coefficient and preserves
$F_{\rm f}$. At the first splitting, cancellation of the factor
$C_*$ in \eqref{eq:secular-co} makes the generators independent of
$L_o,G_o$. Section~\ref{sec:shape} uses the resulting displacements
$\mathcal{O}(|z|^3)$ in the Cartesian variable $z$ and
$\mathcal{O}(|z|^4)$ in $\ell$ to estimate the positions.

We now pass to polar coordinates. In the complex domain we use the
holomorphic extensions $z_j=\sqrt{I_j}\e^{-\ii\phi_j}$ and
$\bar z_j=\sqrt{I_j}\e^{\ii\phi_j}$ of the two conjugate variables.
We take a polydisc of radius $\rho$ in the current actions about
$L=1$, $I=I_*$ and either $Y_o=0$ or $(L_o,G_o)=(L_o^*,1)$.
Since $\rho=o(h)$ and $\inf_{b\in\mathcal B,j} b_j>0$, each $I_j$
lies in the open right half-plane. The square roots are analytic
there, with $|z|+|\bar z|\leqslant C\sqrt h$ on a fixed angular
strip. The remainder in Lemma~\ref{lem:secular-NF}, including
the factor $\lambda^3$, is bounded by
\[
 C\lambda^3 h^4=C\eta^{32}=C\lambda^4 .
\]
It is rotation invariant and independent of $(\ell,\vartheta_o)$,
since the secular transformation commutes with the rotations and
with translations of the fast angles. We include it in $R^{(4)}$
together with the terms of orders $4,\ldots,\mathsf K-1$ from Step~2
composed with this transformation. Thus
\[
 \mathcal H_\lambda
 =F_{\rm f}+\lambda^3 A+R^{(4)}+\mathcal E,\quad
 \norm{R^{(4)}}\leqslant C_{\mathsf{K}}\lambda^4,\quad \norm{\mathcal E}\leqslant C_{\mathsf{K}}\lambda^{\mathsf{K}} .
\]
Here $A$ is the polynomial in \eqref{eq:secular-A}, independent of
$Y_o$ for $N_o\geqslant3$. Only $\mathcal E$ may depend on the fast
angles. Step~4 reduces $R^{(4)}$ to the required order, so the
secular normalization order is independent of $\mathsf K$.

Fix the other actions at their centers and put
$\beta=A_I(0)$ and $\nu=A_{II}(0)b$. By Lemma~\ref{lem:secular-twist}
the linear map $b\mapsto\nu$ is invertible. Choose $b$ in the
interior of $\mathcal B$ so that
\begin{equation}\label{eq:nf-dio}
 k\cdot\nu\ne0\qquad(0\ne k\in\Z^l).
\end{equation}
Indeed, the excluded sets are countably many proper hyperplanes.
This choice can be made in any open subbox. On the above polydisc
Taylor's formula yields, uniformly in the current actions,
\[
 A_I=\beta+\eta^2\nu+\mathcal O(\eta^3),
\]
since the radius is $\eta^3$ and $h^2=\eta^4$.

\step{4}{Averaging the slow angles}
For $N_o=2$ an invariant coefficient independent of $(\ell,\ell_o)$
can still depend on $g_o$. A rotation by $t$ in the exterior plane
acts on the remaining angles by
\[
 (\phi,g_o)\mapsto(\phi+tv,g_o+t),\quad v\in\Z^l .
\]
Here $v$ denotes the vector of weights for the convention
$z_j=\sqrt{I_j}\e^{-\ii\phi_j}$. If the outer plane is principal,
$v_j=-1$ for every $j$. If the new plane is principal, then
$v_{A+}=-1$, $v_{A-}=1$ on the outer plane $A$, and $v_\star=0$.
In either case a coefficient $R_{k,k_o}$ of an invariant function
satisfies
\[
 R_{k,k_o}=\e^{\ii t(k\cdot v+k_o)}R_{k,k_o}\quad(t\in\R),
 \quad R_{k,k_o}\ne0\ \Rightarrow\ k_o=-k\cdot v .
\]
Thus the $\phi$-average is independent of $g_o$ since $k=0$
forces $k_o=0$. For $N_o\geqslant3$ only $\phi$ remains to be
averaged, so in both cases the average depends only on the actions.

Let $J=(L,L_o,I,G_o)$ at the first splitting and $J=(L,Y_o,I)$
thereafter. Write $J=J_*+\eta^3 y$ on the action polydisc, so that
$|y|_\infty<1$. The variable $y$ is used for estimates only. All
Poisson brackets are taken in $x,J$, with the factor $\lambda$
in the exterior bracket when $N_o=2$. In these variables
\[
 z_j=\eta\sqrt{b_j+\eta y_{I_j}}\,\e^{-\ii\phi_j}.
\]
Consequently $R^{(4)}$ is analytic in $\eta$ at zero on a fixed
domain in $(x,y)$, and each Taylor coefficient is a trigonometric
polynomial in $\phi$. Indeed, each occurrence of $z_j$ or $\bar z_j$
costs a factor $\eta$ in the convergent Cartesian expansion from
Steps~2 and~3. At the first splitting $k_o=-k\cdot v$ also bounds
the modes in $g_o$.

For $m=32,\ldots,8\mathsf K-1$, suppose that, apart from the error
$\mathcal E$ of order $\lambda^{\mathsf K}$, the Hamiltonian is
\[
 H_m=F_{\rm f}+\lambda^3 A+E_m+R_m,\qquad
 E_m=\mathcal O(\eta^{32}),\qquad
 R_m=\eta^m f_m(x,y)+\mathcal O(\eta^{m+1}).
\]
Here $E_m$ depends only on the actions, and $R_m$ retains the
symmetry, analyticity and finite Fourier support of each Taylor
coefficient just established. Initially $E_{32}=0$ and
$R_{32}=R^{(4)}$. Let $\mathcal P_\beta$ keep the modes with
$k\cdot\beta=0$. Solve the two equations
\begin{equation}\label{eq:nf-slow}
 \begin{aligned}
 \beta\cdot\partial_\phi u
    &=f_m-\mathcal P_\beta f_m,\\
 \nu\cdot\partial_\phi v_m
    &=\mathcal P_\beta f_m-\avg{f_m}_\phi,\qquad
       \beta\cdot\partial_\phi v_m=0 .
 \end{aligned}
\end{equation}
Divide each nonzero coefficient on the right by $\ii k\cdot\beta$
or $\ii k\cdot\nu$, respectively, and set all other coefficients
to zero. By \eqref{eq:nf-dio} the second division is possible even
on the resonances of $\beta$. Only finitely many divisors occur,
all independent of $\eta$. The solutions are real on the real domain
and inherit the rotation invariance.

Apply successively the time-one maps generated by
$\chi_1=\eta^{m-24}u$ and $\chi_2=\eta^{m-26}v_m$.
For each of the finitely many estimates reserve a fixed loss of
angular width and of radius in $y$, with total losses less than half
the initial widths. For either generator $\chi$, Cauchy's inequalities yield
\[
 \norm{\partial_x\chi}\leqslant C_{\mathsf K}\eta^{m-26},\qquad
 \norm{\partial_J\chi}\leqslant C_{\mathsf K}\eta^{m-29}.
\]
Thus the vector fields in $(x,y)$ are analytic in $\eta$ and
$\mathcal O(\eta^{m-29})$. Since $m\geqslant32$, their flows exist
through time one on the smaller domains.

Both generators commute with $F_{\rm f}$. For $i=1,2$ we have
\[
 \{\lambda^3 A,\chi_i\}
 =-\eta^{24}A_I\cdot\partial_\phi\chi_i
  -\mathbf 1_{\{N_o=2\}}\eta^{32} A_{G_o}\partial_{g_o}\chi_i .
\]
The second term is $\mathcal O(\eta^{m+6})$. In the first term,
$\beta$ acts on $u$ and annihilates $v_m$. Hence the sum of the
two brackets is
\[
 -\eta^m(f_m-\avg{f_m}_\phi)+\mathcal O(\eta^{m+1}),
\]
since the error $\mathcal O(\eta^3)$ in $A_I$ costs at most
$C_{\mathsf K}\eta^{24+3+m-26}$. Moreover,
\[
 \norm{\{E_m,\chi_i\}}\leqslant C_{\mathsf K}\eta^{m+3},\qquad
 \norm{\{R_m,\chi_i\}}\leqslant C_{\mathsf K}\eta^{2m-29}.
\]
Each first bracket with $H_m$ is of order $\eta^m$, so the second
brackets in \eqref{eq:nf-lie}, including the effect of the second
flow on the change made by the first, are $\mathcal O(\eta^{2m-29})$.
As $2m-29\geqslant m+1$, we can take
\[
 E_{m+1}=E_m+\eta^m\avg{f_m}_\phi,\qquad
 \norm{R_{m+1}}\leqslant C_{\mathsf K}\eta^{m+1}.
\]
The flows commute with rotations and fast translations. At every
Taylor order their coefficients are obtained recursively from the
flow equation by finitely many differentiations, products and
integrations in time, since the vector fields vanish at $\eta=0$.
These operations and composition preserve finite Fourier support at
each order. This proves the induction.

The bounds are uniform for $b$ in a sufficiently small closed subbox
about the chosen center. Indeed, the possible modes up to the
prescribed order lie in a fixed finite set, obtained by adjoining
the sums of modes in the finitely many products above, whether or
not their coefficients vanish. The divisors $k\cdot\beta$ are fixed.
By \eqref{eq:nf-dio}, shrinking the subbox bounds the finitely many
required $|k\cdot\nu|$ away from zero throughout it. We call the
centers in this subbox admissible. The separate error $\mathcal E$
retains its bound under composition on the smaller domains.

Summing the displacements, we obtain
\begin{equation}\label{eq:nf-moves}
 |\Delta x|\leqslant C_{\mathsf K}\eta^3,\qquad
 |\Delta\mathsf p|\leqslant C_{\mathsf K}\eta^6 .
\end{equation}
Indeed at the first splitting $\Delta L_o=0$ and
$|\Delta G_o|\leqslant C_{\mathsf K}\lambda\eta^6$ since
$\dot G_o=-\lambda\partial_{g_o}\chi_i$. Thus the action estimate
holds in $Y_1,Y_2$ as well. The accumulated correction
$E_\lambda=E_{8\mathsf K}$ is $\mathcal O(\eta^{32})$ on a
polydisc in $J$ of radius at least $c_{\mathsf K}\eta^3$.
On a smaller polydisc Cauchy's inequalities yield
\begin{equation}\label{eq:nf-E}
 \norm{\partial_J^a E_\lambda}
 \leqslant C_{\mathsf K}\eta^{32-3|a|},\qquad 0\leqslant|a|\leqslant3.
\end{equation}

At the first splitting \eqref{eq:nf-E} bounds derivatives in $L_o,G_o$
before the substitution $(L_o,G_o)=(L_o^*+\lambda Y_1,1+\lambda Y_2)$.

\step{5}{The full Hessian}
It remains to compare the twist of the slow polynomial with
the full Hessian. In the coordinates \eqref{eq:nf-chart} we have
\[
 F_\lambda=F_{\rm f}+\lambda^3A+E_\lambda,\quad
 \|R_\lambda\|\leqslant C_{\mathsf{K}}\lambda^{\mathsf{K}} .
\]
For $N_o\geqslant 3$ the Kepler term, the exterior twist and the slow
polynomial have second derivatives of respective orders
$\lambda^{-3},\lambda,\lambda^3$ on their diagonal blocks. Put
\[
 D_s=\diag(\lambda^{-3/2},\lambda^{1/2}\mathrm{id},
                         \lambda^{3/2}\mathrm{id}).
\]
On the complex action domain in the proposition,
\begin{equation}\label{eq:nf-ind}
 D_s^{-1}F_\lambda''D_s^{-1}
 \ \to\
 \diag\big(K_i''(1),\overline A_o,A_{II}(0,1)\big)
 \quad \lambda\to0^+.
\end{equation}
Indeed the exterior block of $F_{\rm f}''$ is
$\lambda\overline A_o+\mathcal{O}(\lambda^2)$. The mixed $(L,I)$ block of
$\lambda^3 A$ is $\mathcal{O}(\lambda^3)$ and all blocks involving $Y_o$ vanish
for this term. In the slow block, $I=hb+\mathcal{O}(\lambda^{12})$ implies
$A_{II}(I,L)=A_{II}(0,1)+\mathcal{O}(h)$. By \eqref{eq:nf-E},
\[
 \|D_s^{-1}E_\lambda''D_s^{-1}\|
 \leqslant C_{\mathsf K}\lambda^{-3}\eta^{26}=C_{\mathsf K}\eta^2.
\]

For $N_o=2$ the outer Kepler energy is independent of $G_o$.
The twist in this additional slow action must therefore come from
$A$. In the coordinates \eqref{eq:nf-chart},
\[
 \lambda^{-1}(\dd L_o\wedge\dd\ell_o+\dd G_o\wedge\dd g_o)
 =\dd Y_1\wedge\dd\ell_o+\dd Y_2\wedge\dd g_o .
\]
Since $\partial_{Y_2}=\lambda\partial_{G_o}$, the $Y_2,Y_2$
derivative of $\lambda^3A$ is $\lambda^5 A_{G_oG_o}$. We take
\[
 D_b=\diag(\lambda^{-3/2},\lambda^{1/2},
                       \lambda^{3/2}\mathrm{id},\lambda^{5/2}).
\]
In the order $(L,Y_1,I,Y_2)$ we obtain
\[
 D_b^{-1}\partial_{\mathsf{p}}^2(\lambda^3 A)D_b^{-1}=
 \begin{pmatrix}
 \mathcal{O}(\lambda^6)&\mathcal{O}(\lambda^5)&\mathcal{O}(\lambda^3)&\mathcal{O}(\lambda^3)\\
 *&\mathcal{O}(\lambda^4)&\mathcal{O}(\lambda^2)&\mathcal{O}(\lambda^2)\\
 *&*& A_{II}&A_{IG_o}\\
 *&*& *&A_{G_oG_o}
 \end{pmatrix},
\]
where the asterisks indicate transposed blocks.
The derivative of the affine map from $\mathsf{p}$ to $(L,L_o,I,G_o)$
is $S=\diag(1,\lambda,\mathrm{id},\lambda)$. Thus \eqref{eq:nf-E} implies
\[
 \norm{D_b^{-1}\partial_{\mathsf{p}}^2 E_\lambda D_b^{-1}}
 \leqslant \norm{S D_b^{-1}}^2 C_{\mathsf K}\eta^{26}
 \leqslant C_{\mathsf K}\eta^2.
\]
The pure fast terms contribute the diagonal entries $K_i''(L)$ and
$K_o''(L_o)$ after normalization. Consequently
\begin{equation}\label{eq:nf-base}
 D_b^{-1}F_\lambda''D_b^{-1}
 \ \to\
 \diag\big(K_i''(1),K_o''(L_o^*),
        \partial^2_{(I,G_o)}A(0,1;L_o^*,1)\big) .
\end{equation}

Convergence in \eqref{eq:nf-ind} and \eqref{eq:nf-base} is uniform
on the stated action domain and over the selected centers. The
Kepler formulas, the exterior twist hypothesis and
Lemma~\ref{lem:secular-twist} make both limiting matrices invertible.
Write $D_*=D_s$ or $D_b$ as appropriate and denote the corresponding
limit by $B_0$. The estimates above and $h=\eta^2$ yield
\[
 \|B_*-B_0\|\leqslant C_{\mathsf K}\eta^2,
 \qquad B_*=D_*^{-1}F_\lambda''D_*^{-1}.
\]
Once $C_{\mathsf K}\|B_0^{-1}\|\eta^2\leqslant1/2$, the Neumann
series yields $\|B_*^{-1}\|\leqslant 2\|B_0^{-1}\|$. It follows that
\[
 \|(F_\lambda'')^{-1}\|=\|D_*^{-1} B_*^{-1}D_*^{-1}\|
 \leqslant C_{\mathsf{K}}\|D_*^{-1}\|^2\leqslant C_{\mathsf{K}}\lambda^{-5}.
\]
For $N_o\geqslant3$ the same argument yields the sharper inverse
bound $C_{\mathsf K}\lambda^{-3}$. The other derivative bounds in
\eqref{eq:nf-bounds} follow from
\eqref{eq:nf-integrable}, \eqref{eq:nf-E} and the uniform bounds on
$A$. The final radius $4\lambda^{12}$ is $o(\rho)$, and in the original
outer actions at the first step it corresponds to $4\lambda^{13}$.
Hence the stated action domain and a positive angular width remain.
All the transformations commute with the plane rotations by Steps 1--4.
\end{proof}

\subsection{Prescribed frequencies and the nested critical point theorem}\label{sec:select}
The estimates of Proposition~\ref{prop:nf} will allow us to invert the
frequency map on a ball of radius $\lambda^{20}$ about $\nabla
F_\lambda(\mathsf{p}_*)$. We must place an integral image of the
prescribed vector in this ball and retain a divisor bound strong enough
for Theorem~\ref{thm:local}. For the mixed potential the same bound
must hold under large dilations of time.

Only the last splitting requires a prescribed target. At each earlier
step we may choose a Diophantine vector of the requisite dimension and
then keep the resulting exterior torus fixed.

\subsubsection{Integral changes of basis and small divisors}\label{subsec:arith-basis}\label{subsec:arith-dilate}

In the two arithmetic estimates $\mathsf{U}$ denotes an integral matrix,
$\ell$ a numerical exponent and $d\geqslant 3$ the dimension of the
frequency space. We use $|k|_1=\sum_{j=1}^d|k_j|$, the Euclidean
norm $|\cdot|$ and the maximum absolute row sum $\|\mathsf{U}\|_\infty$.
Fix a Diophantine frequency vector $\omega\in\R^d$. Increasing the
exponent weakens the lower bound since $|k|_1\geqslant1$ for $k\ne0$.
We may therefore choose $\gamma>0$ and an integer $\tau>d$ such that
\begin{equation}\label{eq:arith-input}
 |k\cdot\omega|\geqslant\gamma |k|_1^{-\tau}
 \quad (0\ne k\in\Z^d).
\end{equation}
We regard frequencies as columns. If $\mathsf{U}\in\SL(d,\Z)$ and
$\Phi^sK(\theta)=K(\theta+s\mathsf{U}\omega)$, then
\[
 \widetilde K(\theta)=K(\mathsf{U}\theta),\quad
 \Phi^s\widetilde K(\theta)=\widetilde K(\theta+s\omega).
\]
The two parametrizations have the same image. If $K$ extends to
a strip of width $a$, the guaranteed width for $\widetilde K$ is
$a/\|\mathsf{U}\|_\infty$. We therefore work in the natural angles
until the analytic estimates are complete.

To control the divisors of $\mathsf U\omega$ we must approximate the
target to order $Q^{-1}$ with a matrix whose entries grow at most
polynomially in $Q$.

\begin{lem}\label{lem:arith-basis}
Suppose $\omega$ satisfies \eqref{eq:arith-input} and set
$\ell=1+(\tau+4)(\tau+1)$. For each $C_0>0$ there is a constant $C>0$
depending only on $d,\omega,\gamma,\tau,C_0$ such that for every
$Q\geqslant 2$ and every $\xi\in\R^d$ with $|\xi|\leqslant C_0Q$
there exists $\mathsf{U}\in\SL(d,\Z)$ with
\begin{equation}\label{eq:arith-basis}
 \|\mathsf{U}\|_\infty\leqslant C Q^\ell,\quad
 |\mathsf{U}\omega-\xi|\leqslant C Q^{-1}.
\end{equation}
In particular,
\begin{equation}\label{eq:arith-after}
 |k\cdot \mathsf{U}\omega|\geqslant c Q^{-\ell\tau}|k|_1^{-\tau}
 \quad (0\ne k\in\Z^d),
 \quad c=\gamma C^{-\tau}.
\end{equation}
\end{lem}

\begin{proof}
Since $Q\leqslant\lceil Q\rceil\leqslant 2Q$, it suffices to treat
integral $Q$. The two rows constructed at the start of the proof of
Lemma~\ref{app:GL}, followed by the remaining coordinate
rows, form a matrix in $\SL(d,\Z)$ with row lengths at most $CQ$.
Its first row $u$ satisfies
\[
 c_1Q^{-\tau}\leqslant u\omega\leqslant|\omega_2|/Q.
\]

For $2\leqslant j\leqslant d$ let $r_j$ be the $j$th row of this
matrix and let $z_j$ be a nearest integer to
$(\xi_j-r_j\omega)/(u\omega)$. The adjusted rows
$\widetilde r_j=r_j+z_j u$ preserve the determinant and satisfy
\[
 |z_j|\leqslant C Q^{\tau+1},\quad |\widetilde r_j|_1\leqslant C Q^{\tau+2},
 \quad |\widetilde r_j\omega-\xi_j|\leqslant \frac{1}{2}|u\omega|.
\]
Since $d\geqslant3$, we can use $\widetilde r_2,\widetilde r_3$
to adjust the first row. Their pairings with $\omega$ are nonzero
by \eqref{eq:arith-input}. We denote the two rows by
$\widetilde r,\widetilde r'$ in the order
$0<|\widetilde r'\omega|\leqslant|\widetilde r\omega|$.
Applying the fractional-part argument of Lemma~\ref{app:GL} to
$(\widetilde r'\omega)/(\widetilde r\omega)$ with $Q^2$ subintervals,
we obtain
\[
 v=m \widetilde r'+z \widetilde r,\quad 1\leqslant m\leqslant Q^2,\quad |z|\leqslant Q^2+1,
 \quad |v\omega|\leqslant Q^{-2}|\widetilde r\omega|\leqslant C Q^{-1}.
\]
Here $|\widetilde r\omega|\leqslant C Q$ by the approximation of
the corresponding target component. Since the two rows are independent
and $m\geqslant1$, $v\ne0$. The row bounds and \eqref{eq:arith-input} imply
\[
 |v|_1\leqslant C Q^{\tau+4},\quad
 |v\omega|\geqslant c_2 Q^{-\tau(\tau+4)} .
\]
Let $j_*$ be a nearest integer to $(\xi_1-u\omega)/(v\omega)$.
Replacing $u$ by $u+j_*v$ leaves the determinant unchanged,
since $v$ is an integral linear combination of $\widetilde r_2,\widetilde r_3$.
The resulting matrix $\mathsf{U}$ satisfies
\[
 \begin{aligned}
 |(u+j_*v)\omega-\xi_1|&\leqslant |v\omega|/2,\\
 |j_*|&\leqslant C Q^{1+\tau(\tau+4)},\\
 |u+j_*v|_1&\leqslant C Q^{1+\tau(\tau+4)+\tau+4}=C Q^\ell .
 \end{aligned}
\]
This proves \eqref{eq:arith-basis}. For $k\ne0$ one has
$0<|\mathsf{U}^\top k|_1\leqslant\|\mathsf{U}\|_\infty |k|_1$. Applying \eqref{eq:arith-input}
to $\mathsf{U}^\top k$ yields \eqref{eq:arith-after}.
\end{proof}

For the frequency ball of the normal form we take the approximation
error one power of $\lambda$ smaller than the radius. The resulting
exponent $B$ is independent of the center.

\begin{cor}\label{cor:arith-natural}
Let $B=21\tau\ell+2$ and fix $C_1>0$. For every sufficiently
small $\lambda>0$ and every $\xi_*\in\R^d$ with
$|\xi_*|\leqslant C_1\lambda^{-3}$ there exists
$\mathsf{U}_0\in\SL(d,\Z)$ such that $\nu=\mathsf{U}_0\omega$ satisfies
\begin{equation}\label{eq:arith-natural}
 |\nu-\xi_*|<\frac{1}{2}\lambda^{20},\quad
 |k\cdot\nu|\geqslant\lambda^B |k|_1^{-\tau}
 \quad (0\ne k\in\Z^d).
\end{equation}
\end{cor}

\begin{proof}
For $Q=\lceil\lambda^{-21}\rceil$ we have $|\xi_*|\leqslant C_1Q$.
Lemma~\ref{lem:arith-basis} bounds the error by $C\lambda^{21}$
and the divisor constant from below by
$c\,2^{-\ell\tau}\lambda^{21\ell\tau}\geqslant\lambda^B$
for all sufficiently small $\lambda$, uniformly in $\xi_*$.
\end{proof}

For fixed $\varepsilon>0$ the spatial dilation \eqref{eq:dilate}
reduces the coefficient of the additional inverse power to
$\varepsilon\varpi^{1-\alpha}$ but requires a frequency
$t\mathsf{U}_t\omega$ with $t=\varpi^{3/2}$. A direct application of
Lemma~\ref{lem:arith-basis} would leave a loss depending on $t$.

We approximate a fixed Diophantine vector in the frequency ball to
control the low modes. For the high modes we increase the exponent from
$\tau$ to $\tau'$ so that the divisor constant $\lambda^B$ remains
independent of $t$.

\begin{prop}\label{prop:arith-dilate}
Fix $C_1>0$. With $\ell,B$ as above, set
\begin{equation}\label{eq:arith-exponents}
 \varkappa=\frac{1}{2(\tau+1)},\quad
 \tau'=\tau+4\ell\tau(\tau+1)+2 .
\end{equation}
For every sufficiently small $\lambda>0$ and every $\xi_*\in\R^d$
with $|\xi_*|\leqslant C_1\lambda^{-3}$, there exists
$\sigma_0\in\overline B_{\lambda^{20}/4}(\xi_*)$ such that
\begin{equation}\label{eq:arith-sigma0}
 |k\cdot\sigma_0|\geqslant 2\lambda^B |k|_1^{-\tau}
 \quad(0\ne k\in\Z^d).
\end{equation}
For each such $\lambda$ and each $\sigma_0$ satisfying
\eqref{eq:arith-sigma0} in this ball, every sufficiently large real
$t$ admits a matrix $\mathsf{U}_t\in\SL(d,\Z)$ for which
$\sigma_t=t\mathsf{U}_t\omega$ satisfies
\begin{equation}\label{eq:arith-dilate}
 \begin{gathered}
 \|\mathsf{U}_t\|_\infty\leqslant C t^{2\ell},\quad
 |\sigma_t-\sigma_0|\leqslant C t^{-1},\quad
 |\sigma_t-\xi_*|<\frac{1}{2}\lambda^{20},\\
 |k\cdot\sigma_t|\geqslant\lambda^B |k|_1^{-\tau'}
 \quad(0\ne k\in\Z^d).
 \end{gathered}
\end{equation}
The constant $C$ is independent of $t$ and $\lambda$.
The threshold for $t$ may depend on $\lambda$, whereas $\tau'$
is fixed before $\lambda$ is chosen.
\end{prop}

\begin{proof}
Put $R=\lambda^{20}/4$. For each $k\ne0$, the slab excluded by
\eqref{eq:arith-sigma0} has thickness
$4\lambda^B|k|_1^{-\tau}/|k|\leqslant C_d\lambda^B|k|_1^{-\tau-1}$.
Its intersection with the ball has volume at most this thickness
times $C_dR^{d-1}$. Summing over $k$, we bound the excluded fraction by
\[
 C_d\frac{\lambda^B}{R}
 \sum_{0\ne k\in\Z^d}|k|_1^{-\tau-1}=o(1)
\]
uniformly in $\xi_*$, since $\tau>d$ and $B>20$. This proves
the existence of $\sigma_0$.
For fixed $\lambda$ and sufficiently large $t$,
$|\sigma_0|/t\leqslant(C_1\lambda^{-3}+R)/t\leqslant1$.
We apply Lemma~\ref{lem:arith-basis} with $\xi=\sigma_0/t$,
$Q=\lceil t^2\rceil$ and $C_0=1$. The matrix norm is at most
$Ct^{2\ell}$. Multiplication of the frequency estimates by $t$ yields
\[
 |\sigma_t-\sigma_0|\leqslant Ct^{-1},\quad
 |k\cdot\sigma_t|\geqslant c_3 t^{1-2\ell\tau}|k|_1^{-\tau}.
\]
For $t$ so large that $Ct^{-1}<R$ and $Ct^{-1/2}\leqslant\lambda^B$,
the first inequality implies $|\sigma_t-\xi_*|<2R=\lambda^{20}/2$.
For the low modes we compare with $\sigma_0$ and use
$t^{-1}(t^\varkappa)^{\tau+1}=t^{-1/2}$.
For $0<|k|_1\leqslant t^\varkappa$ one has
\[
 \begin{aligned}
 |k\cdot\sigma_t|
 &\geqslant \big(2\lambda^B-Ct^{-1}|k|_1^{\tau+1}\big)|k|_1^{-\tau}\\
 &\geqslant \lambda^B |k|_1^{-\tau}\geqslant\lambda^B |k|_1^{-\tau'}.
 \end{aligned}
\]
For $|k|_1>t^\varkappa$ the direct lower bound above applies.
Since $\varkappa(\tau'-\tau)=2\ell\tau+2\varkappa$, we obtain
\[
 |k\cdot\sigma_t|
 \geqslant c_3 t^{1-2\ell\tau+\varkappa(\tau'-\tau)} |k|_1^{-\tau'}
 =c_3 t^{1+2\varkappa}|k|_1^{-\tau'}
 \geqslant \lambda^B |k|_1^{-\tau'} .
\]
The last inequality holds for all sufficiently large $t$. All
constants in the divisor estimates concern the natural angle
coordinates, before composition with $\mathsf{U}_t$.
\end{proof}

\subsubsection{Inversion of the frequency map}
We first fix an integer $\tau$ greater than all torus dimensions
in the induction and at least the prescribed Diophantine exponent.
This exponent determines $\ell$.
Corollary~\ref{cor:arith-natural} and \eqref{eq:arith-exponents}
then determine $B$ and $\tau'$. To allow for dilation, we use $\tau'$
in Theorem~\ref{thm:local}. Before choosing any orbital scale we fix
the orders $q,a,\mathsf K$ according to
\begin{equation}\label{eq:ordering}
 \begin{gathered}
 q>d+8\tau'+12,\quad a=10(q+\tau'+d+1),\\
 \mathsf{K}>100a(B+30)+20,\quad M_*=\lambda^{-(B+30)} .
 \end{gathered}
\end{equation}
Only $M_*$ depends on $\lambda$. We may take the same integers
$q,\mathsf K$ at every splitting by imposing the inequalities in
the final dimension and evaluating $a$ with the current $d$.
With the exterior torus fixed, we first choose a subbox that separates
the transverse tidal coefficients at the next splitting, if any
(Proposition~\ref{prop:shape-induction}). We then fix $b$ in this
subbox as in \eqref{eq:nf-dio} before choosing $\lambda$. For $H_\varepsilon$
we choose the dilation factor $\varpi$ last, with the final scale
$\lambda$ fixed.

Put $\xi_*=\nabla F_\lambda(\mathsf{p}_*)$. By \eqref{eq:nf-bounds} its norm
is $\mathcal{O}(\lambda^{-3})$. Consider
\[
 \mathcal U_\lambda=
 \{\nu:|\nu-\xi_*|\leqslant\lambda^{20}/2,\quad
 |k\cdot\nu|\geqslant\lambda^B |k|_1^{-\tau'}\quad(0\ne k\in\Z^d)\}.
\]
For $|\sigma-\xi_*|\leqslant\lambda^{20}$ define
\[
 \mathcal T_\sigma(\mathsf{p})=\mathsf{p}-F_\lambda''(\mathsf{p}_*)^{-1}
                     (\nabla F_\lambda(\mathsf{p})-\sigma).
\]
On $\overline B_{\lambda^{12}}(\mathsf{p}_*)$ we have
\begin{align*}
 \|\mathcal T_\sigma'(\mathsf{p})\|
 &\leqslant\|F_\lambda''(\mathsf{p}_*)^{-1}\|
       \|F_\lambda''(\mathsf{p})-F_\lambda''(\mathsf{p}_*)\|
 \leqslant C_{\mathsf{K}}\lambda^{-5-3+12}= C_{\mathsf{K}}\lambda^4,\\
 |\mathcal T_\sigma(\mathsf{p}_*)-\mathsf{p}_*|
 &\leqslant C_{\mathsf{K}}\lambda^{-5}|\sigma-\xi_*|\leqslant C_{\mathsf{K}}\lambda^{15}.
\end{align*}
For small $\lambda$ these bounds are less than $1/2$ and
$\lambda^{12}/2$, respectively. Thus $\mathcal T_\sigma$ contracts
the ball into itself. Its fixed point $\mathsf p(\sigma)$ is analytic
by the implicit function theorem and satisfies
\begin{equation}\label{eq:actioninv}
 \nabla F_\lambda(\mathsf{p}(\sigma))=\sigma,\quad
 |\mathsf{p}(\sigma)-\mathsf{p}_*|\leqslant C_{\mathsf{K}}\lambda^{15},\quad
 \|\partial_\sigma \mathsf{p}(\sigma)\|\leqslant C_{\mathsf{K}}\lambda^{-5}.
\end{equation}
Indeed $\partial_\sigma \mathsf{p}(\sigma)=F_\lambda''(\mathsf{p}(\sigma))^{-1}$.
For $\sigma,\sigma'\in\overline B_{\lambda^{20}}(\xi_*)$ we
integrate the Hessian along the segment joining their two actions
and $\partial_\sigma\mathsf p$ along the frequency segment. This yields
\[
 |\sigma-\sigma'|
 \leqslant C_{\mathsf K}\lambda^{-3}|\mathsf p(\sigma)-\mathsf p(\sigma')|,\quad
 |\mathsf p(\sigma)-\mathsf p(\sigma')|
 \leqslant C_{\mathsf K}\lambda^{-5}|\sigma-\sigma'|.
\]
Thus the frequency map has an inverse on the entire ball, which we
then restrict to $\mathcal U_\lambda$. Since $\tau'\geqslant\tau$,
\eqref{eq:arith-natural} places $\mathsf{U}_0\omega$ in
$\mathcal U_\lambda$ for all sufficiently small $\lambda$.
For each such fixed $\lambda$, \eqref{eq:arith-dilate} also places
$t\mathsf{U}_t\omega$ in $\mathcal U_\lambda$ for all sufficiently large $t$.

\subsubsection{The scaled Hamiltonian and the invariant torus}
We verify \eqref{eq:localhyp} with the same $M_*$ on a common complex
domain for all $\nu\in\mathcal U_\lambda$. To choose a single holomorphic branch of
each inverse power, we first bound the squared distances on this
domain. The inner pair requires a separate estimate since its squared
distance is of order $\lambda^4$.
Let $\Psi_\lambda$ be the embedding of the chart
\eqref{eq:nf-chart} into the physical phase space, with position
components $q_i$. Thus $\mathsf{p}$ denotes the actions in this chart and
$\Psi_\lambda^*\Omega=\lambda\sum_{j=1}^d\dd \mathsf{p}_j\wedge\dd x_j$.
Here $a,b$ are the two labels of the split pair. For complex
positions we use the bilinear squares
\[
 D_{ij}=(q_i-q_j)^\top(q_i-q_j),\quad i<j.
\]
On a smaller angular strip of width independent of $\lambda$ and for
$|\mathsf{p}-\mathsf{p}_*|_\infty< 2\lambda^{12}$ we have
\begin{equation}\label{eq:clearance}
 \Rea D_{ab}\geqslant c\lambda^4,\quad
 \Rea D_{ij}\geqslant c\quad(\{i,j\}\ne\{a,b\}).
\end{equation}
Indeed, on the product of the exterior torus and the inner circle,
the outer mutual distances have a positive minimum and the scaled
inner relative position has length $a_1>0$. For $N_o=2$ the outer
positions range over the noncircular ellipse and its rotations. By compactness the real
parts of the squared lengths on this product remain bounded away
from zero on a smaller angular strip. It suffices to show uniform
convergence to the product in the scaled coordinates on that strip.

The normalization fixes the exterior torus. The change of frame
is $\mathcal{O}(\lambda)$ and the fast transformations move the variables by
$\mathcal{O}(\lambda^3)$. The secular transformation displaces $z$ by
$\mathcal{O}(h^{3/2})$. For the slow flows, $|\partial_I z|\leqslant C/\sqrt h$ and
$|\partial_\phi z|\leqslant C\sqrt h$ on the action polydisc, so that
\eqref{eq:nf-moves} implies
\[
 |\Delta z|\leqslant C_{\mathsf K}\left(\eta^{-1}\eta^6
                    +\eta\,\eta^3\right)=\mathcal O(\eta^4).
\]
Consequently $z=\mathcal{O}(\sqrt h)$ and all the changes in the remaining
scaled coordinates tend uniformly to zero on the indicated domain.
In particular $X=\lambda^{-2}(q_a-q_b)$ converges to the circular
position, while the two physical positions converge to the merged
position. Since $D_{ab}=\lambda^4 X^\top X$, both bounds in
\eqref{eq:clearance} follow.

All $D_{ij}$ lie in the open right half-plane. We use the branch
of $D_{ij}^{-\alpha/2}$ positive on the positive real axis.
For the last splitting we set
\begin{equation}\label{eq:epsstar}
 \begin{aligned}
 W_\lambda(x,\mathsf{p})&=-\lambda^{-1}\sum_{i<j}m_im_jD_{ij}^{-\alpha/2},
 &\|W_\lambda\|&\leqslant C\lambda^{-1-2\alpha},\\
 \varepsilon_*(\lambda)&=\frac{\lambda^{\mathsf{K}}}{1+\|W_\lambda\|},
 &\widehat R_\lambda&=R_\lambda+\delta_0 W_\lambda,
 \quad 0\leqslant\delta_0\leqslant\varepsilon_*(\lambda).
 \end{aligned}
\end{equation}
All norms in \eqref{eq:epsstar} refer to the common smaller domain.
By \eqref{eq:clearance}, the inner pair contributes at most
$C\lambda^{-1-2\alpha}$ to $\|W_\lambda\|$ and each other pair
at most $C\lambda^{-1}$. Thus, up to an additive constant,
\[
 \lambda^{-1}H_{\delta_0}\circ\Psi_\lambda
    =F_\lambda+\widehat R_\lambda,\quad
 \|\widehat R_\lambda\|\leqslant (C_{\mathsf{K}}+1)\lambda^{\mathsf{K}}.
\]
At all nonterminal steps we put $\delta_0=0$. The correction
is invariant under the angular translations induced by the axial
rotations, since the latter preserve every $D_{ij}$.

For each $\nu\in\mathcal U_\lambda$ we now set
$\mathsf{p}=\mathsf{p}(\nu)+\lambda^{12}P$ and
divide the Hamiltonian and the form by $\lambda^{12}$. Define
\begin{equation}\label{eq:localapp}
 \begin{aligned}
 H_0(P)&=\lambda^{-12}\{F_\lambda(\mathsf{p}(\nu)+\lambda^{12}P)
                                      -F_\lambda(\mathsf{p}(\nu))\},\\
 R_m(x,P)&=\lambda^{-12}
 (R_\lambda+\delta_m W_\lambda)(x,\mathsf{p}(\nu)+\lambda^{12}P).
 \end{aligned}
\end{equation}
For fixed $\lambda$ and $\nu$ we omit the term $\delta_m W_\lambda$
at nonterminal steps, taking $\delta_m=0$. At the last step we allow
any sequence
$0\leqslant\delta_m\leqslant\varepsilon_*(\lambda)$ with $\delta_m\to\delta_0$.
Let $R$ be the perturbation in \eqref{eq:localapp} with $\delta_m$
replaced by $\delta_0$. On a fixed smaller angular strip and $|P|_\infty<1/2$,
\[
 \|R_m-R\|\leqslant\lambda^{-12}|\delta_m-\delta_0|\,\|W_\lambda\|
       \to0,\quad m\to+\infty.
\]
Indeed, \eqref{eq:actioninv} implies
$|\mathsf{p}-\mathsf{p}_*|_\infty\leqslant C_{\mathsf{K}}\lambda^{15}+\lambda^{12}/2<2\lambda^{12}$
there. To estimate $H_0$ without losing a power of the action radius,
write
\[
 H_0(P)=\int_0^1\nabla F_\lambda(\mathsf{p}(\nu)+t\lambda^{12}P)\cdot P\,\dd t .
\]
Equations \eqref{eq:nf-bounds} and \eqref{eq:actioninv} now yield
\[
 \begin{aligned}
 H_{0,P}(0)&=\nu,&
 |\nu|+\|H_0\|&\leqslant C_{\mathsf{K}}\lambda^{-3},\\
 H_{0,PP}(0)&=\lambda^{12}F_\lambda''(\mathsf{p}(\nu)),&
 \|H_{0,PP}(0)^{-1}\|&\leqslant C_{\mathsf{K}}\lambda^{-17},\\
 \sup_{k\ne0}\frac{|k|_1^{-\tau'}}{|k\cdot\nu|}
 &\leqslant\lambda^{-B},&
 \sup_m\|R_m\|&\leqslant(C_{\mathsf{K}}+1)\lambda^{\mathsf{K}-12}.
 \end{aligned}
\]
Since $M_*=\lambda^{-(B+30)}$, the bounds on the unperturbed
Hamiltonian and frequency, the inverse twist and the reciprocal
divisors are all $o(M_*)$. By \eqref{eq:ordering},
\[
 M_*^{100a}\sup_m\|R_m\|
 \leqslant (C_{\mathsf{K}}+1)\lambda^{\mathsf{K}-12-100a(B+30)}\to0,\quad\lambda\to0^+ .
\]
The exponent in the last bound exceeds $8$ by \eqref{eq:ordering}.
Here $n_\perp=0$. In Theorem~\ref{thm:local} we take $s_*$
inside the common strip of \eqref{eq:clearance}, $r_*=1/2$ and
$s=s_1$ with $0<s_1<s_*/4$. These widths are independent of
$\lambda$ and $\nu$, so the same threshold $M_0$ applies throughout
this splitting. For small $\lambda$, $M_*\geqslant M_0$, and the
preceding estimates verify \eqref{eq:localhyp} with exponent $\tau'$
and $M=M_*$. The variational argument therefore applies to the actions
\[
 J_m(v)=\left\langle P\cdot D_\nu x-H_0(P)-R_m(x,P)\right\rangle,
 \quad (x,P)=(\vartheta,0)+v .
\]
Fix $\lambda$ and $\nu$ and take the constant action residual
$g_m$ of Step~1 in the proof of Theorem~\ref{thm:local}, with $M=M_*$.
Since $R_m\to R$ uniformly, Lemma~\ref{lem:passage}
provides solutions of $f_1(v_m)=g_m$ such that
\[
 v_m\to v\quad\text{in }H^q\text{ and }|\cdot|_{s_1,q},\qquad
 \mathbb J D_\nu Y=\nabla(H_0+R)(Y),\quad Y=(\vartheta,0)+v .
\]
Both $R_m$ and $g_m$ are invariant under the translations induced
by axial rotations. Thus the $v_m$ may be chosen invariant at every
level. By Theorem~\ref{thm:local} the limit defines an equivariant
Lagrangian embedding, which in the natural coordinates has the form
\begin{equation}\label{eq:actual}
 x=f(\vartheta)=\vartheta+v_\beta(\vartheta),\quad
 \mathsf{p}=y_*(\vartheta)=\mathsf{p}(\nu)+\lambda^{12}v_P(\vartheta),\quad
 |v|_{s_1,q}\leqslant C M_*^{3-100a},
\end{equation}
uniformly for $\nu\in\mathcal U_\lambda$ and the allowed coefficients
$\delta_0$.
Applying Cauchy's inequalities on any fixed smaller strip, we find
for every fixed integer $j\geqslant0$
\[
 \|\partial_\vartheta^j v\|_\infty
 \leqslant C_j\lambda^{(B+30)(100a-3)}=o(\lambda^{17}).
\]

To verify that the frequency is measured in physical time, set
$\widehat\Psi(x,P)=\Psi_\lambda(x,\mathsf{p}(\nu)+\lambda^{12}P)$.
For some constant $c_\nu$ we have
\[
 \widehat\Psi^*\Omega
 =\lambda^{13}\sum_{j=1}^d\dd P_j\wedge\dd x_j,\quad
 H_{\delta_0}\circ\widehat\Psi
 =c_\nu+\lambda^{13}(H_0+R).
\]
Conservation of the angular momentum \eqref{eq:mom} makes the
physical vector field tangent to $\Sigma$, where the restricted
two-form is nondegenerate.
The factors $\lambda^{13}$ therefore cancel in Hamilton's equation.
For $K_\nu=\widehat\Psi\circ Y$ it follows that
\[
 D_\nu K_\nu
 =D\widehat\Psi(Y)\,X_{H_0+R}(Y)
 =X_{H_{\delta_0}}(K_\nu),
\]
which is \eqref{eq:torus} in physical time.

At the final splitting, taking $\delta_m=\varepsilon_*(\lambda)/(m+1)$
for $m\geqslant1$ and $\delta_0=0$ makes the additional coefficient positive at every finite level,
while the limiting critical point solves the Newtonian equation.
For fixed $0<\delta_0\leqslant\varepsilon_*(\lambda)$ we take $\delta_m=\delta_0$
at every level to obtain an invariant torus of the mixed system.
By \eqref{eq:epsstar} and \eqref{eq:localapp}, the two
perturbation norms sum to at most $(C_{\mathsf K}+1)\lambda^{\mathsf K-12}$
even at $\delta_0=\varepsilon_*(\lambda)$. For fixed $\lambda,\nu$, let $v^{\delta_0}$
denote the displacement for $H_{\delta_0}$. Remark~\ref{rem:localmixed}
and \eqref{eq:localapp} yield
\[
 |v^{\delta_0}-v^0|_{s_1,q}
 \leqslant CM_*^3\lambda^{-12}\delta_0\|W_\lambda\|.
\]

\subsection{Frequency ranks and induction on the number of bodies}
\label{sec:shape}

To repeat the splitting about the graph \eqref{eq:actual}, we need an
equivariant symplectic neighborhood with an invertible averaged twist matrix and the
tidal inequalities \eqref{eq:secular-NR} for the next mass.
An estimate for finite translations of the angles will also determine
the frequency ranks and the full distance modules.
Fix the outer system and let $E_o\subset\R^D$ be its
$s$-dimensional coordinate subspace. As in Section~\ref{sec:split},
$D-s\in\{0,1,2\}$, $r=\lfloor D/2\rfloor$ and
$d=d(N_o+1,D)=d_o+D$ with $d_o=d(N_o,s)$.
The initial planar two-body family has $d_o=2$, with angles
$(\ell_o,g_o)$. Both angles vary in the geometric argument,
whereas only $\ell_o$ was averaged in \eqref{eq:secular-co}.
At subsequent splittings the outer motion is dense on its torus.

To verify \eqref{eq:old-chart}, we make the graph \eqref{eq:actual}
the zero section. We use the scaled Hamiltonian
$\cH=F_\lambda+\widehat R_\lambda$ of Section~\ref{sec:select},
with $\|\widehat R_\lambda\|\leqslant C_{\mathsf K}\lambda^{\mathsf K}$
on the domain of \eqref{eq:clearance}. We take $\delta_0=0$ in the
induction and allow the full range in \eqref{eq:epsstar} at the last
splitting. By \eqref{eq:actioninv} and \eqref{eq:actual}, on a smaller
fixed strip, uniformly in $\nu\in\mathcal U_\lambda$ and admissible $I_*=hb$,
\[
 \|f-\mathrm{id}\|_{C^1}=o(\lambda^{17}),\quad
 \|y_*-\mathsf{p}_*\|_{C^1}=\mathcal{O}(\lambda^{15}).
\]
The first estimate makes $f$ a diffeomorphism. By the Lagrangian
property, $\dd(y_*^\top\dd f)=0$. Thus the change of variables
\begin{equation}\label{eq:shape-flat}
 x=f(\vartheta),\quad
 \mathsf{p}=y_*(\vartheta)+Df(\vartheta)^{-\top}J_*
\end{equation}
is symplectic. Indeed, $\mathsf{p}^\top\dd x=y_*^\top\dd f+J_*^\top\dd\vartheta$.
By the conjugacy we have $\dot\vartheta=\nu$, $\dot J_*=0$ on
$J_*=0$. In the new variables,
\begin{align*}
 \cH&=c_\nu+\nu\cdot J_*+
       \frac{1}{2} J_*^\top A_+(\vartheta)J_*+\mathcal{O}(|J_*|^3),\\
 A_+&=(Df)^{-1}\partial_{\mathsf p}^2\cH(f,y_*)(Df)^{-\top}.
\end{align*}
Since $|y_*-\mathsf{p}_*|=o(\lambda^{12})$, Cauchy's estimate yields
$\|\partial_{\mathsf{p}}^2\widehat R_\lambda(f,y_*)\|\leqslant C_{\mathsf{K}}\lambda^{\mathsf{K}-24}$.
Consequently, by \eqref{eq:nf-bounds},
\[
 \|A_+-F_\lambda''(\mathsf{p}_*)\|
 \leqslant C_{\mathsf{K}}\big(\lambda^{14}+\lambda^{12}+\lambda^{\mathsf{K}-24}\big)
 =o(\lambda^5).
\]
Indeed, the factors $(Df)^{-1}$ contribute at most
$C_{\mathsf{K}}\lambda^{-3}\|Df-I\|$ and the action displacement at most
$C_{\mathsf{K}}\lambda^{-3}\|y_*-\mathsf{p}_*\|$. Multiplying by the inverse in
\eqref{eq:nf-bounds}, we obtain
\[
 \|F_\lambda''(\mathsf{p}_*)^{-1}(\avg{A_+}-F_\lambda''(\mathsf{p}_*))\|=o(1).
\]
Upon restoring $J=\lambda J_*$ and the physical Hamiltonian, the quadratic
coefficient becomes $\lambda^{-1}A_+$, since
$\lambda J_*^\top A_+J_*=\lambda^{-1}J^\top A_+J$.
By the Neumann series,
\[
 \|(\lambda^{-1}\avg{A_+})^{-1}\|
 \leqslant 2\lambda\|F_\lambda''(\mathsf p_*)^{-1}\|
 \leqslant 2C_{\mathsf K}\lambda^{-4}.
\]
This proves \eqref{eq:old-chart} with the present scale fixed
at the next splitting.

Since $f-\mathrm{id}$ and $y_*$ are invariant under the axial
translations, \eqref{eq:shape-flat} intertwines them. As in
Section~\ref{sec:chart}, a rotation generated by $A\in\mathfrak t$
with translation vector $\rho_A$ satisfies
$\dd\langle C,A\rangle=\rho_A\cdot\dd J$. Thus its momentum
$c_A+\rho_A\cdot J$ is independent of $\vartheta$.

\subsubsection{Position estimates and spatial span}
We compare the outer positions with those of the preceding torus and
the rescaled relative position with a Kepler ellipse. The error must be
smaller than the terms of second order in the inclination and
eccentricity variables, which will distinguish the angular directions.

Reordering the angles in \eqref{eq:nf-chart}, write
$\vartheta=(\theta,w)$ with $\theta\in\T^{d_o}$,
$w=(\ell,\phi)\in\T^D$, where $\eta=\sqrt h=\lambda^{1/8}$.
Merge the last pair and set
\[
 q_c=\frac{m_aq_a+m_bq_b}{m_a+m_b},\quad
 \mathbf S_\lambda=((q_j)_{j\ne a,b},q_c),\quad
 X_\lambda=\lambda^{-2}(q_a-q_b).
\]
Let $\mathbf S(\theta)$ denote the corresponding positions on the exterior torus in $E_o$.
Let $X_\eta(w)$ denote the position of the unperturbed inner Kepler
problem in the regular coordinates of Section~\ref{sec:chart} at
$L=1$, $I=hb$, before the polynomial normalization of the slow variables.
We claim that
\begin{equation}\label{eq:shape-product}
 \|\mathbf S_\lambda-\mathbf S\|_{C^3}
       +\|X_\lambda-X_\eta\|_{C^3}\leqslant C\eta^3 .
\end{equation}
Use the displacement bounds in the proof of \eqref{eq:clearance}
before taking the circular limit. The normalization fixes the exterior torus pointwise.
The change of frame is $\mathcal O(\lambda)$ and the fast displacements
are $\mathcal O(\lambda^3)$.
Lemma~\ref{lem:secular-NF} bounds the secular displacements of $z,\ell$
by $\mathcal O(\eta^3),\mathcal O(\eta^4)$, respectively.
For the polar map it is important to restrict the action domain
before comparing with $I=hb$. On the full polydisc the radial error
can be of order $\eta^2$. On $|I-hb|_\infty\leqslant\eta^4$ we have
\[
 \sqrt{I_j}=\eta\sqrt{b_j+\mathcal O(\eta^2)}
           =\eta\sqrt{b_j}+\mathcal O(\eta^3).
\]
The final tube of radius $4\lambda^{12}$ lies in this smaller domain,
even after the action shifts in \eqref{eq:nf-moves}, since
$4\lambda^{12}+C_{\mathsf K}\eta^6=o(\eta^4)$.
On the graph the slow flows and the displacement from the center
contribute at most
\[
 C\big(\eta^3+\eta^{-1}\eta^6+\eta^{-1}\lambda^{15}\big)
 =\mathcal O(\eta^3)
\]
by \eqref{eq:nf-moves}, \eqref{eq:actioninv} and \eqref{eq:actual}.
Here $|\partial_I z|\leqslant C/\eta$ and
$|\partial_\phi z|\leqslant C\eta$. The scaled Kepler chart has
bounded derivatives on the common strip. Cauchy's inequalities
on a smaller strip now prove \eqref{eq:shape-product}.

As before, $A_0$ denotes the principal plane, with its axes listed first.
For each transverse block $A$ write $\mathcal J_A$ for the two indices
$A+,A-$ of \eqref{eq:secular-circular} or for the one index of a
transverse line. The independent variables, including the eccentricity
variable, are
\[
 z_j=\eta\sqrt{b_j}\,\e^{-\ii\phi_j},
 \quad j\in\{\star\}\cup\bigcup_A\mathcal J_A,\quad
 0<b_-\leqslant b_j\leqslant b_+ .
\]
In formulas with a Cartesian index $j=3,\ldots,D$, $z_j$ denotes the
coordinate obtained by the inverse unitary transformation. With
$a_1=1/(\mu^2 M_{ab})$ the inner semimajor axis at $L=1$, we have
\begin{equation}\label{eq:shape-first}
 \begin{aligned}
 \pr_{A_0} X_\eta/a_1&=(\cos\ell,\sin\ell)+\mathcal{O}(\eta),\\
 X_{\eta,j}/a_1&=\sqrt2\Im(\e^{\ii\ell}\bar z_j)+\mathcal{O}(\eta^2),
                  &&3\leqslant j\leqslant D,\\
 |X_\eta|/a_1&=1-\sqrt2\Re(\e^{\ii\ell}\bar z_\star)+\mathcal{O}(\eta^2).
 \end{aligned}
\end{equation}
Indeed, the circle has phase $\ell$ with the chosen origin. The
plane of the ellipse satisfies
$B_{12}X_{\eta,j}=B_{1j}X_{\eta,2}-B_{2j}X_{\eta,1}$, where, by \eqref{eq:ch-biv},
$B_{12}=1+\mathcal{O}(\eta^2)$ and $B_{1j}+\ii B_{2j}=\sqrt2z_j+\mathcal{O}(\eta^3)$.
For the last expansion use
\[
 \frac{|X_\eta|}{a_1}
  =\frac{1-|e|^2}{1+e\cdot X_\eta/|X_\eta|},\quad
 e_1+\ii e_2=\sqrt2z_\star+\mathcal{O}(\eta^3),\quad |e|=\mathcal{O}(\eta).
\]
The remainders in \eqref{eq:shape-first} are uniform in $C^3$.

\begin{lem}\label{lem:shape-span}
For all sufficiently small $\lambda$, the positions on each constructed
torus span $\R^D$ as the angles vary. The $r$ angular momentum block
coefficients are nonzero and have pairwise distinct absolute values.
For some $c_1,c_2,c_3>0$ uniform in $\lambda$, the admissible center
and the frequency at this splitting, we have at every phase
\begin{equation}\label{eq:shape-sep}
 c_1\lambda^2\leqslant |q_a-q_b|\leqslant c_2\lambda^2,\quad
 |q_i-q_j|\geqslant c_3,\quad i<j,\ \{i,j\}\ne\{a,b\}.
\end{equation}
\end{lem}
\begin{proof}
Fix the exterior torus and the closed subbox chosen after
\eqref{eq:nf-dio}. The bounds in \eqref{eq:shape-product} and
\eqref{eq:shape-first} are uniform on this subbox, for all
$\nu\in\mathcal U_\lambda$ and, at the last splitting, for every
sequence allowed after \eqref{eq:localapp}. The endpoint
$\varepsilon_*(\lambda)$ in \eqref{eq:epsstar} is evaluated in the
chart of the chosen center.

In particular $a_1/2\leqslant |X_\lambda|\leqslant 2a_1$ for small
$\lambda$. Both $q_a$ and $q_b$ are within $2a_1\lambda^2$ of $q_c$.
Thus \eqref{eq:shape-sep} holds with $c_1=a_1/2$ and $c_2=2a_1$.
For $c_3$ take half the minimum mutual distance in $\mathbf S$.
The embedding of Lemma~\ref{lem:frame} takes values in $\Sigma$,
so the momentum blocks are nonzero with distinct absolute values.
For $D=s+2$ the new coefficient has absolute value $\lambda(1+o(1))$ by
\eqref{eq:ch-moment} and convergence to the principal circle.

Let $E$ be the span of all positions on the torus. Each velocity
is a limit of difference quotients in $E$. Hence $E$ contains the
momenta and, by \eqref{eq:mom}, the range of $C$. This range contains every coordinate rotation
plane. If $D$ is odd, the remaining line has index $j$ and
\eqref{eq:shape-product} and \eqref{eq:shape-first} imply
\[
 X_{\lambda,j}=a_1\eta\sqrt{2b_j}\sin(\ell+\phi_j)+\mathcal{O}(\eta^2).
\]
At $\ell+\phi_j=\pi/2$ this is nonzero since $b_j\geqslant b_->0$.
As $X_\lambda=\lambda^{-2}(q_a-q_b)\in E$, we have $E=\R^D$
also in odd dimension. Density yields the same span on every orbit.
\end{proof}

\subsubsection{Angle translations and the distance lattice}
For a continuous observable $F$ on a torus, set
\[
 \Delta_a F(x)=F(x+a)-F(x),\quad
 H(F)=\{a:\Delta_aF=0\},\quad
 \widetilde L(F)=(\Span_{\R}L(F))\cap\Z^d.
\]
Here $\widetilde L(F)$ is the saturation of $L(F)$. Consider the compact group $G_D$ of independent rotations in the $r$
coordinate planes, together with both signs on the remaining coordinate
line if $D$ is odd. Let $\mathcal H_D\subset\T^d$ be the subgroup of
translations it induces in the natural angles.

It remains to treat the reflection $\Upsilon$ of the remaining
line in odd dimension. By Lemma~\ref{lem:kepler} it fixes $\ell$
and negates the transverse variable $z_j$ of that line, hence
translates $\phi_j$ by $\pi$. If $D=s$ is odd, it also acts on the outer
angles by the translation already constructed. If $D=s+1$, it fixes
$E_o$ pointwise.

The reflection $\Upsilon$ fixes the block algebra $\mathfrak t$
pointwise under conjugation and preserves $\mathfrak t^\perp$.
By uniqueness in \eqref{eq:ch-align},
\[
 A(C_o,\Upsilon C_{ab}\Upsilon^\top,\lambda)
  =\Upsilon A(C_o,C_{ab},\lambda)\Upsilon^\top .
\]
The one-form used for the symplectic correction in
Lemma~\ref{lem:frame} is invariant, so the correcting vector field
commutes with $\Upsilon$. The averages, the projections on monomials and
the zero-mean solutions of the homological equations in
Sections~\ref{sec:avg} and~\ref{sec:nf} commute with this sign
change. Indeed on a monomial in $z,\bar z$ the sign change is scalar,
and after the passage to polar coordinates it is a translation.
The additional potential depends only on squared distances.
Thus we may apply the equivariance assertion of
Theorem~\ref{thm:local} to the full subgroup. By uniqueness in
Corollary~\ref{cor:localwhole}, the displacement with zero mean in the
angle components coincides with the one in \eqref{eq:actual}.
The cotangent change
of variables in \eqref{eq:shape-flat} also respects the translations,
since its graph displacement is invariant. This passes the action
to the next splitting. Its integer weights and the possible half-turn
are fixed independently of the current scale.
The resulting homomorphism $G_D\to\mathcal H_D$ is injective
by the spanning property in Lemma~\ref{lem:shape-span}. The identity component of $G_D$
acts by the $r$ independent axial translations. Write
$\mathfrak l=\operatorname{Lie}(\mathcal H_D)$.

Fix two distinct labels in the merged system. Denote their mutual distance
in $\mathbf S$ by $\varrho(\theta)$ and in $\mathbf S_\lambda$ by
$\varrho_\lambda$. Both are positive.
For a list $U=(U_i)$ put $\operatorname{Gr}(U)=(U_i\cdot U_j)_{ij}$.
Define
\[
 \GF_\lambda=\frac{\operatorname{Gr}(\mathbf S_\lambda,X_\lambda)}
                         {\varrho_\lambda^2},
 \quad
 \GF^0_\eta=\frac{\operatorname{Gr}(\mathbf S,X_\eta)}{\varrho^2}.
\]
By \eqref{eq:shape-product}, $\|\GF_\lambda-\GF^0_\eta\|_{C^1}
\leqslant C\eta^3$. Here the denominator stays bounded away from zero,
including at the first splitting.

After subtracting the barycenter, each vector in
$(\mathbf S_\lambda,X_\lambda)$ is a linear combination of the
physical positions with coefficients summing to zero. For such coefficients,
\[
 \Big(\sum_i a_iq_i\Big)\cdot\Big(\sum_j c_jq_j\Big)
       =-\frac{1}{2}\sum_{i,j}a_ic_j r_{ij}^2 .
\]
The entries of $\GF_\lambda$ are therefore ratios of linear forms in
the squared distances, with nonvanishing denominators. The common
factor in the normalized squared distances cancels in these ratios.
Consequently
\[
 \mathcal H_D\subset H(R)\subset H(S)\subset H(\GF_\lambda).
\]
Here $H(R)\subset H(S)$ follows from the barycentric identity for
$\mathcal I$ in Proposition~\ref{sh:normalized}.

\begin{lem}\label{lem:shape-kernel}
For all sufficiently small $\lambda$, all $a\in\T^d$ and $v\in\R^d$,
\begin{equation}\label{eq:shape-rank-bound}
 \begin{aligned}
 \|\Delta_a\GF_\lambda\|_\infty
       &\geqslant c\eta^2\ddist(a,\mathcal H_D),\\
 \|\partial_v\GF_\lambda\|_\infty
       &\geqslant c\eta^2\ddist(v,\mathfrak l).
 \end{aligned}
\end{equation}
The constant is uniform in the admissible centers and frequencies
at this splitting. In particular $H(\GF_\lambda)=\mathcal H_D$ and
$\partial_v\GF_\lambda\equiv0$ precisely for $v\in\mathfrak l$.
\end{lem}

\begin{proof}
Both Gram matrices are invariant under $\mathcal H_D$ by equivariance
of the product and the perturbed embedding. We first estimate
$\Delta=\|\Delta_a\GF^0_\eta\|_\infty$ for $a=(a_o,a_i)$.
The last diagonal entry $|X_\eta|^2/\varrho^2$ is bounded away from zero.
Taking its logarithm and averaging the difference separately in
$\theta$ and $w$, we obtain
\[
 \|\Delta_{a_o}\log \varrho\|_\infty+
 \|\Delta_{a_i}\log|X_\eta|\|_\infty\leqslant C\Delta ,
\]
since each difference has zero average in its own variables.
Multiplying by $\varrho^2$ recovers the unnormalized Gram matrix.
The squared mutual distances $D_o$ in $\mathbf S$ are linear
combinations of its entries. Hence
\begin{equation}\label{eq:shape-unnormalized}
 \|\Delta_a\operatorname{Gr}(\mathbf S,X_\eta)\|_\infty
       +\|\Delta_{a_o}D_o\|_\infty\leqslant C\Delta .
\end{equation}

By induction $H(D_o)=\mathcal H_s$. For the initial ellipse this
holds because the radius in \eqref{eq:outerdel} has a unique minimum
in $\ell_o$ modulo $2\pi$, leaving only translations of $g_o$.
On the fixed exterior torus,
\[
 \|\Delta_{\xi}D_o\|_\infty\geqslant c\,\ddist(\xi,\mathcal H_s).
\]
Indeed $\partial_v D_o\equiv0$ if and only if $tv\in H(D_o)$ for
every $t$. The derivative norm thus has a positive minimum on the
unit sphere normal to $\operatorname{Lie}(\mathcal H_s)$. Taylor's
formula proves the estimate near the subgroup, and compactness
proves it away from the subgroup.

Every symmetry of the outer system extends to $G_D$ by the identity on $E_o^\perp$,
since $s$ is even whenever the dimension increases. Subtracting a
lift of a nearest element of $\mathcal H_s$ from $a$, we may assume
$|a_o|\leqslant C\Delta$ without changing $\Delta$ or the distance to
$\mathcal H_D$. For each $w$ the mixed entries of
\eqref{eq:shape-unnormalized} now bound
$|\mathbf S_j(\theta)\cdot\Delta_{a_i}X_\eta(w)|$ by $C\Delta$,
since the change of $\mathbf S_j$ is $\mathcal O(\Delta)$.
Taking a basis of $E_o$ from the vectors $\mathbf S_j(\theta)$ at
different phases and using the last diagonal entry, we find
\begin{equation}\label{eq:shape-proj}
 \|\pr_{E_o}\Delta_{a_i}X_\eta\|_\infty+
 \|\Delta_{a_i}|X_\eta|\|_\infty\leqslant C\Delta .
\end{equation}

We now use \eqref{eq:shape-proj} to estimate the inner shifts.
Write $a_i=(a_\ell,(a_j)_j)$ and $|t|_{\T}=\ddist(t,2\pi\Z)$.
For every Fourier index $k$ of an observable $F$,
\[
 |k\cdot a_i|_{\T}\,|\widehat F(k)|
 \leqslant \frac{\pi}{2}\|\Delta_{a_i}F\|_\infty ,
\]
by the multiplier $\exp(\ii k\cdot a_i)-1$.
In \eqref{eq:shape-first} the coefficient of $\ell+\phi_\star$
in $|X_\eta|$ has modulus at least $c\eta$.
For $j\in\mathcal J_A$ with $A\subset E_o$ the vector coefficient
of $\ell+\phi_j$ in $\pr_A X_\eta$ has the same lower bound.
Indeed the unitary change in \eqref{eq:secular-circular} preserves
the norm of the leading coefficient, $a_1\eta\sqrt{b_j/2}$, and
the error is $\mathcal O(\eta^2)$ with $b_j\geqslant b_->0$.
Thus \eqref{eq:shape-proj} implies
\begin{equation}\label{eq:shape-visible}
 |a_\ell+a_j|_{\T}\leqslant C\eta^{-1}\Delta,\qquad
 j=\star\quad\text{or}\quad j\in\mathcal J_A,\ A\subset E_o.
\end{equation}

If $A_0\subset E_o$, the coefficient of $\ell$ in $\pr_{A_0}X_\eta$
is bounded away from zero, so $|a_\ell|_{\T}\leqslant C\Delta$.
For $D=s$ this controls all the shifts by \eqref{eq:shape-visible}.
For $D=s+1$ only the new line $j$ remains. Subtracting
$|\pr_{E_o}X_\eta|^2$ from $|X_\eta|^2$, we obtain
\[
 \|\Delta_{a_i}X_{\eta,j}^2\|_\infty\leqslant C\Delta,\qquad
 X_{\eta,j}^2/a_1^2=2\eta^2 b_j\sin^2(\ell+\phi_j)+\mathcal O(\eta^3).
\]
The coefficient at $2(\ell+\phi_j)$ has modulus at least $c\eta^2$.
Hence $a_\ell+a_j$ lies within $C\eta^{-2}\Delta$ of $\pi\Z$.
The reflection of this line supplies the shift by $\pi$.
If $D=s+2$, all transverse blocks lie in $E_o$. Subtract the principal
rotation $(0,a_\ell,-a_\ell,\ldots,-a_\ell)$ and apply
\eqref{eq:shape-visible} to the remaining components.
In every case $\ddist(a,\mathcal H_D)\leqslant C\eta^{-2}\Delta$.

Choose $a_*\in\mathcal H_D$ nearest to $a$. Both matrices are
$\mathcal H_D$-invariant, so their differences under $a$ equal
those under $a-a_*$. Applying the mean value inequality to
$\GF_\lambda-\GF^0_\eta$ along a shortest lift of $a-a_*$ yields
\[
 \|\Delta_a\GF_\lambda\|_\infty
 \geqslant \Delta-C\eta^3\ddist(a,\mathcal H_D)
 \geqslant(c_0-C\eta)\eta^2\ddist(a,\mathcal H_D).
\]
The coefficient $c_0-C\eta$ is at least $c_0/2$ uniformly for
small $\lambda$. Near zero the subgroup lifts locally to its Lie
algebra, so $\ddist(tv,\mathcal H_D)=|t|\ddist(v,\mathfrak l)$
for small $|t|$. Divide by $|t|$ and let $t\to0$. The difference
quotients converge uniformly by compactness of the torus.
\end{proof}

\begin{prop}\label{prop:shape-rank}
On each constructed torus, the Fourier indices of the joint position
vector generate $\Z^d$.
Each of the two lists
\[
 (r_{ij})_{i<j},\quad
 \left(r_{ij}/\sqrt{\textstyle\sum_k m_k|q_k|^2}\right)_{i<j},
 \quad r_{ij}=|q_i-q_j|,
\]
has joint frequency rank $d-r$.
\end{prop}
\begin{proof}
Proposition~\ref{prop:rank-bounds} proves the assertion for the positions.
For $F=R,S$, the inclusions preceding Lemma~\ref{lem:shape-kernel}
and the lemma itself imply $H(F)=\mathcal H_D$. Since this group
has dimension $r$, the lattice argument in Proposition~\ref{sh:gram}
yields joint frequency rank $d-r$.
\end{proof}

\begin{prop}\label{prop:finite-shape}
The charts and embeddings at each splitting can be chosen so that
on every resulting torus
\[
 H(R)=H(S)=\mathcal H_D,\quad L(R)=L(S),\quad
 [\widetilde L(R):L(R)]=2^{D-2r}.
\]
Consequently $\Gamma(R)=\Gamma(S)$, also when the additional inverse
power is included at the last splitting.
\end{prop}

\begin{proof}
The identity $H(R)=H(S)=\mathcal H_D$ proved above completes
the induction from the initial ellipse. By Fourier
uniqueness and Smith normal form, $L(F)$ is the annihilator of $H(F)$,
and $\widetilde L(F)$ is the annihilator of $H(F)^\circ$. Thus the
lattices for $R$ and $S$ coincide and the index equals the number of
components of $\mathcal H_D$. This number is $2^{D-2r}$ by faithfulness
of the $G_D$ action. A unimodular change of angles preserves equality and index.
\end{proof}

\subsubsection{The tidal field and completion of the induction}
The last condition to propagate is \eqref{eq:secular-NR}. The new
companion dominates the tidal field, and the first nonzero transverse
terms depend linearly on the free parameters $b_j$.

Suppose $a$ is the next body to be split, and $b$ its present companion,
of mass $m_b$. Use $u'_A$ and $C'_*$ for the tidal coefficients of
\eqref{eq:tidal-u} computed on the new Newtonian torus at $a$. With
$C_0=m_b\lambda^{-6}a_1^{-3}$, we claim
\begin{equation}\label{eq:shape-tide}
 \frac{C'_*}{C_0}=1+\mathcal{O}(\eta),\quad
 \frac{u'_{A_0}}{C_0}=\frac{3}{2}+\mathcal{O}(\eta),\quad
 \frac{u'_A}{C_0}=\frac{3h}{m_A}\sum_{j\in\mathcal J_A} b_j
                 +\mathcal{O}(\eta^3), \quad A\ne A_0,
\end{equation}
where $m_A=\dim A$ for the physical blocks already present.
Indeed, the contributions of the other bodies divided by $C_0$
are $\mathcal{O}(\lambda^6)$ by \eqref{eq:shape-sep}. The contribution of $b$
to $u'_A/C_0$ is
\[
 \frac{3}{m_A}
 \avg{\frac{|\pr_A X_\lambda|^2}{a_1^2}
               \left(\frac{a_1}{|X_\lambda|}\right)^5}.
\]
The last factor is $1+\mathcal{O}(\eta)$. For a transverse block
the first factor inside the average is $\mathcal O(\eta^2)$,
so replacing the last factor by one costs $\mathcal O(\eta^3)$.
We average over the natural angles $(\theta,\ell,\phi)$
parametrizing the torus in \eqref{eq:actual}, so no Jacobian
factor from $f$ enters the integral. Averaging the squares
in \eqref{eq:shape-first} over $\ell$ at fixed $\theta,\phi$ yields
\[
 \frac{1}{2\pi}\int_0^{2\pi}
    \frac{|\pr_A X_\lambda|^2}{a_1^2}\dd\ell
  =\sum_{j\in\mathcal J_A}|z_j|^2+\mathcal{O}(\eta^3)
  = h\sum_{j\in\mathcal J_A} b_j+\mathcal{O}(\eta^3).
\]
The sum is preserved by the unitary change of variables in each plane.
This proves \eqref{eq:shape-tide}. In particular $u'_{A_0}$ is
strictly larger than every other block coefficient, $u'_{A_0}-C'_* >0$,
and $u'_A>0$ on every other block already present.

We now use \eqref{eq:shape-tide} to choose the slow actions at each
splitting so as to avoid the finitely many resonances at the next one.

\begin{prop}\label{prop:shape-induction}
Fix an ordering of the positive masses and a Diophantine
frequency vector $\omega\in\R^{d_{\rm N}}$. In the successive splittings of
Section~\ref{sec:split} one can choose the intermediate scales and
centers so that the exterior hypotheses hold at every step.
With these choices fixed, for every sufficiently small final scale
there is an admissible center at which a unimodular change of angles
realizes the prescribed frequency $\omega$.
\end{prop}
\begin{proof}
Put $\widehat M_j=\sum_{l=j}^{N-1}m_l$. The step from $N_o$
to $N_o+1$ bodies, $2\leqslant N_o\leqslant N-1$, replaces
$\widehat M_{N_o-1}$ by $m_{N_o-1}$ and $\widehat M_{N_o}$.
Thus at each nonterminal step $m_a=\widehat M_{N_o}$ and
$m_b=m_{N_o-1}$ are fixed and positive.

Fix a common integer $\tau$ larger than all the dimensions $d$ and
at least the Diophantine exponent of the final vector $\omega$.
Choose $B,\mathsf K$ as in Sections~\ref{sec:nf} and~\ref{sec:select}.
No lower bound common to the small divisors at different steps is
required. At the first splitting \eqref{eq:secular-NR} is vacuous.
From the second splitting onwards assume the data of
Section~\ref{sec:split}, including \eqref{eq:secular-NR} and the
equality of the stabilizer of the outer distances with $\mathcal H_s$.

Suppose $N_o<N-1$. To impose \eqref{eq:secular-NR} at the next
splitting, first identify its principal plane. If the dimension
increases by two, the new plane is principal.
Otherwise $A_0$ remains principal by \eqref{eq:shape-tide},
since $u'_{A_0}>C'_*$ and $u'_{A_0}$ exceeds all other coefficients,
including the zero coefficient of any new line.
For each present transverse block put
\[
 B_A(b)=\frac1{m_A}\sum_{j\in\mathcal J_A}b_j .
\]
The sets $\mathcal J_A$ are disjoint and nonempty. Hence the
equalities $B_A=B_B$ for distinct blocks define proper hyperplanes.
Choose a closed subbox $\mathcal B_1\subset\operatorname{int}\mathcal B$
with nonempty interior on which all the $B_A$ are positive and
pairwise separated by a fixed constant. At the terminal step take
$\mathcal B_1=\mathcal B$. Apply Proposition~\ref{prop:nf} on
$\mathcal B_1$, choosing $b$ by \eqref{eq:nf-dio} before decreasing
$\lambda$.

At a nonterminal step, \eqref{eq:shape-tide} now yields
\[
 \frac{u'_A}{hC_0}=3B_A(b)+\mathcal O(\eta)
 \qquad(A\ne A_0)
\]
for the present transverse blocks. Their coefficients are distinct
and positive for all sufficiently small $\lambda$. A new line has
coefficient zero, and $u'_{A_0}/C_0$ tends to $3/2$. Thus all
transverse values at the next splitting are distinct, whether or
not the current principal plane remains principal. By
\eqref{eq:secular-planes} this is precisely the required separation.

At each intermediate stage the slab estimate in the proof of
Proposition~\ref{prop:arith-dilate} supplies a vector
$\sigma_0\in\mathcal U_\lambda$ satisfying \eqref{eq:arith-sigma0}
in the current dimension. Section~\ref{sec:select} then yields the new
torus. Its divisor constant need only be positive at the fixed scale. The symplectic
extension \eqref{eq:shape-flat}, Lemma~\ref{lem:shape-span} and
Propositions~\ref{prop:shape-rank} and~\ref{prop:finite-shape}
supply the remaining hypotheses for the next splitting, including
the identity for the distance stabilizer.
Keep this torus, its symplectic chart and its positive Diophantine
constant fixed at the next step.

At the last of the $N-2$ splittings, for every sufficiently small $\lambda$,
the selected center satisfies $|\xi_*|\leqslant C_1\lambda^{-3}$ by
\eqref{eq:nf-bounds}. Corollary~\ref{cor:arith-natural} therefore
supplies $\nu=\mathsf{U}_0\omega\in\mathcal U_\lambda$ at that scale.
For the physical embedding $K_\nu$ in the natural
angles set
\[
 K_\omega(\theta)=K_\nu(\mathsf{U}_0\theta),\quad
 \Phi^t K_\omega(\theta)=K_\omega(\theta+t\omega).
\]
A Fourier index $k$ becomes $\mathsf U_0^\top k$, with
$(\mathsf U_0^\top k)\cdot\omega=k\cdot\nu$. Since
$\mathsf U_0\in\GL(d,\Z)$, both the image and the time frequency
modules are unchanged. If the original strip has width $s'_1$,
the new width is at least $s'_1/\|\mathsf U_0\|_\infty>0$,
using the induced matrix norm.
\end{proof}

\subsection{Multiplicity and measure}\label{sec:measure}
To prove Theorem~\ref{thm:newton}, we first fix
the frequency and vary the last orbital scale for $H_{\rm N}$ or the
dilation for $H_\varepsilon$. For the measure assertions we fix the
scales and vary the frequency. Newtonian homogeneity then yields positive
surface measure on every negative energy level.

\subsubsection{Multiplicity at a prescribed frequency}
Fix the masses and a Diophantine frequency vector $\omega\in\R^{d_{\rm N}}$.
By Proposition~\ref{prop:shape-induction}, we can keep the penultimate
Newtonian system fixed and realize $\omega$ at every sufficiently small
final scale. Since the constants in \eqref{eq:shape-sep} are uniform
at this splitting, we can choose a decreasing sequence $\lambda_j\to0^+$
such that
\[
 c_2\lambda_{j+1}^2<c_1\lambda_j^2 .
\]
The last pair then has disjoint distance ranges on different tori.
This separates their images even modulo common orthogonal
transformations. Together, Lemma~\ref{lem:shape-span} and
Propositions~\ref{prop:shape-rank} and~\ref{prop:finite-shape}
establish \eqref{eq:N-claims}. The ranks attain the upper bounds of
Proposition~\ref{prop:rank-bounds}. This proves parts~\ref{it:exist}
and~\ref{it:ranks} of Theorem~\ref{thm:newton} for $H_{\rm N}$.

For the mixed potential, fix $\varepsilon>0$ and $\alpha>2$ and
keep the same frequency $\omega$. Choose a sufficiently small final Newtonian scale $\lambda$ and keep it
fixed. Proposition~\ref{prop:arith-dilate} allows the length factor
$\varpi$ to tend to infinity while the frequency in physical time
remains $\omega$. Put $t=\varpi^{3/2}$ and
$\mathscr D_\varpi(q,p)=(\varpi q,\varpi^{-1/2}p)$. Since $U_\beta(\varpi q)=\varpi^{-\beta}U_\beta(q)$, we have
\begin{equation}\label{eq:dilate}
 \begin{aligned}
 H_\varepsilon\circ\mathscr D_\varpi&=\varpi^{-1}H_{\delta_0},&
 \mathscr D_\varpi^*\Omega&=\varpi^{1/2}\Omega,&
 \delta_0&=\varepsilon \varpi^{1-\alpha},\\
 \Phi_{H_\varepsilon}^{s}\mathscr D_\varpi
 &=\mathscr D_\varpi\Phi_{H_{\delta_0}}^{s/t}.&&&
 \end{aligned}
\end{equation}
Indeed, the two scaling factors in the first line have ratio
$\varpi^{-1}/\varpi^{1/2}=t^{-1}$. Since $\alpha>2$, we may choose $t$ so
large that $\delta_0\leqslant\varepsilon_*(\lambda)$.
The last normal form and all estimates through \eqref{eq:actual}
then hold for $H_{\delta_0}$. To compensate for the factor $t^{-1}$ in the flow, use
Proposition~\ref{prop:arith-dilate} to choose
$\sigma_t=t\mathsf{U}_t\omega\in\mathcal U_\lambda$, with a divisor bound
independent of $t$. Let $K_t$ be the resulting physical embedding
with this natural frequency. For
$\widetilde K_t=\mathscr D_\varpi\circ K_t\circ \mathsf{U}_t$ we have
\[
 \Phi_{H_\varepsilon}^{s}\widetilde K_t(\theta)
 =\mathscr D_\varpi K_t(\mathsf{U}_t\theta+(s/t)\sigma_t)
 =\widetilde K_t(\theta+s\omega).
\]
The distance of the last pair now belongs to
$[\varpi c_1\lambda^2,\varpi c_2\lambda^2]$. A sequence with
$\varpi_{j+1}c_1>\varpi_jc_2$ separates all images. Constant dilation and the integral
reparametrization preserve the equality of the two frequency modules, the ranks,
the position span and the noncollision property. Thus
parts~\ref{it:exist} and~\ref{it:ranks} of Theorem~\ref{thm:newton}
also hold for $H_\varepsilon$.

\subsubsection{Phase volume and Newtonian energy surfaces}
Fix all scales, one admissible center and a single coefficient
$0\leqslant\delta_0\leqslant\varepsilon_*(\lambda)$. For $H_{\delta_0}$,
including $H_{\rm N}$ when $\delta_0=0$, work in the common coordinates
$(x,\mathsf{p})$ of the last splitting, before shifting the center to
$\mathsf{p}(\nu)$. We retain the divisor bound defining $\mathcal U_\lambda$
and halve the radius of the frequency ball. Thus we work on
\[
 \mathcal C=\{\sigma\in\R^d:|\sigma-\xi_*|\leqslant\lambda^{20}/4,\quad
 |k\cdot\sigma|\geqslant\lambda^B|k|_1^{-\tau'}\quad(0\ne k\in\Z^d)\}.
\]
This compact set has positive $d$-dimensional measure by the slab
estimate of Proposition~\ref{prop:arith-dilate}, since $\tau'\geqslant\tau$.
For each $\sigma\in\mathcal C$ denote the graph \eqref{eq:actual}
by $(f_\sigma,y_\sigma)$ and write $Y_\sigma=y_\sigma\circ f_\sigma^{-1}$.

\begin{lem}\label{lem:readfreq}
For $\sigma,\sigma'\in\mathcal C$ put
$\Delta\mathsf p=\mathsf p(\sigma')-\mathsf p(\sigma)$. Then
\begin{equation}\label{eq:inverse-measure}
 \sup_{x\in\T^d}|Y_{\sigma'}(x)-Y_\sigma(x)-\Delta\mathsf p|
 \leqslant C\lambda^B|\Delta\mathsf p|.
\end{equation}
For any points $Q,Q'$ on the respective graphs, in the product metric
with the flat metric on the angle torus,
\begin{equation}\label{eq:readfreq}
 |\sigma'-\sigma|\leqslant C\lambda^{-3}\operatorname{dist}(Q,Q').
\end{equation}
The constants are independent of the frequencies and phases.
\end{lem}
\begin{proof}
Write $p=\mathsf p(\sigma)$, $p'=\mathsf p(\sigma')$ and
$\Delta\sigma=\sigma'-\sigma$. The bounds following \eqref{eq:actioninv} imply
\[
 c\lambda^3|\Delta\sigma|\leqslant|\Delta\mathsf p|
 \leqslant C\lambda^{-5}|\Delta\sigma|.
\]
Let $F^\sigma$ be the residual operator $F_\infty$ of Section~\ref{sec:local}
for \eqref{eq:localapp} with $\nu=\sigma$ and limiting coefficient $\delta_0$.
By \eqref{eq:localgraph} and the remainder bound in \eqref{eq:localapp},
the displacements in \eqref{eq:actual} satisfy
\[
 |v_\sigma|_{s_1,q}+|v_{\sigma'}|_{s_1,q}
 \leqslant A_*:=C_0M_*^3\lambda^{\mathsf K-12}\leqslant M_*^{-a}.
\]
Both have zero mean angular displacement. We estimate the residual
of $w=v_{\sigma'}$ in the equation for $\sigma$.

Subtract $F^{\sigma'}(w)=0$ from $F^\sigma(w)$. The constant term
$\mathbb J(\sigma-\sigma',0)$ cancels
$(0,\nabla F_\lambda(p)-\nabla F_\lambda(p'))$.
The remaining terms from the transport operator and $H_0$ are
\[
 -\mathbb J D_{\Delta\sigma}w+
 \left(0,\lambda^{12}\int_0^1
 [F_\lambda''(p'+t\lambda^{12}w_P)-F_\lambda''(p+t\lambda^{12}w_P)]
 w_P\,\dd t\right).
\]
On the strip of width $s_1$ their sum is bounded by
$C A_*(|\Delta\sigma|+\lambda^9|\Delta\mathsf p|)$
by \eqref{eq:nf-bounds}. Here $q\geqslant1$ controls the first derivatives of $w$.
For the perturbation, the segment from $p$ to $p'$ lies within
$C\lambda^{15}$ of $\mathsf p_*$ by \eqref{eq:actioninv}.
Thus, on a fixed smaller tube in $(x,P)$ containing
$(\vartheta,0)+w(\vartheta)$, we may vary the center in a complex
neighborhood of this segment of radius $c\lambda^{12}$.
By \eqref{eq:epsstar} and Cauchy's inequalities, the derivative in
the center of
$\nabla_{x,P}[\lambda^{-12}\widehat R_\lambda(x,p+\lambda^{12}P)]$
is bounded by $C\lambda^{\mathsf K-24}$.

Passing from the supremum norm to the Fourier norm on the strip of
width $s_1/2$ costs a fixed factor, since
$\sum_k(1+|k|_1)^{q+2\tau'}\exp(-s_1|k|_1/2)<\infty$.
Consequently
\[
 |F^\sigma(w)|_{s_1/2,q+2\tau'}
 \leqslant C(\lambda^{-3} A_*+\lambda^{\mathsf K-24})|\Delta\mathsf p|.
\]
Applying \eqref{eq:stability} at the single frequency $\sigma$ yields
\[
 |w-v_\sigma|_{s_1/2,q}
 \leqslant CM_*^3(\lambda^{-3} A_*+\lambda^{\mathsf K-24})|\Delta\mathsf p|.
\]
No differentiation of the family with respect to $\sigma$ is required.

Fix $x=f_\sigma(\vartheta)$ and put $x'=f_{\sigma'}(\vartheta)$.
By \eqref{eq:actual}, $\|DY_{\sigma'}\|_\infty\leqslant C\lambda^{12}$
and $\operatorname{dist}_{\T^d}(x,x')\leqslant\|w-v_\sigma\|_\infty$.
It follows that
\[
 \begin{aligned}
 |Y_{\sigma'}(x)-Y_\sigma(x)-\Delta\mathsf p|
 &\leqslant |Y_{\sigma'}(x)-Y_{\sigma'}(x')|
             +\lambda^{12}|w_P(\vartheta)-v_{\sigma,P}(\vartheta)|\\
 &\leqslant C\lambda^{12}|w-v_\sigma|_{s_1/2,q}.
 \end{aligned}
\]
This proves \eqref{eq:inverse-measure}, since by \eqref{eq:ordering}
\[
 \lambda^{12} M_*^3(\lambda^{-3}A_*+\lambda^{\mathsf K-24})
 =O(M_*^6\lambda^{\mathsf K-3}+M_*^3\lambda^{\mathsf K-12})
 =o(\lambda^B).
\]
In particular, $|Y_{\sigma'}(x)-Y_\sigma(x)|\geqslant
\frac12|\Delta\mathsf p|$. For an arbitrary second angle $y$, the
bound on $DY_{\sigma'}$ now implies
\[
 c\lambda^3|\Delta\sigma|\leqslant
 |Y_{\sigma'}(y)-Y_\sigma(x)|+C\operatorname{dist}_{\T^d}(x,y),
\]
which proves \eqref{eq:readfreq}.
\end{proof}

By \eqref{eq:inverse-measure}, the upper bound on $|\Delta\mathsf p|$
and the uniform derivative bound, the map
$(x,\sigma)\mapsto(x,Y_\sigma(x))$ is Lipschitz on $\T^d\times\mathcal C$
for fixed $\lambda$. Its inverse is Lipschitz by \eqref{eq:readfreq}.
The image $\mathcal A$ is therefore compact and has positive section
volume, since $\mathcal C$ has positive measure.

Identify $\mathcal A$ with its image in $\Sigma$. By
Section~\ref{sec:split}, $A\mapsto Az$ maps $\mathfrak t^\perp$
isomorphically onto the symplectic orthogonal of $T_z\Sigma$.
Since $\Sigma$ is symplectic, the derivative $(A,v)\mapsto Az+v$
of $(A,z)\mapsto\exp(A)z$ at $(0,z)$ is an isomorphism. This map is
therefore a diffeomorphism on a product neighborhood of $(0,z)$.
Finitely many such neighborhoods cover $\{0\}\times\mathcal A$.
In one of them take the product of a small closed ball about $0$
in $\mathfrak t^\perp$ with a compact subset of $\mathcal A$ of
positive section volume. Its image $\mathcal K$ is compact and has
positive phase volume. Rotations preserve the conjugacy, ranks and
distance modules.
For fixed $\varepsilon>0$, one dilation \eqref{eq:dilate} with
$\delta_0\leqslant\varepsilon_*(\lambda)$ transfers the volume conclusion
from $H_{\delta_0}$ to $H_\varepsilon$.
This proves the phase volume assertion in
Theorem~\ref{thm:newton}\,\ref{it:measure}.
Appendix~\ref{sec:density} quantifies the relative measure in the
last action domain.

On each torus constructed above for $H^{(\beta)}=T-U_\beta$, the
energy $E$ is constant by conservation of energy and density of the
linear flow. Euler's identity and averaging over the angles yield
\[
 D_\omega^2\mathcal I=4T-2\beta U_\beta,\qquad
 2\avg T=\beta\avg{U_\beta},\qquad
 E=\frac{\beta-2}{2}\avg{U_\beta}.
\]
In particular the Newtonian tori have negative energy.
Since $\dd H_{\rm N}(q,p)[(q,0)]=U_1>0$, energy is a local coordinate.
Take $\mathcal K$ from the construction with $\delta_0=0$.
Apply Fubini's theorem in an energy chart meeting $\mathcal K$ in
positive volume. For some $E_*<0$ the compact slice
$\mathcal K\cap H_{\rm N}^{-1}(E_*)$ has positive induced surface
measure. For $E<0$ set $\varpi=E_*/E$ and
$\mathcal K_E=\mathscr D_\varpi(\mathcal K\cap H_{\rm N}^{-1}(E_*))$.
By \eqref{eq:dilate} with $\varepsilon=0$, the dilation is a
diffeomorphism between the two energy surfaces. Thus $\mathcal K_E$
is compact and has positive induced surface measure on $H_{\rm N}^{-1}(E)$.
Multiplying all frequencies by $\varpi^{-3/2}$ preserves the
Diophantine property, ranks and equality of the distance modules.
This proves the energy surface assertion and completes the proof of
Theorem~\ref{thm:newton}.\qed

\subsubsection{Multiplicity at fixed energy}
For either homogeneous potential, a dilation changes the energy and
multiplies all frequencies by the same positive factor. We can therefore
prescribe the direction of the frequency vector on a fixed energy surface.

\begin{cor}\label{cor:ray}
\resultmark{Corollary}{Multiplicity on a fixed energy surface}
In Theorem~\ref{thm:strong-properties} take $H=H_{\rm S}$, $E>0$, $d=d_{\rm S}$.
In Theorem~\ref{thm:newton} take $H=H_{\rm N}$, $E<0$, $d=d_{\rm N}$.
For every Diophantine frequency vector $\omega\in\R^d$, the level
$H=E$ contains infinitely many
pairwise disjoint collision-free analytic tori $K_j$, distinct modulo
rotations, with frequencies $c_j\omega$, $c_j>0$, and ranks
$\mathfrak r(Q)=d$, $\mathfrak r(R)=\mathfrak r(S)=d-r$.
\end{cor}
\begin{proof}
We first record the scaling shared by the homogeneous potentials.
For $H^{(\beta)}=T-U_\beta$ and $\varpi>0$, put
$\mathscr D_\varpi^{(\beta)}(q,p)=(\varpi q,\varpi^{-\beta/2}p)$. Then
\begin{equation}\label{eq:common-dilation}
 \begin{aligned}
 H^{(\beta)}\circ\mathscr D_\varpi^{(\beta)}&=\varpi^{-\beta}H^{(\beta)},&
 (\mathscr D_\varpi^{(\beta)})^*\Omega&=\varpi^{1-\beta/2}\Omega,\\
 \Phi_{H^{(\beta)}}^t\circ\mathscr D_\varpi^{(\beta)}
 &=\mathscr D_\varpi^{(\beta)}\circ
     \Phi_{H^{(\beta)}}^{\varpi^{-1-\beta/2}t}.
 \end{aligned}
\end{equation}
The time factor is the quotient of the two scaling factors.

To distinguish the tori after dilation, put
\[
 \chi(q)=\frac{\min_{i<j}r_{ij}}{\max_{i<j}r_{ij}}.
\]
This ratio is invariant under rotations and dilations. It has a
positive minimum on each collision-free torus. For $\beta=\alpha$
we have $\chi\leqslant r_{01}/r_{0n}\leqslant C\rho^{n-1}$ by
\eqref{app:separate}. For $\beta=1$, fixing the preceding system
in \eqref{eq:shape-sep} yields $\chi\leqslant(c_2/c_3)\lambda^2$.
Hence in either construction we can realize $\omega$ at successive
scales so small that the maximum of $\chi$ on each new torus lies
below its minimum on all earlier tori.

By the averaged identity above, each energy $E_j$ has the sign of
$E$. Taking $\varpi_j=(E_j/E)^{1/\beta}$ in \eqref{eq:common-dilation}
puts the $j$th torus on $H=E$ with frequency
$\varpi_j^{-1-\beta/2}\omega$. The Fourier indices and hence the
ranks are unchanged, and the disjoint ranges of $\chi$ still
separate the images.
\end{proof}

\subsubsection{Counting tori on a regular angular momentum section}
We now fix the entire frequency vector and allow the energy to vary.
On a regular angular momentum section, local uniqueness up to phase
translation yields a countability result under the twist condition.

\begin{prop}\label{prop:exact}
Let $d=d_{\rm N}$. Fix a Diophantine frequency vector $\omega\in\R^d$
and a regular
coordinate section $\Sigma$ as above, allowing the block coefficients
to vary. Consider the analytic Lagrangian tori in $\Sigma$ with
frequency $\omega$ that admit a real-analytic symplectic chart of the form
\eqref{eq:old-chart} with an invertible averaged Hessian in the actions. For $H_{\rm N}$
and for each fixed $H_\varepsilon$, the set of their distinct images
is countably infinite.
\end{prop}
\begin{proof}
For the lower bound we check that the infinitely many tori
constructed above belong to this class. An orthogonal change of coordinates
permutes the rotation planes and, if necessary, reverses individual
plane orientations. It takes the constructed tori to the chosen
ordering and signs of the regular section, preserving the Hamiltonian,
the symplectic form and all distances. The canonical substitution
$(\vartheta,J)=(\mathsf{U}\theta,\mathsf{U}^{-\top}I)$, $\mathsf{U}\in\GL(d,\Z)$, changes
$\avg A$ to $\mathsf{U}^{-1}\avg A \mathsf{U}^{-\top}$. Under dilation
\eqref{eq:dilate}, the new canonical action is $\varpi^{1/2}J$ and the
Hamiltonian is multiplied by $\varpi^{-1}$. Thus the averaged twist matrix is
multiplied by $\varpi^{-2}$ and remains invertible. Dilation also scales
$C$ by $\varpi^{1/2}$, preserving the regular section.

For the upper bound, select one parametrization of frequency
$\omega$ per image. Any conjugacy between two dense linear flows
has the form $\theta\mapsto \mathsf{U}\theta+\theta_0$ with $\mathsf{U}\in\GL(d,\Z)$.
Indeed its lift has the form $\mathsf{U}\theta+w(\theta)$ with $w$ periodic.
Along each orbit the conjugacy equation makes $w$ affine in time.
Boundedness forces its slope $D_\omega w$ to vanish, and density
makes $w$ constant. We can therefore adapt
the chart of a given torus to its selected parametrization. In this
chart the Hamiltonian is
$c+\omega\cdot J+\frac{1}{2}J^\top A(x)J+\mathcal{O}(|J|^3)$ with
$\det\avg A\ne0$. Fix an integer $p>2d+\tau$, where $\tau$ is a
Diophantine exponent of $\omega$. Any sufficiently $C^p$-close
parametrization has a lift $(\vartheta+u,V)$ in this chart, with
$u,V$ periodic and small in $C^p$. Hamilton's equations read
\[
 D_\omega V=\mathcal O(|V|^2),\qquad
 D_\omega u=A(\vartheta+u)V+\mathcal O(|V|^2).
\]
For $k\ne0$ we have two bounds,
\[
 |\widehat V(k)|\leqslant C|k|_1^\tau\|V\|_\infty^2,\qquad
 |\widehat V(k)|\leqslant C|k|_1^{-p}\|V\|_{C^p}.
\]
The first follows from the equation for $V$ and the Diophantine
inequality. For the second, integrate $p$ times by parts in a coordinate
with $|k_j|\geqslant |k|_1/d$. Taking the geometric mean and summing,
we obtain
\[
 \|V-\avg V\|_\infty
 \leqslant C\|V\|_\infty\|V\|_{C^p}^{1/2}
    \sum_{k\ne0}|k|_1^{-(p-\tau)/2}
 \leqslant C'\|V\|_\infty\|V\|_{C^p}^{1/2}.
\]
In the second equation write
\[
 A(\vartheta+u)V
 =A(\vartheta)\avg V+A(\vartheta)(V-\avg V)+\mathcal O(|u||V|).
\]
Averaging and using the invertibility of $\avg A$, we obtain
\[
 |\avg V|\leqslant C\big(\|V-\avg V\|_\infty+
  (\|u\|_\infty+\|V\|_\infty)\|V\|_\infty\big).
\]
Taking the $C^p$ neighborhood small enough, we obtain
$\|V\|_\infty\leqslant\frac12\|V\|_\infty$, hence $V=0$. Then $D_\omega u=0$, so $u$ is constant by density
and the images coincide. The selected parametrizations thus form a
discrete subset of the separable metric space of $C^p$ maps into
the ambient phase space. A countable base assigns a distinct
isolating open set to each member, proving countability.
\end{proof}
This upper bound uses both regularity of the section and invertibility
of the averaged twist matrix. In the full space with rotations counted, for
$D\geqslant 3$ a single constructed torus has a continuum of distinct rotated
images, since its angular momentum has a conjugacy orbit of dimension
$D(D-1)/2-r>0$. The lower bound by disjoint distance intervals does not
count these rotations.

\subsection{A nine-body model of the Solar System}\label{sec:solar}
Locatelli and Giorgilli~\cite{LocG} computed a Kolmogorov normal form
for a Sun--Jupiter--Saturn model. In Corollary~\ref{cor:solar} we fix the
masses of the Sun and the eight planetary systems. The orbital scales
are chosen in the construction and need not agree with the observed
semimajor axes.

For nine bodies moving in three dimensions, the barycentric
constraints leave $6\cdot9-6=48$ phase space coordinates.
Fixing the direction of the nonzero angular momentum while leaving
its magnitude free defines a $46$-dimensional symplectic section
(Section~\ref{sec:split}). Each constructed torus is Lagrangian
in this section and thus has dimension $d_{\rm N}=46/2=23$.
Every orbit is dense in its torus, so its closure has the same
dimension.

Neptune's orbit relative to the barycenter of the inner system contributes
the mean anomaly $\ell_o$ and the argument of periapsis $g_o$.
Each splitting adds three angles $\ell_i,\phi_{i,\star},\phi_{i,3}$
by \eqref{eq:nf-chart}, with $i=1,\ldots,7$ from Mercury to Uranus.
We use these symbols to label the components of the straightened
torus angle $\vartheta$ in \eqref{eq:shape-flat}.
\begin{center}
\small
\renewcommand{\arraystretch}{1.20}
\begin{tabularx}{\linewidth}{@{}lYlc@{}}
\toprule
Motion & Geometric meaning & Phases & Frequencies\\
\midrule
Orbital revolution & Motion around the Sun &
$\ell_o+g_o,\ \ell_i$ & $1+7=8$\\
Apsidal precession & Turning of the perihelion direction &
$g_o,\ -\phi_{i,\star}$ & $1+7=8$\\
Nodal precession & Turning of the line of nodes &
$-\phi_{i,3}$ & $7$\\
\midrule
\multicolumn{3}{@{}l}{Joint frequency rank of the nine barycentric positions}
& $8+8+7=23$\\
\multicolumn{3}{@{}l}{Joint frequency rank of the $36$ mutual distances}
& $23-1=22$\\
\bottomrule
\end{tabularx}
\end{center}
The phase rates in the first row are the projected mean angular velocities
in \eqref{eq:solar-rates}, as shown at the end of the proof of
Corollary~\ref{cor:solar}. For the inner Jacobi
orbits, \eqref{eq:shape-first} identifies the slow phases to leading
order. The radial correction is proportional to
$-\cos(\ell_i+\phi_{i,\star})$, placing periapsis at longitude
$-\phi_{i,\star}$. The height above the reference plane is proportional to $\sin(\ell_i+\phi_{i,3})$,
placing the ascending node at $-\phi_{i,3}$. Fixing the orientation of the
reference plane perpendicular to the total angular momentum removes
the common tilt of the eight planes, leaving seven relative
inclination modes.

Counting phases alone does not establish independence, as illustrated
by Herman's resonance among the classical linear secular frequencies~\cite[Remark~5.1(v)
and Proposition~7.1]{CP}. On our nonlinear tori,
$\dot\vartheta=\nu=\mathsf U_0\omega$ with $\mathsf U_0\in\GL(23,\Z)$
and $\omega$ Diophantine. Replacing $\ell_o$ by $\ell_o+g_o$ while
retaining $g_o$ and making the indicated sign changes is unimodular.
Thus all $23$ phase rates are rationally independent. The positions
generate $\Gamma(Q)=\Z^{23}\cdot\omega$ (Proposition~\ref{prop:shape-rank}).

Rotating all nine bodies about the angular momentum axis adds the
same angle to every phase in the table (Lemma~\ref{lem:kepler})
while preserving all mutual distances. By Lemma~\ref{lem:shape-kernel}
and Proposition~\ref{prop:shape-rank}, no other independent continuous
phase shift preserves the whole list, so its joint frequency rank
is $23-1=22$. Dividing all distances by $\sqrt{\mathcal I}$
preserves their full frequency module (Proposition~\ref{prop:finite-shape}).

For the mass ratios in Corollary~\ref{cor:solar}, let $\tilde m_i$
denote the physical mass of body $i$, with
$\tilde m_0$ the mass of the Sun, and let $G$ be the gravitational
constant in physical units. Put
\[
 L_0=149597870.7\ {\rm km},\quad
 T_0=\sqrt{\frac{L_0^3}{G\tilde m_0}}\simeq58.13244087\ {\rm days},
 \quad m_i=\frac{\tilde m_i}{\tilde m_0}.
\]
With $L_0$, $T_0$ and $\tilde m_0$ as units of length, time and mass,
the equations take the form \eqref{eq:N} with $m_0=1$.
We compute the mass ratios directly from the DE440 gravitational
parameters $G\tilde m_i$ tabulated by the Jet Propulsion Laboratory~\cite{JPL}.
For the Earth--Moon pair we use the sum $398600.435507+4902.800118$
and for Mars through Neptune the listed system values.
We treat the nine centers as point masses and omit Pluto.
\begin{center}
\begin{tabular}{@{}lrr@{}}
\toprule
Label & $G\tilde m_i$ ($\mathrm{km}^3\,\mathrm{s}^{-2}$) & $m_i$ (rounded)\\
\midrule
Sun & $132712440041.279419$ & $1$\\
Mercury & $22031.868551$ & $1.660120825\times 10^{-7}$\\
Venus & $324858.592000$ & $2.447838288\times 10^{-6}$\\
Earth--Moon & $403503.235625$ & $3.040432649\times 10^{-6}$\\
Mars system & $42828.375816$ & $3.227156083\times 10^{-7}$\\
Jupiter system & $126712764.100000$ & $9.547919099\times 10^{-4}$\\
Saturn system & $37940584.841800$ & $2.858856700\times 10^{-4}$\\
Uranus system & $5794556.400000$ & $4.366249613\times 10^{-5}$\\
Neptune system & $6836527.100580$ & $5.151383773\times 10^{-5}$\\
\bottomrule
\end{tabular}
\end{center}

\begin{proof}[Proof of Corollary~\ref{cor:solar}]
With $n=8$, $D=3$ and $r=1$, Theorem~\ref{thm:newton} proves
the multiplicity, rank and measure assertions. To prove
\eqref{eq:solar-shells} and \eqref{eq:solar-rates}, fix $0<\delta<1/3$.
With the labels in the table, apply Proposition~\ref{prop:shape-induction}
to $(m_8,m_7,\ldots,m_1,m_0)$. For $0\leqslant i\leqslant8$ represent
the cluster of bodies $0,\ldots,i$ by its mass $M_i$ at its barycenter
$C_i$. Start with Neptune and the cluster of mass $M_7$. For
$i=7,6,\ldots,1$ split $M_i$ into the planet of mass $m_i$ and the
remaining cluster of mass $M_{i-1}$. The last split separates
Mercury from the Sun, so $C_0=q_0$.

In dimension three each principal circle can be taken in the same
oriented coordinate plane. Write $u(x)=(\cos x,\sin x,0)$ in this
frame. At an intermediate stage with cluster $C_i$ we impose, for
each already separated planet $j>i$,
\begin{equation}\label{eq:solar-ind}
 \begin{aligned}
 &\sup_\vartheta\left|
   \frac{q_j-C_i}{A_j}-u(k_j\cdot\vartheta+\gamma_j)\right|<\delta,\\
 &\Omega_j=k_j\cdot\nu>0,\quad
   \left|\frac{\Omega_j^2 A_j^3}{M_j}-1\right|<\delta .
 \end{aligned}
\end{equation}
Here $\vartheta$ denotes the vector of natural angles, $\nu$ its
frequency and $\gamma_j$ a constant phase. We require the integer vectors
$k_j$ to be linearly independent and the consecutive radii to
satisfy the first inequality of \eqref{eq:solar-shells} whenever both have been selected.

On the outer ellipse take $G_o=1$, $L_o^*=(1-e_o^2)^{-1/2}$ with
$e_o>0$ sufficiently small, and $A_8=a_o$ as in
\eqref{eq:outerdel}. On the two-angle Kepler family the exterior
vector, up to a constant choice of orientation, satisfies
\[
 \frac{q_8-C_7}{A_8}=u(\ell_o+g_o+\gamma_8)+\mathcal{O}(e_o),\quad
 K_o'(L_o^*)=\sqrt{\frac{M_8}{A_8^3}} .
\]
Indeed $|E_o-\ell_o|\leqslant e_o$ and the expression for
$\exp(\ii f_o)$ in \eqref{eq:outerdel} differs uniformly from
$\exp(\ii E_o)$ by $\mathcal{O}(e_o)$. Thus \eqref{eq:solar-ind}
holds for $k_8=(1,1)$ and $\nu=(K_o'(L_o^*),0)$. The outer ellipse
is kept noncircular in applying Lemma~\ref{lem:secular-twist}.

Suppose the strict inequalities hold for the outer bodies.
At split $i$, use a new parameter $\lambda$ and write
$\mu_i=m_iM_{i-1}/M_i$ for the reduced mass. Taking $m_a=M_{i-1}$ and $m_b=m_i$ in \eqref{eq:ch-jac},
we have $x=C_{i-1}-q_i$. We absorb the minus sign in $q_i-C_{i-1}$
by adding $\pi$ to the constant phase. By \eqref{eq:ch-en}, \eqref{eq:shape-product} and
\eqref{eq:shape-first},
\[
 A_i=\frac{\lambda^2}{\mu_i^2 M_i},\quad
 \frac{q_i-C_{i-1}}{A_i}=u(\ell+\gamma_i)+\mathcal{O}(\lambda^{1/8}),
 \quad |C_i-C_{i-1}|=\frac{m_i}{M_i}|q_i-C_{i-1}| .
\]
The center displacement tends uniformly to zero. By convergence
of the merged positions, for $j>i$ the new vectors $q_j-C_{i-1}$
converge uniformly to $q_j-C_i$ on the preceding torus, pulled back
by projection onto its angles.

The corresponding assertion about frequencies follows from
\eqref{eq:nf-chart}, \eqref{eq:nf-integrable} and \eqref{eq:nf-E}.
Indeed $F_\lambda=F_{\rm f}+\lambda^3A+E_\lambda$,
$|\nu-\nabla F_\lambda(\mathsf{p}_*)|\leqslant\lambda^{20}/2$, and hence
\[
 \begin{aligned}
 \nu_\ell&=\lambda^{-3}\mu_i^3 M_i^2+\mathcal{O}(\lambda^3),&
 \frac{\nu_\ell^2 A_i^3}{M_i}&=1+\mathcal{O}(\lambda^6),\\
 (\nu_{\ell_o},\nu_{g_o})&\to(K_o'(L_o^*),0)
      &&\text{at the first split},\\
 \nu_\theta&\to\Omega &&\text{at every subsequent split}.
 \end{aligned}
\]
Here $\nu_\theta$ denotes the components of $\nu$ along the outer
angles $\theta$, and $\Omega$ is the frequency vector of the preceding
torus. In particular $\nu_\ell>0$ for small $\lambda$. Extend the
integer vectors already chosen by zero on the new angles and take $k_i$ to be the coordinate
vector of $\ell$. This preserves independence. All previously imposed
inequalities are strict. After making the finite choices required in
Proposition~\ref{prop:shape-induction}, we may thus take $\lambda$
small enough to preserve them and to ensure
$A_i<\delta A_{i+1}$ and \eqref{eq:solar-ind} for the new planet.
At the last split, the prescribed $\omega$ can be realized at
arbitrarily small scales with all preceding choices fixed. The
separation argument in Section~\ref{sec:measure} then yields infinitely
many disjoint images, distinct modulo rotations.

At the final split $C_0=q_0$. Identify the oriented plane with $\C$
and put $z_j=\Pi(q_j-q_0)/A_j$. By \eqref{eq:solar-ind},
\[
 \big|z_j(\vartheta)\exp(-\ii(k_j\cdot\vartheta+\gamma_j))-1\big|<\delta<1 .
\]
Hence $z_j$ never vanishes and
$z_j(\vartheta)\exp(-\ii(k_j\cdot\vartheta+\gamma_j))$ lies in the
right half-plane, with bounded continuous argument $\beta_j$. Along any orbit,
\[
 \psi_j(t)-\psi_j(0)
  =(k_j\cdot\nu)t+\beta_j(\vartheta+t\nu)-\beta_j(\vartheta).
\]
Dividing by $t$ and passing to the limit identifies the mean angular
velocities with the positive rates $k_j\cdot\nu$ in \eqref{eq:solar-ind}.
They are rationally independent since $\nu=\mathsf U_0\omega$ is
nonresonant and the $k_j$ are independent. The reverse triangle
inequality in \eqref{eq:solar-ind} proves \eqref{eq:solar-shells}.
The radial intervals are disjoint since $\delta(1+\delta)<1-\delta$.
\end{proof}

\clearpage
\appendix
\refstepcounter{section}
\section*{Appendix \thesection. Relative measure in the last action domain}\label{sec:density}
\addcontentsline{toc}{section}{Appendix \thesection. Relative measure in the last action domain}

Theorem~\ref{thm:newton}\,\ref{it:measure} asserts positive volume in phase space.
Here we estimate the fraction of the last action domain covered by
the graphs at each fixed angle. This domain shrinks with $\lambda$.
Fix the preceding scales and an admissible center $b$ in
\eqref{eq:nf-scales}. For each sufficiently small $\lambda$, use
the corresponding chart of Proposition~\ref{prop:nf}.
Fix $0\leqslant\delta_0\leqslant\varepsilon_*(\lambda)$ throughout
the frequency family. The bounds below are uniform in this choice.
\begin{cor}\label{cor:local-density}
Let $R=\lambda^{20}/4$, $B_R=\overline B_R(\xi_*)$ and
$\mathcal C=B_R\cap\mathcal U_\lambda$ as in Section~\ref{sec:measure}.
Thus $\sigma\in B_R$ belongs to $\mathcal C$ precisely when
$|k\cdot\sigma|\geqslant\lambda^B|k|_1^{-\tau'}$ for all $0\ne k\in\Z^d$.
Set
$\mathcal D_\lambda=\mathsf{p}(B_R)$, with $\mathsf{p}$ as in \eqref{eq:actioninv}.
For each $\sigma\in\mathcal C$ choose a graph \eqref{eq:actual} and
write $Y_\sigma(x)=y_\sigma(f_\sigma^{-1}(x))$.
Uniformly for $x\in\T^d$ and $\sigma,\sigma'\in\mathcal C$,
\begin{equation}\label{eq:shape-graphdiff}
 |Y_{\sigma'}(x)-Y_\sigma(x)-(\mathsf{p}(\sigma')-\mathsf{p}(\sigma))|
 \leqslant C\lambda^B|\mathsf{p}(\sigma')-\mathsf{p}(\sigma)|.
\end{equation}
For each fixed sufficiently small $\lambda$ and every $x\in\T^d$,
the map $\sigma\mapsto Y_\sigma(x)$ is bi-Lipschitz on $\mathcal C$.
At this angle the graphs cover a subset of $\mathcal D_\lambda$
of relative Lebesgue measure at least $1-C\lambda^{B-20}$. Moreover, for
every $\bar{\mathsf{p}}\in\mathcal D_\lambda$ there exists
$\sigma\in\mathcal C$, independent of $x$, such that
\[
  \sup_{x\in\T^d}|Y_\sigma(x)-\bar{\mathsf{p}}|\leqslant C\lambda^{B-5}.
\]
\end{cor}
\begin{proof}
Fix $\sigma\in\mathcal C$. By \eqref{eq:actual},
$\|v\|_{H^q}\leqslant C M_*^{3-100a}\leqslant M_*^{-a}$.
If $a_0=\langle v_\beta\rangle$, translating the parameter replaces
$v(\vartheta)$ by $v(\vartheta-a_0)-(a_0,0)$. This removes the
mean angular displacement without increasing the norm or changing
the image. Corollary~\ref{cor:localwhole} now determines the
normalized displacement uniquely. Thus the graph $Y_\sigma$ is
independent of the choice made at this frequency.
Lemma~\ref{lem:readfreq} and the bounds following \eqref{eq:actioninv}
imply \eqref{eq:shape-graphdiff} and the bi-Lipschitz assertion.

To control the boundary, put
$\mathcal C^-=\mathcal C\cap\overline B_{R-\lambda^B}(\xi_*)$.
For $\sigma\in\mathcal C^-$, \eqref{eq:actual} and \eqref{eq:nf-bounds} imply
\[
 |\nabla F_\lambda(Y_\sigma(x))-\sigma|
 \leqslant C\lambda^{-3}\|Y_\sigma-\mathsf{p}(\sigma)\|_\infty
 \leqslant C\lambda^9 M_*^{3-100a}<\lambda^B .
\]
Thus $\nabla F_\lambda(Y_\sigma(x))\in B_R$. Since $Y_\sigma(x)$
belongs to the ball of uniqueness in \eqref{eq:actioninv}, it lies
in $\mathcal D_\lambda$.

The boundary layer and the excluded slabs together have relative
volume $O(\lambda^B/R)$ in $B_R$ by Proposition~\ref{prop:arith-dilate}.
We transfer this estimate to the missing part of the action domain.
Indeed, with $T=F_\lambda''(\mathsf p_*)$, \eqref{eq:actioninv} and
\eqref{eq:nf-bounds} imply uniformly on $B_R$ that
\[
 \|T^{-1}F_\lambda''(\mathsf{p}(\sigma))-I\|\leqslant C\lambda^7,\qquad
 |\det D\mathsf{p}(\sigma)|=|\det T|^{-1}(1+O(\lambda^7)).
\]
The ratio of the largest to the smallest Jacobian is therefore
bounded by two. Changing variables on $B_R\setminus\mathcal C^-$ yields
\[
 \vol(\mathcal D_\lambda\setminus\mathsf p(\mathcal C^-))
 \leqslant C\lambda^{B-20}\vol(\mathcal D_\lambda).
\]
By \eqref{eq:shape-graphdiff}, the inverse of
$\mathsf{p}(\sigma)\mapsto Y_\sigma(x)$ has Lipschitz constant at most
$(1-C\lambda^B)^{-1}$. Applying the Lipschitz inequality for
$d$-dimensional Hausdorff measure, which is proportional to Lebesgue
measure on $\R^d$, we obtain
\[
 \vol\{Y_\sigma(x):\sigma\in\mathcal C^-\}
 \geqslant (1-C\lambda^B)^d\vol(\mathsf{p}(\mathcal C^-))
 \geqslant (1-C'\lambda^{B-20})\vol(\mathcal D_\lambda).
\]

Finally, fix $\bar{\mathsf{p}}=\mathsf{p}(\bar\sigma)$
with $\bar\sigma\in B_R$. Let $r_\lambda=A\lambda^B$ for a fixed
large $A$, and put
\[
 \xi'=\xi_*+(1-r_\lambda/R)(\bar\sigma-\xi_*).
\]
Then $\overline B_{r_\lambda}(\xi')\subset B_R$ and
$|\xi'-\bar\sigma|\leqslant r_\lambda$.
By the slab estimate in Proposition~\ref{prop:arith-dilate}, the
relative measure excluded from this smaller ball is at most
\[
 C_d\frac{\lambda^B}{r_\lambda}
       \sum_{k\in\Z^d\setminus\{0\}}|k|_1^{-\tau'-1}<1
\]
if $A$ is sufficiently large. Choose
$\sigma\in\mathcal C\cap\overline B_{r_\lambda}(\xi')$. Its distance from
$\bar\sigma$ is at most $2r_\lambda=2A\lambda^B$. Applying the
inverse frequency bound \eqref{eq:actioninv} and the graph estimate
\eqref{eq:actual}, we obtain
\[
 \sup_{x\in\T^d}|Y_\sigma(x)-\bar{\mathsf{p}}|
 \leqslant C\lambda^{12}M_*^{3-100a}
         +2C\lambda^{-5}r_\lambda\leqslant C'\lambda^{B-5}.
\]
\end{proof}

\clearpage
\refstepcounter{section}
\section*{Appendix \thesection. Distance to a Newtonian torus}\label{sec:locate}
\addcontentsline{toc}{section}{Appendix \thesection. Distance to a Newtonian torus}

A single grid suffices to estimate the residual of the invariance equation and the distance
from a Cartesian state $z_*$ to a Newtonian torus. For related a posteriori
estimates see~\cite{FLS,HL,LlGJV}.

Fix the last splitting, take $\delta_0=0$ and choose a frequency
$\nu$ in the ball $|\nu-\xi_*|\leqslant\lambda^{20}/2$ satisfying
$|k\cdot\nu|\geqslant\lambda^B |k|_1^{-\tau'}$ for all $0\ne k\in\Z^d$.
In \eqref{eq:localapp} put $M=M_*$ and write
\[
 \widehat\Psi(x,P)=\Psi_\lambda(x,\mathsf p(\nu)+\lambda^{12}P),
 \qquad Y_w(\theta)=(\theta,0)+w(\theta),\qquad K_w=\widehat\Psi\circ Y_w .
\]
For $v$ in \eqref{eq:actual} set $\mathcal T_\nu=K_v(\T^d)$.
Use Euclidean distances in fixed physical units. Let $L_\Psi$ bound
$\|D\widehat\Psi\|$ on the real domain $|P|_\infty\leqslant 1/4$,
which contains both graphs below for large $M$ by Sobolev embedding.

\begin{prop}\label{prop:locate}
Let $w\in Z$ satisfy $\|w\|_{H^q}\leqslant M^{-a}$. Suppose the full residual
\[
 F=\mathbb J D_\nu Y_w-\nabla(H_0+R)(Y_w)
\]
is holomorphic and bounded by $A$ on $|\Im\theta|_\infty<u$ for some $u>0$.
For $J\in\mathbb N$, $J\geqslant1$, let $\mathcal G_J=(2\pi/J)\{0,\ldots,J-1\}^d$
and define $d_J,E_J\geqslant0$ by
\[
 d_J=\min_{\theta\in\mathcal G_J}|K_w(\theta)-z_*|,
 \qquad E_J^2=J^{-d}\sum_{\theta\in\mathcal G_J}|F(\theta)|^2
 +A^2\left[\left(\frac{1+\e^{-Ju}}{1-\e^{-Ju}}\right)^d-1\right].
\]
With $C$ as in \eqref{eq:localerror} for $\tau=\tau'$, set
\[
 r=2M^{-a},\quad e_J=\big(CM^3r^{2\tau'/q}E_J\big)^{q/(q+2\tau')},
 \quad \Delta_J=L_\Psi C_q\sqrt{r e_J},\quad
 C_q^2=\sum_{k\in\Z^d}(1+|k|_1)^{-q}.
\]
For $L_w=L_\Psi(1+\|Dw\|_\infty)$ we have
\begin{equation}\label{eq:loc-window}
 d_J-\pi\sqrt d\,L_w/J-\Delta_J
 \leqslant\ddist(z_*,\mathcal T_\nu)\leqslant d_J+\Delta_J .
\end{equation}
\end{prop}
\begin{proof}
Since $F$ is real on $\T^d$, the holomorphic function $g=F^\top F$
equals $|F|^2$ there and satisfies $|g|\leqslant A^2$ on the strip.
Contour translation yields $|\widehat g(k)|\leqslant A^2\e^{-u|k|_1}$.
The average of $\e^{\ii k\cdot\theta}$ over $\mathcal G_J$ is one for
$k\in J\Z^d$ and zero otherwise. Termwise averaging of the absolutely
convergent Fourier series therefore yields $\sum_{k\in\Z^d}\widehat g(Jk)$.
Summing the geometric series over $k\ne0$ bounds the difference from
$\widehat g(0)=\|F\|_{L^2}^2$ by the last term in $E_J^2$.

Thus $\|F\|_{L^2}\leqslant E_J$ and \eqref{eq:localerror} implies
$\|w-v\|_{L^2}\leqslant e_J$.
Since $\|w-v\|_{H^q}\leqslant r$, Cauchy--Schwarz and interpolation yield
\[
 \|w-v\|_\infty\leqslant C_q\|w-v\|_{H^{q/2}}
 \leqslant C_q\sqrt{r e_J},\qquad
 \|K_w-K_v\|_\infty\leqslant\Delta_J .
\]
Rounding each angle to the nearest grid value moves a phase by
at most $\pi\sqrt d/J$.
As $\|DK_w\|_\infty\leqslant L_w$, the distance from $z_*$ to $K_w(\T^d)$
lies between $d_J-\pi\sqrt d\,L_w/J$ and $d_J$.
The triangle inequality proves \eqref{eq:loc-window}.
\end{proof}

With certified bounds on the constants and samples, \eqref{eq:loc-window}
proves that $\mathcal T_\nu$ meets $B_\epsilon(z_*)$ if the upper bound is
less than $\epsilon$, and misses it if the lower bound exceeds $\epsilon$.

\clearpage
\phantomsection

\end{document}